\documentclass[12pt,a4paper, oneside]{book}
\usepackage[utf8]{inputenc}
\usepackage[numbers]{natbib}
\usepackage[T1]{fontenc}
\usepackage[french, main=english]{babel} 
\usepackage{lineno}
\usepackage{graphicx}
\usepackage{multicol}
\usepackage[most]{tcolorbox}
\usepackage{nccmath}
\usepackage{empheq} 
\usepackage[default,oldstyle, scale=.95]{opensans} 
\usepackage{amsmath}
\usepackage{amsfonts}
\usepackage{amssymb}
\usepackage{algorithm}
\usepackage{algpseudocode}
\usepackage{tabularx}

\algnewcommand{\Inputs}[1]{%
  \State \textbf{Inputs:}
  \Statex \hspace*{\algorithmicindent}\parbox[t]{.8\linewidth}{\raggedright #1}
}
\algnewcommand{\Initialize}[1]{%
  \State \textbf{Initialize}
  \Statex \hspace*{\algorithmicindent}\parbox[t]{.8\linewidth}{\raggedright #1}
}

\usepackage{amsthm}
\usepackage{stmaryrd} 
\usepackage{caption}
\usepackage{subcaption}
\usepackage{float}
\usepackage{xcolor} 
\definecolor{Prune}{RGB}{99,0,60} 
\definecolor{B1}{RGB}{49,62,72} 
\definecolor{C1}{RGB}{124,135,143}
\definecolor{D1}{RGB}{213,218,223}
\definecolor{A2}{RGB}{198,11,70}
\definecolor{B2}{RGB}{237,20,91}
\definecolor{C2}{RGB}{238,52,35}
\definecolor{D2}{RGB}{243,115,32}
\definecolor{A3}{RGB}{124,42,144}
\definecolor{B3}{RGB}{125,106,175}
\definecolor{C3}{RGB}{198,103,29}
\definecolor{D3}{RGB}{254,188,24}
\definecolor{A4}{RGB}{0,78,125}
\definecolor{B4}{RGB}{14,135,201}
\definecolor{C4}{RGB}{0,148,181}
\definecolor{D4}{RGB}{70,195,210}
\definecolor{A5}{RGB}{0,128,122}
\definecolor{B5}{RGB}{64,183,105}
\definecolor{C5}{RGB}{140,198,62}
\definecolor{D5}{RGB}{213,223,61}
\usepackage{mdframed}
\usepackage{multirow} 
\usepackage{multicol} 
\usepackage{tikz}
\usetikzlibrary{arrows, arrows.meta, positioning, fit, calc}
\tikzstyle{int}=[draw, , minimum size=7em]
\tikzstyle{init} = [pin edge={to-,thin,black}]
\usepackage{algorithmicx}
\usepackage[absolute]{textpos} 
\usepackage{colortbl}
\usepackage{array}
\usepackage{geometry}
\usepackage{titlesec}
\usepackage{hyperref}
\usepackage{microtype}
\usepackage{xurl}
\usepackage{bibentry}
\hypersetup{ 
    colorlinks=true,
    linkcolor=black,
    urlcolor=A5}

\newtheorem{theorem}{Theorem}[chapter]
\newtheorem*{theorem*}{Theorem}
\newtheorem{lemma}[theorem]{Lemma}
\theoremstyle{definition}
\newtheorem{definition}[theorem]{Definition}
\newtheorem{assumption}[theorem]{Assumption}
\theoremstyle{plain}
\newtheorem{remark}[theorem]{Remark}
\newtheorem*{remark*}{Remark}

\DeclareMathOperator*{\argmin}{arg\,min}

\DeclareMathOperator\erf{erf}
\DeclareMathOperator\sign{sign}
\DeclareMathOperator{\ReLU}{ReLU}
\DeclareMathOperator{\sigmoid}{sigmoid}
\DeclareMathOperator{\softmax}{softmax}
\DeclareMathOperator{\MSE}{MSE}

\def\nbR{\mathbb{R}}

\makeatletter
\newcases{nocases}
  {\quad}
  {$\m@th\displaystyle{##}$\hfil}
  {$\m@th\displaystyle{##}$\hfil}
  {.}{.}
\makeatother

\iffalse  
\newcommand{\comments}[1]{\footnote{\textcolor{blue}{\textit{#1}}}}
\newcommand{\AV}[1]{\textcolor{red}{#1}}

\else
\newcommand{\comments}[1]{}
\newcommand{\AV}[1]{#1}

\fi

\begin{document}
\nobibliography*

\begin{titlepage}

\newgeometry{left=6cm,bottom=2cm, top=1cm, right=1cm}

\tikz[remember picture,overlay] \node[opacity=1,inner sep=0pt] at
(-13mm,-135mm){\includegraphics{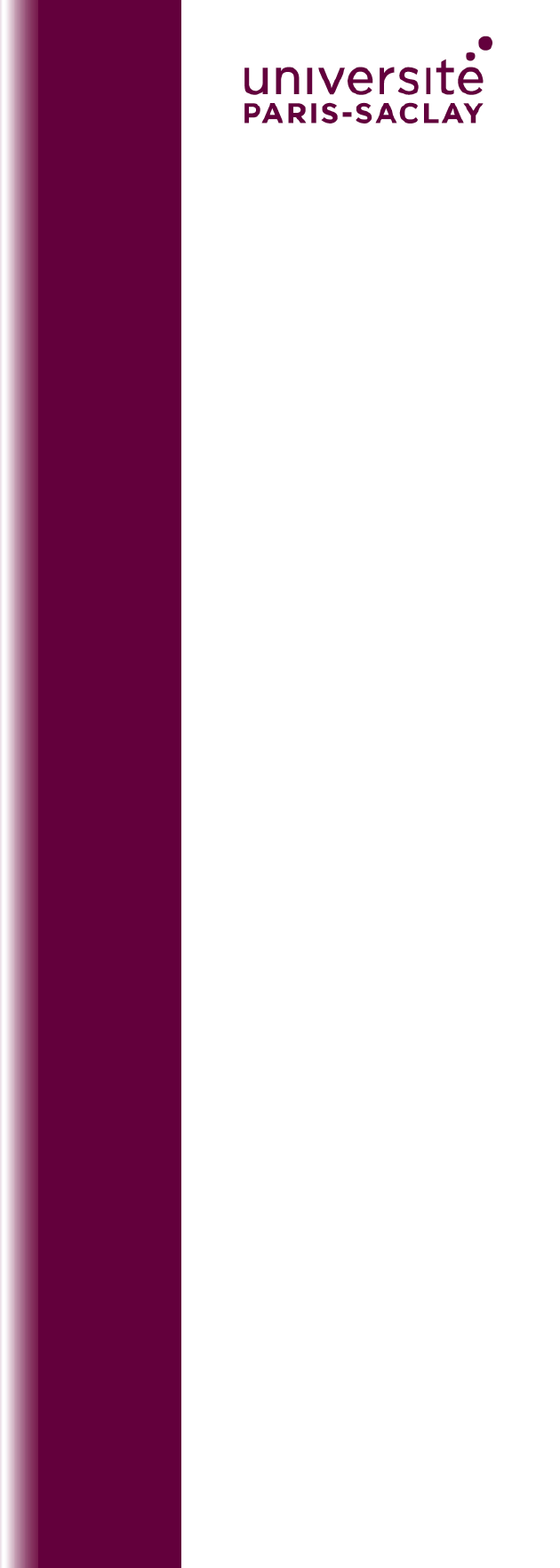}};


\color{white}

\begin{picture}(0,0)
\put(-152,-743){\rotatebox{90}{\Large \textsc{THESE DE DOCTORAT}}} \\
\put(-120,-743){\rotatebox{90}{NNT : 2026UPASG032}}
\end{picture}


\flushright
\vspace{10mm} 
\color{Prune}

\fontsize{22}{26}\selectfont \Huge Contributions to solving optimization and optimal control problems subject to stochastic disturbances using neural networks
  \\

\normalsize
\color{black}
\Large{\textit{Contributions à la résolution de problèmes d'optimisation et de contrôle optimal soumis à des perturbations stochastiques à l'aide de réseaux de neurones}} \\

\fontsize{8}{12}\selectfont

\vspace{1.5cm}

\normalsize
\textbf{Thèse de doctorat de l'université Paris-Saclay} \\

\vspace{6mm}

\small École doctorale n$^{\circ}$ 580 : sciences et technologies de
l’information et de la communication (STIC)\\
\small Spécialité de doctorat: Informatique mathématique\\
\small Graduate School : Informatique et sciences du numérique.\\
Référent :
Faculté des sciences d’Orsay \\
\vspace{6mm}

\footnotesize Thèse préparée dans l'unité de recherche \textbf{Laboratoire des signaux et systèmes (Université Paris Saclay, CNRS, CentraleSupélec)}, sous la direction de \textbf{Abdel LISSER}, Professeur, et le co-encadrement de \textbf{Sihem TEBBANI}, Professeure\\
\vspace{10mm}

\textbf{Thèse soutenue à Paris-Saclay, le 02 juillet 2026, par}\\
\bigskip
\Large {\color{Prune} \textbf{Ange VALLI}}



\flushleft
\small {\color{Prune} \textbf{Composition du jury}}\\
{\color{Prune} \scriptsize {Membres du jury avec voix délibérative}} \\
\vspace{2mm}
\scriptsize
\begin{tabular}{|p{7cm}l}
\arrayrulecolor{Prune}
\textbf{Antoine GIRARD} & Président\\
Directeur de recherche au CNRS, Université Paris-Saclay, CentraleSupélec, Laboratoire des signaux et systèmes, France & \\
\textbf{Mounir HADDOU} & Rapporteur \& Examinateur\\
Professeur des universités à l'Université de Rennes, Institut de recherche mathématique de Rennes, INSA, CNRS, France & \\
\textbf{Miguel LEJEUNE} & Rapporteur \& Examinateur\\ 
Professeur des universités à George Washington University School of Business, United States of America & \\
\textbf{Jia LIU} & Examinateur\\ 
Professeur des universités à Xi’an Jiaotong University, School of Mathematics and Statistics, China & \\ 
\textbf{Francesca MAGGIONI} & Examinatrice\\ 
Professeure des universités à l'Università degli Studi di Bergamo, Department of Management, Information and Production Engineering
\end{tabular} 

\end{titlepage}

\thispagestyle{empty}
\newgeometry{top=1.5cm, bottom=1.25cm, left=2cm, right=2cm}

\noindent 
\includegraphics[height=2.45cm]{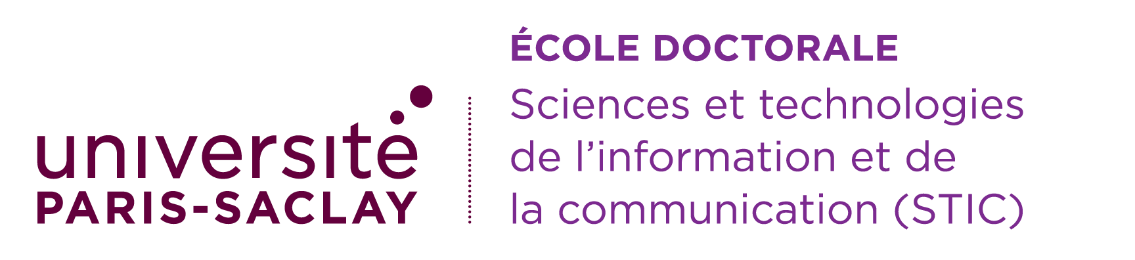}
\vspace{1cm}

\small

\begin{mdframed}[linecolor=Prune,linewidth=1]

\textbf{Titre:} Contributions à la résolution de problèmes d'optimisation et de contrôle optimal soumis à des perturbations stochastiques à l'aide de réseaux de neurones

\noindent \textbf{Mots clés:} Optimisation stochastique, contrôle optimal, optimisation distributionnellement robuste, contraintes en probabilités, copules, réseaux de neurones

\vspace{-.5cm}

\begin{otherlanguage}{french}
\begin{multicols}{2}
\noindent \textbf{Résumé:} Des cadres décisionnels complexes émergent des systèmes physiques de natures diverses. La modélisation de ces systèmes requiert l'utilisation d'outils mathématiques issus de différents domaines afin de définir une représentation fiable de leurs dynamiques. Cette recherche repose sur la théorie des probabilités, l'optimisation, la théorie du contrôle et l'apprentissage automatique pour offrir un cadre mathématique au problème étudié. Nous déterminons ensuite les décisions optimales pour minimiser le coût total encouru et pour concevoir des algorithmes résolvant le problème posé. Cette thèse aborde la programmation stochastique sous l'angle de la programmation sous contraintes aléatoires et de l'optimisation distributionnellement robuste pour résoudre des problèmes d'optimisation et de contrôle optimal. La première partie de cette thèse compare les méthodes directes et indirectes pour résoudre un problème de contrôle optimal appliqué à la planification de trajectoires de référence pour les véhicules autonomes. L'incertitude du problème est modélisée par des contraintes en probabilité et par la théorie des copules, cette dernière permettant de modéliser la structure de dépendance entre les variables aléatoires du problème. Grâce aux conditions nécessaires du premier ordre, obtenues par le Principe du Maximum de Pontryagin (PMP) pour les problèmes de contrôle optimal et par les conditions de Karush-Kuhn-Tucker (KKT) pour les problèmes d'optimisation, les solutions optimales sont déterminées par des systèmes d'équations différentielles ordinaires (EDOs). De ce fait, la formulation du problème ne nécessite pas de discrétisation intrinsèque pour être résolu, ce qui conserve la précision d'une formulation continue inhérente à de nombreux systèmes physiques. La seconde partie de cette thèse étudie la mise à profit des techniques d'apprentissage automatique en tant que solveurs pour les problèmes d'optimisation et les systèmes d'EDOs. Construire des architectures de réseaux de neurones pour être des solveurs permet de bénéficier de la flexibilité des réseaux de neurones que n'offrent pas les solveurs classiques issus de l'état de l'art. Après la phase d'apprentissage d'un réseau de neurones, la prédiction des solutions optimales s'effectue en temps réel. Dans cette thèse, nous proposons une procédure neurodynamique en duplex de réseaux neuronaux récurrents (RNNs) pour résoudre des problèmes géométriques d'optimisations distributionnellement robustes avec des contraintes en probabilités jointes. Nous fournissons également des garanties théoriques de convergence globale vers la solution optimale. Les problèmes de condition initiale, également appelés problèmes de Cauchy, et les problèmes aux deux bouts sont résolus par un réseau de neurones inspiré par la physique (PINN). L'efficacité du PINN est évaluée au travers d'applications numériques sur des systèmes d'EDOs à grande dimension directement obtenus par la discrétisation spatiale d'équations aux dérivées partielles (EDPs).
\end{multicols}
\end{otherlanguage}

\end{mdframed}

\vspace{8mm}

\newpage

\includegraphics[height=2.45cm]{graphic_resources/logo_ups_STIC.png}
\vspace{1cm}

\thispagestyle{empty}
\begin{mdframed}[linecolor=Prune,linewidth=1]

\textbf{Title:} Contributions to solving optimization and optimal control problems subject to stochastic disturbances using neural networks


\begin{multicols}{2}
\noindent \textbf{Abstract:} Complex decision-making frameworks arise from physical systems of different natures. Modeling those systems requires using various mathematical tools to define a suitable representation of their dynamics. This research relies on probability theory, optimization, control theory, and machine learning to provide a mathematical definition of the problem of interest. We then determine optimal decisions to minimize the overall cost incurred and to design algorithms to solve the problem. This thesis approaches stochastic programming, which is subsumed under chance-constrained programming and distributionally robust optimization, to solve optimization and optimal control problems. The first part of this thesis compares direct and indirect methods for solving an optimal control problem applied to the reference trajectory planning for autonomous vehicles. Uncertainty is handled through chance constraints and copula theory, which capture the dependence structure between the random variables involved in the problem. Thanks to the necessary first-order conditions, derived from Pontryagin's Maximum Principle (PMP) for optimal control problems and from the Karush-Kuhn-Tucker (KKT) conditions for optimization problems, optimal solutions are obtained by solving systems of ordinary differential equations (ODEs). This approach means that the problem does not need to be discretized before it is solved, thus preserving the precision of a continuous formulation, which is intrinsic to many physical systems. The second part of this thesis leverages machine learning techniques as solvers for optimization problems and systems of ODEs. Building neural network architectures as solvers allows to obtain the flexibility that state-of-the-art solvers do not offer. After training a neural network, the prediction of the optimal solutions is done in real-time. In this thesis, we provide a neurodynamic duplex of recurrent neural networks (RNNs) for solving distributionally robust joint chance-constrained geometric optimization problems with theoretical guarantees of global convergence to the optimal solution. Initial value problems, also known as Cauchy problems, and two-point boundary value problems (TPBVPs) are solved using a physics-informed neural network (PINN). The efficiency of the PINN is assessed through numerical applications on high-dimensional systems of ODEs derived from spatially discretized partial differential equations (PDEs).
\end{multicols}
\end{mdframed}

\newpage

\titleformat{\chapter}[hang]{\bfseries\Large\color{Prune}}{\thechapter\ -}{.1ex}
{\vspace{0.1ex}
}
[\vspace{1ex}]
\titlespacing{\chapter}{0pc}{0ex}{0.5pc}

\titleformat{\section}[hang]{\bfseries\normalsize}{\thesection\ .}{0.5pt}
{\vspace{0.1ex}
}
[\vspace{0.1ex}]
\titlespacing{\section}{1.5pc}{4ex plus .1ex minus .2ex}{.8pc}

\titleformat{\subsection}[hang]{\bfseries\small}{\thesubsection\ .}{1pt}
{\vspace{0.1ex}
}
[\vspace{0.1ex}]
\titlespacing{\subsection}{3pc}{2ex plus .1ex minus .2ex}{.1pc}

\newpage
\thispagestyle{empty}
\mbox{}
\newpage

\newgeometry{top=1.5cm, bottom=1.25cm, left=2cm, right=2cm}


\thispagestyle{empty}
\begin{center}

\begin{tabular}{cccc}
\includegraphics[height=2cm]{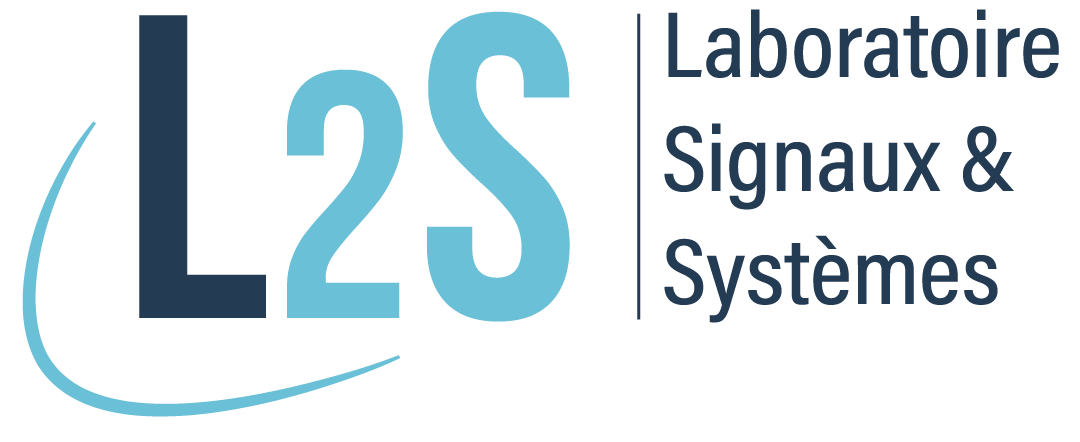} &
\includegraphics[height=2cm]{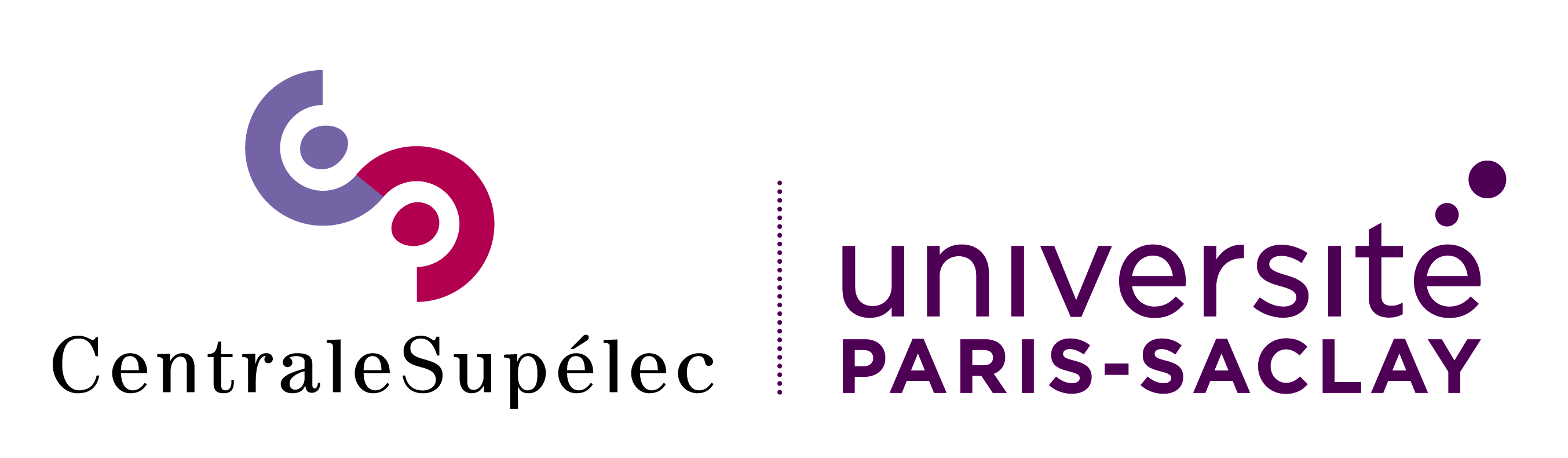} &
\includegraphics[height=2cm]{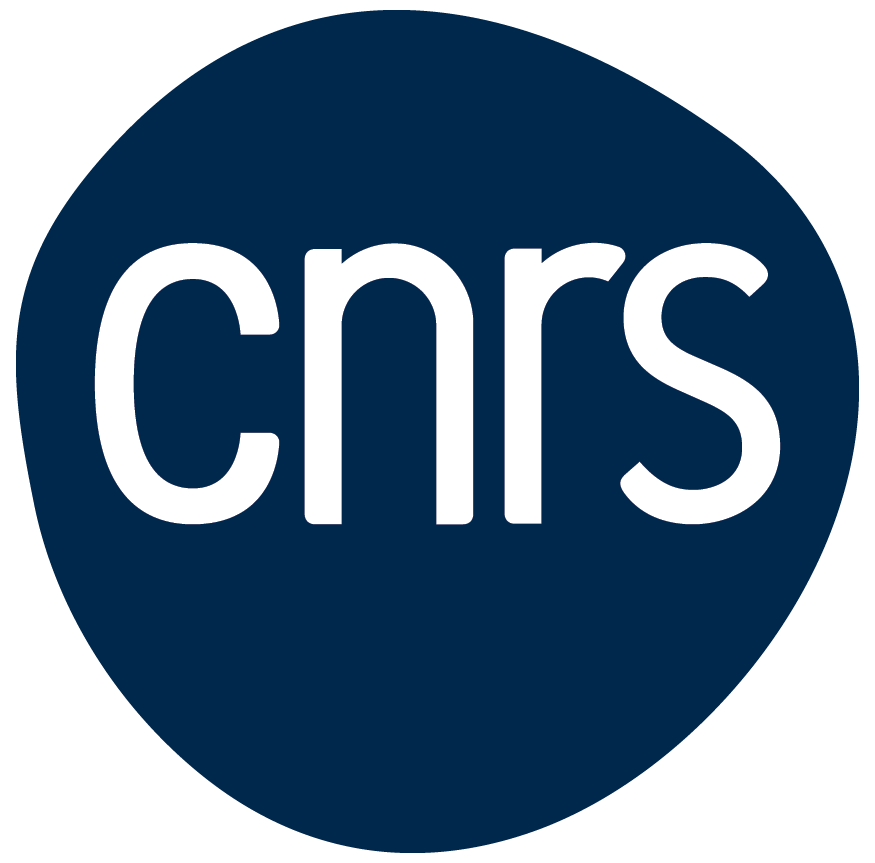}
\end{tabular}

\vspace{1cm}

{\huge\bfseries Contributions to solving optimization and optimal control
  problems subject to stochastic disturbances using neural networks}\\[1cm]

{\Large Ph.D. thesis prepared at CentraleSupélec by}\\[0.3cm]
{\LARGE\bfseries Ange VALLI}\\[0.2cm]
{\small The author also publishes under the name Ángel VALLI MALDONADO.}

\vspace{1cm}

{\large Field of study: Applied Mathematics}\\
\end{center}

\vspace{.5cm}

\noindent \textbf{Supervisors:}\\[0.3cm]
\noindent
\begin{tabularx}{\textwidth}{@{}p{\textwidth}@{}}
\textbf{Abdel LISSER}\\
\scriptsize Full Professor at Université Paris-Saclay, CNRS, CentraleSupélec, Laboratoire des signaux et systèmes, 91190, Gif-sur-Yvette, France \& \\
\scriptsize Université Paris-Saclay, CNRS, CentraleSupélec, Fédération de Mathématiques de CentraleSupélec, 91190, Gif-sur-Yvette, France \\
\textbf{Sihem TEBBANI}\\
\scriptsize Full Professor at Université Paris-Saclay, CNRS, CentraleSupélec, Laboratoire des signaux et systèmes, 91190, Gif-sur-Yvette, France
\end{tabularx}

\vspace{.5cm}

\noindent \textbf{Jury members:}
\vspace{0.5em}

\noindent
\begin{tabularx}{\textwidth}{@{} >{\raggedright\arraybackslash}X >{\raggedright\arraybackslash}p{0.30\textwidth} @{}}
\textbf{Antoine GIRARD} & President\\
\scriptsize Senior researcher (Directeur de recherche), CNRS, Université Paris-Saclay, CentraleSupélec, Laboratoire des signaux et systèmes, 91190, Gif-sur-Yvette, France & \\[1.5ex]
\textbf{Mounir HADDOU} & Reviewer \& Examiner\\
\scriptsize Full Professor at Institut de recherche mathématique de Rennes, Université de Rennes, INSA, CNRS, 35708 Rennes, France & \\[1.5ex]
\textbf{Miguel LEJEUNE} & Reviewer \& Examiner\\
\scriptsize Full Professor of Decision Sciences at the George Washington University School of Business, Washington, D.C. 20052, USA & \\[1.5ex]
\textbf{Jia LIU} & Examiner\\
\scriptsize Full Professor at the School of Mathematics and Statistics, Xi’an Jiaotong University, Xi'An, Shaanxi, 710049, China & \\[1.5ex]
\textbf{Francesca MAGGIONI} & Examiner\\
\scriptsize Full Professor of Operations Research at the Department of Management, Information and Production Engineering (DIGIP), Università degli Studi di Bergamo, 24044 Dalmine, Italy &
 
\end{tabularx}

\vspace{.5cm}

\noindent \small This Ph.D. research includes an exchange period as a visiting researcher in the research group of Prof. \textbf{Ariel NEUFELD} at the Nanyang Technological University, School of Physical and Mathematical Sciences, Division of Mathematical Sciences, Singapore, working with postdoctoral researcher \textbf{Dawen WU}, Ph.D.

\vspace{.5cm}

\small \noindent \texttt{ange.valli.maldonado@gmail.com} \hfill \texttt{https://angevalli.github.io/}

\newpage

\newgeometry{top=4cm, bottom=4cm, left=2cm, right=2cm}

\chapter*{Acknowledgments}

I gratefully acknowledge my supervisors, Prof. Abdel Lisser and Prof. Sihem Tebbani, for their guidance and support throughout this PhD. Thank you for giving me the opportunity to enrol in a PhD program and for accompanying me through the completion of this manuscript. I would like to sincerely thank Prof. Thomas Bonald, Prof. Damien Lamberton and Benoit Vandevelde, Quantitative Analyst Director at Dymon Asia Capital for their recommendation letters, which enabled me to obtain funding for my doctoral studies. I am grateful to the research institution that welcomed me and provided the best environment for my thesis work. I would like to thank the Laboratoire des signaux et systèmes of CentraleSupélec, the Pole C, the doctoral school STIC, and the Graduate School ISN from Université Paris-Saclay for their financial and material support. I am happy to have had the opportunity to present my work in various research conferences and to collaborate with researchers from different institutions in France and abroad. This would not have been possible without the support of my research team and the great work of the financial and IT departments at L2S. I also want to thank all the researchers who have participated in the various lecture series organized by Laboratoire des signaux et systèmes and Fédération de Mathématiques de CentraleSupélec for providing us, PhD students and postdocs in mathematics at CentraleSupélec, with an environment conducive to exploring a wide range of research topics. Thanks to my reporters, Prof. Mounir Haddou and Prof. Miguel Lejeune, for their work on reviewing my PhD thesis, and thanks to all other jury members, Prof. Antoine Girard, Prof. Francesca Maggioni, and Prof. Jia Liu. Thanks to my individual PhD student monitoring committee (CSI), Prof. Véronique Vèque and Prof. Janny Leung. Thanks to the French taxpayers for the funding of my research activities.

I want to thank my colleagues and research group for the moments shared together and for the insightful discussions on various interesting subjects. I want to thank my co-PhD students, Lucas Osmani, Heng Zhang, Raneem Madani, Letao Wang, and Jeanne Painchart. I am glad to have shared this PhD journey with you by my side. I want to thank the past and present PhD Students and postdocs from Telecoms \& Networks team, Henrique Miyamoto, Raymond Zhang, Hugo Parmentier, Silvia Palmucci, Marc Pierre, Younes Mehloul, Yu Yeh, Rida Lali, Elissa Mhanna, Zeinab Nehme, Trong Duy Tran, Hugo Waltsburger, Pablo Orellana, Marouane Battach, Mohammed Abdullah and all those who recognize themselves from the 2nd floor of the lab. I want to thank my other friends I met at the lab or at conferences and PhD schools, to mention but a few: Santos Michelena, Enikő Bartók, Titus Pinta, Florian Vincent, Gianluca Palmari, Karen Bozanian, Daniel de Vicente, Qihao Wu, and François Caffier. A big thank you also to the representatives of past and current PhD students at the laboratory and the university. Thank you, Henrique, Gabriel, and Benoît, for organizing afterworks and coffee breaks within the lab, and thank you, Laury, for your help with administrative duties on teaching. More generally, I would like to thank everyone who has been part of my PhD.

Many thanks to my co-authors with whom I had the pleasure of collaborating on this research, Shangyuan Zhang, Siham Tassouli, and Dawen Wu. I would like to express my special thanks to Dawen for the opportunity to work with him at Nanyang Technological University (NTU) as a visiting researcher. Thanks to Prof. Ariel Neufeld for his confidence in welcoming me into his research group to work directly with Dawen.

\begin{otherlanguage}{french}
Je poursuis ces remerciements en exprimant ma gratitude à ma famille, à mes amis et à mes proches pour leur accompagnement et leur soutien. Je remercie mes parents et mon beau-père, sans qui je n'aurais pas pu parvenir jusqu'au bout de ces nombreuses années d'études. Je remercie tous mes amis pour leur présence à mes côtés jusqu'à aujourd'hui. Je remercie Lucie pour tout l'amour qu'elle m'apporte au quotidien et pour avoir su me soutenir, tant dans les moments les plus joyeux que dans les plus difficiles de ce doctorat. Je remercie mon chat Mira pour les nombreuses heures passées sur mes genoux pendant la rédaction de ce manuscrit. Je termine ces remerciements par une pensée toute particulière à mon grand-père, qui nous a quittés l'année dernière.
\end{otherlanguage}

\newpage
\thispagestyle{empty}
\mbox{}
\newpage

\vspace*{\fill}
\begin{quotation}
\em 
\noindent There is only one way to learn. It’s through action. Everything you need to know you have learned through your journey.

\medskip
\raggedleft
Paulo Coelho, \textit{The alchemist} \cite{Coelho1993}
\end{quotation}
\vspace*{\fill}

\newpage
\thispagestyle{empty}
\mbox{}
\newpage

\chapter*{Résumé}

\begin{otherlanguage}{french}
\noindent Ce manuscrit de thèse rassemble des travaux portant sur l'étude de problèmes d'optimisation et de contrôle optimal soumis à des perturbations stochastiques modélisées par des variables aléatoires. Nous étudions l'application de techniques d'optimisation stochastiques, telles que l'optimisation sous contraintes en probabilité et l'optimisation robuste en distributions, pour résoudre des problèmes issus d'applications industrielles, tout en améliorant les techniques existantes. Nous étudions des modèles théoriques permettant de prendre en compte l'incertitude dans la recherche de la commande optimale d'un système dynamique ou dans la prise de décision optimale visant à minimiser le coût total d'un problème d'optimisation. La littérature scientifique à ce sujet est vaste avec de nombreuses contributions récentes dans le monde de la recherche, notamment parce que ces problèmes possèdent un champ d'application très large dans les domaines de l'ingénierie, de la physique ou encore de l'économie. Les enjeux actuels portent sur le pilotage de systèmes à haute performance, au coût le plus faible possible, tant sur le plan financier que sur le plan énergétique. Notre recherche aborde les thématiques suivantes:
\begin{itemize}
    \item L'optimisation stochastique: le coût associé à la résolution du problème est soumis à un bruit exogène qu'il faut prendre en compte avec un agrégateur aléatoire afin d'obtenir une quantité déterministe. Cet agrégateur est généralement l'espérance ou une mesure de risque.
    \item L'optimisation sous contraintes en probabilité: les paramètres du problème d'optimisation possèdent des propriétés probabilistes à satisfaire, telles que des inégalités ou équations faisant intervenir des variables aléatoires.
    \item L'optimisation robuste en distributions: l'aléa associé au coût de résolution du problème suit une distribution de probabilité inconnue. Cette distribution appartient à une famille de distributions plausibles, qui forment un ensemble d'incertitudes. Un opérateur agrège l'aléa sur cet ensemble d'incertitudes, ce qui constitue souvent une mesure de risque robuste, garantissant ainsi les performances de l'optimiseur pour toutes les réalisations de la distribution de probabilité la moins favorable à la minimisation du coût.
    \item Le contrôle optimal: un système dont la dynamique est régie par une équation différentielle liant les variables d'état aux variables de décision. L'objectif est de déterminer la commande optimale pour minimiser le coût total du problème.
    \item Les réseaux de neurones récurrents: un modèle d'apprentissage automatique constitué d'une multitude de couches de neurones artificiels interconnectés traitant des données temporelles. Les poids synaptiques du réseau sont mis à jour pour apprendre à partir des séquences d'entraî\-nement. L'approche neurodynamique consiste à obtenir un état stationnaire de la séquence de données qui satisfait les conditions d'optimalité d'un problème d'optimisation.
    \item Les réseaux de neurones inspirés par la physique: des modèles d'apprentissage automatique constitués de couches de neurones artificiels dont les poids synaptiques sont mis à jour selon une fonction de perte intégrant explicitement des lois physiques. Ces lois sont souvent des équations différentielles qui caractérisent la dynamique d'un système ou modélisent un phéno\-mène physique. L'approche neurodynamique encode les conditions d'optimalité d'un problème d'optimisation ou de contrôle optimal dans la fonction de perte, s'affranchissant ainsi de la nécessité de définir un maillage discret de l'espace et du temps pour résoudre une équation différentielle.
\end{itemize}
Dans la première partie de ce manuscrit, nous proposons une revue de ces thématiques, en mettant en lumière les contributions historiques des chercheurs au développement de ces méthodes, puis nous discutons des enjeux actuels de recherche abordés dans la littérature scientifique récente. Ensuite, nous développons les équations associées à un problème de contrôle optimal devant satisfaire des contraintes probabilistes en étudiant les reformulations déterministes du problème sous des hypothèses raisonnables, puis nous nous intéressons à la résolution de ce problème. Tout d'abord, nous employons une méthode directe consistant à reformuler le problème de contrôle optimal comme un ensemble de sous-problèmes d'optimisation nonlinéaire, grâce à une discrétisation de la dynamique du système, puis nous étudions la robustesse de la reformulation déterministe des données probabilistes à l'aide d'expériences numériques. Nous proposons ensuite une reformulation par la méthode indirecte en utilisant le Principe du Maximum de Pontryagin pour déterminer la commande optimale par un problème aux deux bouts. Nous intégrons les reformulations déterministes des contraintes probabilistes dans l'opérateur hamiltonien du système, grâce à des multiplicateurs de Lagrange. Nous montrons la robustesse de cette approche pour gérer l'incertitude au travers d'expériences numé\-riques, et nous montrons que la commande optimale obtenue est meilleure dans le cas d'une méthode indirecte que pour une méthode directe dès lors que l'on étudie un système dont les dynamiques sont continues. Plus tard, nous passons en revue détaillée l'optimisation sous contraintes en probabilité et l'optimisation robuste en distributions, en revenant sur les premiers travaux menés sur ces sujets, puis en discutant des avancées récentes tant sur le volet théorique que sur l'étude des différents champs d'application. Nous proposons un modèle mathématique de contrôle optimal en temps continu sous contraintes en probabilités jointes et nous présentons une procédure pour approximer la solution optimale du problème par une approximation convexe séquentielle. Nous introduisons les copules et incorporons la copule de Gumbel-Hougaard dans notre modèle afin de modéliser la structure de dépendance entre les variables aléatoires du problème.

La suite du manuscrit traite de problèmes d'optimisation géométrique sous contraintes en probabilités jointes, fondée sur une optimisation distributionnellement robuste basée sur les moments des variables aléatoires. Nous proposons plusieurs reformulations du problème en fonction des hypothèses sur la dépendance entre les variables aléatoires et des ensembles d'ambiguïté construits à partir des moments du premier ou du second ordre. Les reformulations en problèmes d'optimisation convexe se résolvent par la formulation neurodynamique d'un réseau de neurones récurrent, qui converge vers les conditions d'optimalité de Karush-Kuhn-Tucker (KKT). Les reformulations en problème d'optimisation biconvexe nécessitent l'introduction d'une procédure combinant l'optimisation par essaim de particules et des opérateurs de mutation par ondelettes, afin de garantir la convergence au sens de Lyapunov d'un duplex neurodynamique composé de deux réseaux de neurones récurrents aux pas de temps différents. Nous réalisons des expériences numériques sur un problème d'optimisation de forme multidimensionnelle et sur un problème d'ingénierie des télécommunications afin de montrer la robustesse de notre approche face aux incertitudes. Nous montrons que les réseaux de neurones récurrents présentent des performances similaires à celles des techniques standards, telles que l'algorithme de recherche convexe alternée, pour la résolution de problèmes d'optimisation biconvexes. La flexibilité des réseaux de neurones permet de préconditionner l'apprentissage à partir de données correspondant à de multiples instances du problème grâce aux réseaux de neurones récurrents conditionnels. Nous présentons ainsi une méthode permettant de résoudre de multiples instances d'un problème d'optimisation sans temps de calcul supplémentaire, ce que ne permet pas une méthode standard de résolution. Le dernier chapitre de cette thèse ouvre sur l'approche neurodynamique de la résolution de problèmes d'optimisation et de contrôle optimal par des réseaux de neurones inspirés de la physique. Les conditions d'optimalité permettent de déterminer les décisions optimales en résolvant des systèmes d'équations différentielles ordinaires à grande échelle. Nous écrivons les équations correspondant à la formulation de réseaux de neurones inspirés par la physique, résolvant des problèmes d'optimisation et de contrôle optimal, puis nous examinons l'efficacité de ce type de réseau pour la résolution de systèmes à grande dimension. Afin d'accélérer la résolution, nous introduisons une approximation du gradient qui est calculé durant la phase de rétropropagation de l'entraînement du réseau de neurones. Nous testons notre approche sur un système physique dont la dynamique est régie par un système d'équations différentielles ordinaires, le système chaotique de Lorenz, afin de vérifier, par des expérimentations numériques, que l'approximation du gradient par la méthode de Stein que nous utilisons ne dégrade pas les performances du modèle. Nous investiguons ensuite l'application de notre méthode à la résolution d'un système d'équations différentielles ordinaires en grande dimension obtenu par la discrétisation spatiale d'un système d'équations aux dérivées partielles. Le système que nous étudions est un modèle fondé sur la réaction chimique de Gray-Scott. Les résultats numériques sont prometteurs quant au développement de ces réseaux pour la résolution de systèmes d'équations différentielles ordinaires à grande échelle. Les travaux menés dans cette thèse ouvrent les perspectives suivantes.

\begin{itemize}
    \item Le contrôle optimal sous contraintes de probabilité présente des résultats prometteurs pour les systèmes dynamiques. Dans cette thèse, nous ne traitons pas du cas où la dynamique du système est modélisée par une équation différentielle stochastique, ce qui implique l’usage d’outils mathématiques du contrôle stochastique, tels que les processus de Wiener (ou mouvements browniens). L'étude de ces systèmes fait l'objet d'une recherche à venir.
    \item Nous étudions dans ce manuscrit des problèmes d'optimisation robustes en distribution fondés sur les moments des variables aléatoires. Les avancées récentes de la littérature scientifique sur la construction d'ensembles d'ambiguïté à partir de boules de Wasserstein offrent une perspective d'exploration pour l'optimisation distributionnelle robuste sous contraintes de probabilité. Ces ensembles d'ambiguïtés fondés sur des distances de Wasserstein peuvent être reformulés en forme duale, ce qui rend le problème calculable.
    \item L'utilisation des réseaux de neurones comme solveurs de problèmes d'optimisation et de con\-trôle optimal présente des avantages majeurs. Le développement de ces approches neuro\-dynamiques pour résoudre des problèmes d'optimisation distributionnellement robuste et des problèmes de contrôle stochastique, tels que mentionnés aux deux points précédents, soulève des questions ouvertes pour la recherche scientifique.
\end{itemize}
\end{otherlanguage}

\newpage
\thispagestyle{empty}
\mbox{}
\newpage

\tableofcontents

\newpage
\thispagestyle{empty}
\mbox{}
\newpage

\chapter{Introduction}
\label{chap1}

\section{Overview and motivation}
\label{ch1:sec:overview}

The development of systems to help decision makers gather the most accurate information and efficiently address the problems they face is a critical challenge. Optimization and optimal control are powerful tools used in all quantitative sciences such as engineering, physics, and economics. Modern challenges require efficient, precise computation with low energy consumption. Researchers and scientists work on methods to allow the deployment and usage of systems so that as many people as possible can benefit from the latest innovations. A mathematical framework provides rigorous foundations for determining optimal decisions and policies. It encapsulates the perception of the current state, anticipates future actions, and satisfies operational constraints. In addition, real-world applications of theoretical models are intrinsically linked to random behaviors, uncertain environments, and facing issues not raised by the theory. We can anticipate the stochastic nature of a system by incorporating probabilistic methods in the model and ensuring its proper functioning. At the intersection of probability, optimization, optimal control, and machine learning, this thesis explores the mathematical and computational complexities arising from the development of tools from these fields.

A robust model capable of handling stochastic perturbations can be designed using tools from stochastic optimization. It provides a mathematical approach using random variables in the problem formulation and derives tractable reformulations, equivalences, and approximations to ensure the model finds the optimal solution despite the randomness. The risk is thoroughly quantified to assess the model's performance, ensuring the solution's safety against unexpected behaviors. Chance constrained optimization quantifies this risk by enforcing safety margins via probabilistic thresholds. Those techniques make the system reliable and manage the tradeoff between performant and conservative optimal solutions. Distributionally robust optimization formulates the problem so that the optimum is computed for all realizations of the worst-case distribution, thereby preventing overly conservative, suboptimal solutions while protecting against extreme values and edge cases.

Most scientific fields have explored machine learning techniques to leverage the powerful tools made available by recent advances. More specifically, neural networks have been developed to solve equations, control systems, and model physical laws. Thanks to their universal approximator property, they can capture highly complex mappings. Originally developed for pattern recognition and regression, they are at the core of complex architectures dedicated to specific tasks. Recent developments have shed light on neurodynamic optimization, a technique for treating optimization problems as dynamical systems. It defines a recurrent neural network such that the dynamical system's steady state satisfies the optimality conditions. A parallel is drawn between optimal control and reinforcement learning, both of which follow the same decision-making process. In optimal control problems, the optimal command is computed analytically for a system governed by a time-dependent state equation of evolution, while in reinforcement learning, the problem is described by a Markov Decision Process (MDP) and the optimal policies are computed as mappings between the set of possible states and the set of possible actions which maximize an expected cumulated reward over time. The recent paradigm of physics-informed neural networks has brought new perspectives to the use of neural networks for solving optimization and optimal control problems. Optimality conditions are computed in the overall cost function to minimize, and collocation points are the training data. The neural network, therefore, learns to map time points to the optimal solution, enabling the construction of efficient architectures that overcome the limitations of state-of-the-art solvers.

\section{Context of research}
\label{ch1:sec:context}

Optimization and control of dynamical systems have been studied for centuries, initially through the lens of calculus of variations. The need to account for constrained optimal control problems gave rise to the field of optimal control with two main paradigms, Bellman's principle of optimality in dynamic programming \cite{bellman1952theory} and Pontryagin's Maximum Principle \cite{pontryagin1957some, pontryagin1959optimal}. In finite-dimensional convex optimization problems, the optimal decision is guaranteed to satisfy the Karush-Kuhn-Tucker (KKT) conditions \cite{karush1939minima, kuhn1951nonlinear}, which are also necessary conditions for the nonconvex case. Current research challenges investigate how to leverage those mathematical results to develop computational methods for high-dimensional, complex systems. Numerical approaches are divided into direct and indirect methods. In direct methods, the problem is discretized before it is solved, allowing the solution of piecewise subproblems iteratively. It approximates the solution in a tractable manner using a predefined grid. For continuous systems, there is some degradation in the precision of the dynamics. In indirect methods, the problem is reformulated to be solved, bypassing the need to discretize the system intrinsically in the formulation \cite{bryson1975applied}. Those methods present computational bottlenecks, especially for Pontryagin's Maximum Principle, which reformulates the problem as a two-point boundary-value problem that is highly sensitive to unknown initial conditions. The initial conditions need to be determined with shooting methods, which are computationally expensive \cite{morrison1962multiple}.

This thesis addresses optimal control problems with stochastic optimization, chance constrained optimization, and distributionally robust optimization techniques. Our work is positioning itself within the field of optimal control problems with random variables, distinct from the field of stochastic control. In stochastic control, the system dynamics are governed by a stochastic differential equation, and methods of resolution rely on the Hamilton-Jacobi-Bellman equation to derive an optimal solution. Similarities between the two fields of research are numerous, and important research is being conducted at their crossroads. For this work, the uncertainty is not modeled as an infinitesimal continuous diffusion but rather as random parameters that constrain the system to a stochastic behavior, which must be handled to prevent constraint violations in the solution. Therefore, linear and convex reformulations of those constraints are possible as approximations of the original problem under uncertainty. This is part of the context of the research of this thesis.

The tools of stochastic optimization allow for tractable reformulations of optimization and optimal control problems. Standard solvers use numerical methods from linear programming \cite{chakraborty2020linear} or standard quadratic programming \cite{khardi2011trust, nahayo2011two} to obtain a solution. The recent interest in developing neural networks has led researchers to explore new approaches to overcome the limitations of standard solvers. Using neural networks to solve optimization and optimal control problems is one line of research. For optimization problems, neurodynamic optimization \cite{hopfield1982neural, hopfield1985neural} provides convergence guarantees to an optimal solution, especially for linear and convex optimization problems. For optimal control problems, physics-informed neural networks \cite{raissi2019physics} are governed by control and state equations to learn the optimal command of the system. The flexibility of neural networks provides a significant advantage over classical solvers due to their generalization properties. Therefore, the physics-informed neural network can learn physical laws with different input data, or they can be included as preprocessed data in a recurrent neural network to condition the output. Both approaches allow solving multiple instances of an optimization and an optimal control problem. Current research challenges in physics-informed neural networks focus on solving high-dimensional partial differential equations and ordinary differential equations to overcome the limitations of standard methods \cite{he2023learning, wu2023deep, hu2024tackling, hu2025score}.

\section{Contributions}
\label{ch1:sec:contributions}

\noindent After highlighting the motivation and context of research, we recap the contributions covered by this thesis:
\begin{itemize}
    \item We investigate the chance constrained optimal control problem of reference trajectory planning for autonomous vehicles by using a direct method to handle the integral cost function. We preserve the continuous-time formulation of the problem and derive a deterministic equivalent reformulation of the two-sided chance constraint as second-order conic programming constraints. We assess the efficiency of our approach experimentally on scenarios generated from a professional software used in industry and show that preserving the continuous-time formulation of the problem leads to better stability in the results than the discrete formulation.
    
    \item We compare the direct method with an indirect method by reformulating the chance cons\-trained optimal control problem using Pontryagin's Maximum Principle to obtain a two-point boundary value problem represented by a system of ordinary differential equations with unknown initial conditions for the costates. We handle the deterministic equivalent reformulation of the chance constraint as a state constraint in the system's Hamiltonian. We estimate the initial costates using the direct method and optimize using the Levenberg-Marquardt algorithm. We show that the optimal command obtained is smoother and consumes less energy than the optimal command derived from the direct method, which approximates a bang-bang control.

    \item We propose a literature review of chance constrained optimization and distributionally robust chance constrained optimization with applications to optimal control problems. We review the original contributions and advances in the field, and discuss the current challenges for both chance constrained optimization and distributionally robust optimization. Theoretical advan\-ces propose tractable reformulations for solving these optimization problems under mild assumptions, and relationships between Wasserstein-based distributionally robust optimization and optimal transport also raise new challenges. We reformulate the optimal control problem for reference trajectory planning under uncertainty as a joint chance constrained optimal control problem with copulas. Introducing copulas into the problem allows us to capture the dependence structure between the random variables.
   
    \item We propose a two-time scale neurodynamic duplex to solve a distributionally robust joint chan\-ce-constrained geometric optimization problem. We show that recurrent neural networks converge globally to the global optimum for convex reformulations of the problem and to the partial optimum for biconvex reformulations. The global convergence of the neurodynamic duplex is guaranteed by particle swarm optimization and wavelet mutations. We introduce conditional recurrent neural networks to input preprocessing data and train the recurrent neural network to solve multiple instances of the problem. Numerical experiments are performed on a multidimensional shape optimization problem and a telecommunication problem of maximizing the worst-user Signal-to-Interference-plus-Noise Ratio (SINR) in a Massive Multiple-Inputs-Multiple-Outputs (MaMIMO) system. The neurodynamic duplex performs as well as state-of-the-art solvers for a single instance of the problem, but it can solve multiple instances with the same computational time, whereas classical methods have linear computational time with respect to the number of instances.   
    
    \item We study physics-informed neural networks for solving optimization and optimal control problems. We introduce Stein's method to approximate gradients and accelerate the training. We assess the efficiency of high-dimensional systems of ordinary differential equations obtained by the spatial discretization of partial differential equations. Numerical experiments are conducted on the Lorenz and Gray-Scott systems, the latter of which models chemical reactions. We show that Stein's method for approximating gradients and accelerating the training of a physics-informed neural network yields good results and offers promising prospects for solving large-scale systems with faster computation time than a standard Runge-Kutta method.
\end{itemize}

\section{Author's list of publications and presentations}
\label{ch1:sec:publi_and_pres}

\subsection{Journals}
\label{ch1:subsec:publications}

\begin{itemize}
    \item \bibentry{valli2025continuous}
    \item \bibentry{vallihal05422346} 
    \item \bibentry{vallihal05441033} 
    \item \bibentry{valli2026distributionally}
\end{itemize}

\subsection{Conferences}
\label{ch1:subsec:conferences}

\begin{itemize}
    \item \bibentry{valli2024continuous}
    \item \bibentry{valli2025pontryaginsmai}
    \item \bibentry{valli2025continuousjoint}
    \item \bibentry{valli2025pontryaginicsp}
    \item \bibentry{valli2025distributionally}
    \item \bibentry{valli2026pinn}
\end{itemize}

\subsection{Presentations}
\label{ch1:subsec:presentations}

\begin{itemize}
    \item \bibentry{valli2024posterl2s}
    \item \bibentry{valli2025presentationl2s}
    \item \bibentry{valli2025posterSTICday}
    \item \bibentry{valli2026distributionallysmaimode}
\end{itemize}

\chapter{Related Works}
\label{chap2}

\noindent This chapter presents a review of the literature related to the topics of this thesis. We discuss the state of the art in optimal control, chance constraints, geometric optimization, and neural networks for solving optimization problems. The literature review proposed in this chapter will be supplemented by additional state-of-the-art reviews in the following chapters.
\section{Optimal control}

\noindent Optimal control problems are solved by two types of techniques: direct methods and indirect methods \cite{bryson1975applied}. In direct methods, the optimal control problem is discretized and solved as a nonlinear programming problem (NLP), thereby transforming an infinite-dimensional optimization problem into a finite-dimensional one that can be solved by standard optimization techniques. In indirect methods, the optimal control problem is converted to a boundary-value problem by applying the calculus of variations and deriving optimality conditions, as in Pontryagin's Maximum Principle \cite{pontryagin1957some, pontryagin1959optimal}. The boundary value problem is represented by a system of ordinary differential equations with endpoints or interior-point conditions to satisfy \cite{rao2009survey}. The advances in numerical methods for direct methods in optimal control propose approximations of the continuous functions of the optimal control problem using polynomial splines, which are functions made up of sequences of polynomial segments, with relevant collocation points to get the best approximation of the optimal solution, see \cite{kelly2017introduction} and references therein. Bonnans and Shapiro in \cite{bonnans2013perturbation} perform perturbation analysis to assess the stability of the optimal control and optimization techniques. Laurent-Varin and al. \cite{laurent2004refinement, laurent2007interior} provide algorithms and guarantees to discretize and solve optimal control problems. For indirect methods, shooting methods were studied, from single shooting \cite{morrison1962multiple} to multiple shooting \cite{bock1984multiple}, to mitigate the instability of the state-costate system to initial conditions. Further work developed second-order optimality conditions, in addition to the original first-order approach, to account for singular arcs and additional constraints. The work of Bonnans and al. in \cite{bonnans2013first}, and references therein, discusses how to handle state-constrained optimal control problems with first and second-order optimality conditions. Methods developed to solve deterministic optimal control problems have been deployed for other fields of control theory, such as optimal control of partial differential equations (PDEs) \cite{troltzsch2010optimal, manzoni2021optimal, mowlavi2023optimal}, optimal control of stochastic differential equations (SDEs) \cite{touzi2012optimal, bandini2018backward, pereira2021safe, cosso2023optimal}, optimal control of mean-field games \cite{lasry2007mean, bensoussan2013mean, fornasier2014mean, zhou2020novel} chance constrained optimal control \cite{ouarda2001chance, keil2019application, zhang2022optimal, henrion2025optimal}, robust control \cite{lin2007robust, tsai2014robust, zhang2020cooperative}. The scientific literature includes papers dedicated to the development of software and toolboxes implemented in programming languages Python, C++, MATLAB, and Julia to solve optimal control problems \cite{leek2016optimal, bonnans2017bocop, giftthaler2018control, ross2020enhancements}. Applications of optimal control problems to biological systems \cite{banga2005dynamic, balsa2000efficient, tebbani2008open, tebbani2014nonlinear, misra2026multiobjective}, Unmanned Aerial Vehicles (UAVs) \cite{chen2016uav, novak2024comparative, dobrokhodov2026integrating}, autonomous vehicles \cite{liard2020optimal, wang2021optimal, zhang2022optimal}, energy systems management \cite{sandou2005predictive, minchala2015review, heymann2018continuous, liu2026research}, finance \cite{soner2004stochastic, fatone2014trading, leal2022learning, neufeld2025nonconcave, dupret2026deep}, robotics \cite{bauer2022real, ismail2024narrate, damiani2024improving}, quantum computing \cite{palao2002quantum, nielsen2006optimal, castaldo2021quantum}, medicine \cite{lassounon2024optimal, lassounon2024penalization, fonseca2025optimal}.

The development of machine learning techniques drew researchers' attention to the intersection between optimal control and machine learning. One research direction is the use of neural networks to model optimal control problems. Sperl and al. in \cite{sperl2025existence} describe a control Lyapunov function with neural networks. Zuazua in \cite{zuazua2025machine} shows that deep neural networks can be interpreted as discretized controlled dynamical systems, and training a deep learning neural network can be formulated as an optimal control problem. He proposes reformulations for different types of training: supervised learning \cite{liu2025representation} and self-attention mechanism in transformers \cite{alcalde2025clustering}, and presents works to open the perspective for modeling diffusion models \cite{liu2025pde}, federated learning \cite{song2025fedadmm}, reinforcement learning \cite{veldman2022framework}, neural ordinary differential equations \cite{li2026universal}. The survey paper by Wang and al., see \cite{wang2026optimal} and references therein, mentions all techniques to solve optimal control problems using neural networks, by modeling the controller with a neural network with supervised learning, reinforcement learning, physics-informed neural network and neurodynamic optimization.

\section{Chance constrained optimization}

\noindent Chance constrained optimization, or chance constrained programming\footnote{The term \textit{programming} comes from military logistics, where a program referred to a deployment schedule. Historically, it denotes the mathematical formulation of a structured planning model. The term \textit{optimization} refers to the mathematical methods used to solve that model. The terms are often used interchangeably today.} (CCP), is a mathematical tool used in a decision-making process to handle uncertainty. When an optimization or optimal control problem is subject to stochastic disturbances, chance constraints define a reliable threshold of satisfaction of the constraints rather than providing an optimal solution that strictly satisfies them. It is often too expensive or impossible to guarantee satisfaction of the constraints for all possible values of the random variables, corresponding to the different scenarios an instance of the problem may have. A detailed overview of chance constrained optimization is provided in Chapter \ref{chap5}.

\section{Geometric optimization}
\label{ch2:sec:geometric_optimization}

\subsection{Introduction and problem formulation}

\noindent Geometric optimization, or geometric programming (GP), finds its foundations in the first papers written by Zener \cite{zener1961mathematical, zener1962further} to minimize cost functions in engineering problems. The term geometric optimization originates from the use of the arithmetic–geometric mean inequality in solving optimization problems arising in nonlinear economic models. This approach was developed by Zener to obtain a set of linear equations to compute the optimum \cite{pike1986optimization}. In addition to Zener, the foundational path of the field has been paved by Duffin and Peterson \cite{duffin1962dual, duffin1962cost, duffin1966duality}, leading to a book written by those three authors \cite{duffin1967geometric}.

A standard geometric program is an optimization problem where the objective function and the inequality constraints are posynomials, i.e a sum of monomials, and the equality constraints are monomials. Let $n \in \mathbb{N}$ be the number of variables, the term $c > 0$ is named the coefficient, and $(a_i)_{i \in \llbracket 1, n \rrbracket} \in \mathbb{R}^n$ are the exponents. A monomial is defined, for $x = (x_1, \ldots, x_n) \in \mathbb{R}^n_+$, by a function $f: \mathbb{R}^n_+ \longmapsto \mathbb{R}$ of the form (\ref{ch2:eq:monomial})

\begin{align}
    f(x) = c x_1^{a_1} x_2^{a_2} \dots x_n^{a_n}
    \label{ch2:eq:monomial}
\end{align}

\noindent A posynomial is defined by a sum of $n \in \mathbb{N}$ monomials with $M \in \mathbb{N}$ variables. Let $(a_{ij})_{i \in \llbracket 1, n \rrbracket, j \in \llbracket 1, M \rrbracket} \in \mathbb{R}^{n \times M}$ be the exponents and $(c_i)_{i \in \llbracket 1, n \rrbracket} \in \mathbb{R}^n_+$ be the coefficients. The posynomial is defined, for $x~=~(x_1, \ldots, x_M)^T \in \mathbb{R}^M_{++}$, by a function $f: \mathbb{R}^M_{++} \longmapsto \mathbb{R}$ of the form (\ref{ch2:eq:posynomial})

\begin{align}
    f(x) = \sum_{i=1}^n c_i \prod_{j=1}^M x_j^{a_{ij}}
    \label{ch2:eq:posynomial}
\end{align}

The standard form of a geometric program, with $l \in \mathbb{N}$ inequality constraints and $p \in \mathbb{N}$ equality constraints, is defined as follows (\ref{ch2:eq:standard_geometric_program_1}-\ref{ch2:eq:standard_geometric_program_2})

\begin{align}
    \min_{x \in \mathbb{R}^M_{++}} \quad &f_0(x) \label{ch2:eq:standard_geometric_program_1}\\
    s.t. \quad &f_k(x) \leq 1, \quad k = 1, \ldots, l \\
    &g_r(x) = 1, \quad r = 1, \ldots, p \label{ch2:eq:standard_geometric_program_2}
\end{align}

\noindent where $f_0, \ldots, f_l$ are posynomials and $g_1, \ldots, g_p$ are monomials. Those problems are typically nonconvex. We obtain an equivalent formulation as a convex optimization problem by changing variables to $y_i = \log(x_i)$ for $i = 1, \ldots, M$.

\noindent Let $(c_{i, k})_{i \in \llbracket 1, n_k \rrbracket, k \in \llbracket 0, l \rrbracket}$ be the coefficients associated to the posynomials $(f_k)_{k \in \llbracket 0, l \rrbracket}$. They are defined as a sum of $n_k \in \mathbb{N}$ monomials, for $k \in 0, \ldots, l$. Let $(a_{ij}^{(k)})_{i \in \llbracket 1, n_k \rrbracket, j \in \llbracket 1, M \rrbracket, k \in \llbracket 0, l \rrbracket}$ be the exponents associated to the posynomials $(f_k)_{k \in \llbracket 0, l \rrbracket}$ for each component of the optimization variable $x \in \mathbb{R}^M_{++}$. Finally, we define by $(d_r)_{r \in \llbracket 1, p \rrbracket}$ the coefficients and by $(b_{rj})_{r \in \llbracket 1, p \rrbracket, j \in \llbracket 1, M \rrbracket}$ the exponents associated to the monomials $(g_r)_{r \in \llbracket 1, p \rrbracket}$. A geometric program is written as in equations (\ref{ch2:eq:standard_geometric_program_expanded_1}-\ref{ch2:eq:standard_geometric_program_expanded_2})

\begin{align}
    \min_{x \in \mathbb{R}^M_{++}} \quad & \sum_{i=1}^{n_0} c_{i,0} \prod_{j=1}^{M} x_j^{a^{(0)}_{ij}} \label{ch2:eq:standard_geometric_program_expanded_1} \\
    s.t. \quad & \sum_{i=1}^{n_k} c_{i,k} \prod_{j=1}^{M} x_j^{a^{(k)}_{ij}} \le 1, \quad k = 1, \ldots, l,\\
    & d_{r} \prod_{j=1}^{M} x_j^{b_{rj}} = 1, \quad r = 1, \ldots, p \label{ch2:eq:standard_geometric_program_expanded_2}
\end{align}

\noindent where, for $i \in 1, \ldots, n_k$, $k \in 0, \ldots, l$, $r \in 1, \ldots, p$ and $j \in 1, \ldots, M$:

\begin{align*}
    c_{i,k} > 0, \quad d_r > 0,\quad a^{(k)}_{ij} \in \mathbb{R}, \quad b_{rj} \in \mathbb{R}.
\end{align*}

\noindent With the aforementioned change of variable, we obtain equations (\ref{ch2:eq:standard_geometric_program_convex_1}-\ref{ch2:eq:standard_geometric_program_convex_2})

\begin{align}
\min_{y \in \mathbb{R}^M} \quad & \sum_{i=1}^{n_0} c_{i,0} \exp\!\left( \sum_{j=1}^{M} a^{(0)}_{ij} y_j \right) \label{ch2:eq:standard_geometric_program_convex_1} \\
s.t. \quad & \sum_{i=1}^{n_k} c_{i,k} \exp\!\left( \sum_{j=1}^{M} a^{(k)}_{ij} y_j \right) \le 1, \quad k = 1, \ldots, l, \\
& d_r\exp\!\left( \sum_{j=1}^{M} b_{rj} y_j \right) = 1, \quad r = 1, \ldots, p. \label{ch2:eq:standard_geometric_program_convex_2}
\end{align}

\noindent This problem can be equivalently rewritten as a standard convex program with affine equalities and log-sum-exp inequalities to use tools from convex optimization \cite{boyd2004convex}.

Another approach to solving geometric programs is based on duality theory. By applying the weighted arithmetic-geometric mean inequality, we obtain a lower bound for each posynomials of the original geometric problem. The dual form of this new optimization problem becomes a simpler convex optimization problem \cite{ecker1980geometric}.

\subsection{Advances in geometric optimization and applications}

\noindent Recent advances in geometric optimization extend the scope of the study to more general classes of problems and introduce novel techniques to solve them. The PhD thesis in \cite{tassouli04368943} explores neurodynamic approaches to solve geometric optimization problems and proposes dynamical neural networks for geometric optimization. One research direction studies uncertainty in geometric programs, with chance constraints \cite{fontem2023robust, liu2020rectangular, liu2022distributionally, mondal2022solving, adasme2023stochastic}, Laplace uncertainty \cite{mondal2025solving}, or fuzzy mathematics \cite{jana2024pythagorean, smarandache2022concept}. The inherent randomness of physical systems motivates the study of geometric optimization problems with stochastic perturbations, whether in the constraints or in the objective function, which models a stochastic environment. The aforementioned works propose different approaches to address those problems, such as reformulating the original problem into a deterministic one, using robust optimization techniques, or adopting data-driven approaches. Authors in \cite{hajimohamady2025mixed} propose a Branch and Bound algorithm for mixed-integer geometric optimization problems. Interior-point methods generalized on manifolds leverage unconstrained geometric optimization problems that arise in matrix scaling, matrix balancing, and entropy maximization, see \cite{hirai2023interior} and references therein. A complexity analysis of geometric optimization, consisting of minimizing a function given by the maximum of finitely many log-Laplace transforms of discrete nonnegative measures on an Euclidean space, is proposed in \cite{friedland2025complexitygeometricprogrammingturing}.

Geometric optimization generalizes to signomial optimization, an NP-hard problem in which the problem's coefficients are relaxed to real numbers. Therefore, the logarithmic change of variables is no longer possible, and there is no general convex equivalent as in geometric optimization. Solving signomial optimization problems presents challenges, and researchers have recently made advances in this field. The work in \cite{xu2025cutting} proposes a cutting plane method for solving signomial optimization problems. With advances in exponential conic optimization, authors in \cite{filabadi2024exponentialconicrelaxationssignomial} propose exponential conic relaxations for signomial optimization problems.

\section{Neural networks for solving optimization problems}

\noindent The scientific literature about optimization and machine learning covers two main areas of research. The first area of research focuses on solving optimization problems and providing theoretical guarantees over the training of deep learning neural networks with complex architectures \cite{vu2021new, neufeld2025deep, neufeld2025rectified, koroko2025analysis}. Researchers work to unveil a better understanding of deep learning, to alleviate the training of high-dimensional neural networks, and to provide greater interpretability \cite{gao2023interpretability}. The second area of research focuses on building neural network architectures to solve optimization problems; the purpose of Subsections \ref{ch2:subsec:RNN} and \ref{ch2:subsec:PINN} is to provide a brief overview of the scientific literature and the challenges in this research area.

\subsection{Recurrent neural networks and neurodynamic optimization}
\label{ch2:subsec:RNN}

\noindent A recurrent neural network (RNN) \cite{Goodfellow-et-al-2016} is a neural network architecture that maps an input sequence $x = (x^{\langle 1 \rangle}, \dots, x^{\langle T \rangle})$ to a hidden state sequence $h = (h^{\langle 1 \rangle}, \dots, h^{\langle T \rangle})$. Let $n, m \in \mathbb{N}$, $t \in \mathbb{R}$. Let $h^{\langle t \rangle} \in \mathbb{R}^n$ be the hidden state and $x^{\langle t \rangle} \in \mathbb{R}^m$ be the input vector. We denote $b_h \in \mathbb{R}^n$ the bias, $W_{hh} \in \mathbb{R}^{n \times n}$ the weight matrix for the previous hidden state $h^{\langle t-1 \rangle}$ and $W_{hx} \in \mathbb{R}^{n \times m}$ the weight matrix for the current input $x^{\langle t \rangle}$. The update of hidden states requires a nonlinear element-wise activation function $g_1$, commonly chosen between Rectified Linear Unit ($\ReLU$), hyperbolic tangent ($\tanh$), $\sigmoid$ or $\softmax$. The update of the hidden state of the RNN is defined by the following state-space equation (\ref{ch2:eq:rnn_hidden_state}).

\begin{align}
    h^{\langle t \rangle} = g_1(W_{hh} h^{\langle t-1 \rangle} + W_{hx} x^{\langle t \rangle} + b_h) \label{ch2:eq:rnn_hidden_state}
\end{align}

\noindent The generation of the output $y^{\langle t \rangle}$ is obtained from another activation function $g_2$ applied to the hidden state $h^{\langle t \rangle}$, with $W_{yh} \in \mathbb{R}^{p \times n}$ the corresponding weight matrix and $b_y \in \mathbb{R}^p$ the bias. The output is defined by the following equation (\ref{ch2:eq:rnn_output}).

\begin{align}
    y^{\langle t \rangle} = g_2(W_{yh} h^{\langle t \rangle} + b_y) \label{ch2:eq:rnn_output}
\end{align}

\noindent Equations ($\ref{ch2:eq:rnn_hidden_state}$) and ($\ref{ch2:eq:rnn_output}$) describe a single-layer RNN. A multi-layer RNN is defined by stacking the layers with the same equations as above. For $l \in \mathbb{N}$ layers and $k \in \llbracket 1, l \rrbracket$, $x_k = (x_k^{\langle 1 \rangle}, \dots, x_k^{\langle T \rangle})$ and $h_k = (h_k^{\langle 1 \rangle}, \dots, h_k^{\langle T \rangle})$ are the input vector and the hidden state of the $k$th layer, respectively, with associated weights and biases ($W_{hh}^{(k)}, W_{hx}^{(k)}, W_{yh}^{(k)}, b_h^{(k)}, b_y^{(k)}$). More sophisticated RNN architectures, such as Long Short-Term Memory (LSTM) \cite{hochreiter1997long} and Gated Recurrent Units (GRU) \cite{cho2014properties} are designed to mitigate the problems encountered by standard RNNs, such as the vanishing gradient during backpropagation of the loss function through the neural network. Transformers \cite{vaswani2017attention} propose the self-attention mechanism, which allows the computation of the hidden states in parallel, enabling the processing of large sequences without being subject to any hidden state bottleneck or vanishing gradient phenomena.

In neurodynamic optimization, RNNs are defined in their continuous-time formulation (\cite{tank1986simple, xia2024survey}) and are based on energy functions, projection operators, or KKT conditions. We focus on the KKT conditions \cite{karush1939minima} and establish a link with the previously defined discrete-time RNN in equations (\ref{ch2:eq:rnn_hidden_state}) and (\ref{ch2:eq:rnn_output}).
We define a general constrained optimization problem with affine equality constraints and general inequality constraints as in equations (\ref{ch2:eq:general_constrained_optimization_problem_1} - \ref{ch2:eq:general_constrained_optimization_problem_2})

\begin{align}
\label{ch2:eq:general_constrained_optimization_problem_1}
\min_{x \in \mathbb{R}^n} & \quad f(x) \\
\text{s.t.} & \quad Ax = b \\
& \quad g(x) \leq 0
\label{ch2:eq:general_constrained_optimization_problem_2}
\end{align}

\noindent Let $\lambda$ and $\mu \geq 0$ be the Lagrange multipliers associated to problem (\ref{ch2:eq:general_constrained_optimization_problem_1} - \ref{ch2:eq:general_constrained_optimization_problem_2}). The Lagrangian of the problem is defined by equation (\ref{ch2:eq:lagrangian})

\begin{align}
    L(x, \lambda, \mu) = f(x) + \lambda^T(Ax - b) + \mu^T g(x)
    \label{ch2:eq:lagrangian}
\end{align}

\noindent The optimal solution $(x^*, \lambda^*, \mu^*)$ must satisfy the KKT Conditions (\ref{ch2:eq:KKT_conditions_1} - \ref{ch2:eq:KKT_conditions_2})

\begin{align}
    \label{ch2:eq:KKT_conditions_1}
    &\nabla_x L(x^*, \lambda^*, \mu^*) = \nabla f(x^*) + A^T \lambda^* + \nabla g(x^*)^T \mu^* = 0 \\
    &Ax^* - b = 0 \\
    &g(x^*) \leq 0, \quad \mu^* \geq 0, \quad \mu^{*T} g(x^*) = 0
    \label{ch2:eq:KKT_conditions_2}
\end{align}

\noindent We consider now $x(t)$, $\lambda(t)$ and $\mu(t)$ time-dependent variables. Neurodynamic optimization allows the design of a system of ordinary differential equations (ODEs) that is stable when the KKT conditions are satisfied. Let $\epsilon > 0$ be the time constant determining the time scale of the evolution of the system. The general formulation as a standard primal-dual neural network (PDNN) using KKT conditions is given in equations (\ref{ch2:eq:eps_primal}-\ref{ch2:eq:eps_dual_ineq}). 

\begin{align}
    \epsilon \frac{dx(t)}{dt} &= -\left( \nabla f(x(t)) + A^T \lambda(t) + \nabla g(x(t))^T \mu(t) \right) \label{ch2:eq:eps_primal} \\
    \epsilon \frac{d\lambda(t)}{dt} &= Ax(t) - b \label{ch2:eq:eps_dual_eq} \\
    \epsilon \frac{d\mu(t)}{dt} &= [\mu(t) + g(x(t))]^+ - \mu(t) \label{ch2:eq:eps_dual_ineq}
\end{align}

\noindent Equations (\ref{ch2:eq:eps_primal}) and (\ref{ch2:eq:eps_dual_eq}) are developed in \cite{zhang1992lagrange} for optimization problems with equality constraints, and equation (\ref{ch2:eq:eps_dual_ineq}) is introduced in \cite{xia2004recurrent} to handle nonlinear inequality constraints by a projection-based reformulation of the KKT conditions (see \cite{tassouli04368943}, Subsection 3.1.3, p.42-43). In practice, reformulation of equation (\ref{ch2:eq:eps_primal}) by replacing $\mu(t)$ with the projection $[\mu(t)+g(x(t))]^+$, as given in \cite{xia2004recurrent}, is preferred for global stability of the dynamical system. Finally, when the system is at equilibrium, for $t > t_{eq}$, we have $\frac{dx(t)}{dt} = 0$, $\frac{d\lambda(t)}{dt} = 0$ and $\frac{d\mu(t)}{dt} = 0$, meaning that $x(t)$, $\lambda(t)$ and $\mu(t)$ fulfill the KKT conditions. We retrieve the discrete-time formulation by defining the state vector $h(t) = [x(t), \lambda(t), \mu(t)]^T$. By discretizing this system using a forward Euler method with a discretization step $\Delta(t)$, we obtain equations (\ref{ch2:eq:discrete_time_primal_dual_neural_network_1} - \ref{ch2:eq:discrete_time_primal_dual_neural_network_2})

\begin{align}
    \label{ch2:eq:discrete_time_primal_dual_neural_network_1}
    &\frac{dh(t)}{dt} \approx \frac{h^{\langle t \rangle} - h^{\langle t-1 \rangle}}{\Delta t} =
    \begin{bmatrix}
        \frac{x^{\langle t \rangle} - x^{\langle t-1 \rangle}}{\Delta t} \\
        \frac{\lambda^{\langle t \rangle} - \lambda^{\langle t-1 \rangle}}{\Delta t} \\
        \frac{\mu^{\langle t \rangle} - \mu^{\langle t-1 \rangle}}{\Delta t}
    \end{bmatrix}
    =
    \begin{bmatrix}
        \frac{1}{\epsilon} \left( -\nabla f(x^{\langle t-1 \rangle}) - A^T \lambda^{\langle t-1 \rangle} - \nabla g(x^{\langle t-1 \rangle})^T \mu^{\langle t-1 \rangle} \right) \\
        \frac{1}{\epsilon} \left( A x^{\langle t-1 \rangle} - b \right) \\
        \frac{1}{\epsilon} \left( [\mu^{\langle t-1 \rangle} + g(x^{\langle t-1 \rangle})]^+ - \mu^{\langle t-1 \rangle} \right)
    \end{bmatrix}
    \\
    &\Longleftrightarrow
    \begin{cases}
        x^{\langle t \rangle} = x^{\langle t-1 \rangle} - \frac{\Delta t}{\epsilon} \nabla f(x^{\langle t-1 \rangle}) - \frac{\Delta t}{\epsilon} A^T \lambda^{\langle t-1 \rangle} - \frac{\Delta t}{\epsilon} \nabla g(x^{\langle t-1 \rangle})^T \mu^{\langle t-1 \rangle} \\
        \lambda^{\langle t \rangle} = \lambda^{\langle t-1 \rangle} + \frac{\Delta t}{\epsilon} A x^{\langle t-1 \rangle} - \frac{\Delta t}{\epsilon} b \\
        \mu^{\langle t \rangle} = \left( 1 - \frac{\Delta t}{\epsilon} \right) \mu^{\langle t-1 \rangle} + \frac{\Delta t}{\epsilon} [\mu^{\langle t-1 \rangle} + g(x^{\langle t-1 \rangle})]^+
    \end{cases}
    \label{ch2:eq:discrete_time_primal_dual_neural_network_2}
\end{align}

\noindent By identification, $\frac{\Delta t}{\epsilon}$ is the learning rate of the RNN. With relevant hypothesis on $f(x)$ and $g(x)$ (linear, quadratic, convex, etc.), we can identify weights and biases matrices $W_{hh}$, $W_{hx}$, $W_{yh}$, $b_h$ and $b_y$ to retrieve the standard formulation of a RNN. The nonlinear activation function is exactly the $\ReLU$ function for $\mu^{\langle t \rangle}$ and the identity function for $x^{\langle t \rangle}$ and $\lambda^{\langle t \rangle}$.

The recent advances in neural networks for solving optimization problems have introduced neural ordinary differential equations (Neural ODEs) \cite{chen2018neural}, which define the hidden state of the RNN as the solution to an initial value problem (IVP) of an ODE, rather than by stacking discrete-time layers. Therefore, the forward pass is computed by an ODE solver. It has emerged as a defining framework for flow matching models in generative modelling \cite{bishop2023deep} and for Scientific Machine Learning (SciML) \cite{dietrich2025scientific}.

The connection between mathematical programming and machine learning finds its origins in Hopfield networks \cite{hopfield1982neural}, which are particular recurrent neural networks for solving optimization problems. Recurrent neural networks are at the core of neurodynamic optimization \cite{xia2024survey}. Original formulations define these neural networks by electrical circuits \cite{tank1986simple, kennedy1988neural, hopfield1985neural, hopfield1986computing}, in the wake of the links made between optimization problems and analog computers \cite{pyne1956linear}. Early-stage approximations study RNNs for constrained optimization problems with constraints incorporated into penalty functions, leading to approximate solutions \cite{tagliarini1991optimization, maa1992linear, lillo1993solving}, whereas Lagrange-based approaches converge to the optimal solution for both constrained and unconstrained optimization problems \cite{zhang1992lagrange, zhang1992second, maa1992two}. Studies on the global convergence of RNNs for solving optimization problems are made in \cite{xia1998general, yan2016collective, che2019collaborative}.

Neural networks have been used as heuristics for the study of optimization problems that cannot be solved by exact algorithms. In \cite{villarrubia2018artificial}, the idea is to train a neural network on data generated from the input variables of the optimization problem to output a new objective function. Other approaches use neural networks combined with classical optimization algorithms, such as particle swarm optimization (PSO). PSO searches for the optimum by associating each candidate solution with a particle characterized by its position and velocity, which are iteratively updated over time according to best known positions \cite{clerc2002particle}. In \cite{sun2011chaotic, sun2011fully}, the update of the positions and velocities is made using a neural network to favor the exploration of the search space. RNNs designed to solve optimization problems are shallow networks with at most one or two hidden layers (see \cite{xia2024survey} and references therein) for all families of optimization problems: linear programming, quadratic programming, nonlinear programming, mixed-integer programming, nonsmooth and minimax optimization, with guarantees of global convergence.

Recent challenges have deployed RNNs in neurodynamic optimization settings for various applications. Authors in \cite{liu2020neurodynamic} adapt neurodynamic optimization for complex variables. In \cite{tassouli2024neurodynamic}, the authors solve geometric optimization problems under uncertainty. Distributed learning \cite{ren2021distributed, luan2022distributed} leverages neurodynamic optimization to solve subproblems, as neurodynamic optimization is, by essence, decentralized. The distributed RNNs solve the optimization problem in cooperation. Collaborative neurodynamic optimization (CNO) \cite{yang2017collaborative, leung2018collaborative, che2019collaborative, zhong2023collaborative} presents the advantage of escaping from local minima, whilst standard RNNs often get trapped there because of their greediness. It creates a parallel mechanism to explore different regions of the state space. Neurodynamic duplex optimization \cite{che2021bicriteria, huang2024duplex} is employed for the global convergence of recurrent neural networks in mixed-integer optimization \cite{che2020two}, minimax optimization \cite{xia2023two}, or portfolio selection \cite{leung2022cardinality}.

\subsection{Physics-informed neural networks}
\label{ch2:subsec:PINN}

\noindent The seminal work introducing physics-informed neural networks (PINNs) is given in \cite{raissi2019physics}. The solution of a PDE is approximated by a neural network, with the equations included in the loss function. The training set is built from sampled points in space and time. Let $d \in \mathbb{N}$ be the dimension of the PDE and $n_b \in \mathbb{N}$ the number of boundary conditions. We denote $\Omega$ and $\partial \Omega$ two subdomains of $\mathbb{R}^d$, the latter being the boundary of the former. We introduce $\mathcal{D}_x(\cdot)$ the differential operator with respect to $x$ and $\mathcal{B}_k(\cdot)$ the operator representing the $k$th boundary conditions, for $k = 1, \ldots, n_b$. The solution of the PDE is defined by $u: \Omega \cup \partial \Omega \to \mathbb{R}$ and parameters of the PDE are defined by $\lambda$. The general form of a PDE is given by equations (\ref{ch2:eq:general_pde_1} - \ref{ch2:eq:general_pde_2})

\begin{align}
    \label{ch2:eq:general_pde_1}
    &\mathcal{D}_x(u; \lambda) = f(x), \quad x \in \Omega \subset \mathbb{R}^d \\
    &\mathcal{B}_k(u) = g_k(x), \quad x \in \partial \Omega \subset \mathbb{R}^d, \text{ for } k = 1, \ldots, n_b, \label{ch2:eq:general_pde_2}
\end{align}

\noindent We denote $u_\theta(x)$ a fully-connected neural network parametrized by $\theta$ evaluated at point $x$. We sample $N_b \in \mathbb{N}$ points from the boundary conditions and $N_r \in \mathbb{N}$ points from the PDE residual. Let $\mathbf{x_b} = (x_b^{(i)})_{i \in \llbracket 1, N_b \rrbracket}$ and $\mathbf{u_b} = (u_b^{(i)})_{i \in \llbracket 1, N_b \rrbracket}$ define the boundary conditions for the solution $u_b^{(i)}$ to be respected at points $x_b^{(i)}$, i.e $\forall i \in 1, \ldots, N_b \quad u_\theta \big( x_b^{(i)} \big) = u_b^{(i)}$. We denote $\mathbf{x_r} = (x_r^{(i)})_{i \in \llbracket 1, N_r \rrbracket}$ the points sampled for the PDE residual. The mean square errors (MSEs) for boundary conditions $\MSE_b(\mathbf{x}_b, \mathbf{u}_b; \theta)$ and for the PDE residual $\MSE_r(\mathbf{x}_r; \theta)$ are defined by equations (\ref{ch2:eq:MSE_boundary_conditions} - \ref{ch2:eq:MSE_pde_residual})

\begin{align}
    &\MSE_b(\mathbf{x}_b, \mathbf{u}_b; \theta) = \frac{1}{N_b} \sum_{i=1}^{N_b} \left| u_b^{(i)} - u_\theta(x_b^{(i)}) \right|^2, \label{ch2:eq:MSE_boundary_conditions} \\
    &\MSE_r(\mathbf{x}_r; \theta) = \frac{1}{N_r} \sum_{i=1}^{N_r} \left| \mathcal{D}_x(u_\theta(x_r^{(i)}); \lambda) - f(x_r^{(i)}) \right|^2, \label{ch2:eq:MSE_pde_residual}
\end{align}

\noindent Let $\mathbf{w}_b, \mathbf{w}_r$ be the weights associated with each MSE. The loss function defining the PINN is given by equation (\ref{ch2:eq:PINN_loss_function})

\begin{align}
    \mathcal{L}(\theta) = \mathbf{w}_b \, \MSE_b(\mathbf{x}_b, \mathbf{u}_b; \theta) + \mathbf{w}_r \, \MSE_r(\mathbf{x}_r; \theta) \label{ch2:eq:PINN_loss_function}
\end{align}

\begin{remark*}
    Training a PINN for solving an ODE system is a particular case of the general formulation given for PDEs, where the domain $\Omega$ corresponds to a time interval $[0, T]$ for a time horizon $T > 0$.
\end{remark*}

\noindent The PINNs have found numerous applications in fluid mechanics \cite{zhu2024new, mochalin2025enhancement, rawden2026physics}, biomedical systems \cite{roquemen2025recent, mehmood2026physics}, electromagnetism \cite{shaviner2025pinns, oh2025physics, deng2025physics} and quantum mechanics \cite{dehaghani2025quantum, zeng2025physics, alsaui2025physics}. Recent research exhibits variants for PINNs, replacing the standard multilayer perceptron and loss function for the neural network $u_\theta$ with enhanced architectures. Extended physics-informed neural networks (XPINNs) introduce domain decomposition in the loss function to scale PINN to high-dimensional PDEs \cite{jagtap2020extended}. Bayesian physics-informed neural networks (BPINNs) \cite{yang2021b} use Bayesian Neural Networks (BNNs) \cite{kononenko1989bayesian} to quantify uncertainty of noisy data and avoid overfitting for solving forward and inverse nonlinear problems described by PDEs. Physics-Informed Kolmogorov-Arnold networks (PIKANs) \cite{toscano2025pinns} adapt better to PDEs thanks to the Kolmogorov-Arnold representation theorem \cite{shukla2024comprehensive}, which allows for more flexibility in the activation functions, those being fixed in MLPs. Authors in \cite{guilbery2025solving} propose a PINN framework for solving Fractional Differential Equations.

Architectures of PINNs for solving optimization and optimal control problems are proposed in continuity of neurodynamic optimization. The PhD Thesis in \cite{wu04439527} discusses the links between the two fields of research. Authors in \cite{wu2023deep} propose a PINN approach to solve multiple instances of linear programs (LPs). Constraint-guided physics-informed neural network (CGPINNs) \cite{rombouts2025constraint} are made for constrained optimization problems. Pontryagin Neural Networks (PoNNs) \cite{d2021pontryagin} solve optimal control problems via the Pontryagin Maximum Principle (PMP). General policy iteration physics-informed neural networks (GPI-PINNs) \cite{dupret2026deep} use Hamilton-Jacobi-Bellman (HJB) dynamics to solve high-dimensional stochastic control problems.

\section{Conclusion}

\noindent This thesis presents several contributions to solving optimization and optimal control problems subject to stochastic disturbances, modeled by random variables, and investigates the use of neural networks to solve those problems. This thesis is structured into eight chapters with the following key contributions:
\begin{itemize}
    \item Chapter \ref{chap1} provided an overview and motivations for this research, the scientific context of the research, a summary of the contributions of this manuscript, and the list of publications and conference presentations produced as part of this doctoral research.
    \item Chapter \ref{chap2} is a bibliography research on the main topics addressed throughout this research work, with a review of original contributions and current challenges in the scientific literature. The literature review is completed across all chapters of this thesis.
    \item Chapter \ref{chap3} formulates the optimal control problem of reference trajectory planning for autono\-mous vehicles under uncertainty and formulates a chance constrained optimal control problem with integral cost function. It is reformulated as a second-order conic optimal control problem, which is deterministic and equivalent to the chance constrained optimal control problem. This problem is solved using direct methods, and the efficiency of the chance constrained approach is assessed through numerical experiments across different scenarios generated with a professional software of industrial relevance.
    \item Chapter \ref{chap4} introduces an indirect method, Pontryagin's Maximum Principle, to solve the optimal control problem of reference trajectory planning for autonomous vehicles under uncertainty. The chance constrained optimal control problem is reformulated as a system of ordinary differential equations, which constitutes a two-point boundary-value problem with unknown initial conditions for the costates. The direct method is used to obtain candidate initial conditions for the costates, and the Levenberg-Marquardt algorithm is used to search for the optimal initial conditions that determine the optimal command. Numerical experiments compare results obtained from direct and indirect methods and present the advantages of the indirect method, which preserves the continuous-time formulation of the problem.
    \item Chapter \ref{chap5} presents a detailed overview of chance constrained optimization and distributionally robust optimization. It covers original contributions and discusses the current research advances, from theoretical results to practical applications. The optimal control problem of reference trajectory planning for autonomous vehicles under uncertainty is formulated as a joint chance constrained optimal control problem with copula functions, which captures the dependence structure among the problem's random variables.
    \item Chapter \ref{chap6} develops neurodynamic approaches for distributionally robust joint chance-constrai\-ned geometric optimization problems. Moment-based distributionally robust optimization pro\-blems are reformulated as convex or biconvex optimization problems, depending on the assumptions made on the random variables. Thanks to KKT conditions, a dynamical system is given as a system of ordinary differential equations, which can be solved with a recurrent neural network for convex problems, and a two-time-scale neurodynamic duplex of recurrent neural networks for biconvex problems. Conditional recurrent neural networks are introduced to leverage the flexibility of recurrent neural networks to solve multiple instances of the same problem with a single training. The numerical experiments apply those methods to solve a shape optimization problem and a telecommunication problem. The results show that the performance of the neurodynamic duplex is equivalent to the state-of-the-art method of alternate convex search for a single instance of the problem, and the neurodynamic duplex is better for multiple instances of the problem.
    \item Chapter \ref{chap7} investigates physics-informed neural networks (PINNs) for solving high-dimensional systems of ordinary differential equations (ODEs). Optimization and optimal control problems can be formulated as systems of ODEs thanks to necessary conditions of optimality.The training of the PINN is carried out using Stein’s method to approximate gradients, and numerical experiments indicate that this approach accelerates training without compromising the quality of the resulting solution. High-dimensional systems of ODEs are derived from the spatial discretization of partial differential equations (PDEs) describing two physical systems: the Lorenz chaos system and the Gray-Scott model of a chemical reaction-diffusion system.
    \item Chapter \ref{chap8} concludes the research presented in this thesis and gives perspectives for future research studies.
\end{itemize}

\noindent The manuscript is supplemented by appendices to complement the main aspects developed in this thesis.

\chapter{Chance-constrained optimal control: direct method}
\label{chap3}

\noindent This chapter is the article \cite{valli2025continuous} published in the journal International Journal of Vehicle Autonomous Systems in 2025. This research presents a chance-constrained approach to an optimal control problem for trajectory planning of autonomous vehicles. The optimal control problem is formulated as a nonlinear optimization problem with an integral cost function, demonstrating the efficiency of a continuous-time approach over a discretized one. We assess the efficiency of solving an individual chance-constrained optimal control problem on an industrial application.

\section{Introduction}
\label{ch3:section:introduction}

\noindent The development of autonomous vehicles is a core research interest in the automotive industry. It aims to meet the challenges of the transport sector. Autonomous vehicle decision-making problems represent a vast research field, and trajectory planning is one of its intrinsic components. The trajectory is a spatial-temporal curve connecting the initial position of an ego vehicle (the vehicle on which we perform the control) to a goal to reach, avoiding obstacles and collisions with a target vehicle (another vehicle over which we have no control over its behavior) \cite{guo2023survey}. The constraints on the vehicle's dynamics must consider the safety, performance, and comfort of the passenger in the proposed solutions. Trajectory planning enhances the safety of autonomous vehicle driving by predicting complex situations \cite{li2023real} and compensating for human errors in inattention or judgment. The need to model real scenarios and perform trajectory planning on all types of vehicles and robots, including space aircraft \cite{takemura2024uncertainty} and commercial aircraft \cite{nahayo2011optimal}, has stimulated research to explore new techniques \cite{le2024stochastic}, including different approaches such as fuzzy-logic systems \cite{hentout2023review} and neural networks \cite{chu2024motion}.

Simulations of autonomous vehicles cannot reproduce the complexity of a real-world environment, including its unexpected events. Furthermore, complex components in autonomous vehicles interact with one another, and each can contribute to a deviation from nominal functioning. The noise from a sensor, a false measurement due to weather conditions, or a technical failure can compromise the user's safety.

Therefore, a stochastic component in the model enables the software to anticipate errors caused by hardware components and unpredictable environmental events. Safety is a significant concern in autonomous vehicles, and the ability to model errors across various driving scenarios addresses this issue. As one cannot anticipate all real-life scenarios, simulators must accurately reproduce the most common situations in road traffic. In trajectory planning, a reference trajectory is used as a benchmark for comparing the vehicle's simulated path.

This chapter proposes a continuous-time optimal control problem for generating reference trajectories addressed to autonomous vehicles. The structure of the chapter is as follows: The current Section \ref{ch3:section:introduction} presents the background and motivation for the research. Section \ref{ch3:section:related_work} provides an overview of the literature, addressing current challenges in trajectory planning and optimal control, and compares our method with other methods for autonomous vehicles and other types of mobile robots. Section \ref{ch3:section:problem_formulation} describes and formulates in equations the continuous-time optimal control problem. We first present the deterministic case and then introduce our stochastic model with chance constraints. Our chance-constrained approach aims to derive conditions from the probability that constraints are satisfied. Constraints that are willing to be violated involve a stochastic component. Constraints violations are verified each time a solution is found. Uncertainty is captured by chance constraints derived from the minimal distance between the ego and target vehicles, as the source of stochasticity is the measurement of the position of the target vehicle with respect to the ego vehicle. Section \ref{ch3:section:numerical_experiments} is a comparison of different solutions obtained by solving the problem with input samples of scenarios and realizations of the same scenario, including the stochastic component. We assess the models' performance by counting the number of times a constraint is violated in the solution and by determining whether the model produces a feasible solution. It shows the continuous-time model performs better than the discrete-time model, as it computes faster, and the solver finds solutions for trajectory planning over long-term horizons. Section \ref{ch3:section:conclusion} concludes the study and provides perspectives for further research using approaches beyond chance constraints, incorporating additional stochastic components to develop a better model for trajectory planning of autonomous vehicles.

Trajectory planning is a core research area for ensuring safety in autonomous driving. Numerous challenges in optimal control for vehicles and mobile robots are discussed in the scientific literature. We present our choice to investigate a chance-constrained approach for optimal trajectory planning and its advantages over other methods.

\section{Related Work}
\label{ch3:section:related_work}

\noindent The trajectory planning problem for autonomous and semi-autonomous vehicles has been studied through various frameworks as interest in this problem has grown across several research fields.

Optimal control with constraints has been developed since 2010 \cite{anderson2010optimal}, as it enables the development of a model that considers the bounds of the environment and measures the level of threats based on the vehicle's current state. Various models have been developed for vehicle modeling, including unicycle and 4-wheeled models, which are widely studied today in both robotics \cite{choi2023motion} \cite{sobanski2024predefined} and autonomous vehicle research \cite{adzkiya2024control}. Extending advances in robotics research to autonomous vehicles has opened new avenues of research, such as guidance \cite{degorre2023survey} and trajectory prediction \cite{vishnu2023improving}. Those aspects address the challenges of road traffic for vehicle navigation in real-world conditions.

In particular, safety is a major concern in intelligent vehicle navigation \cite{zhang2022adversarial}, and new research is underway. The complexity of the real-world navigation environment requires considering uncertainties, which are often modeled using stochastic components. Recent research in the literature \cite{ren2022chance} \cite{vaskov2024friction} \cite{wang2020non} describes it. This line of research is motivated by the desire to have a model that can capture this stochastic component and incorporate it into the vehicle's control to assess safety more precisely and improve vehicle performance. The overview \cite{schwarting2018planning} describes several approaches explored in the literature: game theory, probability, Partially Observable Markov Decision Processes (POMDP), and learning. Various research fields highlight the pros and cons of addressing problems in autonomous vehicles. All techniques present their advantages and weaknesses. Dynamical systems can be modeled by a fractional differential equation, which has already been used to model other nonlinear optimal control problems for submarine vehicles \cite{rigatos2020nonlinear} and, more recently, for space aircraft \cite{rigatos2024nonlinear}. Those methods are still being explored today \cite{zouari2024finite}) and offer the advantage of a robust, stable Lyapunov control. In those systems, uncertainty can be captured using neural network approximations \cite{zouari2018neural}. Those methods can be applied to a wide range of systems.

Neural networks are used to capture information, with the most recent approaches based on deep learning \cite{wu2023ccgnet} and deep reinforcement learning \cite{chen2022deep}, enabling neural networks to model the environment's uncertainty and constraints. While this approach captures much information, the computational cost is high. Using deep learning methods to fit real-life contexts is a tough challenge. In autonomous vehicles, embedded systems are used to learn about the environment, but the computation cost can be too high to handle. Therefore, when simulating a driving scenario and planning trajectories in real-world conditions, it is important to consider hardware constraints that other simulation methods can handle more effectively. Some methods use neural network approximations for motion planning \cite{chu2024motion} or fuzzy-logic systems to capture uncertainty \cite{hentout2023review}.

Even if those methods offer advantages in robustness and system control stability, our research focuses on optimal control with chance constraints to provide a robust model that accounts for stochastic behavior. Recent studies were conducted in various fields of research using chance constraints, such as game theory \cite{peng2021chance} \cite{wu2023ccgnet}, linear programming \cite{tassouli2022solving}, geometric optimization \cite{liu2022distributionally}, or decision-making problems modeled by Markov Decision Process (MDP) \cite{varagapriya2023joint}. The advantage of chan\-ce constraints is to quantify the level of risk we admit to the decision-maker. Recent research \cite{peng2022bounds} presents advances in joint chance constraint approximations for obtaining bounds to solve problems efficiently based on convex or nonconvex assumptions. In our case, we know there is no guarantee that the optimal control solution will satisfy all constraints at all time steps due to the stochastic term. Therefore, we capture the probability of satisfying a constraint and assert that it exceeds a threshold $\alpha$ we determine. It provides a guarantee that a certain level of performance can be expected from a model. We show the robustness of the model in our numerical experiments presented in Section \ref{ch3:section:numerical_experiments}. These experiments rely on professional software used in the automotive industry, and our method shows its effectiveness in this use case.

optimization methods with chance constraints are advantageous, as the model is sufficiently robust to provide a feasible solution while maintaining a good level of approximation. Recent research \cite{ren2022chance} \cite{zhang2022optimal} presents advances in modeling uncertainty using this framework. The article \cite{ren2022chance} proposes a Gaussian mixture model for uncertainty, allowing convexity properties over the chance constraints to ensure tractability. The authors present simulations of vehicle trajectory planning with multimodal, uncertain obstacles modeled as general polyhedral geometric forms. Previous work in \cite{zhang2022optimal} addresses a constrained nonlinear optimization problem for generating reference trajectories, with scenarios including an ego vehicle to be controlled and a third-party target vehicle. In both works, the optimization problems are formulated in discrete time.

In most cases, as stated in the introduction of \cite{ornelas2010discrete}, discrete-time models are derived from approximations of continuous-time models. The interest in tackling discrete-time optimal control problems stems from the need to adapt to real-world applications, where numerical sensors are widely used compared to analog sensors. Furthermore, some stability results hold in discrete time but not in continuous-time edge cases, so they provide better stability in the control of systems. Ensuring the stability of some continuous-time frameworks is challenging. Still, they are more representative of real-world settings than discrete-time models, so the choice of model should be made based on the problem context.

The scientific literature on optimal control problems presents several approaches in recent research: fractional-order systems, fuzzy-logic systems, neural network approximations, Gaussian mixture models, and optimal control problems formulated as discrete-time nonlinear optimization problems.\\
We focused our research on challenging a Model Predictive Control approach in continuous time by introducing chance constraints to account for stochastic components arising from measurement errors. Compared to the aforementioned methods, our method offers the advantage of requiring only classical mathematical tools and less computational power than implementing neural networks or fractional derivatives. Section \ref{ch3:section:problem_formulation} presents the mathematical formulation for our problem and conditions for dealing with stochasticity
\section{Problem Formulation}
\label{ch3:section:problem_formulation}

\noindent We divided this section into multiple subsections to fully define the problem. Subsection \ref{ch3:subsection:driving_scenario} defines what a scenario is, with details on inputs that intervene in formulating the optimal control problem. Then, the general form of the optimal control problem is given in Subsection \ref{ch3:subsection:general_optimal_control}, and the trajectory planning problem is formulated in Subsection \ref{ch3:subsection:reference_trajectory_generator}. Finally, we present the stochastic model in Subsection \ref{ch3:subsection:stochastic_model} by introducing chance constraints on the minimum distance between ego and target vehicles as modeling errors of measurements of the position of the target vehicle.

\subsection{Driving scenario}
\label{ch3:subsection:driving_scenario}

\noindent We present a generalization in continuous time from the previous work in \cite{zhang2022optimal}. We consider driving scenarios that provide information about the vehicles' trajectories and their environments. This includes other vehicles on the roads and potential obstacles, such as pedestrians. All driving scenarios are defined for a given time horizon.

The prerequisites we consider to be known from the environment to define a driving scenario are the following :

\begin{itemize}
    \item As in discrete time, if we consider $n$ vehicles on the road, for $n \in \mathbb{N}$, $i \in [1, n]$, the trajectory of the $i^{\text{th}}$ vehicle at time $t \in \mathbb{R}$ is represented by its Cartesian coordinates $X_i(t), Y_i(t)$.
    \item The center lane of the road is a continuous curve represented by its Cartesian coordinates $(x, C(x))_{x \in \mathbb{R^+}}$.
    \item Likewise, the boundaries of the road are represented by $(x, B(x))_{x \in \mathbb{R^+}}$.
    \item We define a maximum speed allowed by regulations on the road, denoted by $v_{max}$.
\end{itemize}

Those elements constitute the minimum information needed to define a driving scenario. None\-theless, the reference trajectory needs slightly more input. As in the discrete-time case in \cite{zhang2022optimal}, some additional constraints are also considered:

\begin{itemize}
    \item The initial state of the ego vehicle to control: $z_0$.
    \item A predefined waypoint for anticipating the next actions to undertake. This can account for lane changes, overtaking, or steady driving. Our study considers waypoints defined from the center lane only for simplicity. See Remark \ref{ch3:remark:obj_1}.
    \item An optimality criterion to define, here represented by a cost function.   
    \item Additional constraints of the vehicle for considering the passenger's comfort. Those constraints are both cinematic and dynamic.
\end{itemize}

\noindent With this scenario definition, we can now formulate the general form of the optimal control problem in continuous time with constraints before modeling the reference trajectory generator.

\subsection{Optimal control problem}
\label{ch3:subsection:general_optimal_control}
    
\noindent Let's recall the formulation of the optimal control problem as in \cite{zhang2022optimal} :

\begin{itemize}
    \item $z(t)$ the control states variable, with $z(t) \in \mathcal{Z}$ and $\mathcal{Z}$ the feasible set of states. $z_0$ and $z_{t_f}$ are initial and terminal states of the system.
    \item $u(t)$ the optimal control input, with $u(t) \in \mathcal{U}$ and $\mathcal{U}$ the feasible set of control inputs.
    \item $t_0$ and $t_f$ are initial and final time, $t_0, t_f \geq 0$.
    \item  $\ell(\cdot)$ the objective function to minimize, $\ell: \mathcal{Z} \times \mathcal{U} \longmapsto \mathbb{R}^+$.
    \item $f(\cdot)$ the function designing the system dynamics of the control state $z(t)$,\\$f: \mathcal{Z} \times \mathcal{U} \longmapsto \mathcal{Z}$.
    \item $c(\cdot)$ is the inequality constraint function, $c: \mathcal{Z} \times \mathcal{U} \longmapsto \mathbb{R}$.
\end{itemize}

The optimal control problem is then given by :

\begin{align}
\underset{\mathbf{u}}{\textrm{min}} \quad & \int_{t_{0}}^{t_f} \ell(z(t),\ u(t)) dt \label{ch3:eq:general_continuous}\\
\textrm{s.t.} \quad & \frac{dz(t)}{dt}=f(z(t), u(t)), \quad && \forall t \in [t_0, t_f], \tag{\ref{ch3:eq:general_continuous}a} \label{ch3:eq:general_control_state}\\
& c(z(t), u(t)) \leq 0, \quad && \forall t \in [t_0, t_f], \tag{\ref{ch3:eq:general_continuous}b} \label{ch3:eq:general_constraints}\\
& z\left(t_{0}\right)=z_0, \quad z\left(t_f\right)=z_{t_f}, \tag{\ref{ch3:eq:general_continuous}c} \label{ch3:eq:general_bounds}\\
& z(t) \in \mathcal{Z}, \quad u(t) \in \mathcal{U}, \quad && \forall t \in [t_0, t_f]. \nonumber
\end{align}

With the following constraints on the optimal control problem:
\begin{itemize}
    \item The constraint (\ref{ch3:eq:general_control_state}) is the control-state equation of the system. It shows the relationship among the system state $z(t)$, the system control $u(t)$, and the system's future state.
    \item The constraint (\ref{ch3:eq:general_constraints}) describes the boundaries of the possible values over the state and the control of the system. It preserves the stability of our system while accounting for constraints from the physical problem.
    \item The constraint (\ref{ch3:eq:general_bounds}) describes the initial and terminal states of the system. The solution to the optimal control problem must provide a path connecting them.
\end{itemize}

\noindent In this study, our goal is to compare the performance of dynamic simultaneous control for reference trajectory generation with the discretized version of the problem, which is solved as a constrained nonlinear optimization problem. We now have all the ingredients to define the optimal control problem of trajectory planning. Subsection \ref{ch3:subsection:reference_trajectory_generator} presents the mathematical formulation and the study framework of our research.

\subsection{Modeling a reference trajectory generator}
\label{ch3:subsection:reference_trajectory_generator}

\noindent The choices for modeling the vehicle align with the discrete-time problem tackled in \cite{zhang2022optimal}. The unicycle kinematic model gives the following state of the ego vehicle at time $t$:
$$z_t = [x_t, y_t, \theta_{t}, v_{t}]^T$$
where $x_t$ is the longitudinal position, $y_t$ is the lateral position, $\theta_t$ is the heading angle of the vehicle and $v_t$ is the linear speed. The control input at time $t$ is given by
$$u_t = [a_t, \omega_t]$$
where $a_t$ is the linear acceleration and $\omega_t$ is the angular velocity. The ego vehicle's control-state relationship at time $t$ is given by :
\begin{gather}
\begin{aligned}
\label{ch3:eq:control_state}
    \frac{dz_t}{dt} = f(z_t, u_t)
\end{aligned}
\end{gather}
where $f(z_t, u_t) = [v_t \cos(\theta_t), v_t \sin(\theta_t), \omega_t, a_t]^T$. Let $T \geq 0$ be the final time. The optimal control problem proposed for the reference trajectory generation is the following :

\begin{align}
    \min_{\mathbf{u}} \quad & \int_{0}^{T} \mathbf{w}_g * D^2_t(x_t, y_t) + \mathbf{w}_v * (v_r - v_t)^2 + \mathbf{w}_a * a^2_t \nonumber \label{ch3:eq:obj_1}\\
    & + \mathbf{w}_{\omega} * \omega^2_t + \mathbf{w}_j * \biggl( \frac{da_t}{dt} \biggl)^2 + \mathbf{w}_h * H(\theta_t)^2 \nonumber \\
    & + \mathbf{w}_p * P(x^{tgt}_t, y^{tgt}_t, x_t, y_t) \hspace{.1cm} dt \\
    \textrm{s.t.} \quad
& \frac{dz_t}{dt} = f(z_t, u_t), \quad && \forall t \in [0, T], \tag{\ref{ch3:eq:obj_1}a}\label{ch3:eq:ct1}\\
& L(x_t, y_t) \quad \leq \quad 0 , \quad && \forall t \in [0, T], \tag{\ref{ch3:eq:obj_1}b}\label{ch3:eq:ct2}\\ 
& |v_t|  \leq v_{max} , \quad && \forall t \in [0, T], \tag{\ref{ch3:eq:obj_1}c}\label{ch3:eq:ct3}\\
& |\omega_t|  \leq \omega_{max} , \quad && \forall t \in [0, T], \tag{\ref{ch3:eq:obj_1}d}\label{ch3:eq:ct4}\\
& |a_t|  \leq a_{max} , \quad && \forall t \in [0, T], \tag{\ref{ch3:eq:obj_1}e}\label{ch3:eq:ct5}\\
& \biggl| \frac{da_t}{dt} \biggl| \leq j_{max}, \quad && \forall t \in [0, T], \tag{\ref{ch3:eq:obj_1}f}\label{ch3:eq:ct6}\\
& K(x^{tgt}_t, y^{tgt}_t, x_t, y_t) \geq d_{min} , \quad && \forall t \in [0, T], \tag{\ref{ch3:eq:obj_1}g}\label{ch3:eq:ct7}\\
& x^{tgt}_t, y^{tgt}_t, x_t, y_t, v_t \in \mathbb{R}^+, \quad && \forall t \in [0, T], \nonumber\\
& a_t \in \mathbb{R}, \quad \theta_t, \omega_t \in [-\pi, \pi], \quad && \forall t \in [0, T]. \nonumber
\end{align}

\noindent With $\mathbf{u}$ and $\mathbf{z}$ vectors representing the input control and the system's state, respectively.

\noindent The objective function (\ref{ch3:eq:obj_1}) comprises a weighted sum of quantities, with terms that control the ego vehicle. The weights are chosen as a trade-off between the passenger's comfort and security and the vehicle's speed. Those weights represent the model's design parameters, and their resolution is discussed in Section \ref{ch3:subsection:design_weights}.

\begin{itemize}
    \item $D_t^2(x_t, y_t)$ is the distance to the next waypoint at instant $t$. This term is responsible for controlling the vehicle on the center line. We have $D_t: \mathbb{R}^2_+ \longmapsto \mathbb{R}^+$.
    \item $(v_r - v_t)^2$ is the $L^2$-distance to the recommended linear speed value $v_r$, considered as a known input parameter.
    \item Minimizing quantities $a^2_t$ and $\omega^2_t$ is for penalizing input control on linear and angular accelerations, so the values do not become too large, which can make the control unstable.
    \label{ch3:jerk_first_mention}
    \item $\bigl( \frac{da_t}{dt} \bigl)^2$ is the jerk term. The jerk is the rate of change of the linear acceleration over time. A high value of jerk can have physiological effects on the human body. Minimizing this quantity allows the vehicle to perform smooth accelerations, which does not make the journey uncomfortable for the passenger. We assume the control variable $a_t$ to be differentiable on $[0, T]$.
    \item $H(\theta_t)^2$ is the distance between the heading angle of the vehicle and the degree of curvature of the center lane. We have $H: [-\pi, \pi] \longmapsto \mathbb{R}^+$.
    \item $P(x^{tgt}_t, y^{tgt}_t, x_t, y_t)$ is a potential field function useful to regulate the speed of the ego vehicle towards its distance to the target vehicle. This term models the vehicle's Adaptive Cruise Control (ACC) \cite{liu2017path} feature, enabling the ego vehicle to brake quickly if the target vehicle ahead is too close. We have $P: \mathbb{R}^4_+ \longmapsto \mathbb{R}^+$.
\end{itemize}

\begin{remark}
\label{ch3:remark:obj_1}
    The waypoints $(x^{waypoint}_t, y^{waypoint}_t, \theta^{waypoint}_t)_{t \geq 0}$ are derived from the center lane coordinates directly. Waypoint planning challenges are not tackled in our study.
\end{remark}

The constraints cover several aspects of the modeling:
\begin{itemize}
    \item The constraint (\ref{ch3:eq:ct1}) is the control-state relationship (\ref{ch3:eq:control_state}) derived from the unicycle kinematic model.
    \item $L(x_t, y_t)$ is the distance between the coordinates of the ego vehicle and the limits of the road defined in constraint (\ref{ch3:eq:ct2}). It ensures the vehicle stays within the environment's boundaries. We have $L: \mathbb{R}^2_+ \longmapsto \mathbb{R}^+$.
    \item The constraint (\ref{ch3:eq:ct3}) is the maximum linear speed limit of the vehicle.
    \item The constraint (\ref{ch3:eq:ct4}) is the maximum angular speed limit of the vehicle.
    \item The constraint (\ref{ch3:eq:ct5}) is the maximum linear acceleration limit of the vehicle.
    \item The constraint (\ref{ch3:eq:ct6}) is the maximum jerk limit of the vehicle. A large value can be harmful for both the passengers and the vehicle.
    \item $K(x^{tgt}_t, y^{tgt}_t, x_t, y_t)$ is the distance between ego and target vehicles defined in constraint (\ref{ch3:eq:ct7}). It guarantees a minimum distance $d_{min}$ between vehicles to prevent collisions. We have $K: \mathbb{R}^4_+ \longmapsto \mathbb{R}^+$.
\end{itemize}

\noindent This deterministic formulation of the optimal control problem does not consider the randomness in target vehicle positions $(x^{tgt}_t,y^{tgt}_t)_{t\in\mathbb{R}^+}$. We present the first contribution of the article, the continuous-time formulation of the problem, and Subsection \ref{ch3:subsection:stochastic_model} extends it to a stochastic model.

\subsection{Stochastic model}
\label{ch3:subsection:stochastic_model}

\noindent Our stochastic model has been developed in \cite{zhang2022optimal}. Let's suppose $(x^{tgt}_t)_{t \in \mathbb{R}^+}$ and $(y^{tgt}_t)_{t \in \mathbb{R}^+}$ are sampled from Gaussian processes such as for all $t\in \mathbb{R}^+$:
\begin{align}
    & x^{tgt}_t \sim \mathcal{N}(\mu_{x_t},\sigma_{x_t}),
    \label{ch3:eq:x_tgt_random}\\ \nonumber \\
    & y^{tgt}_t \sim \mathcal{N}(\mu_{y_t}, \sigma_{y_t}).
    \label{ch3:eq:y_tgt_random}
\end{align}

\noindent We consider the Manhattan distance between ego and target vehicles, such as described in equation (\ref{ch3:eq:chance_constraint_manhattan}).

\begin{align}
    \mathbb{P}(|x^{tgt}_t - x_t| + |y^{tgt}_t - y_t| \geq d_{min} ) \geq \alpha.
    \label{ch3:eq:chance_constraint_manhattan}
\end{align}

\noindent As it is developed by authors in \cite{zhang2022optimal}, we apply the triangular inequality to equation (\ref{ch3:eq:chance_constraint_manhattan}).

\begin{align}
    |x^{tgt}_t - x_t| + |y^{tgt}_t - y_t| \geq |x^{tgt}_t - x_t + y^{tgt}_t - y_t|.
    \nonumber
\end{align}

\noindent Therefore, we consider the tighter constraint (\ref{ch3:eq:tighter_constraint})

\begin{align}
    |x^{tgt}_t - x_t + y^{tgt}_t - y_t| \geq d_{min},
    \label{ch3:eq:tighter_constraint}
\end{align}

\noindent in chance constraint (\ref{ch3:eq:chance_constraint_tight})

\begin{align}
    \mathbb{P}(|x^{tgt}_t - x_t + y^{tgt}_t - y_t| \geq d_{min} ) \geq \alpha.
    \label{ch3:eq:chance_constraint_tight}
\end{align}


\noindent We derive a conservative reformulation and approximation of the initial optimal control problem with chance constraint using linear programming techniques. We have the disjunction described in equations (\ref{ch3:eq:disjunction_1}) and (\ref{ch3:eq:disjunction_2}).

\begin{align}
    \label{ch3:eq:disjunction_1}
    &x^{tgt}_t - x_t + y^{tgt}_t - y_t \geq d_{min}\\
    &\text{or} \nonumber\\
    &x_t - y^{tgt}_t + y_t - x^{tgt}_t \geq d_{min}.
    \label{ch3:eq:disjunction_2}
\end{align}

\noindent In urban driving scenarios, we consider the target vehicle to be in front of the ego vehicle, so we have $x^{tgt}_t > x_t$ and $y^{tgt}_t > y_t$. Therefore, it is a sufficient condition to consider the disjunction case (\ref{ch3:eq:disjunction_1}) only. We focus on the chance constraint (\ref{ch3:eq:chance_constraint_true}).

\begin{align}
    \label{ch3:eq:chance_constraint_true}
    &\mathbb{P}(x^{tgt}_t - x_t + y^{tgt}_t - y_t \geq d_{min} ) \geq \alpha.
\end{align}

\noindent As $x^{tgt}_t \sim \mathcal{N}(\mu_{x_t}, \sigma_{x_t}^2)$ and $y^{tgt}_t \sim \mathcal{N}(\mu_{y_t}, \sigma_{y_t}^2)$, then $x^{tgt}_t+y^{tgt}_t \sim \mathcal{N}(\mu_{x_t}+\mu_{y_t}, \sigma_{x_t}^2 + \sigma_{y_t}^2)$ by properties of the normal distribution. Therefore, we can center and normalize the variable $x^{tgt}_t+y^{tgt}_t$ such that $\frac{x^{tgt}_t + y^{tgt}_t  - \mu_{x_t} - \mu_{y_t}}{\sqrt{\sigma_{x_t}^2 + \sigma_{y_t}^2}} \sim \mathcal{N}(0, 1)$. Let $F_N^{-1}$ be the inverse cumulative distribution function of the standard normal distribution. We obtain

\begin{align*}
    &\mathbb{P}(x^{tgt}_t - x_t + y^{tgt}_t - y_t \geq d_{min} ) \geq \alpha\\
    \Longleftrightarrow \quad &\mathbb{P} \bigg( \frac{x^{tgt}_t  + y^{tgt}_t  - \mu_{x_t} - \mu_{y_t}}{\sqrt{\sigma_{x_t}^2 + \sigma_{y_t}^2}} \leq \frac{d_{min} + x_t + y_t - \mu_{x_t} - \mu_{y_t}}{\sqrt{\sigma_{x_t}^2 + \sigma_{y_t}^2}} \bigg) \leq 1 - \alpha\\
    \Longleftrightarrow \quad &\frac{d_{min} + x_t + y_t - \mu_{x_t} - \mu_{y_t}}{\sqrt{\sigma_{x_t}^2 + \sigma_{y_t}^2}} \leq F_N^{-1} \bigg(1 - \alpha \bigg)\\
    \Longleftrightarrow \quad & 
    x_t + y_t \leq \mu_{x_t} + \mu_{y_t} - d_{min} + \sqrt{\sigma_{x_t}^2 + \sigma_{y_t}^2} \cdot F_N^{-1} \bigg(1-\alpha \bigg).
\end{align*}
Using $F_N^{-1}(1-\alpha) = -F_N^{-1}(\alpha)$, we derive finally
\begin{align}
    x_t + y_t \leq \mu_{x_t} + \mu_{y_t} - d_{min} - \sqrt{\sigma_{x_t}^2 + \sigma_{y_t}^2} \cdot F_N^{-1} (\alpha).
    \label{ch3:eq:deterministic_constraint}
\end{align}

\noindent We derive our stochastic model from the deterministic model with a modified constraint (\ref{ch3:eq:ct7}). 
The measurement errors are taken into account in the mathematical formulation, and we include those constraints to guarantee the condition (\ref{ch3:eq:deterministic_constraint}) holds for all scenarios and for any time step $t$. From \cite{prekopa2013stochastic}, 
we can obtain a deterministic approximation of the constraint. Let $K(x_1,x_2,x_3,x_4) = |x_1 - x_2 + x_3 - x_4|$. Therefore, the constraint (\ref{ch3:eq:ct7}) is replaced by the deterministic 
constraint (\ref{ch3:eq:deterministic_constraint}).
The main contribution of this chapter is the continuous-time model with constraint (\ref{ch3:eq:deterministic_constraint})
defined by the following equations :

\begin{align}
\label{ch3:eq:stochastic_model}
    \min_{\mathbf{u}} \quad & \int_{0}^{T} \mathbf{w}_g * D^2_t(x_t, y_t) + \mathbf{w}_v * (v_r - v_t)^2 + \mathbf{w}_a * a^2_t \nonumber \\
    & + \mathbf{w}_{\omega} * \omega^2_t + \mathbf{w}_j * \biggl( \frac{da_t}{dt} \biggl)^2 + \mathbf{w}_h * H(\theta_t)^2 \nonumber \\
    & + \mathbf{w}_p * P(x^{tgt}_t, y^{tgt}_t, x_t, y_t) \hspace{.1cm} dt \\
    \textrm{s.t.} \quad
& \frac{dz_t}{dt} = f(z_t, u_t), \quad && \forall t \in [0, T], \tag{\ref{ch3:eq:stochastic_model}a}\\
& L(x_t, y_t) \quad \leq \quad 0 , \quad && \forall t \in [0, T], \tag{\ref{ch3:eq:stochastic_model}b}\\ 
& |v_t|  \leq v_{max} , \quad && \forall t \in [0, T], \tag{\ref{ch3:eq:stochastic_model}c}\\
& |\omega_t|  \leq \omega_{max} , \quad && \forall t \in [0, T], \tag{\ref{ch3:eq:stochastic_model}d}\\
& |a_t|  \leq a_{max} , \quad && \forall t \in [0, T], \tag{\ref{ch3:eq:stochastic_model}e}\\
& \biggl| \frac{da_t}{dt} \biggl| \leq j_{max},\quad && \forall t \in [0, T], \tag{\ref{ch3:eq:stochastic_model}f}\\
& x_t + y_t \leq \mu_{x_t} + \mu_{y_t} - d_{min} - \sqrt{\sigma_{x_t}^2 + \sigma_{y_t}^2} \cdot F_N^{-1} (\alpha), \quad && \forall t \in [0, T], \tag{\ref{ch3:eq:stochastic_model}g} \\
& x^{tgt}_t, y^{tgt}_t, x_t, y_t, v_t \in \mathbb{R}^+, \quad && \forall t \in [0, T], \nonumber\\
& a_t \in \mathbb{R}, \quad \theta_t, \omega_t \in [-\pi, \pi], \quad && \forall t \in [0, T]. \nonumber
\end{align}

\begin{figure}[htp]
    \centering
    \includegraphics[width=\textwidth]{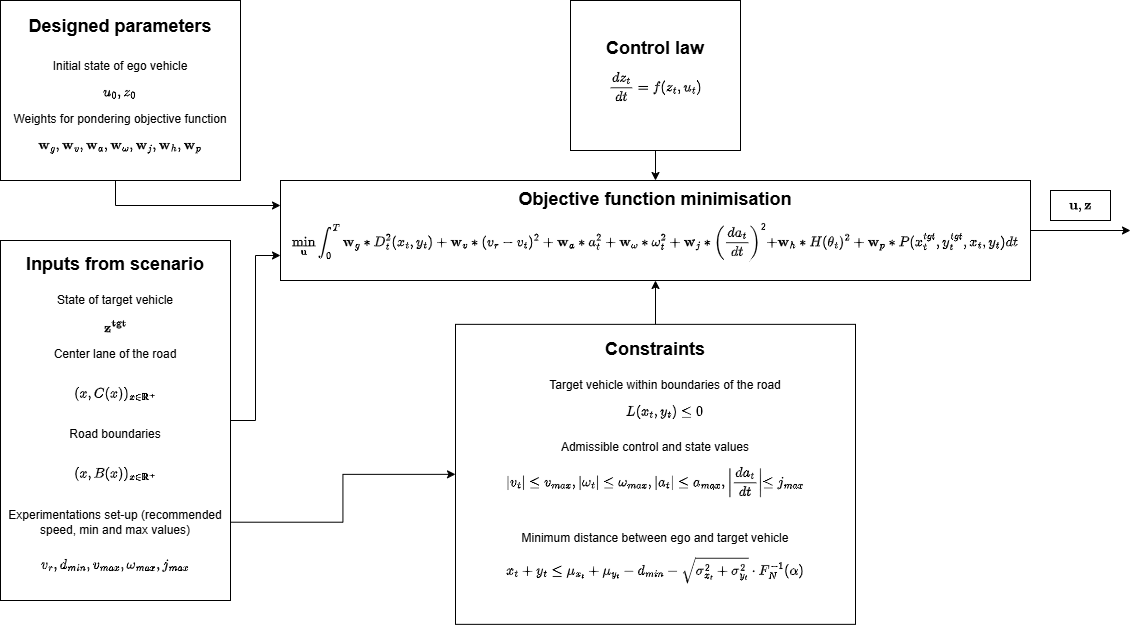}
    \caption{Diagram of the optimal control under uncertainty.}
    \label{ch3:fig:control_diagram}
\end{figure}

\noindent Figure \ref{ch3:fig:control_diagram} is the control structure diagram of our optimal control problem. In trajectory planning, the goal is to find a control $\mathbf{u}$ over a time horizon $T$ such that our ego vehicle's state $\mathbf{z}$ is a feasible solution for the autonomous vehicle.

\noindent We formulated the problem of reference trajectory generation within the framework of auto\-nomous vehicles and scenarios involving an ego and target vehicle. Section \ref{ch3:section:numerical_experiments} assesses the advantage of the continuous-time approach compared to discrete-time for various types of scenarios.

\section{Numerical Experiments}
\label{ch3:section:numerical_experiments}

\noindent The numerical experiments aim to show the efficiency of the continuous-time model compared to previous discrete-time results \cite{zhang2022optimal}. The optimal control problem (\ref{ch3:eq:obj_1}) is solved by the Python Package GEKKO \cite{beal2018gekko} in both deterministic and stochastic forms.

The driving scenarios are sampled from the same experimental setup in discrete time to keep the comparison relevant. All scenarios explored in our numerical experiments in Subsection \ref{ch3:subsection:risky_scenario} and Subsection \ref{ch3:subsection:multiple_scenarios} were produced using SCANeR Studio software \cite{that2011integrated}. It is a tool designed to simulate the technology of Advanced Driver Assistance Systems (ADAS) to assist drivers.

All experimental results in this section are obtained by solving the trajectory planning problem for input scenarios from this software. Therefore, we assess the quality of our controller against industry standards, with stringent validation requirements for our method.

\begin{figure}[htp]
    \color{red}
    \centering
    \scalebox{.545}{\includegraphics{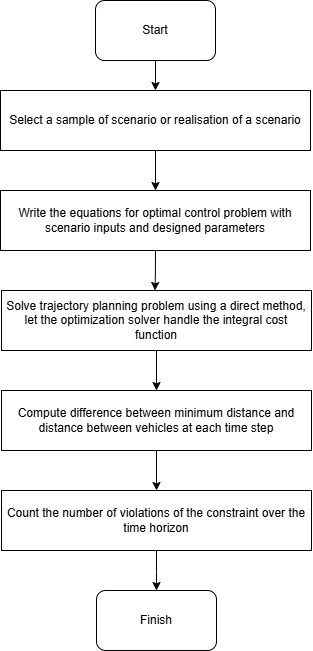}}
    \caption{Flowchart of the experiments' setup.}
    \label{ch3:fig:flowchart_experiments}
\end{figure}

\noindent Figure \ref{ch3:fig:flowchart_experiments} is a flowchart of the experiments and provides details about the metrics. As safety is our main concern, we assess the performance of our model by examining the solution's constraint violations. In both experiments from Subsection \ref{ch3:subsection:risky_scenario} and Subsection \ref{ch3:subsection:multiple_scenarios}, the process is the same. In the first experiment, we consider multiple realizations of the same scenario, that is, multiple measurements of the target's vehicle position. In the second experiment, multiple scenarios are considered. We recall that this experiment setup is performed in an urban driving scenario with the following input parameters :

\begin{table}[ht]
\centering
\begin{tabular}{|c|c|c|}
\hline
Parameter                      & Function & Value \\ \hline
$v_r$                     &  Reference linear speed     &   $12\ m.s^{-1}$ \\ \hline
$d_{min}$   &  Minimum distance between ego and target vehicle  &   $5\ m$
\\ \hline
$v_{max}$   &    Maximum linear speed    &   $40\ m.s^{-1}$    \\ \hline
$\omega_{max}$  &         Maximum angular speed    &  $\frac{\pi}{6} \ s^{-1}$   \\ \hline
$j_{max}$       &     Maximum jerk    &  $0.6 \ m.s^{-3}$    \\ \hline
\end{tabular}
\caption{Parameters' values for urban driving scenarios during the simulation.}
\label{ch3:tab:parameters}
\end{table}

\begin{figure}[htp]
    \centering
    \scalebox{.5}{\includegraphics{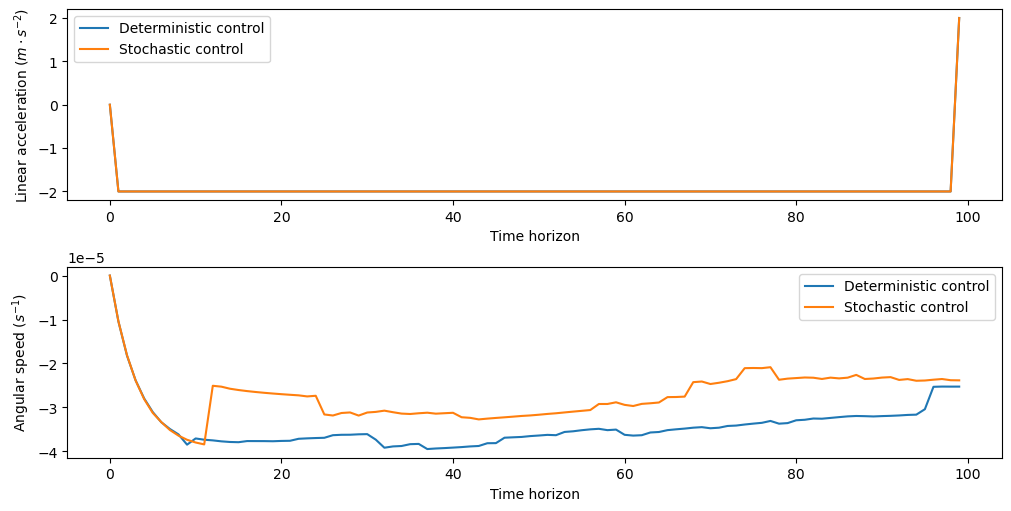}}
    \caption{Control values for an example scenario.}
    \label{ch3:fig:example}
\end{figure}

\noindent Figure \ref{ch3:fig:example} represents the control values (linear acceleration $(a_t)_{t \in [0,T]}$ and angular speed $(\omega_t)_{t \in [0,T]}$) in deterministic and stochastic controls for a given example scenario. We consider this scenario as risky, so the ego and target vehicles are willing to collide. This risky scenario is used for our first experiment in Section \ref{ch3:subsection:risky_scenario}.

\noindent After introducing the context of our experiments, we need to address the issues related to the deterministic model. Subsection \ref{ch3:subsection:shortcomings_deterministic_model} depicts the limited results given by a purely deterministic model.

\subsection{Shortcomings of the deterministic model}
\label{ch3:subsection:shortcomings_deterministic_model}

\begin{figure}[htp]
    \centering
    \scalebox{.4}{\includegraphics{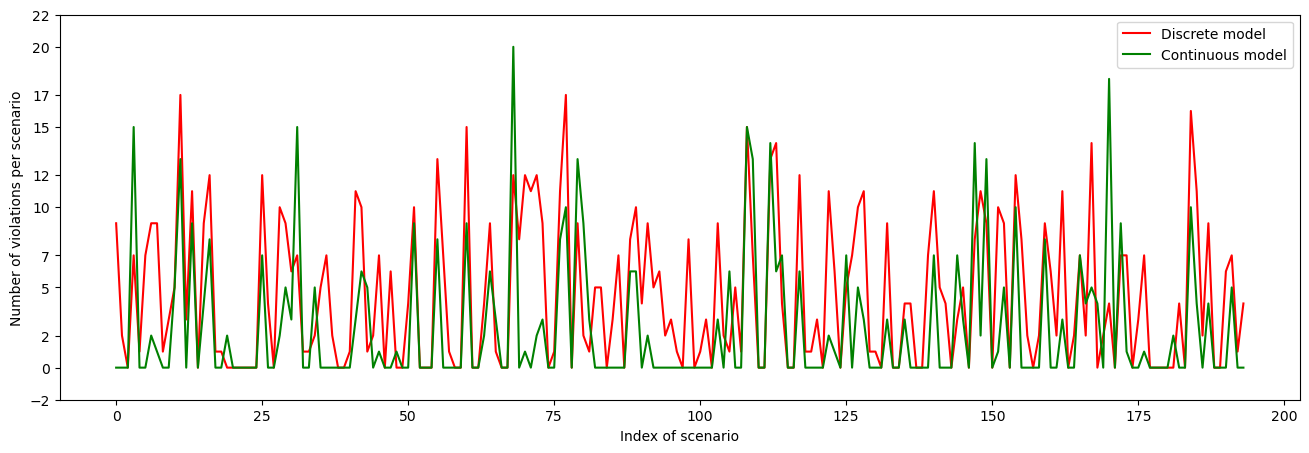}}
    \caption{Violations of constraints for deterministic models in discrete time and continuous time.}
    \label{ch3:fig:deterministic_violations}
\end{figure}

\noindent The deterministic model performs worse than the stochastic model and is subject to a high risk of collision in discrete time \cite{zhang2022optimal}. To show the robustness of the stochastic model, Figure \ref{ch3:fig:deterministic_violations} presents the number of violations for solutions given by the deterministic models in continuous time and discrete time on a corpus of 200 driving scenarios with different levels of risk.

\noindent The number of constraint violations is very high for both models. We can therefore conclude that abandoning the deterministic model in favor of stochastic models is preferable. In the remainder of this study, we conduct our experiments only on stochastic models.

As we discard deterministic models, we now focus on the model's design parameters before performing the experiments. They are the weights $(\mathbf{w}_g, \mathbf{w}_v, \mathbf{w}_a, \mathbf{w}_{\omega}, \mathbf{w}_j, \mathbf{w}_h, \mathbf{w}_p)$ of the components of the objective function. Subsection \ref{ch3:subsection:design_weights} studies the impact of those weights to find a suitable solution.

\subsection{Impact of the continuous-time model and design parameters}
\label{ch3:subsection:design_weights}

\begin{table*}[t]
\centering
\scriptsize
\begin{tabular}{clccccll}
\hline
\multicolumn{2}{|c|}{  $\mathbf{w}_g:\mathbf{w}_v:\mathbf{w}_a:\mathbf{w}_{\omega}:\mathbf{w}_j:\mathbf{w}_h:\mathbf{w}_p$} & \multicolumn{3}{c|}{5:1:1:1:1:1:1} & \multicolumn{3}{c|}{1:5:1:1:1:1:1}  \\ \hline
\multicolumn{2}{|c|}{$T$} & \multicolumn{1}{c|}{50} & \multicolumn{1}{c|}{200} & \multicolumn{1}{c|}{400} & \multicolumn{1}{c|}{50} & \multicolumn{1}{c|}{200} & \multicolumn{1}{c|}{400} \\ \hline
\multicolumn{2}{|c|}{Average CPU times} & \multicolumn{1}{c|}{0.261} & \multicolumn{1}{c|}{0.800} & \multicolumn{1}{c|}{1.079} & \multicolumn{1}{c|}{0.322} & \multicolumn{1}{c|}{0.794} & \multicolumn{1}{c|}{1.035} \\ \hline
\multicolumn{2}{|c|}{Average acceleration} & \multicolumn{1}{c|}{1.961} & \multicolumn{1}{c|}{1.98} & \multicolumn{1}{c|}{1.532} & \multicolumn{1}{c|}{1.849} & \multicolumn{1}{c|}{1.732} & \multicolumn{1}{c|}{1.373} \\ \hline
\multicolumn{2}{|c|}{Average angular velocity} & \multicolumn{1}{c|}{0} & \multicolumn{1}{c|}{0} & \multicolumn{1}{c|}{0} & \multicolumn{1}{c|}{0} & \multicolumn{1}{c|}{0} & \multicolumn{1}{c|}{0} \\ \hline
\multicolumn{2}{|c|}{Average velocity} & \multicolumn{1}{c|}{14.743} & \multicolumn{1}{c|}{15.741} & \multicolumn{1}{c|}{17.031} & \multicolumn{1}{c|}{14.718} & \multicolumn{1}{c|}{15.667} & \multicolumn{1}{c|}{16.861}  \\ \hline
\multicolumn{2}{|c|}{Average distance} & \multicolumn{1}{c|}{14.764} & \multicolumn{1}{c|}{31.523} & \multicolumn{1}{c|}{68.265} & \multicolumn{1}{c|}{14.739} & \multicolumn{1}{c|}{31.375} & \multicolumn{1}{c|}{67.589} \\ \hline
\multicolumn{1}{l}{} &  & \multicolumn{1}{l}{} & \multicolumn{1}{l}{} & \multicolumn{1}{l}{} & \multicolumn{1}{l}{} & 
 &  \\ \hline
\multicolumn{2}{|c|}{  $\mathbf{w}_g:\mathbf{w}_v:\mathbf{w}_a:\mathbf{w}_{\omega}:\mathbf{w}_j:\mathbf{w}_h:\mathbf{w}_p$} & \multicolumn{3}{c|}{1:1:5:1:1:1:1}  & \multicolumn{3}{c|}{1:1:1:5:1:1:1}  \\ \hline
\multicolumn{2}{|c|}{$T$} & \multicolumn{1}{c|}{50} & \multicolumn{1}{c|}{200} & \multicolumn{1}{c|}{400} & \multicolumn{1}{c|}{50} & \multicolumn{1}{c|}{200} & \multicolumn{1}{c|}{400} \\ \hline
\multicolumn{2}{|c|}{Average CPU times}  & \multicolumn{1}{c|}{0.247}   & \multicolumn{1}{c|}{0.744}   & \multicolumn{1}{c|}{1.145}   & \multicolumn{1}{c|}{0.251} & \multicolumn{1}{c|}{0.804}   & \multicolumn{1}{c|}{1.045}   \\ \hline
\multicolumn{2}{|c|}{Average acceleration} & \multicolumn{1}{c|}{1.960}   & \multicolumn{1}{c|}{1.972}   & \multicolumn{1}{c|}{1.437}   & \multicolumn{1}{c|}{1.960} & \multicolumn{1}{c|}{1.928}   & \multicolumn{1}{c|}{1.436}   \\ \hline
\multicolumn{2}{|c|}{Average angular velocity} & \multicolumn{1}{c|}{0}   & \multicolumn{1}{c|}{0}   & \multicolumn{1}{c|}{0}   & \multicolumn{1}{c|}{0}   & \multicolumn{1}{c|}{0}   & \multicolumn{1}{c|}{0}   \\ \hline
\multicolumn{2}{|c|}{Average velocity} & \multicolumn{1}{c|}{14.743}   & \multicolumn{1}{c|}{15.730}   & \multicolumn{1}{c|}{17.029}   & \multicolumn{1}{c|}{14.743}   & \multicolumn{1}{c|}{15.727}   & \multicolumn{1}{c|}{17.019}   \\ \hline
\multicolumn{2}{|c|}{Average distance} & \multicolumn{1}{c|}{14.764}   & \multicolumn{1}{c|}{31.501}   & \multicolumn{1}{c|}{68.256}   & \multicolumn{1}{c|}{14.764}   & \multicolumn{1}{c|}{31.496}   & \multicolumn{1}{c|}{68.220}   \\ \hline
\multicolumn{1}{l}{}               &               & \multicolumn{1}{l}{}    & \multicolumn{1}{l}{}    & \multicolumn{1}{l}{}    & \multicolumn{1}{l}{}    &                         &                         \\ \hline
\multicolumn{2}{|c|}{  $\mathbf{w}_g:\mathbf{w}_v:\mathbf{w}_a:\mathbf{w}_{\omega}:\mathbf{w}_j:\mathbf{w}_h:\mathbf{w}_p$} & \multicolumn{3}{c|}{1:1:1:1:5:1:1} & \multicolumn{3}{c|}{1:1:1:1:1:5:1}  \\ \hline
\multicolumn{2}{|c|}{$T$} & \multicolumn{1}{c|}{50} & \multicolumn{1}{c|}{200} & \multicolumn{1}{c|}{400} & \multicolumn{1}{c|}{50} & \multicolumn{1}{c|}{200} & \multicolumn{1}{c|}{400} \\ \hline
\multicolumn{2}{|c|}{Average CPU times} & \multicolumn{1}{c|}{0.245} & \multicolumn{1}{c|}{0.795} & \multicolumn{1}{c|}{1.044} & \multicolumn{1}{c|}{0.249} & \multicolumn{1}{c|}{0.947} & \multicolumn{1}{c|}{1.060} \\ \hline
\multicolumn{2}{|c|}{Average acceleration} & \multicolumn{1}{c|}{1.961} & \multicolumn{1}{c|}{1.928} & \multicolumn{1}{c|}{1.436} & \multicolumn{1}{c|}{1.960} & \multicolumn{1}{c|}{1.928} & \multicolumn{1}{c|}{1.436} \\ \hline
\multicolumn{2}{|c|}{Average angular velocity} & \multicolumn{1}{c|}{0} & \multicolumn{1}{c|}{0} & \multicolumn{1}{c|}{0} & \multicolumn{1}{c|}{0} & \multicolumn{1}{c|}{0} & \multicolumn{1}{c|}{0} \\ \hline
\multicolumn{2}{|c|}{Average velocity} & \multicolumn{1}{c|}{14.743} & \multicolumn{1}{c|}{15.727} & \multicolumn{1}{c|}{17.019} & \multicolumn{1}{c|}{14.743} & \multicolumn{1}{c|}{15.727} & \multicolumn{1}{c|}{17.019}  \\ \hline
\multicolumn{2}{|c|}{Average distance} & \multicolumn{1}{c|}{14.764} & \multicolumn{1}{c|}{31.496} & \multicolumn{1}{c|}{68.220} & \multicolumn{1}{c|}{14.739} & \multicolumn{1}{c|}{31.375} & \multicolumn{1}{c|}{68.220} \\ \hline
\multicolumn{1}{l}{} &  & \multicolumn{1}{l}{} & \multicolumn{1}{l}{} & \multicolumn{1}{l}{} & \multicolumn{1}{l}{} & 
 &  \\ \hline
\multicolumn{2}{|c|}{  $\mathbf{w}_g:\mathbf{w}_v:\mathbf{w}_a:\mathbf{w}_{\omega}:\mathbf{w}_j:\mathbf{w}_h:\mathbf{w}_p$} & \multicolumn{3}{c|}{1:1:1:1:1:1:5}  & \multicolumn{3}{c|}{1:1:1:1:1:1:1}  \\ \hline
\multicolumn{2}{|c|}{$T$} & \multicolumn{1}{c|}{50} & \multicolumn{1}{c|}{200} & \multicolumn{1}{c|}{400} & \multicolumn{1}{c|}{50} & \multicolumn{1}{c|}{200} & \multicolumn{1}{c|}{400} \\ \hline
\multicolumn{2}{|c|}{Average CPU times}  & \multicolumn{1}{c|}{0.242}   & \multicolumn{1}{c|}{0.799}   & \multicolumn{1}{c|}{1.038}   & \multicolumn{1}{c|}{0.241} & \multicolumn{1}{c|}{0.797}   & \multicolumn{1}{c|}{1.043}   \\ \hline
\multicolumn{2}{|c|}{Average acceleration} & \multicolumn{1}{c|}{1.960}   & \multicolumn{1}{c|}{1.928}   & \multicolumn{1}{c|}{1.436}   & \multicolumn{1}{c|}{1.960} & \multicolumn{1}{c|}{1.928}   & \multicolumn{1}{c|}{1.436}   \\ \hline
\multicolumn{2}{|c|}{Average angular velocity} & \multicolumn{1}{c|}{0}   & \multicolumn{1}{c|}{0}   & \multicolumn{1}{c|}{0}   & \multicolumn{1}{c|}{0}   & \multicolumn{1}{c|}{0}   & \multicolumn{1}{c|}{0}   \\ \hline
\multicolumn{2}{|c|}{Average velocity} & \multicolumn{1}{c|}{14.743} & \multicolumn{1}{c|}{15.727} & \multicolumn{1}{c|}{17.019} & \multicolumn{1}{c|}{14.743} & \multicolumn{1}{c|}{15.727} & \multicolumn{1}{c|}{17.019}  \\ \hline
\multicolumn{2}{|c|}{Average distance} & \multicolumn{1}{c|}{14.764} & \multicolumn{1}{c|}{31.496} & \multicolumn{1}{c|}{68.220} & \multicolumn{1}{c|}{14.739} & \multicolumn{1}{c|}{31.375} & \multicolumn{1}{c|}{68.220} \\ \hline
\multicolumn{1}{l}{}               &               & \multicolumn{1}{l}{}    & \multicolumn{1}{l}{}    & \multicolumn{1}{l}{}    & \multicolumn{1}{l}{}    &                         &                         \\ \hline
& \\ \hline
\end{tabular}
\caption{Comparison under different configurations over 100 different scenarios of the continuous-time model.}
\label{ch3:tab:compara}
\end{table*}

\noindent Table \ref{ch3:tab:compara} shows analytics for different configurations. As in \cite{zhang2022optimal}, the sensors are imperfect, and their measures contain errors which are modeled by adding a random noise with a normal distribution $\mathcal{N}(0,1)$ over the real positions of the target vehicle. To compensate for the noise effect, we compute the average of control-state values across 100 different scenarios for each set of weights.

The time horizons $T$ considered here have higher values than the number of samples $N$ for discrete-time analysis \cite{zhang2022optimal}, thanks to dynamic solvers in continuous time, which can handle long-term horizons. Steady-state real-time optimization for discrete-time optimal control problems requires solving $N$ distinct control-state equations, where each variable corresponds to a time step $k$. In contrast, dynamic solvers solve the equation for each control-state variable through the time horizon. In addition, the average CPU times are lower than for the discrete-time model \cite{zhang2022optimal}. The dynamics are similar across all sets of weights, as they increase proportionally with the time horizons. The most significant increases in computational time are for weights $\mathbf{w}_a$ and $\mathbf{w}_v$.

\begin{remark}
\label{ch3:remark:weights}
    The weights influence the ego vehicle's behavior, causing it to respond more strongly to the terms of the objective function that are weighted. The most representative setup of a real-life simulation is with equal weights. We conducted the following experiments in Subsection \ref{ch3:subsection:risky_scenario} and Subsection \ref{ch3:subsection:multiple_scenarios} with this setup, as imbalance introduces unwanted bias for the analysis of the results.
\end{remark}

\begin{figure}[htp]
    \centering
    \scalebox{.7}{\includegraphics{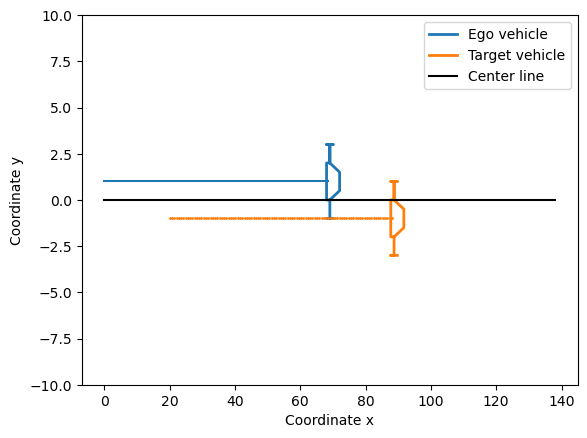}}
    \caption{Trajectory of ego and target vehicles.}
    \label{ch3:fig:trajectory}
\end{figure}

\noindent We now have all the theoretical elements to perform the simulations. The remainder of the study is focused on experiments. The first experiment from Subsection \ref{ch3:subsection:risky_scenario} illustrates the trajectory of a simple but risky scenario in Figure \ref{ch3:fig:trajectory}.

\subsection{Experiment 1: comparison of multiple realizations of one risky scenario}
\label{ch3:subsection:risky_scenario}

\noindent In the risky scenario, the recommended linear speed $v_r$ is $14\ m.s^{-1}$, which is $50.4\ km.h^{-1}$, while the maximum speed limit in cities is $50\ km.h^{-1}$. Here, we suppose $(x^{tgt}_t, y^{tgt}_t)_{t \in [0, T]}$ to be sampled from random variables as in (\ref{ch3:eq:x_tgt_random}) and (\ref{ch3:eq:y_tgt_random}).

The number of steps for the discrete-time model and the time horizon for the continuous-time model are fixed, with lower values in the first experiment than in the second, where the scenarios are considered well-dimensioned. If they are not dimensioned correctly, the optimal control problem for trajectory planning does not guarantee the convergence to a feasible or realistic solution. As an example, if the linear recommended speed $v_r$ is too high and the associated weight $\mathbf{w}_v$ is large enough, the solution of the optimal control problem could give the ego vehicle to remain motionless at the beginning and wait for some time before accelerating. The horizon is lower to prevent this phenomenon in the simulation, especially in risky scenarios. As speed increases, other parameters must be adjusted to account for different dimensions.

\begin{figure}[htp]
    \centering
    \scalebox{.2}{\includegraphics{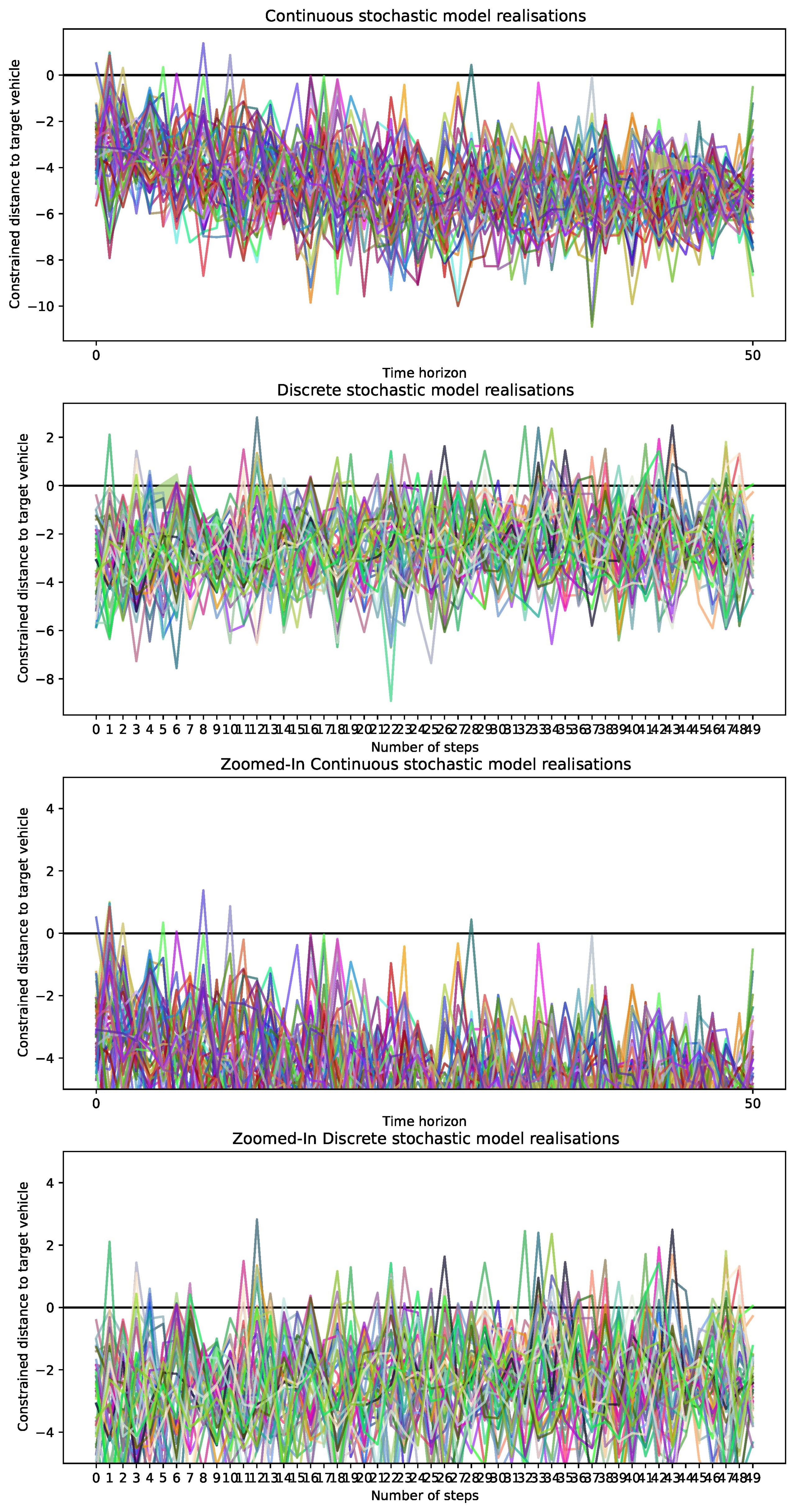}}
    \caption{Constraint function values of all realizations of the scenario for stochastic models.}
    \label{ch3:fig:one_scenario_plots}
\end{figure}

Figure \ref{ch3:fig:one_scenario_plots} shows the value of the quantity $d_{min} - K(x^{tgt}_t, y^{tgt}_t, x_t, y_t)$ derived from constraint (\ref{ch3:eq:ct7}) for each realization, on the time interval $[0; T]$ for the continuous model and on the steps $\{1, ..., N\}$ for the discrete model. A constraint violation is visualized on positive values, which implies $d_{min} >  K(x^{tgt}_t, y^{tgt}_t, x_t, y_t)$, meaning vehicles are too close.

This chart presents results for both continuous-time and discrete-time stochastic solvers. The two plots at the bottom of the figure are zoomed-in figures of the two plots at the top. Zoomed-in plots are represented to better visualize the number of times the curve is above 0 during the simulation.\\
Each colored curve corresponds to a solution obtained for a realization of the scenario. We performed 200 realizations, so 200 curves are represented. We simulated the same scenario 200 times and recorded 200 position measurements of the target vehicle. When the curve is above the threshold of $0$, the vehicles are closer to each other than the minimum distance $d_{min}$ specified in the constraint. This corresponds to a violation of the constraint.\\
On the y-axis, we visualize the distance between vehicles with respect to $d_{min}$. In continuous time, the ego vehicle stays further from the target vehicle than in discrete time. On the x-axis, we visualize the time horizon of the scenario. For the continuous-time model, the first moments of the simulation present more violations. Then, the model controls the ego vehicle to maintain a sufficient distance from the target vehicle, ensuring the minimum distance is respected. In the discrete-time model, violations are more frequent in the final moments, indicating the model fails to prevent the vehicle from violating the constraint.
\label{ch3:end_subsection:risky_scenario}

\begin{figure}[htp]
    \centering
    \scalebox{.4}{\includegraphics{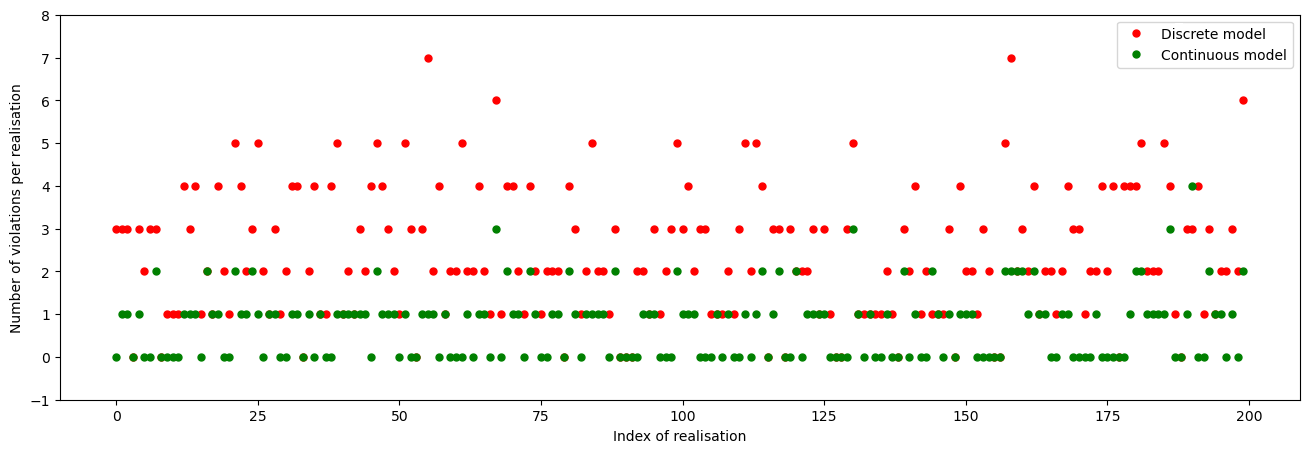}}
    \caption{Number of violations per realization of the scenario for stochastic models.}
    \label{ch3:fig:one_scenario_points}
\end{figure}

Figure \ref{ch3:fig:one_scenario_points} represents the number of violations for each solution given by our model. Each solution is labeled for a realization of the scenario, so there are 200 realizations represented on the x-axis. The number of violations is represented on the y-axis. Green dots are the number of violations in the solution given by the continuous-time model, and red dots are for solutions given by the discrete-time model. As we consider the scenario here to be risky, we observe more constraint violations in the realizations than in unstressed urban driving scenarios, as discussed in Section \ref{ch3:subsection:multiple_scenarios}. However, the discrete-time model has the highest number of violations, and the average number of violations per realization is higher in the discrete-time stochastic model than in the continuous-time stochastic model.

\begin{figure}[htp]
    \centering
    \scalebox{.4}{\includegraphics{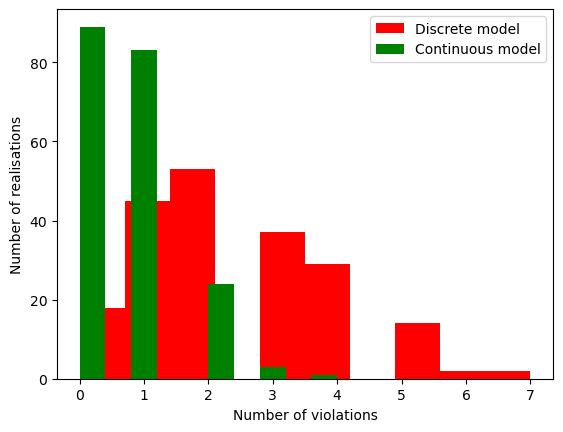}}
    \caption{Histogram of the number of violations per realization of the scenario for stochastic models.}
    \label{ch3:fig:one_scenario_histogram}
\end{figure}

Figure \ref{ch3:fig:one_scenario_histogram} presents the histogram of the number of realizations per number of violations. We observe that more than 160 solutions have no or only one violation in continuous time. In contrast, more than half of the solutions given by the discrete-time model have more than two violations.

\subsection{Experiment 2: comparison of multiple urban driving scenarios}
\label{ch3:subsection:multiple_scenarios}

\begin{figure}[p]
    \centering
    \scalebox{.5}{\includegraphics{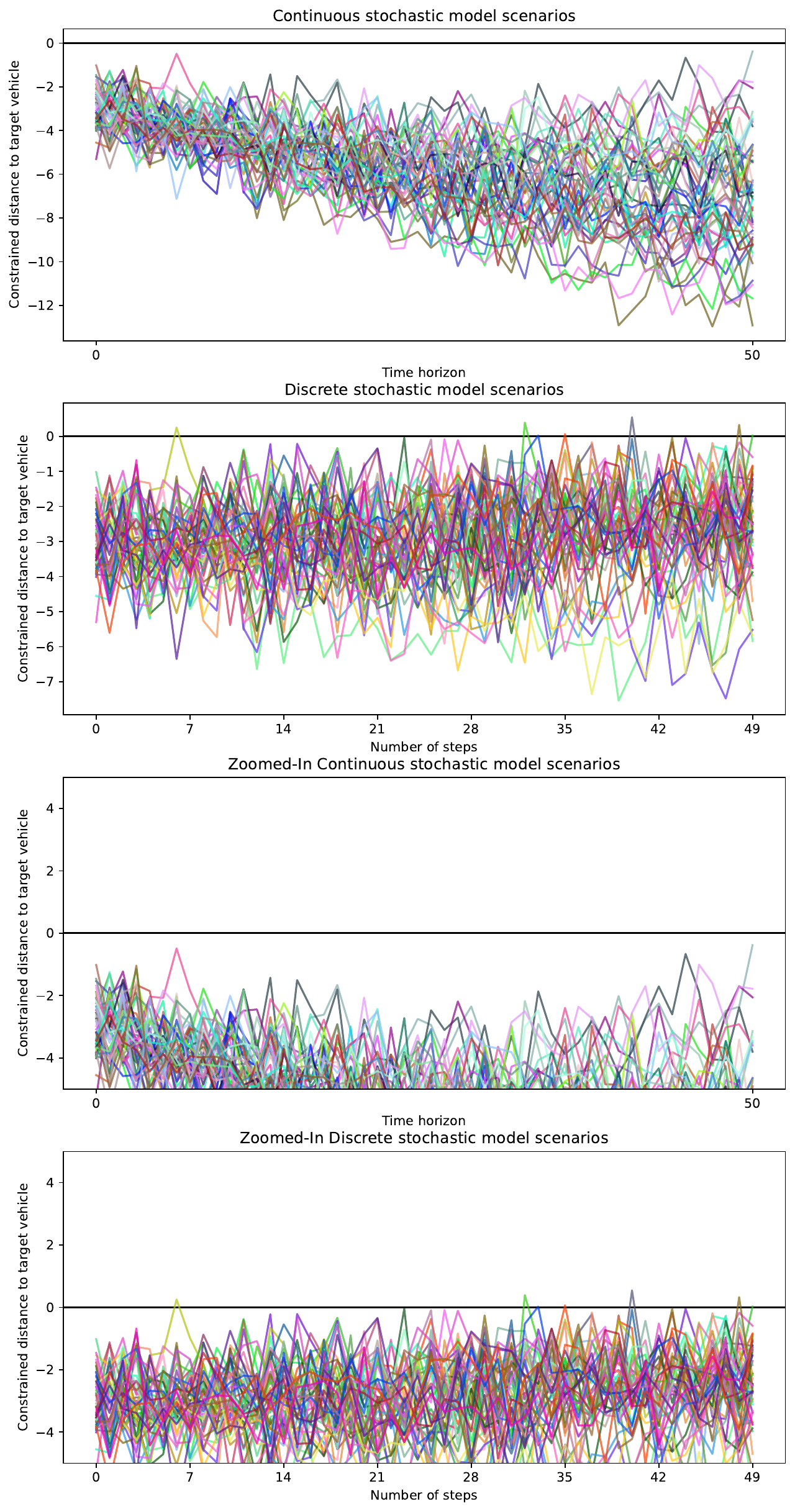}}
    \caption{Constraint function values of all scenarios for stochastic models.}
    \label{ch3:fig:multiple_scenarios_plots}
\end{figure}

\noindent Figure \ref{ch3:fig:multiple_scenarios_plots} represent the same charts as the previous experiment in Subsection \ref{ch3:subsection:risky_scenario}, but each solution corresponds to a different scenario. Those scenarios are various urban driving scenarios generated from the simulator. As those are less risky scenarios than in the first experiment, both models perform better.

Each colored curve corresponds to a solution computed for a scenario. Solutions obtained in continuous time are sparser, as scenarios are more diverse than in previous experiments, but results are better because the distance between vehicles is always respected. Over time, the risk of vehicle collisions diminishes.

In discrete time, results are better than in the previous experiment, but they still present more violations than in continuous time. A higher collision risk is observed as the simulation steps increase, indicating that the model cannot handle distances between vehicles exceeding the threshold $d_{min}$.

\begin{figure}[htp]
    \centering
    \scalebox{.4}{\includegraphics{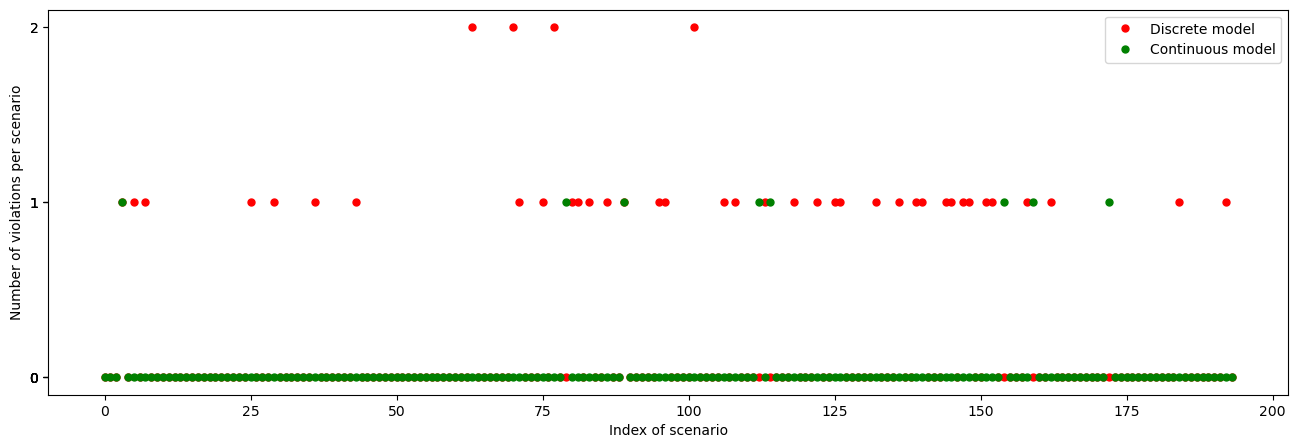}}
    \caption{Number of violations per scenario for stochastic models.}
    \label{ch3:fig:multiple_scenarios_points}
\end{figure}

\begin{figure}[htp]
    \centering
    \scalebox{.5}{\includegraphics{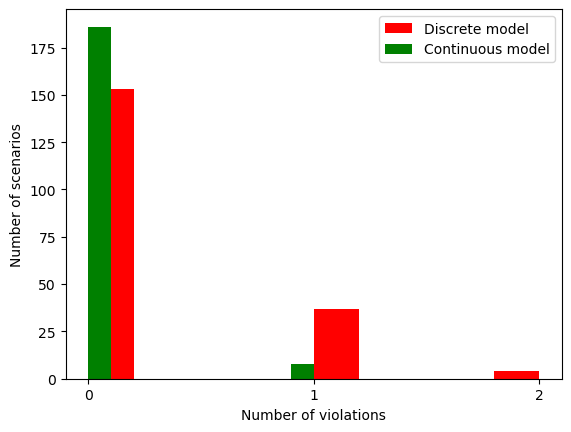}}
    \caption{Histogram of the number of violations per realization of the scenario for stochastic models.}
    \label{ch3:fig:multiple_scenarios_histogram}
\end{figure}

Figure \ref{ch3:fig:multiple_scenarios_points} and \ref{ch3:fig:multiple_scenarios_histogram} are charts equivalent to Figure \ref{ch3:fig:one_scenario_points} and \ref{ch3:fig:one_scenario_histogram} in Subsection \ref{ch3:subsection:risky_scenario}. Observations show that in over 200 scenarios, the number of violations is small. The discrete-time model exhibits at most 2 violations, whereas the continuous-time model exhibits at most 1 violation in a few scenarios. The histogram shows no violations in more than 180 scenarios for the continuous-time model and more than 150 scenarios for the discrete-time one.

\noindent Our experiments proved the efficiency of our method. To assess the effectiveness of the reformulation experimentally of the deterministic constraint proposed in equation (\ref{ch3:eq:deterministic_constraint}), the following Subsection \ref{ch3:subsection:chance_constraints} presents the ratio of time the minimum distance between vehicles is respected with respect to the threshold $\alpha$.

\subsection{Chance-constraints in stochastic models}
\label{ch3:subsection:chance_constraints}

\begin{figure}[htp]
    \centering
    \scalebox{.5}{\includegraphics{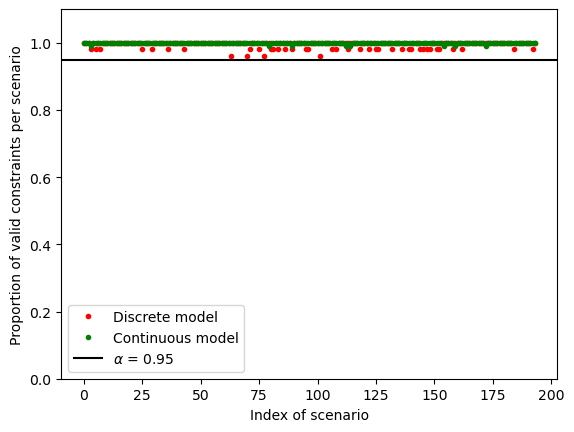}}
    \caption{Proportion of valid constraints per scenario for discrete-time and continuous-time stochastic models}
    \label{ch3:fig:multiple_scenario_alpha_threshold}
\end{figure}

\noindent Figure \ref{ch3:fig:multiple_scenario_alpha_threshold} is a representation of the chance constraint (\ref{ch3:eq:chance_constraint_manhattan}) over all scenarios for both discrete-time and continuous-time models. We set the confidence value $\alpha = 0.95$, represented by the bold line in this figure. The deterministic 
second-order conic problem constraints (\ref{ch3:eq:x_tgt_random}) and (\ref{ch3:eq:y_tgt_random}) are
sufficiently robust to guarantee the ego vehicle does not violate the constraint $95\%$ of the time through one simulation. The continuous-time stochastic model performs better than the discrete-time stochastic model, as for 200 scenarios, the model is valid more than $99\%$ of the time.

\section{Conclusion}
\label{ch3:section:conclusion}

\noindent In this study, our experiments demonstrated the effectiveness of a continuous-time approach using dynamic solvers for solving the optimal control problem in trajectory planning for autonomous vehicles. The vehicle's dynamics are modeled using nonlinear equations that capture kinematic and dynamic constraints, including road boundaries and operational limits. Experiments were conducted to validate the stochastic approach for handling constraints on the target's vehicle position. This Chapter \ref{chap3} shows the effectiveness of a continuous-time approach for optimal control-based reference trajectory generation compared to a discrete-time framework. A central contribution of this Chapter \ref{chap3} lies in the integration of chance-constrained optimization to address the stochastic aspect of the optimal control model, which considers the uncertainty of information concerning autonomous vehicles. Uncertainties arise from sensor noise or environmental disturbances. By imposing chance constraints, we ensure that the safety-related conditions for maintaining road-boundary limits and vehicle spacing are satisfied with a prescribed confidence level. This probabilistic treatment allows a systematic balance between performance and risk, leading to solutions that are both efficient and statistically reliable. Our analysis showed that deterministic models performed worse than stochastic models in continuous time. Promising results are obtained for urban driving scenarios with both continuous-time and discrete-time stochastic models, with slightly better results in continuous time, particularly for risky scenarios, where they reduce the risk of collisions. Still, the discrete-time stochastic model fails to find solutions for national roads and highways with higher speed limits, as those scenarios require planning over long-term horizons. The computation time is higher for the discrete-time stochastic model as the number of control-state variables increases with the horizon. The continuous-time stochastic model reflects real-life driving conditions better and converges faster to an optimal solution. The model developed shows its effectiveness for solving a trajectory planning problem. The robustness of the chance-constraints approach yields a model with a controlled level of risk. The chance-constraints approach provides a framework for controlling various types of autonomous vehicles. To model a complex environment accurately, further research should investigate both recent advances in chance constraints and in control theory and its applications.

The approach using dynamic solvers allows simultaneous parametrization and optimization of the state and control trajectories, thereby embedding the continuous-time dynamics directly into the optimization structure. This method offers a greater flexibility in handling path constraints and control bounds than steady-state solvers. Numerical results show that the chance-constrained framework, coupled with dynamic solvers, yields solutions that remain feasible with high probability while avoiding overly conservative behavior. Beyond its application to reference trajectory planning for autonomous vehicles, the framework studied in this Chapter \ref{chap3} is a generic, extensible tool for the optimal control of nonlinear dynamical systems operating in uncertain and constrained environments. The methodology can be adapted to aerial systems, robotic platforms, energy systems, and other cyber-physical systems where safety, uncertainty management, and real-time feasibility are critical issues.

This Chapter \ref{chap3} presents a chance-constrained approach for reference trajectory planning of auto\-nomous vehicles under uncertainty. This research shows the interest of chance-constrained optimal control for handling randomness rather than solving a deterministic problem, which yields solutions with constraint violations. Letting the dynamical solver handle the discretization scheme and time grid yields better results than formulating the problem as a nonlinear optimization problem with a uniform time grid and the direct Euler method. The Chapter \ref{chap4} investigates indirect methods to solve the problem without requiring discretization.

\chapter{Chance-constrained optimal control: indirect method}
\label{chap4}

\noindent This chapter is the working paper \cite{vallihal05422346}. It focuses on the development of a method to solve chance-constrained optimal control problems using an indirect method and compares it with the direct me\-thod proposed in Chapter \ref{chap3}. The optimal control problem is reformulated as a system of ordinary differential equations, which is a two-point boundary-value problem with unknown initial conditions for the costates. The reformulation is obtained from Pontryagin's Maximum Principle, which provides necessary conditions for optimal control problems. We provide a practical implementation of the reference trajectory planning problem for autonomous vehicles and show the advantage of formulating the problem using this indirect method, compared to the direct method from Chapter \ref{chap3}, for handling optimal control problems subject to stochastic disturbances.

\section{Introduction}
\label{ch4:sec:introduction}

\noindent Pontryagin's Maximum Principle \citep{pontryagin2018mathematical2, bryson1975applied} is an indirect method to solve optimal control problems: it provides a framework with necessary first-order optimality conditions. The Euler-Lagrange equations are continuous, and the optimal control $u^*$ is obtained by minimizing the Hamiltonian of the problem. Therefore, the quantity $u^*$ is determined completely by the initial costates of the problem, provided the terminal conditions are satisfied. The problem is formulated as a system of ordinary differential equations (ODE). Using this method, we can define collocation points tailored to the problem we are solving, whereas direct methods solve nonlinear optimization problems numerically, after its discretization. In this chapter, we investigate the application of Pontryagin's Maximum Principle to an optimal control problem under uncertainty handled by chance constraints.

Chance constraints are useful for handling uncertainty, as they guarantee a threshold of robustness for the problem. We can derive a second-order conic deterministic reformulation of the constraint \citep{prekopa2013stochastic}. The unknown behavior of a stochastic process in the constraints is captured by its deterministic formulation, and it guarantees a level of satisfaction of the constraint in the optimal control $u^*$ obtained. We discuss the application of our model on a reference trajectory planning problem for autonomous vehicles. Multiple sources of uncertainty arise from the environment, such as road obstacles \citep{zhang2022personalized} or localization drift in the vehicle's GPS coordinates \citep{kumar2023survey}. In our work, we perform optimal control of the ego vehicle with respect to the target vehicle's uncertain position. We consider the uncertainty to be due to the target vehicle's position measurement, which can be affected by a defective sensor or bad weather.

The remainder of this chapter is organized as follows. We provide a review of the relevant literature on continuous-time optimal control and chance constraints in Section \ref{ch4:sec:related_work}. We present our main contribution in Section \ref{ch4:sec:contribution}, and we detail the formulation of the reference trajectory planning problem in Section \ref{ch4:sec:application}. Finally, we compare the different methods through numerical experiments in which we control the vehicle's evolution in urban driving scenarios. The results are described in Section \ref{ch4:sec:numerical_experiments}. The summary of the research findings and perspectives is presented in Section \ref{ch4:sec:conclusion}.

\section{Related Work}
\label{ch4:sec:related_work}

\noindent Optimal control of dynamical systems is a wide area within control theory that focuses on determining a control strategy that optimizes a specified objective function \citep{vinter2010optimal, bryson1975applied}. The optimality conditions can be written to formulate the problem as a nonlinear optimization problem \citep{betts2010practical}, which is a direct method, a nonlinear partial differential equation (PDE) \citep{bardi1997optimal} or a two-point boundary value problem of ordinary differential equations \citep{pontryagin1959optimal}, which are indirect methods. Direct and indirect methods are the two main paradigms to determine the optimal solution of the considered problem. Variants of those paradigms exist, with hybrid methods \citep{oz1997direct, spada2023direct}.

In the indirect approach, the solution to the optimization problem is derived from optimality conditions, through two main approaches, namely the Hamilton-Jacobi-Bellman approach and  Pontryagin’s Maximum Principle. The Hamilton-Jacobi-Bellman (HJB) equation is derived from the dynamic programming principle and formulates the problem as a nonlinear PDE. It provides sufficient conditions for optimality. Pontryagin’s Maximum Principle is rooted in the field of calculus of variations, which is the mathematical study of optimizing trajectories over time. It provides necessary optimality conditions. In this method, the optimal problem is reformulated as a two-point boundary value problem for ordinary differential equations, that is a system of ordinary differential equations that must satisfy specific conditions at both the beginning and the end of the time interval. Indirect methods reformulate the problem before solving. On the other side, in the direct approach, optimal control problems can be approximated as nonlinear optimization problems through time discretization, then solving the resulting problem using standard nonlinear optimization techniques \citep{betts2010practical}. In the direct approach, when applied to optimal trajectory generation, the time-dependent evolution law of the dynamical system and the objective function to minimize are discretized. The approach corresponds then to solving several nonlinear optimization problems by obtaining a tractable approximation to the solution of the optimal control problem.

Pontryagin's Maximum Principle has been widely used in the industry to control dynamical systems. The survey in \citep{chertovskih2024sixty} provides a classification of research publications related to Pontryagin's Maximum Principle since its first formulation. Authors in \citep{martinon2009numerical} apply Pontryagin's Maximum Principle to a flight mission in the geostationary transfer orbit (GTO) for an Ariane 5 launcher, and authors in \citep{weston2024application} use a solver based on Pontryagin's Maximum Principle for path planning of unmanned aerial vehicles (UAVs) and autonomous underwater vehicles (AUVs). Pontryagin's Maximum Principle is also used for the optimal control of bioprocesses \citep{harmand2019optimal}.

However, solving the optimal control problem with the aforementioned approaches can lead to a high computational burden. Therefore, recent research advances investigate the efficiency of tools from the machine learning field, such as reinforcement learning \citep{bertsekas2019reinforcement} or Physics-Informed Neural Networks (PINNs) \citep{mowlavi2023optimal}, to solve optimal control problems. The solution of the HJB equation is the value function of the optimal control problem and can be estimated through reinforcement learning \citep{han2018solving}. The PINNs can be used as PDE solvers \citep{luo2025physics}. Recently, \citep{wu2023deep} developed an approach using PINNs to solve optimization problems formulated as linear programs (LPs).

The solution of an optimal control problem is typically derived under the assumption of a deterministic, perfectly known model. As a result, such formulations generally lack robustness with respect to uncertainties, including model mismatch, measurement noise, and external disturbances. Consequently, particularly in real-world applications, these uncertainties must be explicitly taken into account when formulating the optimal control problem to be solved.
Chance-constrained optimization uses stochastic programming techniques to handle uncertainty over the constraints of an optimization problem \citep{prekopa2013stochastic}. It can be used to handle the physical constraints of a system that requires a stochastic component in the model, given the system's intrinsic behavior. One of the pioneering works in the field is \citep{charnes1959chance}. Numerous applications for this technique were developed in the following years, for example, the authors in \citep{naslund1962model} investigated how to build a decision-making model to invest in the stock market, or the authors in \citep{van1963minimum} and \citep{kataoka1963stochastic} developed the approach to guarantee robust solutions for a transportation type problem and the optimal composition of a cattle field, respectively. Nowadays, chance-constrained optimization finds applications in different research areas, including optimal control of partial differential equations (PDEs) \citep{henrion2025optimal}, probabilistic control \citep{van2024pontryagin}, geometric optimization \citep{tassouli2024neurodynamic}, game theory \citep{verma2025single,nguyen2024random, zhang2022variational}, blend planning \citep{peng2022bounds}, or machine learning \citep{peng2025chance} and the references therein. Recent literature shows that, for several applications, chance-constrained optimal control is an active research area. With applications in trajectory planning for autonomous vehicles \citep{zhang2022optimal}, optimal control of aircraft and UAVs \citep{evangelisti2024finite, wu2025chance}, and submarines \citep{kim2025data}, the chance-constrained approach handles potential violations by specifying an acceptable risk threshold. It formulates the problem with probabilistic constraints that require the probability of satisfying the constraints to be at least equal to this threshold.

Trajectory planning for autonomous vehicles is an active research area, with major challenges related to the safety and performance of autonomous navigation. Autonomous vehicle driving must address both performance challenges related to obtaining accurate, efficient navigation and meeting critical safety requirements to ensure that passengers benefit from safe and comfortable transportation. Several approaches have been explored to solve the trajectory planning problem. Authors in \citep{zhang2025optimization} propose a model with multiple reference lines to improve driving and solve the optimal control problem by discretizing it as a nonlinear optimization problem. Model predictive control is used in \citep{guo2025uncertainty} to solve the trajectory planning problem under uncertainty. In the reviews of trajectory planning provided in \citep{rahman2025trajectory, de2025trajectory}, the authors discuss state-of-the-art techniques, optimization methods, and machine learning approaches to address trajectory planning problems, highlighting advances and contributions from recent research. Recent studies have explored chance-constrained optimal control for trajectory planning under uncertainty \citep{ren2022chance, valli2025continuous}, either in discrete time or via a direct method. Authors in \citep{zhang2024collision} propose a direct method for solving a collision-free trajectory planning problem for UAVs by locally linearizing the system dynamics and defining a trust region to prevent collisions with obstacles thanks to a sequential convex approximation.
In our previous work \citep{valli2025continuous}, the continuous-time optimal control framework for autonomous vehicle trajectory generation under uncertainty using chance constraints was studied. The problem was solved using a direct approach and compared in simulation with a discrete-time framework, highlighting its superior performance. Nevertheless, the obtained solution strongly depends on the parametrization of the direct method, in particular, the time discretization step. This direct approach involves a trade-off between computational burden and model accuracy. In addition, when solving the resulting NLP problem, there is no guarantee that the solution is optimal, since it depends heavily on the algorithm's initialization.

In this chapter, we propose an optimal control framework based on an indirect approach using Pontryagin’s Maximum Principle, with chance constraints incorporated to account for uncertainty. This new approach benefits from preserving the continuous-time formulation of the optimal control problem and from deriving a deterministic reformulation of the chance constraint. Since the optimal control is determined by solving a two-point boundary value problem, the proposed approach leverages numerical solvers for systems of ordinary differential equations, providing a novel framework for solving optimal control problems in reference trajectory planning for autonomous vehicles under uncertainty. Consequently, in the proposed approach, the new problem formulation simultaneously addresses model accuracy through the indirect method, robustness via a chance-constrained framework, and reduced computational burden through warm initialization using a solution obtained from a direct approach.

The following Section \ref{ch4:sec:contribution} details the contribution of this chapter. We formulate an optimal control problem as a two-point boundary value problem with partially unknown initial conditions for a system of ordinary differential equations using Pontryagin's Maximum Principle. We introduce chance constraints to account for uncertainty in the inequality constraints on the system's states. Finally, we propose a new method that uses the solution to the optimal control problem obtained with a direct method, approximating the problem as a nonlinear optimization problem to determine the optimal initial conditions of our system. We propose a framework to solve chance-constrained optimal control problems under an integral cost function. This model is a generic framework for problems with path constraints, such as trajectory planning problems, as discussed in \citep{bryson1975applied}. It applies to the trajectory planning of aircrafts \citep{kasmi2023holistic, hua2022time}, UAVs \citep{wu2025two, wang2024review}, underwater vehicles \citep{gan2023trajectory, ni2026review} or bioprocesses \citep{harmand2019optimal, tebbani2008open}.

\section{Chance-constrained optimal control}
\label{ch4:sec:contribution}

\noindent To state the optimal control problem, we will make the following notational conventions. Let $E$ be an Euclidean space \citep{fleming2012deterministic}. Without loss of generality, we consider the Euclidean space of real numbers $E = \mathbb{R}$ in the remainder of this chapter. Let the time $t \in \mathbb{R}_+$. From \citep{vinter2010optimal, bonnans2013shooting}, we denote by $n,m \in \mathbb{N}$ the dimensions of state and control at time $t$ such that $z(t) \in \mathbb{R}^n$ and $u(t) \in \mathbb{R}^m$. Let $U$ be a closed subset of $\mathbb{R}^m$ and $\mathcal{U}$ be a set of piecewise continuous functions $\textbf{u}=(u(t))_{[0, t_f]}$ with values in $U$. Each function $\textbf{u}$ is defined on some interval $[0, t_f]$ with $t_f \in \mathbb{R}^*_+$ the time horizon. We assume the set $\mathcal{U}$ to be the set of admissible controls \citep{fleming2012deterministic}. Let $f: \mathbb{R}^n \times \mathbb{R}^m \longmapsto \mathbb{R}^n$ be the control-state function. We assume $f$ is smooth and verify the property of Lipschitz continuity. For a control \textbf{u} defined on $[0, t_f]$, the solution $\textbf{z} = (z(t))_{[0, t_f]}$ of the differential equation (\ref{ch4:eq:control-state_1}) on the interval $[0, t_f]$ with initial condition $z(0)=z_0$ is the state trajectory corresponding to the control $u(t)$ and initial condition $z_0$. The value of $z(t)$ at time $t$ is the state of the system at time $t$, with $z(t) \in Z$ where $Z$ is a closed subset of $\mathbb{R}^n$. The state trajectory \textbf{z} belongs to the space of absolutely continuous functions over the interval $[0, t_f]$ taking values in $\mathbb{R}^n$, typically denoted as $W^{1,\infty}([0, t_f]; \mathbb{R}^n)$.

\begin{align}
    \frac{dz(t)}{dt} = f(z(t), u(t))
    \label{ch4:eq:control-state_1}
\end{align}

\noindent The equality (\ref{ch4:eq:control-state_1}) is in the infinite-dimensional function space $L^\infty([0, t_f]; \mathbb{R}^n)$ of essentially bounded, Lebesgue measurable functions over the interval $[0, t_f]$ taking values in $\mathbb{R}^n$, therefore it holds almost everywhere on $[0, t_f]$. Let $\alpha \in [0.5,1]$, $b \in \mathbb{R}$. We write $\mathbf{w}_z = [\mathbf{w}^1_z, ...,\mathbf{w}^n_z]$ and $\mathbf{w}_u = [\mathbf{w}^1_u, ...,\mathbf{w}^{m}_u]$ respectively the strictly positive weights associated with the state and control in the integral cost. We denote by $\bar{z}(t) = [\bar{z}_1(t),..., \bar{z}_n(t)]$ the waypoints values of the state trajectory at time $t$. We assume the waypoints trajectory $\bar{\textbf{z}} = (\bar{z}(t))_{t \in [0, t_f]}$ is a smooth, continuous function. We introduce $a \sim \mathcal{N}(\mu, \Sigma)$ a vector with $n$ components with $\mu \in \mathbb{R}^n$ the mean vector and $\Sigma \in \mathbb{R}^{n \times n}$, $\Sigma=\Sigma^\top$ positive semidefinite, the covariance matrix. Let $J: \mathbb{R}^m \longmapsto \mathbb{R}$ be the cost functional having the form of an integral cost with integrand $\ell: \mathbb{R}^n \times \mathbb{R}^m \longmapsto \mathbb{R}$ such that

\begin{align}
    J(\mathbf{u}) = \int^{t_f}_0 \ell(z(t),u(t))dt
    \label{ch4:eq:integral_cost_function}.
\end{align}

\noindent We suppose $\ell$ to be a smooth function, therefore $J$ is smooth. We consider an optimal control problem with an individual chance constraint in the equation (\ref{ch4:eq:chance_constraint_contribution}):

\begin{align}
    \label{ch4:eq:chance_constraint_contribution}
    \min_{\mathbf{u} \in \mathcal{U}} \quad &J(\mathbf{u}) = \int^{t_f}_0 \bigg( \sum^n_{i=1} \mathbf{w}^i_z (z_{i}(t)-\bar{z}_i(t))^2 + \sum^m_{j=1}\mathbf{w}^{j}_u u^2_j(t) \bigg) dt, \\
    \text{s.t.} \quad &\frac{dz(t)}{dt} = f(z(t), u(t)), \quad \forall t \in [0, t_f], \nonumber \\
    &\mathbb{P}(a^T z(t) \leq b) \geq \alpha, \quad \forall t \in [0, t_f], \nonumber \\
    &z(0) = z_0. \nonumber
\end{align}

\noindent We have the equivalence for any $t \in [0, t_f]$, \citep{prekopa2013stochastic}

\begin{align*}
    \mathbb{P}(a^T z(t) \leq b) \geq \alpha &\Longleftrightarrow \mu^T z(t) + F_N^{-1}(\alpha) \|\Sigma^{\frac{1}{2}} z(t)\| \leq b \\
    &\Longleftrightarrow \mu^T z(t) + F_N^{-1}(\alpha) \sqrt{z(t)^T\Sigma z(t)} \leq b. \nonumber
\end{align*}

\noindent With $F_N^{-1}$ the inverse cumulative distribution function of the standard normal distribution. Therefore, the reformulated problem is:

\begin{align}
    \min_{\mathbf{u} \in \mathcal{U}} \quad &\int^{t_f}_0 \bigg( \sum^n_{i=1} \mathbf{w}^i_z(z_{i}(t)-\bar{z}_i(t))^2 + \sum^m_{j=1} \mathbf{w}^{j}_uu^2_j(t) \bigg) dt, \label{ch4:eq:cost}\\
    \text{s.t.} \quad &\frac{dz(t)}{dt} = f(z(t), u(t)), \quad \forall t \in [0, t_f], \label{ch4:eq:control-state_equation} \\
    &\mu^T z(t) + F_N^{-1}(\alpha)\|\Sigma^{\frac{1}{2}} z(t)\| \leq b, \quad \forall t \in [0, t_f], \label{ch4:eq:equivalent_constraint}\\
    & z(0)=z_0 \label{ch4:eq:init_conditions}.
\end{align}

\noindent In this cost function (\ref{ch4:eq:cost}), we prevent the value of the control variable \textbf{u} from becoming too large by penalizing the components $(\textbf{u}_j)_{j \in [1, m]}$ in the integral cost function. We annotate the left-hand side of the constraint (\ref{ch4:eq:equivalent_constraint}) by equation (\ref{ch4:eq:inequality_constraint_state_only}), for any $t \in [0, t_f]$,

\begin{align}
\label{ch4:eq:inequality_constraint_state_only}
S(z(t)) := &\mu^T z(t) + F_N^{-1}(\alpha)\|\Sigma^{\frac{1}{2}} z(t)\| - b \\
= &\mu^T z(t) + F_N^{-1}(\alpha) \sqrt{z^T(t)\Sigma z(t)} - b.
\nonumber
\end{align}

\noindent Therefore, the constraint (\ref{ch4:eq:equivalent_constraint}) rewrites by equation (\ref{ch4:eq:inequality_constraint_rewritten})

\begin{align}
S(z(t)) \leq 0 \label{ch4:eq:inequality_constraint_rewritten}.
\end{align}

\noindent To solve the cost minimization problem (\ref{ch4:eq:cost}), under dynamics (\ref{ch4:eq:control-state_equation}), (\ref{ch4:eq:equivalent_constraint}) and initial conditions (\ref{ch4:eq:init_conditions}), the Pontryagin's Maximum Principle is applied. Further details about Pontryagin's Maximum Principle can be found in \citep{bryson1975applied, vinter2010optimal, fleming2012deterministic}. Under assumptions stated above, we assume the existence of a solution for the problem of minimization of cost (\ref{ch4:eq:cost}), under dynamics (\ref{ch4:eq:control-state_equation}), (\ref{ch4:eq:equivalent_constraint}) and (\ref{ch4:eq:init_conditions}). Feasibility can be assessed a priori via a direct approach based on a discretized formulation of the optimization problem. Let $t \in [0, t_f]$ be the time, $\lambda(t) \in \mathbb{R}^n$, an $n$-dimensional vector function, be the costate associated with state $z(t)$ and $\eta(t) \in \mathbb{R}^+$ be the Lagrangian multiplier associated with $S(z(t))$. The constraint (\ref{ch4:eq:inequality_constraint_rewritten}) is an inequality constraint over the state vector only. To determine the optimal control, we differentiate (\ref{ch4:eq:inequality_constraint_rewritten}) with respect to time as many times as required until we obtain an expression that is explicitly dependent on $u(t)$ \citep{bryson1975applied,hartl1995survey}. If $q$ time derivatives are required, we shall call constraint (\ref{ch4:eq:inequality_constraint_rewritten}) a $q$th-\textit{order state variable inequality constraint} (or a constraint of \textit{order} $q$). Now $\frac{d^{(q)}S(z(t))}{dt^{(q)}}$, the $q$-th total derivative of $S(z(t))$ appears in the Hamiltonian of the system. We denote by $g: \mathbb{R}^n \times \mathbb{R}^m \longmapsto \mathbb{R}$ the function modeling the explicit dependence in $u(t)$ such as in equation (\ref{ch4:eq:definition_g})

\begin{align}
    g(z(t), u(t)) := \frac{d^{(q)}S(z(t))}{dt^{(q)}}.
    \label{ch4:eq:definition_g}
\end{align}

\noindent The Hamiltonian $H: \mathbb{R}^n \times \mathbb{R}^m \times \mathbb{R}^n \times \mathbb{R}^+ \longmapsto \mathbb{R}$ can be written as in equation (\ref{ch4:eq:hamiltonian})

\begin{align}
    &H(z(t), u(t), \lambda(t), \eta(t)) \nonumber\\
    &= \ell(z(t), u(t)) + \lambda^T(t) f(z(t), u(t)) + \eta(t)\frac{d^{(q)}S(z(t))}{dt^{(q)}} \label{ch4:eq:hamiltonian}\\
\end{align}

\noindent From \citep{bryson1975applied}, the Euler-Lagrange equations determine the partial differential equations for the costates $\lambda(t)$

\begin{align}
    \frac{d\lambda(t)}{dt} = - \frac{\partial H(z(t), u(t), \lambda(t), \eta(t))}{\partial z(t)}.
    \label{ch4:eq:euler_lagrange}
\end{align}

\noindent Let us consider that there is no constraint on $z(t_f)$. Therefore, the transversality conditions give

\begin{align}
    \lambda(t_f) = 0.
    \label{ch4:eq:transversality_conditions}
\end{align}

\noindent We can derive values for the optimal control $u(t)$ and the Lagrangian multiplier $\eta(t)$. We need to distinguish the cases where the constraint is binding or not:

\begin{itemize}
    \item If $\mu^T z(t) + F_N^{-1}(\alpha)\|\Sigma^{\frac{1}{2}} z(t)\| < b$ \textit{i.e.} $S(z(t)) < 0$, the constraint is not binding and we have $\eta(t) = 0$. The optimal control $u^*(t)$ is given by:
    
        \begin{align}
            u^*(t) = \argmin_{u(t) \in U}(H(z(t), u(t), \lambda(t), \eta(t))).
            \label{ch4:eq:u_optimal}
        \end{align}
        
        \noindent In the case of unconstrained problem (\textit{i.e.} $U=\mathbb{R}^m$), the optimal control $u^*(t)$ is determined using equation (\ref{ch4:eq:deriv_u})
        
        \begin{align}
            \frac{\partial H(z(t), u^*(t), \lambda(t))}{\partial u(t)} = 0.
            \label{ch4:eq:deriv_u}
        \end{align}
    
    \item If the constraint is tight, \textit{i.e.} $S(z(t)) = 0$, therefore we need to determine the optimal control $u^*(t)$ using equation (\ref{ch4:eq:definition_g})

        \begin{align*}
            g(z(t), u^*(t)) = \frac{d^{(q)}S(z(t))}{dt^{(q)}} = 0.
        \end{align*}

        \noindent Then, equation (\ref{ch4:eq:u_optimal}) (or (\ref{ch4:eq:deriv_u}) if $U=\mathbb{R}^m$) is used to determine $\eta(t) \geq 0$ such that the control $u^*(t)$ is the optimal control.
\end{itemize}

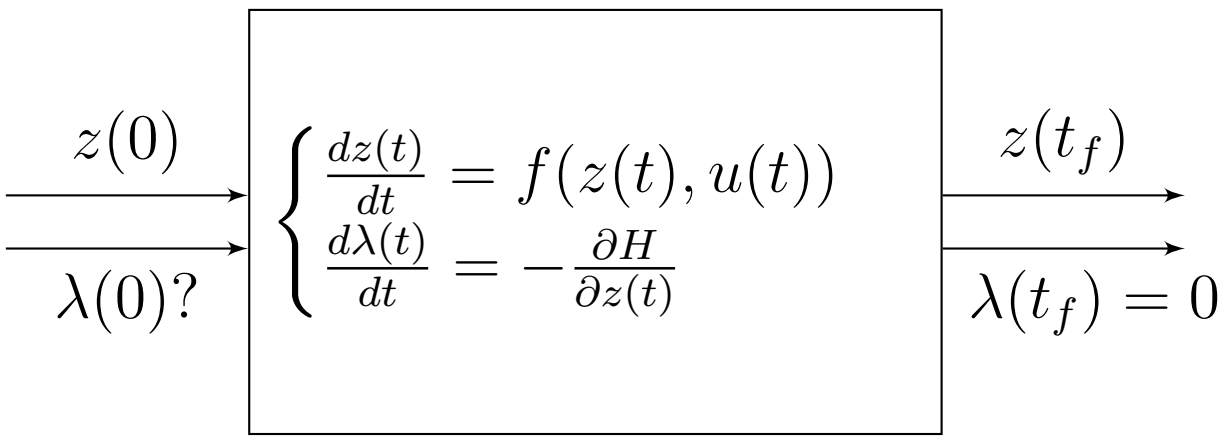
\begin{figure}
    \centering
    \begin{tikzpicture}[node distance=2.5cm,auto,>=latex']
    \node [int,align=center] (a) {
    $\begin{cases}
    \frac{dz(t)}{dt} = f(z(t), u(t))\\
    \frac{d\lambda(t)}{dt} = -\frac{\partial H}{\partial z(t)}
    \end{cases}$
    };    
    \draw[<-] ([yshift=5pt]a.west)  -- node[above]{$z(0)$} ++(-4em,0em);
    \draw[<-] ([yshift=-5pt]a.west) -- node[below]{$\lambda(0)?$} ++(-4em,0em);
    \draw[->] ([yshift=5pt]a.east)  -- node[above]{$z(t_f)$} ++(4em,0em);
    \draw[->] ([yshift=-5pt]a.east) -- node[below]{\quad $\lambda(t_f)=0$} ++(4em,0em);
    \end{tikzpicture}
    \caption{Two-point boundary value problem (TPBVP) with unknown initial costates}
    \label{ch4:fig:TPBVP}
\end{figure}

\noindent Finally, we obtain the two-point boundary value problem (TPBVP) described in Figure \ref{ch4:fig:TPBVP}. This problem is a system of ordinary differential equations in which the initial costates $\lambda(0)$ are unknown and the terminal costates $\lambda(t_f)$ are fixed by the transversality conditions from equation (\ref{ch4:eq:transversality_conditions}). In our problem, we do not impose constraints on the system's terminal states. Therefore, the optimal control problem is determined from the optimization problem (\ref{ch4:eq:argmin_lambda_tf})

\begin{align}
    \label{ch4:eq:argmin_lambda_tf}
    \lambda^*(0) = \argmin_{\lambda(0) \in \mathbb{R}^n} \|\lambda(t_f)\|.
\end{align}

\noindent The classical approach to solve problem (\ref{ch4:eq:argmin_lambda_tf}) is to use the shooting method \citep{morrison1962multiple, bonnans2013shooting}. In this chapter, we estimate the initial states $\tilde \lambda(0)$ by solving the ODE system backward from the final states $z(t_f)$ obtained by the method developed in \citep{valli2025continuous}, using the final costates $\lambda(t_f) = 0$. The gap between the estimated initial states $\tilde z(0)$ and the initial states $z(0)$ measures the approximation error in the discretization of the problem. The iteration steps of this procedure are described in Figure \ref{ch4:alg:seq}. It shows how to solve an optimal control problem using this approach with a classical optimization solver. We perform our numerical experiments in Section \ref{ch4:sec:numerical_experiments} using GEKKO Optimization Suite \citep{beal2018gekko}. To illustrate the robustness of our approach, we solve the reference trajectory planning problem for autonomous vehicles.

\begin{figure}
    \centering
    \begin{algorithm}[H]
    \caption{\textbf{Pseudo-code}} \textbf{Initialize} $z(0)$ initial state, $t_f$
    final time, discretization step $\Delta_t$ \\\textbf{Solve} the discretization-based nonlinear optimization problem using GEKKO
    solver starting from initial state $z(0)$ with discretization step $\Delta_t$\\
    \quad \Return $\big( z^{GEKKO}(t), u^{GEKKO}(t) \big)_{[0,t_f]}$ \nonumber
    \\\textbf{Reverse integration} of the two-point boundary value problem starting from \big($z^{GEKKO}(t_f)$,
    $\lambda(t_f)=0$\big)\\
    \quad \Return $\big( \tilde z(0), \tilde \lambda(0) \big)$ \\\textbf{Optimize}
    the initial costates by Levenberg–Marquardt algorithm applied on the two-point boundary value problem
    starting from $\big( z(0), \tilde \lambda(0) \big)$\\
    \quad \Return $\lambda^*(0)$
    \\\textbf{Forward integration} of the two-point boundary value problem \\
    \quad \Return $\big( z^{Pontryagin}(t), u^{Pontryagin}(t) \big)_{[0,t_f]}$
    \end{algorithm}
    \caption{Solving the continuous-time optimal control problem}
    \label{ch4:alg:seq}
\end{figure}

\section{Application on reference trajectory planning generation}
\label{ch4:sec:application}

\noindent The general formulation above is hereafter applied to the case of an autonomous vehicle problem. We consider a first vehicle to control, namely the ego vehicle, and a second vehicle that we do not control, namely the target vehicle. For safety concerns, the optimal control problem is constrained by a minimum acceptable distance between vehicles. The source of uncertainty is the target vehicle's position. To ensure this constraint is satisfied in the solution, we consider the chance constraint on the minimum distance and apply Pontryagin's Maximum Principle to derive the optimal control, following the steps described in Section \ref{ch4:sec:contribution}.

\subsection{Problem formulation}
\label{ch4:sec:problem_formulation}

\noindent We recall the framework of reference trajectory generation problem from our previous work \citep{valli2025continuous}. To guarantee the consistency of the control $u(t) \in \mathbb{R}^2$, we consider the following control

\begin{align*}
    \forall t \in [0, t_f], \quad u(t) = 
    \begin{pmatrix}
        j_t\\
        \omega_t
    \end{pmatrix},
\end{align*}

\noindent where $j_t$ is the rate of change of the linear acceleration over time. A high jerk value can cause discomfort to the vehicle's passengers and pose a safety risk. The angular speed of the vehicle is denoted $\omega_t$. Therefore, the state $z(t) \in \mathbb{R}^5$ and the control-state relationship $f(z(t), u(t)) : \mathbb{R}^5 \times \mathbb{R}^2 \longmapsto \mathbb{R}^5$ are respectively

\begin{equation*}
  \forall t \in [0, t_f], \quad z(t) =
  \begin{pmatrix}
      x_t\\
      y_t\\
      \theta_t\\
      v_t\\
      a_t
  \end{pmatrix}
  \qquad \text{and} \qquad
  f(z(t), u(t)) =
  \begin{pmatrix}
      v_t \cos(\theta_t)\\
      v_t \sin(\theta_t)\\
      \omega_t\\
      a_t\\
      j_t
  \end{pmatrix}
\end{equation*}

\noindent where $(x_t, y_t)$ are the cartesian coordinates of the vehicle, $\theta_t$ is the heading angle and $v_t$ (respectively $a_t$) is the linear speed (respectively acceleration). We define the following potential field function $P:\mathbb{R}^4 \longmapsto \mathbb{R}$, which is a nonlinear component, modeling the adaptive cruise control (ACC) feature on autonomous vehicles \citep{liu2017path}:

\begin{align}
    \label{ch4:eq:acc}
    \forall t \in [0, t_f], \quad &P(x^{tgt}_t, y^{tgt}_t, x_t, y_t) \nonumber \\
    &= \exp\bigg(-\frac{(x^{tgt}_t - x_t)^2+(y^{tgt}_t - y_t)^2}{2}\bigg) \bigg( 1 +\\
    &\erf \bigg( \frac{\sign(x^{tgt}_t-x_t) \sqrt{(x^{tgt}_t-x_t)^2 + (y^{tgt}_t-y_t)^2}}{\sqrt{2}} \bigg) \bigg), \nonumber
\end{align}

\noindent such that

\begin{align*}
    \forall z \in \mathbb{R} \quad \erf(z) = \frac{2}{\sqrt{\pi}} \int^z_0 \exp(-x^2) dx,
\end{align*}

\noindent and  $(x^{tgt}_t, y^{tgt}_t)$ are the cartesian coordinates of the target vehicle. The objective function to be minimized is defined as in equation (\ref{ch4:eq:min_criteria})

\begin{align}
    &\int^{t_f}_0 \mathbf{w}_{g_x} \biggl( x_t - x^{waypoint}_t \biggl)^2 + \mathbf{w}_{g_y} \biggl( y_t - y^{waypoint}_t \biggl)^2 + \mathbf{w}_v \biggl( v_t - v_r \biggl)^2 \nonumber\\
    &+ \mathbf{w}_a a^2_t + \mathbf{w}_h \biggl( \theta_t - \theta^{waypoint}_t \biggl)^2 + \mathbf{w}_{\omega} \omega^2_t + \mathbf{w}_j j_t^2 \nonumber\\
    &+ \mathbf{w}_p P(x^{tgt}_t, y^{tgt}_t, x_t, y_t) dt,
    \label{ch4:eq:min_criteria}
\end{align}

\noindent where $(x^{waypoint}_t, y^{waypoint}_t, \theta^{waypoint}_t)$ are the cartesian coordinates to represent waypoints for the ego vehicle. We assume the reference speed $v_r$ to be strictly positive. In this chapter, we derived those waypoints from the center lane coordinates directly. The bounds for the states are defined in equation (\ref{ch4:eq:state_bounds}):
\begin{align}
    0 \leq x \leq x_{max}, 0 \leq y \leq y_{max}, -a_{max} \leq a \leq a_{max}.
    \label{ch4:eq:state_bounds}
\end{align}
These bounds were not directly taken into account in the optimization problem, but indirectly through penalization terms in the objective function (\ref{ch4:eq:min_criteria}).
\noindent The bounds for the control input, corresponding to the set $U$ of admissible values for the control, are described in equation (\ref{ch4:eq:control_constraints}):

\begin{align}
    -\omega_{max} \leq \omega \leq \omega_{max}, -j_{max} \leq j \leq j_{max}.
    \label{ch4:eq:control_constraints}
\end{align}

\noindent The constraints on the control are therefore upper and lower bounds, i.e. $|u(t)| \leq u_{max} , \forall t \in [0,t_f]$. We can decompose the integrand of the cost function from equation (\ref{ch4:eq:integral_cost_function}), detailed for the reference trajectory planning problem of autonomous vehicles in equation (\ref{ch4:eq:min_criteria}) as a sum of two parts, the first part being the objective function to minimize over the state variables $Obj(z(t)): \mathbb{R}^5 \longmapsto \mathbb{R}$ and the second part being the penalization term over the control variables $Pen(u(t)): \mathbb{R}^2 \longmapsto \mathbb{R}$ such as

\begin{align*}
    \forall t \in [0, t_f], \quad \ell(z(t), u(t)) = Obj(z(t)) + Pen(u(t)),
\end{align*}

\noindent with

\begin{align*}
    \forall t \in [0, t_f], \quad &Obj(z(t)) =
    \mathbf{w}_{g_x} \biggl( x_t - x^{waypoint}_t \biggl)^2 + \mathbf{w}_{g_y} \biggl( y_t - y^{waypoint}_t \biggl)^2 \\
    &+ \mathbf{w}_v \biggl( v_t - v_r \biggl)^2 + \mathbf{w}_a a^2_t + \mathbf{w}_h \biggl( \theta_t - \theta^{waypoint}_t \biggl)^2 \\
    &+ \mathbf{w}_p P(x^{tgt}_t, y^{tgt}_t, x_t, y_t), \nonumber
\end{align*}

\noindent and

\begin{align*}
    Pen(u(t)) = \mathbf{w}_{\omega} \omega^2_t + \mathbf{w}_j j_t^2.
\end{align*}

\subsection{Chance constraints approach}

\noindent The uncertainty over the target vehicle position is described by the following random variables:

\begin{align}
    \forall t \in [0, t_f], \quad &x^{tgt}_t \sim \mathcal{N}(\mu_{x_t},\sigma_{x_t}^2), \label{ch4:eq:x_tgt_t}\\
    &y^{tgt}_t \sim \mathcal{N}(\mu_{y_t}, \sigma_{y_t}^2). \label{ch4:eq:y_tgt_t}
\end{align}

\noindent Those assumptions model the ego's vehicle measurement of the position of the target vehicle, which can be affected by multiple factors, such as sensor noise or bad weather, as discussed in Section \ref{ch4:sec:related_work}. The optimization problem with constraints, including the chance constraint, can be written as:

\begin{align}
    \min_{\mathbf{u}} \quad & \int^{t_f}_0 \ell(z(t), u(t)) dt, \nonumber\\
    \textrm{s.t.} \quad & \frac{dz(t)}{dt} = f(z(t), u(t)), &&\forall t \in [0, t_f], \nonumber\\
    &z(0) =z_0, && \nonumber\\
    &|u(t)| \leq u_{max}, && \forall t \in [0, t_f], \nonumber\\
    &\mathbb{P}(|x_t-x^{tgt}_t| + |y_t - y^{tgt}_t| \geq d_{min}) \geq \alpha. && \forall t \in [0, t_f].
    \label{ch4:eq:chance_constrained_ocp}
\end{align}

\noindent To solve the chance-constrained optimal control problem, we propose to solve a new optimal control problem with second-order conic programming constraints as a reformulation and approximation of chance constraints using linear programming techniques \citep{wu2025two}. The formulation of the optimal control problem is given in Lemma \ref{ch4:lemma:chance_constraint}.

\begin{lemma}

\noindent Under the following assumptions.

\begin{itemize}
    \item The random variables $x^{tgt}_t$ and $y^{tgt}_t$ follow independent normal distributions, as described in equations (\ref{ch4:eq:x_tgt_t}) and (\ref{ch4:eq:y_tgt_t}).
    \item The threshold $\alpha$ is greater or equal than $0.5$.
    \item
    $
    \left\{ x^{tgt}_t, y^{tgt}_t \;\middle|\;
       \mathbb{P}(x^{tgt}_t - x_t + y^{tgt}_t - y_t \geq d_{min} ) \geq \alpha
    \right\} \neq \emptyset
    $
\end{itemize}

\noindent The optimal control problem with second-order conic programming constraint, which is a conservative reformulation and approximation of the chance-constrained optimal control problem (\ref{ch4:eq:chance_constrained_ocp}), is defined by

\begin{align}
    \min_{\mathbf{u}} \quad & \int_{0}^{T} \ell(z(t), u(t)) dt, \nonumber\\
    \textrm{s.t.} \quad & \frac{dz(t)}{dt} = f(z(t), u(t)), \nonumber\\
    &z(0) =z_0, && \nonumber\\
    &|u(t)| \leq u_{max}, && \forall t \in [0, t_f], \nonumber\\
    &x_t + y_t \leq \mu_{x_t} + \mu_{y_t} - d_{min} - \sqrt{\sigma_{x_t}^2 + \sigma_{y_t}^2} \cdot F_N^{-1} (\alpha), \quad && \forall t \in [0, t_f], \label{ch4:eq:chance_constraint_reformulated_true}
\end{align}

\label{ch4:lemma:chance_constraint}
\end{lemma}

\begin{proof}{Lemma \ref{ch4:lemma:chance_constraint}}
\\
\noindent The reformulation and approximation of the chance-constrained optimal control for reference trajectory planning for autonomous vehicles has been proposed by the authors in \citep{zhang2022optimal}. Let $t \in \mathbb{R}^+$ be the time, we apply the triangular inequality to the left-hand side of the inner inequality in the chance constraint from problem (\ref{ch4:eq:chance_constrained_ocp}).

\begin{align}
    |x^{tgt}_t - x_t| + |y^{tgt}_t - y_t| \geq |x^{tgt}_t - x_t + y^{tgt}_t - y_t|.
\end{align}

\noindent Therefore, we consider the tighter constraint (\ref{ch4:eq:tighter_constraint})

\begin{align}
    |x^{tgt}_t - x_t + y^{tgt}_t - y_t| \geq d_{min},
    \label{ch4:eq:tighter_constraint}
\end{align}

\noindent in chance constraint (\ref{ch4:eq:chance_constraint_tight})

\begin{align}
    \mathbb{P}(|x^{tgt}_t - x_t + y^{tgt}_t - y_t| \geq d_{min}) \geq \alpha.
    \label{ch4:eq:chance_constraint_tight}
\end{align}

\noindent We transform the chance constraint (\ref{ch4:eq:chance_constraint_tight}) with the reformulation given by authors in \citep{wu2025two}. We consider reformulating and approximating the chance constraint under the assumptions of Lemma \ref{ch4:lemma:chance_constraint}. As $x^{tgt}_t$ and $y^{tgt}_t$ are continuous random variables, they contain no discrete atoms.

\begin{align}
    \label{ch4:eq:disjunction_1}
    &x^{tgt}_t - x_t + y^{tgt}_t - y_t \geq d_{min} \text{ if } x^{tgt}_t - x_t + y^{tgt}_t - y_t \geq 0,\\
    &\text{or} \nonumber\\
    &x_t - y^{tgt}_t + y_t - x^{tgt}_t \geq d_{min} \text{ if } x^{tgt}_t - x_t + y^{tgt}_t - y_t \leq 0.
\end{align}

\noindent In urban driving scenarios, we consider the target vehicle to be in front of the ego vehicle, so we have $x^{tgt}_t > x_t$ and $y^{tgt}_t > y_t$. Therefore, it is a sufficient condition to consider the disjunction case (\ref{ch4:eq:disjunction_1}) only. We focus on the chance constraint (\ref{ch4:eq:chance_constraint_true})

\begin{align}
    \label{ch4:eq:chance_constraint_true}
    &\mathbb{P}(x^{tgt}_t - x_t + y^{tgt}_t - y_t \geq d_{min} ) \geq \alpha.
\end{align}

\noindent As $x^{tgt}_t \sim \mathcal{N}(\mu_{x_t}, \sigma_{x_t}^2)$ and $y^{tgt}_t \sim \mathcal{N}(\mu_{y_t}, \sigma_{y_t}^2)$, then $x^{tgt}_t+y^{tgt}_t \sim \mathcal{N}(\mu_{x_t}+\mu_{y_t}, \sigma_{x_t}^2 + \sigma_{y_t}^2)$ by properties of the normal distribution. Therefore, we can center and normalize the variable $x^{tgt}_t+y^{tgt}_t$ such that $\frac{x^{tgt}_t + y^{tgt}_t  - \mu_{x_t} - \mu_{y_t}}{\sqrt{\sigma_{x_t}^2 + \sigma_{y_t}^2}} \sim \mathcal{N}(0, 1)$. We obtain

\begin{align*}
    &\mathbb{P}(x^{tgt}_t - x_t + y^{tgt}_t - y_t \geq d_{min} ) \geq \alpha\\
    \Longleftrightarrow \quad &\mathbb{P} \bigg( \frac{x^{tgt}_t  + y^{tgt}_t  - \mu_{x_t} - \mu_{y_t}}{\sqrt{\sigma_{x_t}^2 + \sigma_{y_t}^2}} \leq \frac{d_{min} + x_t + y_t - \mu_{x_t} - \mu_{y_t}}{\sqrt{\sigma_{x_t}^2 + \sigma_{y_t}^2}} \bigg) \leq 1 - \alpha\\
    \Longleftrightarrow \quad &\frac{d_{min} + x_t + y_t - \mu_{x_t} - \mu_{y_t}}{\sqrt{\sigma_{x_t}^2 + \sigma_{y_t}^2}} \leq F_N^{-1} \bigg(1 - \alpha \bigg)\\
    \Longleftrightarrow \quad & 
    x_t + y_t \leq \mu_{x_t} + \mu_{y_t} - d_{min} + \sqrt{\sigma_{x_t}^2 + \sigma_{y_t}^2} \cdot F_N^{-1} \bigg(1-\alpha \bigg).
\end{align*}

Using $F_N^{-1}(1-\alpha) = -F_N^{-1}(\alpha)$, we derive finally

\begin{align*}
    x_t + y_t \leq \mu_{x_t} + \mu_{y_t} - d_{min} - \sqrt{\sigma_{x_t}^2 + \sigma_{y_t}^2} \cdot F_N^{-1} (\alpha)
\end{align*}
\end{proof}

\noindent We define, for $t \in [0, t_f]$, $S(z(t)): \mathbb{R} \longmapsto\mathbb{R}$ such as:

\begin{align*}
    S(z(t)) := x_t + y_t - \mu_{x_t} - \mu_{y_t} + d_{min} - \sqrt{\sigma_{x_t}^2 + \sigma_{y_t}^2} \cdot F_N^{-1} (\alpha)
\end{align*}

\noindent We apply the procedure described in Section
\ref{ch4:sec:contribution}. We need to determine the order of derivative $q$ such that the control appears explicitly in $\frac{d^{(q)}S(z(t))}{dt^{(q)}}$. Therefore, we obtain the existence of $g(z(t), u(t))$ defined as in equation (\ref{ch4:eq:definition_g}).

\begin{lemma}
\noindent Under the hypothesis $\cos(\theta)-\sin(\theta) \neq 0$, the constraint is of order q=2, with:
\begin{align*}
    &\forall t \in [0, t_f],\\
    &\frac{d^{(2)}S(z(t))}{dt^{(2)}} = g(z(t), u(t)) = a_t (\cos(\theta_t) + \sin(\theta_t)) + v_t \omega_t( \cos(\theta_t) - \sin(\theta_t))
\end{align*}
\label{ch4:lemma:order_q}
\end{lemma}

\subsection{Writing the Hamiltonian}

\noindent As developed in Section \ref{ch4:sec:contribution}, we define for $t \geq 0$, $\lambda(t) \in \mathbb{R}^5$ the costates associated to $z(t)$ and $\eta(t) \in \mathbb{R}_+$ the positive time-dependent Lagrangian multipliers associated with the constraint $S(z(t))$. We can write the Hamiltonian as

\begin{align*}
    &\forall t \in [0, t_f], \\
    &H(z(t), u(t), \lambda(t), \eta(t)) = Obj(z(t)) + Pen(u(t)) + \lambda^T(t) f(z(t), u(t)) + \eta(t)\frac{d^2 S(z(t))}{dt^2}. \nonumber
\end{align*}

\noindent We obtain

\begin{align*}
    &\forall t \in [0, t_f], \quad H(z(t), u(t), \lambda(t), \eta(t)) = \mathbf{w}_{g_x} \biggl( x_t - x^{waypoint}_t \biggl)^2 + \mathbf{w}_{g_y} \biggl( y_t - y^{waypoint}_t \biggl)^2 \\
    &+ \mathbf{w}_v \biggl( v_t - v_r \biggl)^2 + \mathbf{w}_a a^2_t + \mathbf{w}_h \biggl( \theta_t - \theta^{waypoint}_t \biggl)^2 \\
    &+ \mathbf{w}_p \exp\bigg( -\frac{(x^{tgt}_t - x_t)^2+(y^{tgt}_t - y_t)^2}{2} \bigg) \bigg( 1 \nonumber\\
    &+ \erf \bigg( \frac{\sign(x^{tgt}_t-x_t) \sqrt{(x^{tgt}_t-x_t)^2 + (y^{tgt}_t-y_t)^2}}{\sqrt{2}} \bigg) \bigg) + \mathbf{w}_{\omega} \omega^2_t + \mathbf{w}_j j_t^2 \nonumber\\
    &+\lambda_x(t) v_t \cos(\theta_t) + \lambda_y(t) v_t \sin(\theta_t) + \lambda_{\theta}(t)\omega_t + \lambda_v(t)a_t + \lambda_a(t)j_t \nonumber\\
    &+ \eta(t) (a_t (\cos(\theta_t) + \sin(\theta_t)) + v_t \omega_t( \cos(\theta_t) - \sin(\theta_t)), \nonumber
\end{align*}

\noindent with $\lambda(t) = [\lambda_x(t), \lambda_y(t), \lambda_{\theta}(t), \lambda_v(t), \lambda_a(t)]^T$. The Euler-Lagrange equations (\ref{ch4:eq:euler_lagrange}) for the costates are given in Section \ref{ch4:subsec:TPBVP}. As there is no constraint on the final position of the vehicle in our problem, the transversality condition in equation (\ref{ch4:eq:transversality_conditions}) holds.

\subsection{Optimal control and Lagrange multipliers}

\noindent The Euler-Lagrange equations give a framework to determine the optimal control $u^*(t)$ and the Lagrange multipliers $\eta(t) \geq 0$ depending on whether the constraint $S(z(t)) \leq 0$ is binding.

\begin{lemma}
\noindent Under the hypothesis $\cos(\theta_t) - \sin(\theta_t) \neq 0$, the optimal control and the Lagrangian multipliers, respectively $u^*(t)$ and $\eta(t)$ for $t \geq 0$, are given by:
\begin{itemize}
    \item $j^*(t) = -\sign(\lambda_a(t)) \min \biggl(j_{max}, \biggl| \frac{\lambda_a(t)}{2\mathbf{w}_j} \biggl| \biggl)$,
    \item $\omega^*(t) =\\
    \begin{cases}
        -\sign(\lambda_{\theta}(t)) \min \biggl(\omega_{max}, \biggl| \frac{\lambda_{\theta}(t)}{2\mathbf{w}_{\omega}} \biggl| \biggl) \quad \text{if } S(z(t)) < 0 \\ 
        - \sign \bigg( \frac{a_t (\cos(\theta_t) + \sin(\theta_t))}{v_t( \cos(\theta_t) - \sin(\theta_t))} \bigg) \min \bigg(\omega_{max}, \Bigg| \frac{a_t (\cos(\theta_t) + \sin(\theta_t))}{v_t( \cos(\theta_t) - \sin(\theta_t))} \Bigg| \bigg) \quad \text{if } S(z(t)) = 0
    \end{cases}$,
    \item $\eta(t) =
    \begin{cases} 
    \frac{2 \mathbf{w}_{\omega} \omega_t^*}{v_t( \cos(\theta_t) - \sin(\theta_t))} - \frac{\lambda_{\theta}(t)}{v_t(\cos(\theta_t) - \sin(\theta_t))} \quad \text{if } S(z(t)) = 0 \\ 
    0 \quad \text{otherwise} \\ 
    \end{cases}$.
\end{itemize}
\label{ch4:lemma:cases_disjunction}
\end{lemma}

\begin{proof}{Lemma \ref{ch4:lemma:cases_disjunction}}

\noindent Let $t \in [0, t_f]$ be the time.

\subsection*{Case 1: No constraint activation}

\noindent We have $S(z_t) < 0$ so $\eta(t) = 0$. We determine the optimal control $u^*(t)$ such as:

\begin{align*}
    u^*(t) = \argmin_{u(t) \in U}(H(z(t), u(t), \lambda(t), \eta(t))).
\end{align*}

\noindent Therefore, we obtain:

\begin{align*}
    \frac{\partial H(z(t), u^*(t), \lambda(t), \eta(t))}{\partial u(t)} = 0 &\Longleftrightarrow
    \begin{cases}
    \frac{\partial H(z(t), u^*(t), \lambda(t), \eta(t))}{\partial j_t} = 2 \mathbf{w}_j j_t + \lambda_a(t) = 0 \\
    \frac{\partial H(z(t), u^*(t), \lambda(t), \eta(t))}{\partial \omega_t} = 2 \mathbf{w}_{\omega} \omega_t + \lambda_{\theta}(t) = 0
    \end{cases}\\
    &\implies
    \begin{cases}
        j_t = -\frac{\lambda_a(t)}{2\mathbf{w}_j}\\
        \omega_t = -\frac{\lambda_{\theta}(t)}{2\mathbf{w}_{\omega}}
    \end{cases}.
\end{align*}

\noindent Finally, we include the control bounds (\ref{ch4:eq:control_constraints}) to determine the optimal feasible $u^*(t)$ such as:

\begin{align*}
    j^*_t &= -\sign(\lambda_a(t)) \min \biggl(j_{max}, \biggl| \frac{\lambda_a(t)}{2\mathbf{w}_j} \biggl| \biggl),
\end{align*}

and

\begin{align*}
    \omega^*_t &= -\sign(\lambda_{\theta}(t)) \min \biggl(\omega_{max}, \biggl| \frac{\lambda_{\theta}(t)}{2\mathbf{w}_{\omega}} \biggl| \biggl).
\end{align*}

\subsection*{Case 2: constraint activation $S(z(t)) = 0$}

\noindent We suppose $S(z(t)) = 0$. We want to determine the optimal control $ \omega^*_t$ such as $\frac{d^2 S(z(t))}{dt^2} = 0$. Therefore,

\begin{align*}
    \frac{d^2 S(z(t))}{dt^2} = 0 &\Longleftrightarrow a_t (\cos(\theta_t) + \sin(\theta_t)) + v_t \omega_t( \cos(\theta_t) - \sin(\theta_t)) = 0\\
    &\Longleftrightarrow \omega_t = -\frac{ a_t (\cos(\theta_t) + \sin(\theta_t))}{v_t( \cos(\theta_t) - \sin(\theta_t))}. \nonumber
\end{align*}

\noindent We have the following equations.

\begin{alignat*}{2}
    & &&\frac{\partial H(z(t), u(t), \lambda(t), \eta(t))}{\partial u(t)} = 0\\
    &\Longleftrightarrow &&
    \begin{cases}
    \frac{\partial H(z(t), u(t), \lambda(t), \eta(t))}{\partial j_t} = 2 \mathbf{w}_j j_t + \lambda_a(t) = 0 \\
    \frac{\partial H(z(t), u(t), \lambda(t), \eta(t))}{\partial \omega_t} = 2 \mathbf{w}_{\omega} \omega_t + \lambda_{\theta}(t) + v_t\eta(t) ( \cos(\theta_t) - \sin(\theta_t)) = 0
    \end{cases}\\
    &\implies &&\frac{\partial H(z(t), u^*(t), \lambda(t), \eta(t))}{\partial \omega^*_t} = 2 \mathbf{w}_{\omega} \omega^*_t + \lambda_{\theta}(t) + v_t\eta(t) ( \cos(\theta_t) - \sin(\theta_t)) = 0\\
    &\implies &&
    \begin{cases}
        j_t = -\frac{\lambda_a(t)}{2\mathbf{w}_j} \\
        \eta(t) = -  \frac{2 \mathbf{w}_{\omega} \omega_t^*}{v_t( \cos(\theta_t) - \sin(\theta_t))} - \frac{\lambda_{\theta}(t)}{v_t(\cos(\theta_t) - \sin(\theta_t))}
    \end{cases}.
\end{alignat*}

\noindent By including the control constraints (\ref{ch4:eq:control_constraints}), we obtain:

\begin{align}
    \begin{cases}
    j^*_t = -\sign(\lambda_a(t)) \min \biggl(j_{max}, \biggl| \frac{\lambda_a(t)}{2\mathbf{w}_j} \biggl| \biggl) \\
    \omega^*_t = - \sign \bigg( \frac{a_t (\cos(\theta_t) + \sin(\theta_t))}{v_t( \cos(\theta_t) - \sin(\theta_t))} \bigg) \min \bigg(\omega_{max}, \Bigg| \frac{a_t (\cos(\theta_t) + \sin(\theta_t))}{v_t( \cos(\theta_t) - \sin(\theta_t))} \Bigg| \bigg)
    \label{ch4:eq:optimal_omega_1}
    \end{cases}.
\end{align}

\noindent \textit{Remark}: For the considered case study, further analysis of the optimal control when constraints are binding shows that the control input cannot maintain the system at the constraint boundary. This simplifies the study of the Pontryagin's Maximum Principle when applied to the considered system.
\end{proof}

\begin{remark}
    We show in Section \ref{ch4:sec:driving_scenarios} that the range of admissible values for $(\theta_t)_{t \geq 0} \in \mathbb{R}$ are constrained by the scenario parameters such that for any $t \in [0, t_f]$ we have $\cos(\theta_t) - \sin(\theta_t) \neq 0$.
    \label{ch4:remark:theta_admissibles}
\end{remark}

\subsection{Two-point boundary value problem for reference trajectory planning generator}
\label{ch4:subsec:TPBVP}

\noindent To compute the derivative of the Adaptive Cruise Control (ACC) term (\ref{ch4:eq:acc}) in the system Hamiltonian, we approximate the $\sign(\cdot)$ function that appears in this term. From \citep{chatchanayuenyong2006neural}, we define an approximation of the $\sign(\cdot)$ function by:

\begin{align}
    \sign(x) = \tanh \biggl( \frac{x}{\phi} \biggl).
    \label{ch4:eq:sign_approximation}
\end{align}

\noindent With $\phi > 0$ a hyperparameter for the precision of approximation. The Euler-Lagrange equations (\ref{ch4:eq:euler_lagrange}) for the costates give the following equations:

\begin{align}
    \frac{d\lambda_x(t)}{dt} &= - \frac{\partial H(z(t), u(t), \lambda(t), \eta(t))}{\partial x_t} \nonumber\\
    &= -2 \mathbf{w}_{g_x} (x_t - x^{waypoint}_t) - \mathbf{w}_{p} (x^{tgt}_t - x_t) \exp\bigg(-\frac{(x^{tgt}_t - x_t)^2+(y^{tgt}_t - y_t)^2}{2}\bigg) \bigg( 1 \nonumber \\
    &+\erf \bigg( \frac{\tanh{(\frac{x^{tgt}_t-x_t}{\phi})} \sqrt{(x^{tgt}_t-x_t)^2 + (y^{tgt}_t-y_t)^2}}{\sqrt{2}} \bigg) \bigg) \nonumber \\
    &- \mathbf{w}_{p} \sqrt{\frac{2}{\pi}} \exp\big(-(x^{tgt}_t-x_t)^2-(y^{tgt}_t-y_t)^2\big) \Biggl( \sqrt{(x^{tgt}_t-x_t)^2 + (y^{tgt}_t-y_t)^2} \nonumber\\
    &\bigg(\tanh^2 \bigg(\frac{x_t-x^{tgt}_t}{\phi}\bigg)-1\bigg) + \tanh{\biggl(\frac{x^{tgt}_t-x_t}{\phi}\biggl)} \nonumber\\
    &\frac{x^{tgt}_t-x_t}{\sqrt{(x^{tgt}_t-x_t)^2 + (y^{tgt}_t-y_t)^2}} \Biggl), \nonumber \\
    \frac{d\lambda_y(t)}{dt} &= - \frac{\partial H(z(t), u(t), \lambda(t), \eta(t))}{\partial y_t} \nonumber\\
    &= -2 \mathbf{w}_{g_y} (y_t - y^{waypoint}_t) - \mathbf{w}_{p} (y^{tgt}_t - y_t) \exp\bigg(-\frac{(x^{tgt}_t - x_t)^2+(y^{tgt}_t - y_t)^2}{2}\bigg) \bigg( 1 \nonumber\\
    &+ \erf \ bigg( \frac{\tanh{ ( \frac{x^{tgt}_t-x_t}{\phi}) } \sqrt{(x^{tgt}_t-x_t)^2 + (y^{tgt}_t-y_t)^2}}{\sqrt{2}} \bigg) \bigg) \nonumber \\
    &- \mathbf{w}_{p} \sqrt{\frac{2}{\pi}} \exp\ big(-(x^{tgt}_t-x_t)^2-(y^{tgt}_t-y_t)^2\ big) \sign(x^{tgt}_t-x_t) \nonumber \\
    &\frac{y^{tgt}_t-y_t}{\sqrt{(x^{tgt}_t-x_t)^2 + (y^{tgt}_t-y_t)^2}}, \nonumber\\
    \frac{d\lambda_{\theta}(t)}{dt} &= - \frac{\partial H(z(t), u(t), \lambda(t), \eta(t))}{\partial \theta_t} \nonumber \\
    &= -2 \mathbf{w}_h (\theta_t - \theta^{waypoint}_t) + \lambda_x(t) v_t \sin(\theta_t) - \lambda_y(t) v_t \cos(\theta_t) \nonumber\\
    &+ \eta(t) \big( a_t (\cos(\theta_t) - \sin(\theta_t)) + v_t \omega_t( \cos(\theta_t) + \sin(\theta_t) \big), \nonumber\\
    \frac{d\lambda_v(t)}{dt} &= - \frac{\partial H(z(t), u(t), \lambda(t), \eta(t))}{\partial v_t} \nonumber\\
    &= 2 \AV{\mathbf{w}_a} a_t - \lambda_v(t) - \eta(t) (\cos(\theta_t) + \sin(\theta_t)) \nonumber\\
    \frac{d\lambda_a(t)}{dt} &= - \frac{\partial H(z(t), u(t), \lambda(t), \eta(t))}{\partial a_t} \nonumber\\
    &= 2 \AV{\mathbf{w}_a} a_t -\lambda_v(t)  - \eta(t) (\cos(\theta_t) + \sin(\theta_t)). \nonumber
\end{align}

\noindent To obtain those equations, we need to derive the term (\ref{ch4:eq:acc}) from the integrand of the objective function. In (\ref{ch4:eq:x_pff_1}), we derive with respect to $x_t$:

\begin{align}
    \frac{\partial P(x_t, y_t, x^{tgt}_t, y^{tgt}_t)}{\partial x_t} &= \frac{\partial}{\partial x_t} \Bigg( \exp\bigg(-\frac{(x^{tgt}_t - x_t)^2+(y^{tgt}_t - y_t)^2}{2}\bigg) \bigg( 1 \nonumber\\
    &+ \erf \bigg( \frac{\sign(x^{tgt}_t-x_t) \sqrt{(x^{tgt}_t-x_t)^2 + (y^{tgt}_t-y_t)^2}}{\sqrt{2}} \bigg) \bigg) \Bigg) \nonumber\\
    &= \frac{\partial \exp\bigg(-\frac{(x^{tgt}_t - x_t)^2+(y^{tgt}_t - y_t)^2}{2}\bigg)}{\partial x_t} \bigg( 1 \nonumber\\
    &+ \erf \bigg( \frac{\sign(x^{tgt}_t-x_t) \sqrt{(x^{tgt}_t-x_t)^2 + (y^{tgt}_t-y_t)^2}}{\sqrt{2}} \bigg) \bigg) \nonumber\\
    &+ \exp\bigg(-\frac{(x^{tgt}_t - x_t)^2+(y^{tgt}_t - y_t)^2}{2}\bigg) \nonumber \\
    &\frac{\partial \bigg( 1 + \erf \bigg( \frac{\sign(x^{tgt}_t-x_t) \sqrt{(x^{tgt}_t-x_t)^2 + (y^{tgt}_t-y_t)^2}}{\sqrt{2}} \bigg) \bigg)}{\partial x_t} \nonumber \\
    &= (x^{tgt}_t - x_t) \exp\bigg(-\frac{(x^{tgt}_t - x_t)^2+(y^{tgt}_t - y_t)^2}{2}\bigg) \bigg( 1 \label{ch4:eq:x_pff_1}\\
    &+ \erf \bigg( \frac{\sign(x^{tgt}_t-x_t) \sqrt{(x^{tgt}_t-x_t)^2 + (y^{tgt}_t-y_t)^2}}{\sqrt{2}} \bigg) \bigg) \nonumber\\
    &+ \exp\bigg(-\frac{(x^{tgt}_t - x_t)^2+(y^{tgt}_t - y_t)^2}{2}\bigg) \nonumber \\
    &\frac{1}{\sqrt{2}} \frac{\partial \biggl( \sign(x^{tgt}_t-x_t) \sqrt{(x^{tgt}_t-x_t)^2 + (y^{tgt}_t-y_t)^2} \biggl)}{\partial x_t} \nonumber\\
    &\frac{2}{\sqrt{\pi}} \exp\biggl(-\bigg(\frac{\sign(x^{tgt}_t-x_t) \sqrt{(x^{tgt}_t-x_t)^2 + (y^{tgt}_t-y_t)^2}}{\sqrt{2}} \biggl)^2\biggl) \nonumber
\end{align}

\noindent The last term of the sum in (\ref{ch4:eq:x_pff_1}) develops as:

\begin{align}
    &\exp\bigg(-\frac{(x^{tgt}_t - x_t)^2+(y^{tgt}_t - y_t)^2}{2}\bigg) \sqrt{\frac{2}{\pi}} \frac{\partial \biggl( \sign(x^{tgt}_t-x_t) \sqrt{(x^{tgt}_t-x_t)^2 + (y^{tgt}_t-y_t)^2} \biggl) }{\partial x_t} \nonumber\\
    &\exp\bigg(-\frac{(x^{tgt}_t-x_t)^2 + (y^{tgt}_t-y_t)^2}{2}\bigg) \nonumber
\end{align}

\begin{align}
    &= \sqrt{\frac{2}{\pi}} \exp\big(-((x^{tgt}_t-x_t)^2+(y^{tgt}_t-y_t)^2)\big) \Biggl( \frac{\partial \biggl( \sign(x^{tgt}_t-x_t) \biggl) }{\partial x_t} \nonumber\\
    &\sqrt{(x^{tgt}_t-x_t)^2 + (y^{tgt}_t-y_t)^2} \nonumber\\
    &+ \sign(x^{tgt}_t-x_t)\frac{\partial \biggl( \sqrt{(x^{tgt}_t-x_t)^2 + (y^{tgt}_t-y_t)^2} \biggl) }{\partial x_t}\Biggl) \nonumber \\
    &= \sqrt{\frac{2}{\pi}} \exp\big(-(x^{tgt}_t-x_t)^2-(y^{tgt}_t-y_t)^2\big) \Biggl( \frac{\partial \biggl( \sign(x^{tgt}_t-x_t) \biggl) }{\partial x_t}\sqrt{(x^{tgt}_t-x_t)^2 + (y^{tgt}_t-y_t)^2} \nonumber\\
   &+ \sign(x^{tgt}_t-x_t) \frac{x^{tgt}_t-x_t}{\sqrt{(x^{tgt}_t-x_t)^2 + (y^{tgt}_t-y_t)^2}} \Biggl)  \label{ch4:eq:x_pff_2}
\end{align}

\noindent With the approximation of the $\sign(\cdot)$ function in (\ref{ch4:eq:sign_approximation}), we have:

\begin{align*}
    \frac{\partial \biggl( \sign(x^{tgt}_t-x_t) \biggl) }{\partial x_t} &= \frac{\partial}{\partial x_t} \tanh{ \bigg( \frac{x^{tgt}_t-x_t}{\phi} \bigg) } = - \frac{\partial}{\partial x_t} \tanh{ \bigg( \frac{x_t-x^{tgt}_t}{\phi} \bigg) } \\
    &= - \bigg( 1 - \tanh^2 \bigg( \frac{x_t-x^{tgt}_t}{\phi} \bigg) \bigg) = \tanh^2 \bigg( \frac{x_t-x^{tgt}_t}{\phi} \bigg) - 1
\end{align*}

\noindent We also need to derive with respect to $y_t$, which appears in the equation (\ref{ch4:eq:x_pff_2}):

\begin{align}
    \frac{\partial P(x_t, y_t, x^{tgt}_t, y^{tgt}_t)}{\partial y_t} = &\frac{\partial}{\partial y_t} \Bigg( \exp\bigg(-\frac{(x^{tgt}_t - x_t)^2+(y^{tgt}_t - y_t)^2}{2}\bigg) \bigg( 1 \nonumber\\
    &+ \erf \bigg( \frac{\sign(x^{tgt}_t-x_t) \sqrt{(x^{tgt}_t-x_t)^2 + (y^{tgt}_t-y_t)^2}}{\sqrt{2}} \bigg) \bigg) \Bigg) \nonumber\\
    &= \frac{\partial \exp\bigg(-\frac{(x^{tgt}_t - x_t)^2+(y^{tgt}_t - y_t)^2}{2}\bigg)}{\partial y_t} \bigg( 1 \nonumber\\
    &+ \erf \bigg( \frac{\sign(x^{tgt}_t-x_t) \sqrt{(x^{tgt}_t-x_t)^2 + (y^{tgt}_t-y_t)^2}}{\sqrt{2}} \bigg) \bigg) \nonumber\\
\end{align}

\begin{align}
    &+ \exp\bigg(-\frac{(x^{tgt}_t - x_t)^2+(y^{tgt}_t - y_t)^2}{2}\bigg) \frac{\partial \bigg(1 + \erf \bigg( \frac{\sign(x^{tgt}_t-x_t) \sqrt{(x^{tgt}_t-x_t)^2 + (y^{tgt}_t-y_t)^2}}{\sqrt{2}} \bigg) \bigg)}{\partial y_t} \nonumber \\
    &= (y^{tgt}_t - y_t) \exp\bigg(-\frac{(x^{tgt}_t - x_t)^2+(y^{tgt}_t - y_t)^2}{2}\bigg) \bigg( 1 \label{ch4:eq:y_pff_2}\\
    &+ \erf \bigg( \frac{\sign(x^{tgt}_t-x_t) \sqrt{(x^{tgt}_t-x_t)^2 + (y^{tgt}_t-y_t)^2}}{\sqrt{2}} \bigg) \bigg) \nonumber\\
    &+ \exp\bigg(-\frac{(x^{tgt}_t - x_t)^2+(y^{tgt}_t - y_t)^2}{2}\bigg) \frac{\sign(x^{tgt}_t-x_t)}{\sqrt{2}} \frac{\partial \biggl( \sqrt{(x^{tgt}_t-x_t)^2 + (y^{tgt}_t-y_t)^2} \biggl) }{\partial y_t} \nonumber\\
    &\frac{2}{\sqrt{\pi}} \exp\biggl(\biggl(-\frac{\sign(x^{tgt}_t-x_t) \sqrt{(x^{tgt}_t-x_t)^2 + (y^{tgt}_t-y_t)^2}}{\sqrt{2}}\biggl)^2\biggl) \nonumber
\end{align}

\noindent The term in (\ref{ch4:eq:y_pff_2}) develops as:

\begin{align*}
    &\exp\bigg(-\frac{(x^{tgt}_t - x_t)^2+(y^{tgt}_t - y_t)^2}{2}\bigg) \sqrt{\frac{2}{\pi}} \sign(x^{tgt}_t-x_t) \frac{\partial \biggl( \sqrt{(x^{tgt}_t-x_t)^2 + (y^{tgt}_t-y_t)^2} \biggl) }{\partial y_t}\\
    &\exp\bigg(-\frac{(x^{tgt}_t-x_t)^2 + (y^{tgt}_t-y_t)^2}{2}\bigg)\\
    &= \sqrt{\frac{2}{\pi}} \exp\big(-((x^{tgt}_t-x_t)^2+(y^{tgt}_t-y_t)^2)\big) \sign(x^{tgt}_t-x_t) \frac{y^{tgt}_t-y_t}{\sqrt{(x^{tgt}_t-x_t)^2 + (y^{tgt}_t-y_t)^2}}\\
    &= \sqrt{\frac{2}{\pi}} \exp(-(x^{tgt}_t-x_t)^2-(y^{tgt}_t-y_t)^2) \sign(x^{tgt}_t-x_t) \frac{y^{tgt}_t-y_t}{\sqrt{(x^{tgt}_t-x_t)^2 + (y^{tgt}_t-y_t)^2}}
\end{align*}

\noindent Deriving with respect to $y_t$ does not require approximating the
$\sign(\cdot)$ function. The development of these equations proves the following Lemma \ref{ch4:lemma:costates_derive}.

\begin{lemma}
    The system of ordinary differential equations corresponding to the generation of the reference trajectory planning problem is given by:
    \begin{align*}
        & \frac{dx_t}{dt} &&= v_t \cos(\theta_t),\\
        & \frac{dy_t}{dt} &&= v_t \sin(\theta_t),\\
        &\frac{d\theta_t}{dt} &&= \omega^*_t,\\
        &\frac{dv_t}{dt} &&= a_t,\\
        &\frac{da_t}{dt} &&= j^*_t,\\
        &\frac{d\lambda_x(t)}{dt} &&= -2 \mathbf{w}_{g_x} (x_t - x^{waypoint}_t) - \mathbf{w}_p (x^{tgt}_t - x_t) \exp\bigg(-\frac{(x^{tgt}_t - x_t)^2+(y^{tgt}_t - y_t)^2}{2}\bigg) \bigg( 1\\
        & &&+\erf \bigg( \frac{\tanh{ ( \frac{x^{tgt}_t-x_t}{\phi}) } \sqrt{(x^{tgt}_t-x_t)^2 + (y^{tgt}_t-y_t)^2}}{\sqrt{2}} \bigg) \bigg) \nonumber\\
        & &&- \mathbf{w}_{p} \sqrt{\frac{2}{\pi}} \exp\big(-(x^{tgt}_t-x_t)^2-(y^{tgt}_t-y_t)^2\big) \Biggl( \sqrt{(x^{tgt}_t-x_t)^2 + (y^{tgt}_t-y_t)^2}\\
        & && \bigg( \tanh^2 \bigg( \frac{x_t-x^{tgt}_t}{\phi} \bigg) - 1 \bigg) + \tanh{\biggl(\frac{x^{tgt}_t-x_t}{\phi}\biggl)}\\
        & &&\frac{x^{tgt}_t-x_t}{\sqrt{(x^{tgt}_t-x_t)^2 + (y^{tgt}_t-y_t)^2}} \Biggl),\\
        &\frac{d\lambda_y(t)}{dt} &&= -2 \mathbf{w}_{g_y} (y_t - y^{waypoint}_t) - \mathbf{w}_{p}(y^{tgt}_t - y_t) \exp\bigg(-\frac{(x^{tgt}_t - x_t)^2+(y^{tgt}_t - y_t)^2}{2}\bigg) \bigg( 1\\
        & &&+ \erf \bigg( \frac{\tanh{ ( \frac{x^{tgt}_t-x_t}{\phi}) } \sqrt{(x^{tgt}_t-x_t)^2 + (y^{tgt}_t-y_t)^2}}{\sqrt{2}} \bigg) \bigg)\\
        & &&- \mathbf{w}_{p}\sqrt{\frac{2}{\pi}} \exp\big(-(x^{tgt}_t-x_t)^2-(y^{tgt}_t-y_t)^2\big) \sign(x^{tgt}_t-x_t)\\
        & &&\frac{y^{tgt}_t-y_t}{\sqrt{(x^{tgt}_t-x_t)^2 + (y^{tgt}_t-y_t)^2}}, \nonumber\\
        &\frac{d\lambda_{\theta}(t)}{dt} &&= -2 \mathbf{w}_h(\theta_t - \theta^{waypoint}_t) + \lambda_x(t) v_t \sin(\theta_t) - \lambda_y(t) v_t \cos(\theta_t) \nonumber\\
        & &&+ \eta(t) \big( a_t (\cos(\theta_t) - \sin(\theta_t)) + v_t \omega_t( \cos(\theta_t) + \sin(\theta_t) \big),\\
        &\frac{d\lambda_v(t)}{dt} &&= - 2 \mathbf{w}_v \biggl( v_t - v_r \biggl) - \lambda_x(t) \cos(\theta_t) - \lambda_y(t) \sin(\theta_t)\\
        & &&- \omega^*_t \eta(t) (\cos(\theta_t) - \sin(\theta_t)),\\
        &\frac{d\lambda_a(t)}{dt} &&= 2 \mathbf{w}_a a_t -\lambda_v(t)  - \eta(t) (\cos(\theta_t) + \sin(\theta_t)),\\
        &\lambda (t_f) &&= 0,
    \end{align*}
\noindent with $\phi > 0$ a smoothing parameter defined in the approximation of the sign function, as described in equation (\ref{ch4:eq:sign_approximation}).
\label{ch4:lemma:costates_derive}
\end{lemma}

\section{Numerical experiments}
\label{ch4:sec:numerical_experiments}

\noindent To assess the efficiency of our approach, we solve the optimal control problem on urban driving scenarios with values defined in Table \ref{ch4:tab:parameters}. In this section, we compared the results obtained with those derived by the direct method in \cite{valli2025continuous}.

\subsection{Urban driving scenarios}
\label{ch4:sec:driving_scenarios}

\noindent The urban driving scenarios are defined with the parameters given
in Table \ref{ch4:tab:parameters}:
\begin{table}[ht]
\centering
\begin{tabular}{|c|c|c|}
\hline
Parameter                      & Function & Value \\ \hline
$v_r$                     &  Reference linear speed     &   $12\ m.s^{-1}$ \\ \hline
$d_{min}$   &  Minimum distance between vehicles &   $5\ m$
\\ \hline
$v_{max}$   &    Maximum linear speed    &   $40\ m.s^{-1}$    \\ \hline
$\omega_{max}$  &         Maximum angular speed    &  $\frac{\pi}{6} \ s^{-1}$   \\ \hline
$a_{max}$  &         Maximum acceleration    &  $2 \ m.s^{-2}$   \\ \hline
$j_{max}$       &     Maximum jerk    &  $0.6 \ m.s^{-3}$    \\ \hline
\end{tabular}
\caption{Parameters' values for urban driving scenarios during the simulation.}
\label{ch4:tab:parameters}
\end{table}

\noindent Our numerical experiments rely on scenarios generated by the SCANeR Studio software \citep{that2011integrated}, an industrial software used for the simulation of Advanced Driver Assistance Systems (ADAS). We consider the numerical experiments setup proposed in \citep{valli2025continuous} with the weights in the objective function all equal to $1$. We set the satisfaction threshold to $\alpha = 0.95$. From the optimal control $\omega^*_t$ in (\ref{ch4:eq:optimal_omega_1}), we focus on the following quantity defined in equation (\ref{ch4:eq:omega_max})
\begin{align}
    |\omega^*_t| = \bigg|\frac{ a_t (\cos(\theta_t) + \sin(\theta_t))}{v_t( \cos(\theta_t) - \sin(\theta_t))}\bigg| < \omega_{max}.
    \label{ch4:eq:omega_max}
\end{align}

\noindent We suppose $ v_t > 0$, we have

\begin{align*}
    |\omega^*_t| = \bigg|\frac{ a_t (\cos(\theta_t) + \sin(\theta_t))}{v_t( \cos(\theta_t) - \sin(\theta_t))}\bigg| = \bigg|\frac{ a_t (1+\tan(\theta_t))}{v_t( 1 - \tan(\theta_t))}\bigg| < a_{max}\bigg|\frac{(1+\tan(\theta_t))}{v_t( 1 - \tan(\theta_t))}\bigg| < \omega_{max}.
\end{align*}

\noindent For values $\theta_t \in ]-\frac{\pi}{4}, \frac{\pi}{4}[$, we have $1+\tan(\theta_t) > 0$ and $1-\tan(\theta_t) > 0$, therefore we obtain

\begin{align*}
    \bigg|\frac{ a_t (1+\tan(\theta_t))}{v_t( 1 - \tan(\theta_t))}\bigg| &< a_{max}\bigg|\frac{(1+\tan(\theta_t))}{v_t( 1 - \tan(\theta_t))}\bigg| = \frac{ a_{max} (1+\tan(\theta_t))}{v_t( 1 - \tan(\theta_t))} < \omega_{max} \\
    &\implies \tan(\theta_t) < \frac{v_t\omega_{\max}-a_{\max}} {v_t\omega_{\max}+a_{\max}}
     \\
    &\implies \theta_t < \arctan \bigg( \frac{v_t\omega_{\max}-a_{\max}} {v_t\omega_{\max}+a_{\max}} \bigg).
\end{align*}

\noindent Therefore, the upper bound for the heading angle $\theta_t$ is

\begin{align*}
    \theta_t < \arctan \bigg( \frac{v_t\omega_{\max}-a_{\max}} {v_t\omega_{\max}+a_{\max}} \bigg) \leq \arctan \bigg( {\frac{v_{max}\omega_{\max}-a_{\max}} {v_{max}\omega_{\max}+a_{\max}}} \bigg) \approx 0.68 \text{ rad}.
\end{align*}

\noindent Under the hypothesis of $\theta_t \in ]-\frac{\pi}{4}, \frac{\pi}{4}[$, the constraint of maximum angular speed $\omega_{max}$ induces a tighter constraint for the angle $\theta_t$. Therefore, the numerical experiments conducted guarantee that $\cos(\theta_t) - \sin(\theta_t) \neq 0$. As the initial heading angle of the ego vehicle is $\theta_0=0$, the scenario constraints enforce the values of $\theta_t$ in the interval $ \bigg[ -\arctan \bigg( {\frac{v_{max}\omega_{\max}-a_{\max}} {v_{max}\omega_{\max}+a_{\max}}} \bigg),\arctan \bigg( {\frac{v_{max}\omega_{\max}-a_{\max}} {v_{max}\omega_{\max}+a_{\max}}} \bigg) \bigg]$, which is a subset of the interval $]-\frac{\pi}{4}, \frac{\pi}{4}[$.

\subsection{Comparison of Pontryagin's Maximum Principle solution with GEKKO solver}

\noindent We compare both the solutions obtained by Pontryagin's Maximum Principle and the optimization problem solved by a classical optimization solver. For our experiments, we have chosen the GEKKO Optimization Suite \citep{beal2018gekko}, as mentioned in Section \ref{ch4:sec:contribution}.

\subsubsection{Experiment of a risky scenario}
\label{ch4:sec:first_experiment}

\noindent We consider a time horizon $t_f=4 s$ and a time step $\Delta t = 0.04s$ for both the ODE solver for Pontryagin's Maximum Principle approach and the GEKKO solver. The CPU time is of the same order of magnitude for both solvers, including the reverse integration from final states obtained by the GEKKO solver as described at the end of Section \ref{ch4:sec:contribution}. This approach gives the computation time to find the best initial values using the shooting method, which can be expensive when no information about the initial costates $\lambda(0)$ is known. In this setting, we consider a risky scenario and solve the optimal control problem using both methods. The first method is the direct method, described in the paper \citep{valli2025continuous}, which discretizes the problem to obtain a nonlinear optimization problem. The second method is the method described in this chapter using Pontryagin's Maximum Principle. We compute objective values obtained from both solutions using Simpson's rule to approximate the integral cost function.

We obtain that the value of the objective function with the optimal control determined using the direct method is greater than the value of the objective function determined using the indirect method. If we distinguish all terms in the integrand of the objective function, we can identify the terms responsible for the difference between the two solutions. 

We observe some noise for values around 0 in Pontryagin's Maximum Principle solution, but the terms depending on the positions, the linear speed and the linear acceleration are small as the jerk values are closer to 0. We observe that the quadratic term for linear speed has a lower value for Pontryagin's Maximum Principle rather than for the nonlinear optimization problem solved using GEKKO Optimization Suite. This indicates that the linear speed is closer to the recommended speed $v_r$, and that the positions $x_t$ are closer to the waypoints with the optimal control obtained using Pontryagin's Maximum Principle than the optimal control obtained using GEKKO Optimization's Suite.

We note that Pontryagin's Maximum Principle solution minimizes the objective function more effectively, while GEKKO's solution is more conservative, as the ego vehicle remains farther from the target vehicle. Both solvers work well and produce similar vehicle trajectories, but the resulting controls differ. The solver used by the GEKKO optimization package presents an approximated bang-bang control $\{-j_{max}, j_{max}\}$ while Pontryagin's Maximum Principle control is smoother, as visualized on curves 1 and 2 presented in Figure \ref{ch4:fig:controls_T_4}. It better reflects the behavior expected from a driver who seeks to protect passengers from excessive acceleration and deceleration. The angular velocity is equal to 0 for each solution, which corresponds to curves 3 and 4 of Figure \ref{ch4:fig:controls_T_4} as we consider a scenario with the vehicles in a straight line, so they should not deviate from it. The stability along the center line required in this scenario is achieved in both solutions.

We compare the energies of each optimal control obtained $(u^{GEKKO}(t))_{t \in [0, t_f]}$ and $(u^{Pontryagin}$ $(t))_{t \in [0, t_f]}$ to illustrate the gap between the solutions. We use Simpson's rule again to integrate the controls over the L2-norm, and we obtain that the energy consumption associated with the optimal control obtained using Pontryagin's Maximum Principle is low compared to the energy consumption of the optimal control obtained by the direct method. The bang-bang approximation induces more variation to the control than the smooth control obtained using Pontryagin's Maximum Principle.

\begin{figure}[H]
    \centering
    \scalebox{.8}{\includegraphics{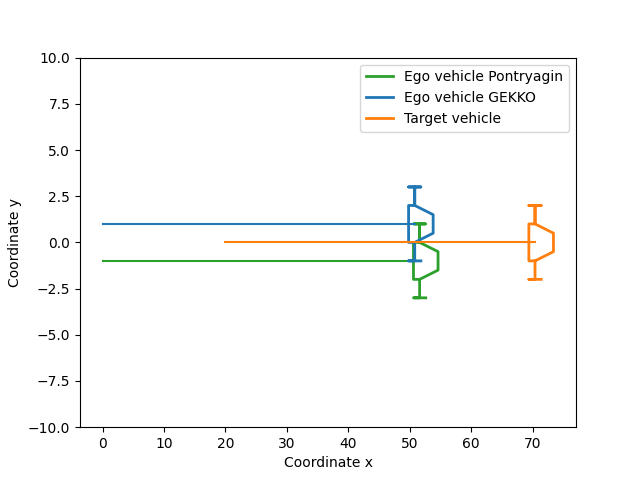}}
    \caption{Trajectories on interval $[0, t_f]$ with $t_f=4s$. Positions of both ego vehicles have been shifted on the $y$-axis for clarity of the visualization.}
    \label{ch4:fig:trajectory_T_4}
\end{figure}

\begin{figure}[htp]
    \centering
    \scalebox{.9}{\includegraphics{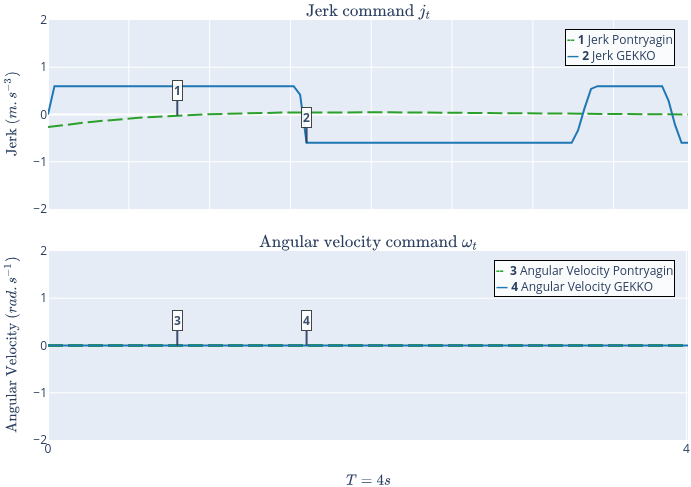}}
    \caption{Optimal controls obtained with both methods}
    \label{ch4:fig:controls_T_4}
\end{figure}

\begin{figure}[htp]
    \centering
    \includegraphics[scale=0.4]{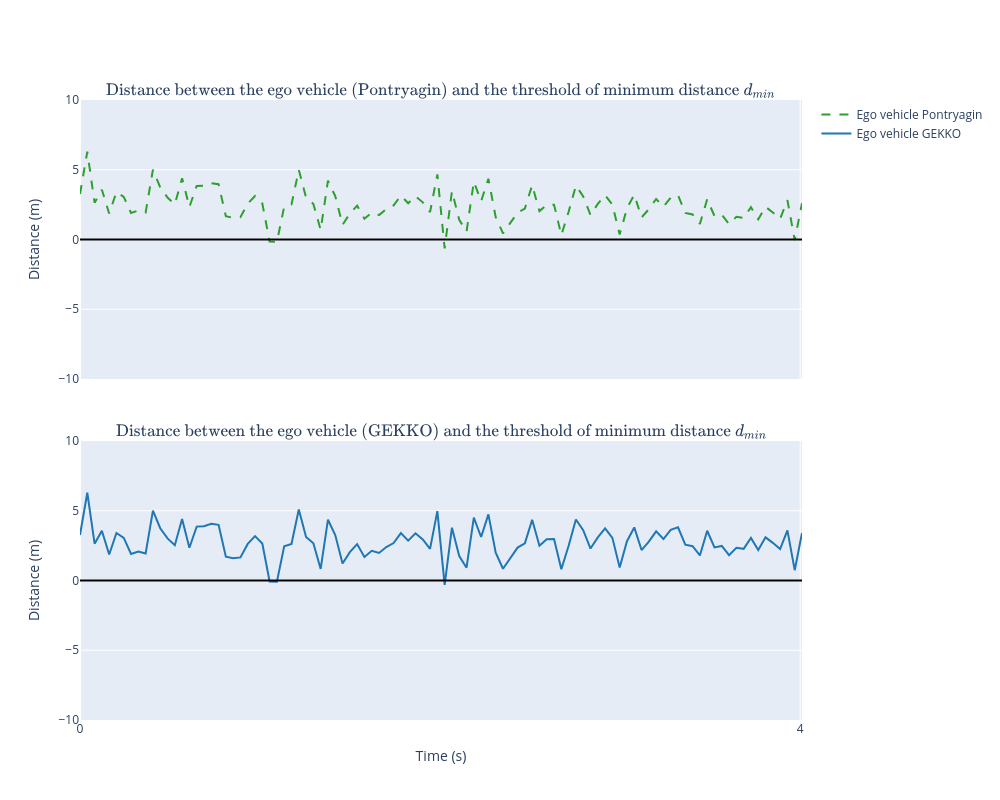}
    \caption{Relative distance between vehicles with respect to the minimum distance $d_{min}$. Negative values indicate that the distance between vehicles is less than $d_{min}$, corresponding to a violation of the constraint.}
    \label{ch4:fig:violated_constraints_T_4}
\end{figure}

The following figures show the solutions obtained by each solver. Figure \ref{ch4:fig:trajectory_T_4} presents the trajectories at final time $t_f=4s$, Figure \ref{ch4:fig:controls_T_4} plots the corresponding optimal controls obtained from GEKKO Optimization Suite and using Pontryagin's Maximum Principle. Finally, Figure \ref{ch4:fig:violated_constraints_T_4} shows the distance between the vehicles, representing the constraint violations.

\subsubsection{Out-of-sample analysis}

\begin{figure}[htp]
    \centering
    \scalebox{.45}{\includegraphics{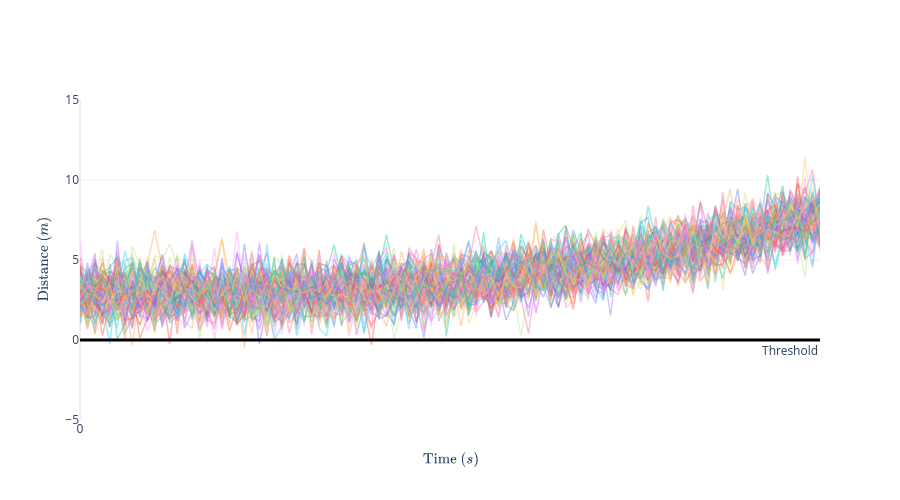}}
    \caption{Relative distance between vehicles with respect to the minimum distance $d_{min}$ for 100 realizations}
    \label{ch4:fig:violated_constraints_oof_T_4}
\end{figure}

\begin{figure}[htp]
    \centering
    \scalebox{.7}{\includegraphics{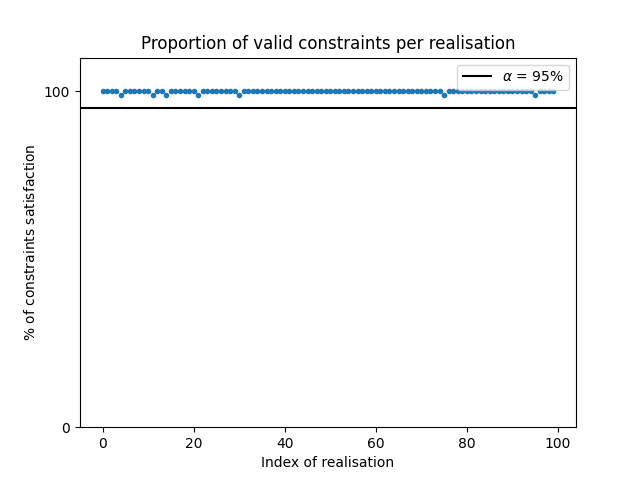}}
    \caption{Proportion of constraints violations per realization}
    \label{ch4:fig:threshold_95}
\end{figure}

\noindent To assess the performance of the method presented in this chapter, we perform an out-of-sample analysis. Considering the optimal control $(u^{Pontryagin}(t))_{t \in [0, t_f]}$, we apply it to different realizations of the urban driving scenario studied in the previous Subsection \ref{ch4:sec:first_experiment}. We draw 100 realizations, corresponding to 100 scenarios on which the target vehicle positions $(x^{tgt}(t), y^{tgt}(t))$ are sampled from the same Gaussian distributions $\mathcal{N}(\mu_{x_t}, \sigma_{x_t}^2)$ and $\mathcal{N}(\mu_{y_t}, \sigma_{y_t}^2)$ respectively. The results are presented in Figure \ref{ch4:fig:violated_constraints_oof_T_4}.
\\
\noindent We observe that a few violations occur per scenario, and most scenarios have none. Figure \ref{ch4:fig:threshold_95} presents, for each scenario, the proportion of violated constraints and compares it with the threshold $\alpha = 0.95$ defined in the chance constraint. Our approach achieves the required level of constraint satisfaction defined in the problem formulation.

\section{Conclusion}
\label{ch4:sec:conclusion}

\noindent This chapter proposes a continuous-time framework for optimal control problems under uncertainty. The optimal solution of the problem is fully characterized by the initial values of the costates in the ODE system obtained by Pontryagin's Maximum Principle. The chance-constrained approach captures the stochastic component in the problem's constraints. Since finding the unknown initial costates can be cumbersome using the shooting method, we optimize these values using the Leven\-berg-Marquardt algorithm, starting from an initial guess obtained by a direct method. We show that this method yields a smoother optimal control for the reference trajectory planning of autonomous vehicles in urban driving scenarios. It preserves the continuous-time formulation of the problem within the system of ordinary differential equations, whereas direct methods require discretization before solving. As discussed in Section \ref{ch4:sec:numerical_experiments}, the result obtained by the direct method finds the optimal control as a bang-bang control, with values strictly taken between the maximum and the minimum admissible values, while our method finds an optimal control ensuring smoothness and efficiency of the driving, respecting the admissible threshold of constraint violations defined in the problem. We also present how to handle the second-order conic programming constraint reformulation to the chance constraint with Pontryagin's Maximum Principle.

Further research could extend the method to joint probabilistic constraints, as discussed in \citep{valli2025continuous}, and investigate other applications to assess the method's efficiency in controlling other types of systems, such as aircraft and submarines, which involve more physical constraints due to the complexity of modeling their environments. As discussed in the introduction, Section \ref{ch4:sec:introduction}, the chance-constrained approach proposed in this paper would adapt to other sources of uncertainty in trajectory planning for autonomous vehicles, such as obstacle avoidance \citep{zhang2022personalized} or localization drift in GPS coordinates of the vehicle \citep{kumar2023survey}.

\vspace{.5cm}

\noindent The next Chapter \ref{chap5} presents a review of chance-constrained optimization and distributionally robust optimization, and introduces the joint chance-constrained counterpart of the optimal control problem of reference trajectory planning for autonomous vehicles addressed in Chapter \ref{chap3} and Chapter \ref{chap4}. It also introduces copula functions and how to incorporate them in the optimal control problem to capture the dependence structure between random variables.

\chapter{Literature review on chance constraints and distributionally robust optimization with an introduction to copulas for joint chance-constrained optimal control}
\label{chap5}

\noindent In this chapter, we provide a detailed overview of chance-constraints optimization and distributionally robust optimization, extending the approaches from Chapters \ref{chap3} and \ref{chap4}. We introduce copula functions that model the dependence structure between random variables. We incorporate copulas into the deterministic-equivalent reformulation of a joint chance-constrained optimal control problem. Copulas introduce a dependency parameter in the reformulation. We apply this approach in the optimal control problem of reference trajectory planning for autonomous vehicles, which is reformulated from the original problem given in Section \ref{ch3:section:problem_formulation} of this manuscript. In this chapter, the stochastic model differs from Chapter \ref{chap3}, Section \ref{ch3:subsection:stochastic_model}, as we consider joint chance constraints and copulas.

\section{Introduction}
\label{ch5:sec:intro}

\noindent Optimal control problems (OCPs) under integral cost functions, also known as path integral optimal control, are significantly studied in control theory \cite{bryson1975applied}, which provides a rigorous mathematical foundation for defining the optimal control of a dynamical system that minimizes an objective function under integral cost. It has applications in the real-time control of Unmanned Aerial Vehicles (UAVs) \cite{minavrik2024model}, robotics \cite{alvarez2025real}, stochastic control, autonomous navigation \cite{kazim2024recent}, and various other fields; see \cite{valli2025continuous} and references therein. When dealing with real-world problems, it is crucial to account for system uncertainty. Chance-constrained optimal control allows for deterministic reformulations of a probabilistic approach to the optimal control problem \cite{nakka2022trajectory}. In this chapter, we propose a joint chance-constrained optimal control model to ensure robustness of the optimal command. The chance-constrained approach guarantees that a certain level of performance can be expected from a model. Thanks to results from \cite{prekopa2013stochastic}, we derive a deterministic equivalent of the chance-constrained optimal control problem as a second-order conic-constrained optimal control problem. We apply our approach to reference trajectory planning for autonomous vehicles, a topic widely studied in control engineering, \cite{kim2025vehicle} \cite{zhang2025carplanner}. We define an admissible threshold $\alpha \in [0,1]$ of satisfying the constraints subject to a random parameter in the optimal solution. We have a two-sided chance-constrained optimal control problem \cite{wu2025two}. To obtain deterministic reformulations of the joint chance constraints, we introduce artificial variables that capture each constraint's contribution to the system's stochastic behavior. We derive optimal values of those constraints.

One important contribution of this work is the introduction of copulas in the modeling. They have been introduced by Sklar in \cite{sklar1959fonctions}. Copulas are functions that join or couple multivariate distribution functions to their one-dimensional marginal distribution functions \cite{nelsen2006introduction}. They have been widely studied in statistics as a measure of dependence between random variables. Several families of copulas, with different properties, have been constructed for statistical modeling. They have applications across a wide range of research domains, with recent scientific literature using copulas to model predictions in health research \cite{risca2025archimedean}, power systems \cite{hu2025spatiotemporal}, and weather forecasting \cite{huang2025suitable}. Recent advances in copula theory give results on the convergence of Archimedean copulas \cite{kasper2024convergence}, the construction of statistical estimators \cite{kojadinovic2024class, purkayastha2024fastmi}, and the construction of models based on copulas, with literature on vine copulas \cite{czado2022vine}, high-dimensional copulas \cite{blier2024new}, and factor models \cite{fan2024high}. Copulas for chance-constrained programming (CCP) were first introduced in \cite{henrion2011convexity} for studying convexity of chance constraints with random right-hand side and extended in \cite{houda2014use} to deal with the dependence structure between chance constraints and benefit from a deterministic equivalent definition of the chance-constrained programming problem as a second-order conic programming (SOCP) problem. Copula-based chance-constrained programming finds applications in combinatorial optimization \cite{hosseini2020joint}, mixed integer and bilevel optimization \cite{johnn2025data}, network flow problems \cite{khezri2023joint}, and quantum optimization \cite{madani2025chance}.

\vspace{.5cm}

\noindent This Section \ref{ch5:sec:intro} introduces joint chance-constrained optimal control problems with copulas and provides scientific references for this type of problem. In Section \ref{ch5:sec:chance-constrained_programming}, a review of the early work in chance-constrained optimization is provided, and it traces the progress made in the field to the present day. A discussion of current challenges and future research directions is presented, ranging from theoretical advances to practical applications. The same outline is followed for distributionally robust optimization in Section \ref{ch5:sec:DRO}. The joint chance-constrained optimal control problem with copulas for reference trajectory planning of autonomous vehicles is defined in Section \ref{ch5:sec:joint-chance-constraints}. An introduction to copula theory, with an overview of chance constraints and their application to the optimal control problem, is described in Section \ref{ch5:sec:copulas}. Section \ref{ch5:sec:conclusion} concludes on the topics covered in this chapter in the light of the research conducted in the manuscript and presents perspectives for further research.

\section{Chance-constrained optimization}
\label{ch5:sec:chance-constrained_programming}

\noindent Chance-constrained optimization has been motivated by the need to model uncertainty in decision-making processes. The first formulation of a model with probabilistic constraints, corresponding to individual chance constraints before the term was coined, was given in \cite{charnes1958cost}, which applied it to a scheduling problem in heating oil production, categorized as a management problem. The first paper mentioning the term "chance constraint" was written by Charnes and Cooper in \cite{charnes1959chance}, where they introduced chance constraints for linear programming. The main idea is to allow constraints to be probabilistically satisfied with respect to a predefined threshold, rather than requiring them to be satisfied strictly. Then, the papers \cite{kataoka1963stochastic} and \cite{van1963minimum} proposed a deterministic reformulation of the individual chance constraints problem as a second-order conic programming problem. In his paper, Kataoka \cite{kataoka1963stochastic} applies the technique to a transportation problem on a single row normal constraint problem and Van de Panne and Popp in \cite{van1963minimum} present an application to an optimization problem for cattle feed with random inputs being the proteins contained in ingredients, with the goal to minimize the cost of the feed and ensure to meet the minimal nutritional requirements. Contributions to joint chance constraints have been made by Miller and Wagner in \cite{miller1965chance}, with convex reformulations of linear joint chance constraints with independent random variables on the right-hand side, thanks to logarithmic transformations and linearization algorithms using the Dantzig-Wolfe decomposition method \cite{dantzig1955linear} or KKT conditions. The case of joint chance constraints with dependent random variables on the right-hand side has been treated by Jagannathan in \cite{jagannathan1974chance}. The author also introduces an independent random coefficient matrix with a common row variance. Results on deterministic second-order conic programming reformulations of joint chance constraints were proposed in \cite{cheng2012second}. Several results on convexity properties for chance constraints have to be attributed to Prekopa and al. \cite{prekopa1970probabilistic, prekopa1971logarithmic, prekopa1972class, prekopa1973contributions, prekopa1974programming}. Foundational studies on the stability of chance-constrained optimization problems with empirical estimates have been conducted by Ka{\v{n}}kov{\'a}. The first paper establishing consistency for chance-constrained optimization is \cite{kankova1989estimates}, which builds on her previous work in \cite{kavnkova1978approximative}. A following paper studies convergence rates \cite{kavnkova1990convergence}, and further research focuses on stability analysis for individual probabilistic constraints \cite{kavnkova1997stability}. Generalizations to other stochastic programming problems are given in \cite{kavnkova2017stability}. Chance-constrained optimization has rapidly caught the attention of practitioners for applications in various fields of research, such as supply chain management \cite{prekopa1978reliability, lejeune2007efficient}, finance \cite{naslund1962model}, optimal control \cite{charnes1966chance, henrion2001optimal}, chemistry \cite{henrion2001optimal, henrion2003optimization}, or water management \cite{andrieu2010model, van2010probabilistic}. It has also been developed with other optimization techniques, such as pure integer programming \cite{luedtke2010integerA, luedtke2010integerB} and mixed-integer chance-constrained optimization \cite{arnold2013mixed} or distributionally robust chance-constrained optimization \cite{erdougan2006ambiguous, calafiore2006distributionally}. 

The formulation of a standard stochastic programming problem is given as follows \cite{prekopa2013stochastic, shapiro2021lectures}. Let $(\Omega, \mathcal{F}, \mathbb{P})$ be a complete probability space. We define $d \in \mathbb{N}$ and $\xi: \Omega \to \mathbb{R}^d$ a random vector. Let $n \in \mathbb{N}$ and $\mathcal{X} \subseteq \mathbb{R}^n$ be the feasible set of decisions, we denote $x \in \mathcal{X}$ the optimization variable. The general formulation of a standard stochastic programming problem with $r \in \mathbb{N}$ constraints is given by equation (\ref{ch5:eq:general_stochastic_programming}).

\begin{align}
    &\min_{x \in \mathcal{X}} &&h(x, \xi) \label{ch5:eq:general_stochastic_programming}\\
    &s.t. \quad &&g_1(x, \xi) \geq 0, g_2(x, \xi) \geq 0, \ldots, g_r(x, \xi) \geq 0 \nonumber
\end{align}

\noindent To write a deterministic optimization problem with chance constraints, we need to relax the assumption that the objective function contains a random parameter, so we rewrite $h(x)$ instead of $h(x, \xi)$. Let $\alpha \in [0, 1]$ be the threshold of satisfaction of the constraints. Let $\mathcal{P}(\Omega)$ be the entire set of all Borel probability distributions on $\Omega$. For a given probability distribution $\mathbb{P} \in \mathcal{P}(\Omega)$, the general formulation of an individual chance-constrained optimization problem is given by equation (\ref{ch5:eq:individual_chance_constraint_programming}).

\begin{align}
    &\min_{x \in \mathcal{X}} &&h(x) \label{ch5:eq:individual_chance_constraint_programming}\\
    &s.t. \quad &&\mathbb{P}(g_i(x, \xi) \geq 0) \geq \alpha \quad i = 1, \ldots, r \nonumber
\end{align}

\noindent Depending on model construction, we may prefer to impose probabilistic constraints individually, as above in equation (\ref{ch5:eq:individual_chance_constraint_programming}), or a more general formulation to consider the probability of satisfying all constraints jointly, as in equation (\ref{ch5:eq:joint_chance_constraint_programming}).

\begin{align}
    &\min_{x \in \mathcal{X}} &&h(x) \label{ch5:eq:joint_chance_constraint_programming}\\
    &s.t. \quad &&\mathbb{P}(g_1(x, \xi) \geq 0, g_2(x, \xi) \geq 0, \ldots, g_r(x, \xi) \geq 0) \geq \alpha \nonumber
\end{align}

\noindent The general formulation of a chance-constrained optimization problem encapsulates special underlying problems, allowing for different problem formulations, for example the model can be separable, which corresponds to the constraints having a random right-hand side case only, i.e. $\forall i \in \llbracket 1, r \rrbracket \quad g_i(x,\xi) = g_i(x) - \xi$ or the bilinear model, where the constraints are defined by an affine function of a random constraint matrix $M$ and a constant vector $b$, i.e. $Mx \geq b$.

To obtain reformulations of a chance constraint, it is necessary to have strong assumptions on the convexity of the constraints and the distributions of the random variables. Otherwise, there are no tractable reformulations, as is often the case with nonlinear chance constraints, and researchers have developed approximation techniques to address these problems. Scenario approximations \cite{calafiore2005uncertain, campi2008exact, nemirovski2006scenario}, Bernstein approximations \cite{nemirovski2007convex}, or sample average approximations \cite{ahmed2002sample, kleywegt2002sample, linderoth2006empirical, cheng2019partial}, recently extended in \cite{wang2025proximal, zhou20250, wang2025proximal}, have been developed as computational techniques to solve chance-constrained optimization problems. Scenario approximations use Monte Carlo sampling to generate scenarios and evaluate the chance-constraint optimization problem on those scenarios using standard optimization techniques as deterministic problems. Bernstein approximations use Bernstein polynomials to approximate probability distributions. Sample average approximations draw a finite number of samples from the random variables and solve the deterministic optimization problem on those samples. Then, the precision depends on the number of samples evaluated. Other approximations of chance-constrained optimization problems include deterministic approximations with bounds, thereby solving a surrogate problem that provides guarantees on the optimal value of the chance-constrained problem. Original contributions were developed with classical inequalities \cite{hoeffding1963probability, szantai1986evaluation, pinter1989deterministic, birge1997introduction}, with more recent studies in \cite{liu2016stochastic, peng2022bounds}. Further research leverages other techniques, such as linear programming \cite{geletu2017inner}, Lagrangian duality \cite{ahmed2017nonanticipative}, quantile cuts \cite{xie2018quantile}, or partial sample average approximations \cite{karimi2021framework}. Recent research provides new inequalities for a lot-sizing problem with chance constraints \cite{zhang2023new}.

The recent literature presents novel techniques to solve chance-constrained optimization problems, such as regularization and Bender's decomposition \cite{adam2020solving}, scenario grouping and decomposition algorithms \cite{deng2021scenario}, and bicriteria approximations for chance-constrained covering problems, i.e., problems of set covering under uncertainty captured with chance constraints \cite{xie2020bicriteria}. The PhD thesis in \cite{nguyentel04214042} tackles reformulations for chance-constrained games (CCGs) and distributionally robust chance-constrained Markov decision processes (DRCCMDPs). Rahimian and Pagnoncelli in \cite{rahimian2023data} study contextual chance-constrained programs, i.e., optimization problems with conditional probabilistic constraints, and derive a lower bound for the optimal value in a data-driven fashion. van Ackooij and al. in \cite{van2024inner} provide regularizations of nonsmooth conic chance-constrained optimization problems and lay the groundwork for the use of gradient-based optimization techniques for solving those problems, by providing convergence and well-posedness guarantees. Roland and al. in \cite{roland2025adaptive} propose an adaptive partitioning method to solve chance-constrained problems with finite support. De Oliveira \cite{de2025derivative} proposes two derivative-free optimization methods to solve chance-constrained problems with right-hand side uncertainty. In their working paper, Cattaruzza and al. in \cite{cattaruzzahal05457829} derive new bounds for a branch-and-cut approach for solving mixed-integer linear chance-constrained problems with finite support of the random vector. Chance-constrained optimal control problems have also drawn the attention of researchers, with a recent work \cite{geiersbach2025optimality} providing optimality conditions for PDE-constrained optimization with chance constraints and the article \cite{henrion2025optimal}, which derives bounds for the convergence of the optimal control of PDEs under joint chance constraints. Another direction of research presents applications on the control of aircraft \cite{cerezo2026chance}, optimization of energy systems \cite{mohebi2025chance, najafi2025chance, chen2026sequential, cruz2026bridging, wen2026forecast}, supply chain planning \cite{laouini2026decision, ghorbani2026risk}, portfolio optimization \cite{fang2025algorithmic, liu2026international, chen2026chance}, gas transport \cite{heitsch2025probabilistic, bernhard2025gradient}, transportations and logistics \cite{chen2025probability, sun2025maritime, lei2026cost}, risk management \cite{tong2022optimization, zhang2023modeling, yilmaz2025hybrid}.

\section{Distributionally robust optimization with chance constraints}
\label{ch5:sec:DRO}

\noindent Distributionally robust optimization (DRO) is a decision-making framework for solving optimization problems under uncertainty in the worst-case setting. It is at the intersection of stochastic programming and robust optimization. The first paper introducing the approach was written by Scarf \cite{scarf1958minmax} as a minimax solution of a newsvendor problem. Then, it was extended to linear programming by Jagannathan in \cite{jagannathan1977minimax}. Theoretical guarantees on duality for minimax stochastic programs have been given in \cite{Dupačová1966}, on stability in \cite{dupavcova1987minimax}, and applications in \cite{dupavcova1994applications}. Structural properties of the unknown probability distributions are given in \cite{shapiro2002minimax}.

From \cite{kuhn2025distributionally}, we give the definition of a stochastic programming problem to determine the best solution in expectation, but for an unconstrained stochastic program, which is different from equation (\ref{ch5:eq:general_stochastic_programming}). We keep the framework of the previous Section \ref{ch5:sec:chance-constrained_programming}, and we define the stochastic programming problem by the following equation (\ref{ch5:eq:stochastic_programming_expectation}).

\begin{align}
    \inf_{x \in \mathcal{X}} \mathbb{E}_\mathbb{P}[h(x, \xi)] \label{ch5:eq:stochastic_programming_expectation}
\end{align}

\noindent Stochastic programming problems assume a known probability distribution $\mathbb{P}$ and their complexity is exponentially dependent on the dimension of the random vector $\xi$. Robust optimization problems were developed in \cite{soyster1973convex} to focus on the worst-case only, hence introducing the ambiguity set (often denoted uncertainty set) $\Xi$ defined as the set of realizations of the random vector $\xi$. A general definition of a robust optimization problem is given in equation (\ref{ch5:eq:robust_optimization}).

\begin{align}
    \inf_{x \in \mathcal{X}} \sup_{\xi \in \Xi} h(x, \xi) \label{ch5:eq:robust_optimization}
\end{align}

\noindent For some applications, a robust optimization framework is too conservative. It guarantees the optimal value for the worst-case realization of the random vector $\xi$ in a given uncertainty set, but it does not account for the variance of the realizations. Intuitively, if the worst-case realization is extreme and never occurs in practice, the minimizer might not perform well on the realizations $\xi$ appearing more frequently, as it is designed to protect against the worst-case. Distributionally robust optimization overcomes this issue by considering the worst-case distribution rather than a worst-case realization: the optimizer produces the best decision across all realizations of the worst-case distribution. Now, we consider $\mathcal{Z} \subseteq \mathcal{P}(\Omega)$ the ambiguity set defined as a subset of probability distributions. The mathematical definition of a DRO problem is given in equation (\ref{ch5:eq:dro_equation}).

\begin{align}
    \inf_{x \in \mathcal{X}} \sup_{\mathbb{P} \in \mathcal{Z}} \mathbb{E}_{\mathbb{P}}[h(x, \xi)] \label{ch5:eq:dro_equation}
\end{align}

\noindent The DRO approach has been rapidly adapted to chance-constrained optimization in \cite{erdougan2006ambiguous, calafiore2006distributionally}. The distributionally robust counterpart of the individual chance-constrained problem described in equation (\ref{ch5:eq:individual_chance_constraint_programming}) is given by equation (\ref{ch5:eq:dro_individual_cc}).

\begin{align}
    &\min_{x \in \mathcal{X}} &&h(x) \label{ch5:eq:dro_individual_cc}\\
    &s.t. \quad &&\sup_{\mathbb{P} \in \mathcal{Z}} \mathbb{P}(g_i(x, \xi) \geq 0) \geq \alpha \quad i = 1, \ldots, r \nonumber
\end{align}

\noindent By analogy, the joint chance-constrained case from equation (\ref{ch5:eq:joint_chance_constraint_programming}) is described in equation (\ref{ch5:eq:dro_joint_cc}).

\begin{align}
    &\min_{x \in \mathcal{X}} &&h(x) \label{ch5:eq:dro_joint_cc}\\
    &s.t. \quad &&\sup_{\mathbb{P} \in \mathcal{Z}} \mathbb{P}(g_1(x, \xi) \geq 0, g_2(x, \xi) \geq 0, \ldots, g_r(x, \xi) \geq 0) \geq \alpha \nonumber
\end{align}

\noindent The formulation given by Calafiore and El Gahoui in \cite{calafiore2006distributionally} is a moment-based DRO. It is one of the techniques for defining a suitable ambiguity set $\mathcal{Z}$, and the first proposed in the literature \cite{ermoliev1985stochastic, gaivoronski1991numerical}. It defines a precise ambiguity set based on available information of the problem \cite{popescu2007dynamic, chen2011tight}. Deterministic reformulations as second-order conic programming problem were proposed in \cite{ghaoui2003worst}. Work in \cite{delage2010distributionally, cheng2014distributionally} studies ambiguity sets for known and unknown first and second-order moments. Zymler and al. in \cite{Zymler2013} propose an approximation as a tractable semidefinite program (SDP), which is an exact reformulation in the individual chance-constrained case. Tractability and convexity results under mild assumptions were presented in \cite{yang2016distributionally} and \cite{xie2018deterministic}, respectively. In \cite{li2019ambiguous}, ambiguity sets are built from moments and unimodality information of the problem. Examples of common constructions for moment-based ambiguity sets are given in equations (\ref{ch5:eq:moments_known_mean_support}) and (\ref{ch5:eq:moments_bounds}). For equation (\ref{ch5:eq:moments_known_mean_support}), we assume to know the mean $\mu \in \mathbb{R}^+$ and covariance $\Sigma \in \mathbb{R}^+$ and consider the ambiguity set of all probability distributions with mean $\mu$ and covariance $\Sigma$.

\begin{align}
    \mathcal{Z} = \left\{\mathbb{P} \in \mathcal{P}(\Omega) \;\middle|\;
    \begin{aligned}
      &\mathbb{E}_{\mathbb{P}}[\xi] = \mu\\
      &\mathbb{E}_{\mathbb{P}}[(\xi - \mu)(\xi - \mu)^T] = \Sigma
    \end{aligned}
    \right\}
    \label{ch5:eq:moments_known_mean_support}
\end{align}

\noindent Moment bounds were proposed by authors in \cite{delage2010distributionally} to allow more flexibility by considering a neighborhood for the mean $\mu$ and covariance $\Sigma$. When they are estimated from data, the true mean and variance might deviate from the sample estimates. The mean lies within an ellipsoid centered in $\mu$ and the expected second-order moment is bounded by a positive semi-definite (PSD) cone. Let $\gamma_1 \in \mathbb{R}^+$ be a parameter defining the size of the ellipsoid and $\gamma_2 \in \mathbb{R}^+$ be a parameter used as a scaling factor for the PSD cone. The moment bounds approach is defined in equation (\ref{ch5:eq:moments_bounds}).

\begin{align}
    \mathcal{Z} = \left\{ \mathbb{P} \in \mathcal{P}(\Omega) \;\middle|\;
    \begin{aligned}
    &(\mathbb{E}_{\mathbb{P}}[{\xi}]-\mu)^T \Sigma^{-1}(\mathbb{E}_{\mathbb{P}}[{\xi}]-\mu) \leq \gamma_1 \\
    &\mathbb{E}_{\mathbb{P}}[(\xi - \mu)(\xi - \mu)^T] \preceq \gamma_2\Sigma
    \end{aligned}
    \right\}
    \label{ch5:eq:moments_bounds}
\end{align}

\noindent Moments-based ambiguity sets include all distributions $\mathbb{P}$ satisfying the constraints on mean and variance, which can raise concern because highly unrealistic distributions are included in the sets and might cause the optimizer to be too conservative. Popescu in \cite{popescu2007robust} shows that from the theory of moments \cite{rogosinski1958moments}, a moment-based DRO would reduce to optimizing over discrete distributions only, which can be seen as an unrealistic representation of truly continuous random processes. Other constructions of ambiguity sets have been proposed using statistical distance measures between probability distributions. Therefore, the construction of ambiguity sets relies on the choice of distance, offering greater flexibility. In recent years, the literature has investigated data-driven construction of ambiguity sets based on $\phi$-divergence distances and Wasserstein distances.

$\phi$-divergence distances are a family of distances quantifying the difference between two distributions based on the density of probability. The Hellinger distance \cite{hellinger1909neue}, the Total Variation (TV) distance \cite{jordan1881serie}, the Kullback-Leibler (KL) divergence \cite{kullback1951information}, and the Jensen-Shannon (JS) divergence \cite{lin1991divergence} belong to the family of $\phi$-divergence distances. They were first proposed by Csisz{\'a}r in \cite{csiszar1963informationstheoretische} in information theory and generalized as statistical measures by Ali and Silvey in \cite{ali1966general}. They have been used for distributionally robust optimization in \cite{ben2013robust} and for distributionally robust chance-constrained optimization in \cite{jiang2016data, hu2018robust}. Jiang and Guan in \cite{jiang2016data} have established an equivalent reformulation of a distributionally robust joint chance-constrained optimization problem allowing for tractable computation. Hu and Mehrotra in \cite{hu2018robust} define the uncertainty set based on Kullback-Leibler divergence for the distributionally robust individual chance-constrained case. The mathematical definition of $\phi$-divergence is given as follows. The generator function $\phi$ is an entropy function given in the following Definition \ref{ch5:def:phi-entropy-functions}.

\begin{definition}
\cite{kuhn2025distributionally} (Entropy Functions) An entropy function $\phi: \mathbb{R} \longrightarrow \mathbb{\bar R}$ is a lower semicontinuous function with $\phi(1)=0$ and $\phi(s) = + \infty$ for all $s <0$ \label{ch5:def:phi-entropy-functions}
\end{definition}

\noindent Let $\mathbb{P}, \mathbb{Q} \in \mathcal{P}(\Omega)$ be two probability distributions with $\mathbb{P}$ absolutely continuous with respect to $\mathbb{Q}$, i.e $\mathbb{P} \ll \mathbb{Q}$. The $\phi$-divergence of $\mathbb{P}$ with respect to $\mathbb{Q}$ is given by equation (\ref{ch5:eq:phi_divergence}).

\begin{align}
    D_{\phi}(\mathbb{P} \| \mathbb{Q}) = \int_{\Omega} \phi \bigg( \frac{d\mathbb{P}}{d\mathbb{Q}} \bigg) d\mathbb{Q}
    \label{ch5:eq:phi_divergence}
\end{align}

\noindent Therefore, the ambiguity set is constructed within a ball of all probability measures centered on a reference probability distribution $\mathbb{\hat P} \in \mathcal{P}(\Omega)$ that does not exceed a budget $\rho \in \mathbb{R}^+$ as in equation \ref{ch5:eq:phi-divergence_ball}:

\begin{align}
    \mathcal{B}(\mathbb{\hat P}, \rho) = \left\{ \mathbb{P} \in \mathcal{P}(\Omega) \;\middle|\;
    \begin{aligned}
        &\mathbb{P} \ll \mathbb{\hat P} \quad \text{(absolute continuity)}\\
        &D_{\phi}(\mathbb{P} \| \mathbb{\hat P}) \leq \rho \quad \text{($\phi$-divergence)}
    \end{aligned} \right\} \label{ch5:eq:phi-divergence_ball}
\end{align}

\noindent Recent advances in tractable reformulations of distributionally robust optimization with the Was\-serstein distance \cite{vaserstein1969markov} have sparked interest among researchers for practical applications. The Was\-serstein distance is a metric for optimal transport problems \cite{villani2009optimal}. Hanasusanto and al. in \cite{hanasusanto2015distributionally} use the Wasserstein distance as a discrepancy measure between distributions to show that the distributionally robust joint linear chance-constrained optimization problem is a strong NP-hard problem. Mohajerin Esfahani and Kuhn \cite{mohajerin2018data} have derived tractable reformulations for the distributionally robust expected utility optimization problem with some conditions and Gao and Kleywegt \cite{gao2023distributionally} have given an equivalent exact reformulation of the standard Wasserstein DRO problem using Kantorovich-Rubinstein duality under reasonable assumptions. Those advances have opened new perspectives on Wasserstein-based DRO approaches, with new methods for constructing the ambiguity set and generalizations of the assumptions. Theoretical guarantees and performance analysis have been made in \cite{gao2023finite}. In \cite{liu2022distributionally}, the authors use the geodesic distance as the ground cost for the optimal transport problem induced in the Wasserstein distance. Ehyaei and al. in \cite{ehyaei2024wasserstein} introduce causal fairness in the construction of the ambiguity set, by restricting the optimal transport plan to a Structural Causal Model (SCM), and the authors provide strong duality results for tractable reformulation with convergence guarantees. Wang and al. in \cite{wang2025sinkhorn} introduce Sinkhorn distributionally robust optimization, an entropy-regularized Wasserstein distance with tractable dual reformulations. Sinkhorn distance-based ambiguity sets yield continuous worst-case distributions, while Wasserstein-based ambiguity sets present finite support distributions in the worst case. It has been developed for distributionally robust chance-constrained optimization by Yang and Li in \cite{yang2023distributionally}. Let $c: \mathbb{R}^d \times \mathbb{R}^d \rightarrow \mathbb{R}$ be a distance (or cost function) defined on the sample space. It is the ground metric for defining the Wasserstein distance. A common choice for defining this distance is the Euclidean distance $c(x,y) = \| x-y \|$ for any $x,y \in \mathbb{R}^d$. We define by $\Gamma(\mathbb{P}, \mathbb{Q})$ the set of all joint distributions whose marginals are two probability distributions $\mathbb{P}, \mathbb{Q} \in \mathcal{P}(\Omega)$. Let $p \geq 1$, the $p$-Wasserstein distance between $\mathbb{P}$ and $\mathbb{Q}$ is defined by equation (\ref{ch5:eq:wasserstein_dro}).

\begin{align}
    \mathcal{W}_p(\mathbb{P}, \mathbb{Q}) = \left( \inf_{\gamma \in \Gamma(\mathbb{P}, \mathbb{Q})} \int_{\mathbb{R}^d \times \mathbb{R}^d} c(x,y)^p d\gamma(x, y) \right)^{\frac{1}{p}}
    \label{ch5:eq:wasserstein_dro}
\end{align}

\noindent In transportation theory, the set $\Gamma(\mathbb{P}, \mathbb{Q})$ is defined as the set of all transport plans $\gamma(\mathbb{P}, \mathbb{Q})$ between $\mathbb{P}$ and $\mathbb{Q}$. To define a transport plan, we need to recall the definition of a push-forward measure.

\begin{definition}
    \cite{santambrogio_l_2015} (Push-forward)
    Let $T : X \rightarrow Y$ be a measurable map. The image (or push-forward) measure of a measure $\mu$ on $X$ through a measurable map $T$ is the measure on $Y$ denoted by $T_{\#}\mu$ and characterized by $(T_{\#}\mu)(A) = \mu(T^{-1}(A))$ for every measurable set A. \label{ch5:def:push-forward}
\end{definition}

\noindent This definition was originally given by Monge to define the Monge optimal transport problem in \cite{monge1781memoire}. The Wasserstein distance defined in equation (\ref{ch5:eq:wasserstein_dro}) is a Kantorovich optimal transport problem \cite{kantorovich1942translocation}. Let $\pi_x: X \times Y \rightarrow X$ and $\pi_y: X \times Y \rightarrow Y$ be the projection plans of $X \times Y$ on $X$ and $Y$, respectively, i.e for all $x \in X, y \in Y$ $\pi_x(x, y) = x \text{ and } \pi_y(x, y) = y$. Given $\mu \in \mathcal{P}(X)$ and $\nu \in \mathcal{P}(Y)$, the set of transport plans is defined by equation (\ref{ch5:eq:transport_plans}).

\begin{align}
    \Gamma(\mu, \nu) = \left\{ \gamma \in \mathcal{P}(X \times Y)  \;\middle|\;
    \begin{aligned}
    &(\pi_x)_{\#}{\gamma} = \mu\\
    &(\pi_y)_{\#}{\gamma} = \nu
    \end{aligned} \right\}
    \label{ch5:eq:transport_plans}
\end{align}

\noindent The set of transport plans $\Gamma(\mathbb{P}, \mathbb{Q})$ between $\mathbb{P}$ and $\mathbb{Q}$ in the definition of the Wasserstein distance (\ref{ch5:eq:wasserstein_dro}) is then defined by equation (\ref{ch5:eq:transport_plans_wasserstein})

\begin{align}
    \Gamma(\mathbb{P}, \mathbb{Q}) = \left\{ \gamma \in \mathcal{P}(\Omega \times \Omega)  \;\middle|\;
    \begin{aligned}
    &(\pi_{\mathbb{P}})_{\#}{\gamma} = \mathbb{P}\\
    &(\pi_{\mathbb{Q}})_{\#}{\gamma} = \mathbb{Q}
    \end{aligned} \right\}
    \label{ch5:eq:transport_plans_wasserstein}
\end{align}

\noindent Finally, the $p$-Wasserstein ball ambiguity set centered on a reference probability distribution $\mathbb{\hat P} \in \mathcal{P}(\Omega)$ with radius $\rho > 0$ is defined by equation (\ref{ch5:eq:wasserstein_ball})

\begin{align}
    \mathcal{B}_{W_p}(\mathbb{\hat P}, \rho) = \left\{\mathbb{P} \in \mathcal{P}(\Omega) \middle| W_p(\mathbb{P},\mathbb{\hat P}) \leq \rho \right\}
    \label{ch5:eq:wasserstein_ball}
\end{align}

\noindent Supplementary material is provided in Appendix \ref{appendixA} for the formulation of a Wasserstein distributionally robust optimal control problem using Pontryagin's Maximum Principle, as presented in Chapter \ref{chap4}. Multiple applications of DRO are found in machine learning \cite{kuhn2019wasserstein, blanchet2019robust, xie2024adjusted, kuhn2025distributionally}, contextual bandits \cite{shen2023wasserstein} and reinforcement learning \cite{kordabad2022safe, gao2024wasserstein, wang2024achieving}. Recently, Vincent and al. in \cite{JMLRv27241840} developed a Python library for computing Wasserstein-based distributionally robust estimators with entropic regularization. Liu and al. have also developed a library for DRO regressions and classification problems in \cite{liu2025dro}. DRO has also been developed with distributionally robust fractional optimization in \cite{lejeune2026distributionally, nguyen2026convexification}, uncertainty quantification \cite{nguyen2026distributionally}, portfolio optimization \cite{singh2026distributionally}, network flow problem \cite{khodayifar2026distributionally}, standard quadratic optimization \cite{bomze2026decision}, supply chain \cite{seyedi2025wasserstein}, energy systems \cite{arrigo2022wasserstein}

\section{Joint chance constraints for the reference trajectory planning problem}
\label{ch5:sec:joint-chance-constraints}

\noindent We consider having uncertainty over the positions of the target vehicle $(x^{tgt}_t, y^{tgt}_t)$ and we make the following assumptions :
\begin{align}
    &x^{tgt}_t \sim \mathcal{N}(\mu_{x_t},\sigma_{x_t}), \quad y^{tgt}_t \sim \mathcal{N}(\mu_{y_t}, \sigma_{y_t})\\
    &\mu_{x_t}, \mu_{y_t}, \sigma_{x_t}, \sigma_{y_t} \in \mathbb{R}^+ \nonumber
\end{align}

\noindent So we study the following chance constraint

\begin{align}
    \forall t \in \mathbb{R}^+, \ \mathbb{P}(|x^{tgt}_t - x_t| + |y^{tgt}_t - y_t| \geq d_{min}) \geq \alpha
    \label{ch5:eq:chance_constraint}
\end{align}

\noindent Let's consider the problem with joint probabilistic constraints. We consider uncertainty due to both terms $(x^{tgt}_t)_{t \in \mathbb{R}^+}$ and $(y^{tgt}_t)_{t \in \mathbb{R}^+}$ to be covered by the entire probability. We assume that we sample the random variables $x^{tgt}_t$ and $y^{tgt}_t$ from independent distributions. The reformulation and approximation of the chance-constrained optimal control for reference trajectory planning for autonomous vehicles has been proposed by the authors in \citep{zhang2022optimal}. Let $t \in \mathbb{R}^+$ be the time, we apply the triangular inequality to the left-hand side of the inner inequality in the chance constraint (\ref{ch5:eq:chance_constraint}).

\begin{align}
    |x^{tgt}_t - x_t| + |y^{tgt}_t - y_t| \geq |x^{tgt}_t - x_t + y^{tgt}_t - y_t|.
\end{align}

\noindent Therefore, we consider the tighter constraint (\ref{ch5:eq:tighter_constraint})

\begin{align}
    |x^{tgt}_t - x_t + y^{tgt}_t - y_t| \geq d_{min},
    \label{ch5:eq:tighter_constraint}
\end{align}

\noindent in chance constraint (\ref{ch5:eq:chance_constraint_tight})

\begin{align}
    \mathbb{P}(|x^{tgt}_t - x_t + y^{tgt}_t - y_t| \geq d_{min} ) \geq \alpha.
    \label{ch5:eq:chance_constraint_tight}
\end{align}

\noindent We reformulate the chance constraint (\ref{ch5:eq:chance_constraint_tight}) such as

\begin{align}
    \forall t \in \mathbb{R}^+ \quad &\mathbb{P}(|x^{tgt}_t - x_t + y^{tgt}_t - y_t| \geq d_{min} ) \geq \alpha\\
    \Longleftrightarrow \quad &1-\mathbb{P}(|x^{tgt}_t - x_t + y^{tgt}_t - y_t| \geq d_{min} ) =\mathbb{P}(|x^{tgt}_t - x_t + y^{tgt}_t - y_t| \leq d_{min}) \leq 1 - \alpha \\
    \Longleftrightarrow \quad &\mathbb{P} ( -d_{min} \leq x^{tgt}_t - x_t + y^{tgt}_t - y_t \leq d_{min} ) \leq 1 - \alpha \\
    \Longleftrightarrow \quad &\mathbb{P} ( x^{tgt}_t - x_t + y^{tgt}_t - y_t \leq d_{min} ) - \mathbb{P} ( x^{tgt}_t - x_t + y^{tgt}_t - y_t \leq -d_{min}) \leq 1 - \alpha\\
    \Longleftrightarrow \quad &\mathbb{P} ( x^{tgt}_t - x_t + y^{tgt}_t - y_t \leq d_{min} ) - (1 - \mathbb{P} ( x^{tgt}_t - x_t + y^{tgt}_t - y_t \geq -d_{min} )) \leq 1 - \alpha\\
    \Longleftrightarrow \quad &\mathbb{P} ( x^{tgt}_t - x_t + y^{tgt}_t - y_t \leq d_{min} ) + \mathbb{P} ( x^{tgt}_t - x_t + y^{tgt}_t - y_t \geq -d_{min} ) \leq 2 - \alpha
\end{align}

\noindent We introduce artificial variables for the right-hand side of the inequality, as done in \cite{wu2025two}, and we can define the following equivalent formulation for any $t \in \mathbb{R}^+$

\begin{align}
\begin{cases}
    & \mathbb{P} (x^{tgt}_t - x_t + y^{tgt}_t - y_t \leq d_{min}) \leq \beta_1\\
    & \mathbb{P} (x^{tgt}_t - x_t + y^{tgt}_t - y_t \geq -d_{min}) \leq \beta_2\\
    & \beta_1 + \beta_2 \leq 2 - \alpha \\
    & \beta_1, \beta_2 \in [0, 1]
\end{cases}
\end{align}

\noindent As $x^{tgt}_t \sim \mathcal{N}(\mu_{x_t}, \sigma^2_{x_t})$ and $y^{tgt}_t \sim \mathcal{N}(\mu_{y_t}, \sigma^2_{y_t})$, then $x^{tgt}_t+y^{tgt}_t \sim \mathcal{N}(\mu_{x_t}+\mu_{y_t}, \sigma^2_{x_t} + \sigma^2_{y_t})$ by properties of the normal distribution. Therefore, we can centre and normalise the variable $x^{tgt}_t+y^{tgt}_t$ such that $\frac{x^{tgt}_t + y^{tgt}_t  - \mu_{x_t} - \mu_{y_t}}{\sqrt{\sigma_{x_t}^2 + \sigma_{y_t}^2}} \sim \mathcal{N}(0, 1)$. Let $F_N^{-1}$ be the inverse cumulative distribution function of the standard normal distribution. We obtain the following equivalent formulations:

\begin{align}
    \forall t \in \mathbb{R}^+ \quad &\mathbb{P} (x^{tgt}_t - x_t + y^{tgt}_t - y_t \leq d_{min}) \leq \beta_1\\
    \Longleftrightarrow \quad &\mathbb{P} \bigg( \frac{x^{tgt}_t  + y^{tgt}_t  - \mu_{x_t} - \mu_{y_t}}{\sqrt{\sigma_{x_t}^2 + \sigma_{y_t}^2}} \leq \frac{d_{min} + x_t + y_t - \mu_{x_t} - \mu_{y_t}}{\sqrt{\sigma_{x_t}^2 + \sigma_{y_t}^2}} \bigg) \leq \beta_1\\
    \Longleftrightarrow \quad &\frac{d_{min} + x_t + y_t - \mu_{x_t} - \mu_{y_t}}{\sqrt{\sigma_{x_t}^2 + \sigma_{y_t}^2}} \leq F_N^{-1} (\beta_1)\\
    \Longleftrightarrow \quad &x_t + y_t \leq \mu_{x_t} + \mu_{y_t} - d_{min} + \sqrt{\sigma_{x_t}^2 + \sigma_{y_t}^2} \cdot F_N^{-1}(\beta_1)
\end{align}

\noindent Symmetrically,

\begin{align}
    \forall t \in \mathbb{R}^+ \quad &\mathbb{P} (x^{tgt}_t - x_t + y^{tgt}_t - y_t \geq -d_{min}) \leq \beta_2\\
    \Longleftrightarrow \quad &1 - \mathbb{P} (x^{tgt}_t - x_t + y^{tgt}_t - y_t \geq -d_{min}) \geq 1-\beta_2\\
    \Longleftrightarrow \quad &\mathbb{P} (x^{tgt}_t - x_t + y^{tgt}_t - y_t \leq -d_{min}) \geq 1-\beta_2\\
    \Longleftrightarrow \quad &\mathbb{P} \bigg( \frac{x^{tgt}_t  + y^{tgt}_t  - \mu_{x_t} - \mu_{y_t}}{\sqrt{\sigma_{x_t}^2 + \sigma_{y_t}^2}} \leq \frac{-d_{min} + x_t + y_t - \mu_{x_t} - \mu_{y_t}}{\sqrt{\sigma_{x_t}^2 + \sigma_{y_t}^2}} \bigg) \geq 1-\beta_2 \\
    \Longleftrightarrow \quad &\frac{-d_{min} + x_t + y_t - \mu_{x_t} - \mu_{y_t}}{\sqrt{\sigma_{x_t}^2 + \sigma_{y_t}^2}} \leq F_N^{-1} (1-\beta_2)\\
    \Longleftrightarrow \quad &x_t + y_t \geq \mu_{x_t} + \mu_{y_t} + d_{min} + \sqrt{\sigma_{x_t}^2 + \sigma_{y_t}^2} \cdot F_N^{-1} (1-\beta_2)
\end{align}

\noindent Finally, we derive an equivalent formulation of the constraint (\ref{ch5:eq:chance_constraint}) as joint deterministic equivalent second-order cone programming constraints in equation (\ref{ch5:eq:joint_chance_constraints}).
\begin{align}
    & \forall t \in \mathbb{R}^+, \ &&x_t + y_t \leq \mu_{x_t} + \mu_{y_t} - d_{min} + \sqrt{\sigma_{x_t}^2 + \sigma_{y_t}^2} \cdot F_N^{-1}(\beta_1) \\
    & &&x_t + y_t \geq \mu_{x_t} + \mu_{y_t} + d_{min} + \sqrt{\sigma_{x_t}^2 + \sigma_{y_t}^2} \cdot F_N^{-1} (1-\beta_2) \\
    & &&\beta_1 + \beta_2 \leq 2 - \alpha \\
    & &&\beta_1, \beta_2 \in [0,1]
    \label{ch5:eq:joint_chance_constraints}
\end{align}

\noindent The peculiar case for values $\beta_1 = \beta_2 = 1 - \frac{\alpha}{2}$ corresponds to an individual chance-constrained approach. We preserve the joint chance-constrained formulation and derive suitable values for $\beta_1$ and $\beta_2$ thanks to the sequential convex approximation (SCA) algorithm \cite{scheffe2022sequential}. As discussed in \cite{liu2016stochastic}, the idea behind this approximation is to decompose the original problem into subproblems where each subset of variables is fixed alternatively. The algorithm requires to initialize values for $\beta_1$ and $\beta_2$, respectively $\beta^0_1$ and $\beta^0_2$. At each iteration $n \in \mathbb{N}^*$, we solve the optimal control problem with fixed values for $\beta^n_1$ and $\beta^n_2$ to derive solutions $(z^n_t, u^n_t)_{t \in [\![0, T]\!]}$ with $T \in \mathbb{R}^*_+$. Then, we need to update the values of $\beta^{n+1}_1$ and $\beta^{n+1}_2$ along a given research direction. We solve the following problem:

\begin{align}
    & \min_{\tilde{\beta}_1, \tilde{\beta}_2 \in [0, 1]} \phi_1 \tilde{\beta}_1 + \phi_2 \tilde{\beta}_2 \nonumber \\
    \textrm{s.t.} \quad & \tilde{\beta}_1 \leq F_N \biggl( \frac{\mu_{x_t} -  x_t - \frac{d_{min}}{\sqrt{2}}}{|\sigma^{\frac{1}{2}}_{x_t}|} \biggl) \\
    & \tilde{\beta}_2 \leq F_N \biggl( \frac{\mu_{y_t} -  y_t - \frac{d_{min}}{\sqrt{2}}}{|\sigma^{\frac{1}{2}}_{y_t}|} \biggl) \\
    & \tilde{\beta}_1 + \tilde{\beta}_2 \leq 2 - \alpha \\
    & \tilde{\beta}_1, \tilde{\beta}_2 \in [0, 1]
\end{align}

\noindent With $\phi_1$ and $\phi_2$ chosen search directions. From \cite{liu2016stochastic}, we fix those values such that:

\begin{align}
    & \phi_1 = (F_N^{-1})'(\beta^n_1)|\sigma^{\frac{1}{2}}_{x_t}| = \frac{|\sigma^{\frac{1}{2}}_{x_t}|}{\psi(F_N^{-1}(\beta^n_1))} \\
    & \phi_2 = (F_N^{-1})'(\beta^n_2)|\sigma^{\frac{1}{2}}_{y_t}| = \frac{|\sigma^{\frac{1}{2}}_{y_t}|}{\psi(F_N^{-1}(\beta^n_2))}
\end{align}

\noindent With $\psi$ the probability density function of the standard normal distribution. Finally, we update the values of $\beta^{n+1}_1$ and $\beta^{n+1}_2$ such as:

\begin{align}
    \beta^{n+1}_1 = \beta^n_1 + \eta(\tilde{\beta_1}-\beta^n_1)\\
    \beta^{n+1}_2 = \beta^n_2 + \eta(\tilde{\beta_2}-\beta^n_2)
\end{align}

\noindent with $0 \leq \eta \leq 1$ a parameter corresponding to the step length. The stopping criterion is defined for some $\epsilon > 0$ such that $\|\beta^{n+1}-\beta^n\| \leq \epsilon$.

\section{Copulas}
\label{ch5:sec:copulas}

\noindent To model dependencies between the random variables, we derive joint distributions from the theory of copulas \cite{tassouli2022solving}. The definition of a copula is given in Definition \ref{ch5:def:copula}

\begin{definition}
    Let $d \in  \mathbb{N}^*$. A copula $C: [0, 1]^d \longrightarrow [0, 1]$ of dimension $d$ is a joint cumulative distribution function for which the marginals are uniformly distributed on the interval $[0, 1]$.
    \label{ch5:def:copula}
\end{definition}

\noindent The Sklar's theorem is given by the following Theorem \ref{ch5:theorem:sklar}.

\begin{theorem}[\cite{sklar1959fonctions}]
\label{ch5:theorem:sklar}
    Let $F$ be a $d$-dimensional cumulative distribution function with marginals $F_1, F_2, F_3,$ $\ldots, F_d$. Let $x = (x_1, x_2, \ldots, x_d) \in \mathbb{R}^d$, there exists a copula $C$ such that
    \[ F(x) = C(F_1(x_1), F_2(x_2), \ldots, F_d(x_d)) \]
    If $F_1, F_2, \ldots, F_d$ are all continuous, from the probability integral transform, we have
    \[ \forall i \in \llbracket 1, d \rrbracket \quad F_i(x_i) \sim \mathcal{U}(0, 1) \]
    Hence, we have the uniqueness of $C$, which is given by
    \[ C(u) = F(F_1^{-1}(u_1), F_2^{-1}(u_2), \ldots, F_d^{-1}(u_d)), \]
    with $u = (u_1, u_2, \ldots, u_d) \in [0,1]^d$. Otherwise, $C$ is uniquely determined on $\prod_{i=1}^d \mathrm{rank}(F_i)$.
\end{theorem}

\vspace{.2cm}

\noindent We need the definition of a copula's density. As a cumulative distribution function, a copula need not be differentiable. However, if it is the case, then we can define its density as in Definition \ref{ch5:def:copula_density}.

\begin{definition}
    Let $c \in [0, 1]^d$ be the density of copula $C$ i.e
    \begin{align*}
        C(u_1,\dots,u_d) = \int_0^{u_1} \cdots \int_0^{u_d} c(t_1,\dots,t_d) dt_1 \cdots dt_d
    \end{align*}
    We can express it as follows
    \begin{align*}
    c(u_1, u_2, \ldots, u_d) = \frac{\partial^d C(u_1, u_2, \ldots, u_d)} {\partial u_1 \partial u_2 \cdots \partial u_d}
    \end{align*}
    \label{ch5:def:copula_density}
\end{definition}

\noindent There is no explicit analytical expression for most copulas, for example, the Gaussian copula. Therefore, to model dependencies between random variables, we use a class of explicit copulas: the Archi\-medean copulas. Their definition is given in the following Definition \ref{ch5:def:archimedean_copula}.

\begin{definition}
    Let $\theta \in \Theta$ be a dependency parameter and $\psi : [0,1] \times \Theta \longrightarrow [0,\infty)$ be a strictly continuously decreasing function with $\psi(1, \theta)=0$. We define $\psi^{-1}$ the pseudo-inverse of $\psi$ by
    \begin{align}
    \psi^{-1}(t, \theta) =
    \begin{cases}
    \psi^{-1}(t, \theta) & \text{if } 0 \le t \le \psi(0, \theta), \\
    0 & \text{if } t \ge \psi(0, \theta),
    \end{cases}
    \end{align}
    The copula $C$ is Archimedean if it is represented as follows
    \begin{align*}
    C(u_1, u_2, \ldots, u_d, \theta)
    =
    \psi^{-1}\!\left(
    \psi(u_1,\theta),
    \psi(u_2,\theta),
    \ldots,
    \psi(u_d,\theta),
    \theta
    \right).
    \end{align*}
    $\psi$ is called the generator of the copula.
    \label{ch5:def:archimedean_copula}
\end{definition}

\noindent Some examples of Archimedean copulas are given in Table \ref{ch5:table:copulas}.

\begin{table}[ht!]
\centering
\caption{Examples of some commonly used Archimedean copulas with inverse generators.}
\begin{tabular}{llll}
\hline
Name of copula & Parameter $\theta$ & Generator $\psi_\theta(t)$ & Inverse Generator $\psi_\theta^{-1}(s)$ \\
\hline
Clayton & $\theta > 0$ 
& $\displaystyle \frac{1}{\theta}\left(t^{-\theta}-1\right)$ 
& $\displaystyle (1+\theta s)^{-1/\theta}$ \\[10pt]

Frank & $\theta > 0$ 
& $\displaystyle -\ln\!\left(\frac{e^{-\theta t}-1}{e^{-\theta}-1}\right)$ 
& $\displaystyle -\frac{1}{\theta} \ln\!\left(1 + e^{-s}(e^{-\theta}-1)\right)$ \\[10pt]

Gumbel--Hougaard & $\theta \ge 1$ 
& $\displaystyle (-\ln t)^{\theta}$ 
& $\displaystyle \exp\!\left(-s^{1/\theta}\right)$ \\[10pt]

Joe & $\theta > 1$ 
& $\displaystyle -\ln\!\left(1-(1-t)^{\theta}\right)$ 
& $\displaystyle 1 - \left(1-e^{-s}\right)^{1/\theta}$ \\
\hline
\end{tabular}
\label{ch5:table:copulas}
\end{table}

\newpage

\noindent We consider the Gumbel-Hougaard copula, which verifies the Archimedean property. The Gumbel-Hougaard family of copulas is defined in Definition \ref{ch5:def:gumbel_hougaard_copula} \cite{cheng2015chance}.

\begin{definition}
    Let $\theta \geq 1$ be the dependency parameter and $u = (u_1, \ldots, u_d) \in [0, 1]^d$. The Gumbel-Hougaard copula is defined by
    \begin{align*}
        C_{\theta}(u) = \exp \biggl\{ - \biggl[ \sum_{i=1}^d (-\ln u_i)^{\theta} \biggl]^{\frac{1}{\theta}} \biggl\}
    \end{align*}
    \label{ch5:def:gumbel_hougaard_copula}
\end{definition}

\begin{remark*}
For the specific case $\theta=1$, the Gumbel-Hougaard copula degrades into the independent copula, defined by $C_{\prod}(u) = \prod_{i=1}^d u_i$, which represents the joint distribution of independent random variables. 
\end{remark*}

\noindent We suppose that the random vector $(x_t^{tgt}, y_t^{tgt})^T$ has a joint distribution driven by the Gumbel-Hou\-gaard copula $C_\theta$ with some $\theta \geq 1$. From \cite{cheng2015chance}, the deterministic equivalent reformulation of the chance constraint (\ref{ch5:eq:chance_constraint}) as a second-order conic programming problem is given by equations $(\ref{ch5:eq:joint_chance_constraints_copula_1}) - (\ref{ch5:eq:joint_chance_constraints_copula_2})$.

\begin{align}
    & \forall t \in \mathbb{R}^+, \ &&x_t + y_t \leq \mu_{x_t} + \mu_{y_t} - d_{min} + \sqrt{\sigma_{x_t}^2 + \sigma_{y_t}^2} \cdot F_N^{-1} \left( \beta_1^{\frac{1}{\theta}} \right) \label{ch5:eq:joint_chance_constraints_copula_1}\\
    & &&x_t + y_t \geq \mu_{x_t} + \mu_{y_t} + d_{min} + \sqrt{\sigma_{x_t}^2 + \sigma_{y_t}^2} \cdot F_N^{-1} \left ((1-\beta_2)^{\frac{1}{\theta}} \right) \\
    & &&\beta_1 + \beta_2 \leq 2 - \alpha \\
    & &&\beta_1, \beta_2 \in [0,1] \label{ch5:eq:joint_chance_constraints_copula_2}
\end{align}

\noindent Finally, the optimal control problem of reference trajectory planning for autonomous vehicles is given by equations $(\ref{ch5:eq:optimal_control_1})-(\ref{ch5:eq:optimal_control_2})$
\begin{align}
    \min_{\mathbf{u}} \quad & \int_{0}^{t_f} \mathbf{w}_g * D^2_t(x_t, y_t) + \mathbf{w}_v * (v_r - v_t)^2 + \mathbf{w}_a * a^2_t \nonumber \label{ch5:eq:optimal_control_1}\\
    & + \mathbf{w}_{\omega} * \omega^2_t + \mathbf{w}_j * \biggl( \frac{da_t}{dt} \biggl)^2 + \mathbf{w}_h * H(\theta_t)^2 \nonumber \\
    & + \mathbf{w}_p * P(x^{tgt}_t, y^{tgt}_t, x_t, y_t) \hspace{.1cm} dt\\
\textrm{s.t.} & \frac{dz_t}{dt} = f(z_t, u_t), \tag{\ref{ch5:eq:optimal_control_1}a}\\
& L(x_t, y_t) \quad \leq \quad 0 , \tag{\ref{ch5:eq:optimal_control_1}b}\\ 
& x_t + y_t \leq \mu_{x_t} + \mu_{y_t} - d_{min} + \sqrt{\sigma_{x_t}^2 + \sigma_{y_t}^2} \cdot F_N^{-1} \left ( \beta_1^{\frac{1}{\theta}} \right ) \tag{\ref{ch5:eq:optimal_control_1}c}\\
& x_t + y_t \geq \mu_{x_t} + \mu_{y_t} + d_{min} + \sqrt{\sigma_{x_t}^2 + \sigma_{y_t}^2} \cdot F_N^{-1} \left( (1-\beta_2)^{\frac{1}{\theta}} \right ) \tag{\ref{ch5:eq:optimal_control_1}d}\\
& \beta_1 + \beta_2 \leq 2 - \alpha \tag{\ref{ch5:eq:optimal_control_1}e}\\
& \beta_1, \beta_2 \in [0,1] \tag{\ref{ch5:eq:optimal_control_1}f}\\
& |v_t| \leq v_{max}, |\omega_t| \leq \omega_{max}, |a_t| \leq a_{max}, \biggl| \frac{da_t}{dt} \biggl| \leq j_{max} \tag{\ref{ch5:eq:optimal_control_1}g}\\
& x^{tgt}_t, y^{tgt}_t, x_t, y_t, v_t \in \mathbb{R}^+, a_t \in \mathbb{R}, \theta_t, \omega_t \in [-\pi, \pi] \tag{\ref{ch5:eq:optimal_control_1}h} \label{ch5:eq:optimal_control_2}
\end{align}
We refer the reader to Chapter 3, Subsection \ref{ch3:subsection:reference_trajectory_generator} for details about the different terms of the cost function and the physical constraints of the optimal control problem.

\section{Conclusion}
\label{ch5:sec:conclusion}

\noindent In this chapter, we provide a detailed review of chance constraints optimization and distributionally robust optimization. The scientific literature is extensive, with numerous contributions aimed at generalizing theoretical results and expanding the scope of applications to the optimization and optimal control of dynamical systems. Recent scientific publications highlight research topics worthy of further exploration. In previous Chapters \ref{chap3} and \ref{chap4}, we explored one line of research, which is chance-constrained optimal control with direct and indirect methods, with an application of industrial relevance. This chapter extends the individual chance-constrained approach by introducing joint chance constraints on a continuous-time optimal control problem under an integral cost function formulated as a nonlinear optimization problem. We use a sequential convex approximation algorithm to derive upper bounds on the probabilistic safety constraints, and we introduce copula functions to capture dependencies among random variables. We use chance constraints to obtain a continuous-time approach using dynamic solvers to solve the optimal control problem of trajectory planning for autonomous vehicles.

The proposed model is generic and can be adapted to other types of vehicles by adding constraints to account for different environments. Those constraints could consider physical parameters such as height, depth, wind velocity, and ocean current strength to control different types of vehicles, such as aircraft, spacecraft, and submarines. We conducted our study using joint chance constraints to distribute the constraints' importance across the different stochastic variables. Depending on the scenario and the time step, measurement errors are due to one source of uncertainty or another. The stochastic model can compensate for one constraint by embedding stochastic components into multiple deterministic equivalent second-order conic constraints to control the distance between vehicles when they get too close. The weights are adapted so that the most restrictive component is not violated in the solution of the optimal control problem.

\vspace{.5cm}

\noindent The Section \ref{ch5:sec:DRO} introduces distributionally robust optimization and distributionally robust chance-constrained optimization to solve optimization and optimal control problems under uncertainty. The next Chapter \ref{chap6} develops a moment-based distributionally robust approach for geometric optimization problems. In the Chapter \ref{chap6}, we show that the Karush-Kuhn-Tucker (KKT) conditions, the optimality conditions for optimization problems, provide a reformulation for optimization problems as a system of ordinary differential equations, thus drawing the parallel with Pontryagin's Maximum Principle for reformulating optimal control problems as it has been developed in the previous Chapter \ref{chap4}. We also extend the approach from the current Chapter \ref{chap5} with joint chance constraints to its distributionally robust counterpart, and we develop deterministic equivalent reformulations as convex and biconvex optimization problems. For optimization problems, the KKT conditions can be formulated as an initial value problem (IVP), allowing the design of a dynamical system to solve them. This allows us to introduce recurrent neural networks to solve such a problem.

\chapter{Neurodynamic approaches for distributionally robust joi\-nt chance constrained geometric optimization}
\label{chap6}

\noindent This chapter is the article \cite{valli2026distributionally} published in the journal Computers \& Operations Research in 2026. We explore a geometric optimization problem under uncertainty and its reformulations as a system of ordinary differential equations. We extend the joint chance constrained approach already discussed in Chapter \ref{chap5} to distributionally robust optimization and provide deterministic equivalent reformulations as convex and biconvex problems. Thanks to the Karush-Kuhn-Tucker (KKT) conditions, those optimization problems are reformulated as a system of ordinary differential equations (ODEs) which form an initial value problem (IVP). We design dynamical systems and introduce architectures of recurrent neural networks to solve convex and biconvex problems, and demonstrate their efficiency compared to state-of-the-art methods.

\section{Introduction}
\label{ch6:sec:introduction}

\noindent Chance constrained programming appears with the increased need to include uncertainty in complex decision-making models. It was first introduced by Charnes \& Cooper \cite{charnes1959chance}. Since then, chance constrained optimization has been widely studied, and the range of applications is very large, e.g., resource allocation in communication and network systems \cite{kandukuri2002optimal,Hadi17}, information theory \cite{posada2020gait}, chemical engineering \cite{SONMEZ1999297}, computational finance \cite{kabanov2004geometric, ZHANG2012217}, metal cutting optimization \cite{Dupacov2010StochasticGP}, spatial gate sizing \cite{singh2008geometric}, profit maximization  \cite{kojic2018solving} and biochemical systems \cite{xu2014improved}, portfolio selection \cite{HAN20171189}, energy systems operations \cite{HUO2021107153}, water quality management \cite{dhar2006chance} and transportation problems \cite{sluijk2023chance}. In this chapter, we study chance constrained geometric programs. Liu et al. \cite{liu2016stochastic} propose some convex-based approximations to come up with lower and upper bounds for geometric programs with joint probabilistic constraints when the stochastic parameters are normally distributed and pairwise independent. Shiraz et al. \cite{khanjani2017fuzzy} use a duality algorithm to solve fuzzy chance constrained geometric programs. Tassouli \& Lisser \cite{TASSOULI2023765} propose a neurodynamic approach to solve geometric programs with joint probabilistic constraints, where the coefficients are normally distributed and the row vectors of the matrix are independent. Liu et al. \cite{liu2022distributionally} propose convex approximation-based algorithms to solve distributionally robust geometric programs with individual and joint chance constraints.

Geometric programming is a method for solving a class of nonlinear problems. It is used to minimize functions that are in the form of posynomials subject to constraints of the same type. It was first introduced by Duffin et al. \cite{duffin1967geometric}. Since then geometric programming was employed to solve several optimization problems, e.g, resource allocation in communication and network systems \cite{kandukuri2002optimal,Hadi17}, information theory \cite{posada2020gait, muqattash2006performance}, chemical engineering \cite{SONMEZ1999297}, computational finance \cite{kabanov2004geometric, ZHANG2012217}, metal cutting optimization \cite{Dupacov2010StochasticGP}, spatial gate sizing \cite{singh2008geometric}, profit maximization \cite{kojic2018solving} and biochemical systems \cite{xu2014improved}.

In this chapter, we focus on solving joint chance constrained geometric optimization problems. We study the case where the distribution of the random parameters is unknown, aka distributionally robust optimization. In fact, we may only know partial information about the statistical properties of the stochastic parameters. El Ghaoui \& Lebret \cite{el1997robust} use second-order cone programming to solve least-squares problems in which the stochastic parameters are not known but are bounded. Bertsimas \& Sim \cite{bertsimas2004price} introduce a less conservative approach to solve linear optimization problems with uncertain data. Bertsimas \& Brown \cite{bertsimas2009constructing} propose a general scheme for designing uncertainty sets for robust optimization. Wiesemann et al. \cite{wiesemann2014distributionally} propose standardized ambiguity sets for modeling and solving distributionally robust optimization problems. Peng et al. \cite{peng2021games} study one density-based uncertainty set and four two-moments based uncertainty sets to solve games with distributionally robust joint chance constraints. Cheng et al. \cite{cheng2014distributionally} solve a distributionally robust quadratic knapsack problem. Dou \& Anitescu \cite{DOU2019294} propose a new ambiguity set tailored to unimodal and seemingly symmetric distributions to deal with distributionally robust chance constraints. Li \& Ke \cite{LI2019452} approximate a distributionally robust chance constraint by the worst-case Conditional Value-at-Risk. Hanasusanto et al. \cite{HANASUSANTO20166} approximate two-stage distributionally robust programs with binary recourse decisions. Georghiou et al. \cite{georghiou2020primal} propose a primal-dual lifting scheme for the solution of two-stage robust optimization problems. Xia et al. \cite{XIA2023315} propose an efficient solution approach to the Nash equilibrium of the distributionally robust chance constrained games. Yang \& Li \cite{yang2023distributionally} use Sinkhorn ambiguity set to solve distributionally robust chance constrained optimization problems.

Recent papers have considered the use of distributionally robust approaches in transportation network optimization problems \cite{dai2020distributionally}, multistage distribution system planning \cite{zare2018distributionally}, portfolio optimization problems \cite{fonseca2012robust, wang2023distributionally}, planning and scheduling \cite{SHANG201853}, risk measures \cite{postek2016computationally}, multimodal demand problems \cite{hanasusanto2015distributionally}, design of hub location \cite{zhao2023distributionally}, studying flexibility of networks \cite{rayati2022distributionally}, appointment scheduling \cite{ZHANG2017139}, vehicle routine problems \cite{ghosal2020distributionally} and energy and reserve dispatch \cite{ORDOUDIS2021291}.

The use of neural networks to solve optimization problems has been actively studied since the 1980s, when the idea was first introduced by Tank \& Hopfield \cite{tank1986simple}. Xia \& Wang \cite{xia2004recurrent} present a recurrent neural network for solving nonlinear convex programming problems subject to nonlinear inequality constraints. Wang \cite{WANG1994629} proposes a deterministic annealing neural network for convex programming. Nazemi \& Omedi \cite{NAZEMI20131} present a neural network model for solving the shortest path problems. Tassouli \& Lisser \cite{TASSOULI2023765} propose a recurrent neural network to solve geometric joint chance constrained optimization problems. Wu \& Lisser \cite{wu2023deep} propose a physics-informed neural network to solve multiple linear programs formulated as initial value problems. Flexible architectures of neural networks have been developed to overcome the limitations of standard feed-forward neural networks and vanilla recurrent neural networks: physics-informed neural networks (PINNs) \cite{raissi2019physics}, conditional recurrent neural networks (RNNs), long short-term memories (LSTMs), gated recurrent units (GRUs) \cite{lauria2024conditional}. Conditional recurrent neural networks were developed for computer vision applications \cite{karpathy2015deep,vinyals2015show}. Recently, they found applications in neuroscience \cite{driscoll2024flexible}, optics \cite{lauria2024conditional} and big data \cite{fan2025conditional}, allowing to incorporate external features independent in time, which condition the sequential data learned by the model.

In addition to the significant accomplishments of individual recurrent neural networks, it is important to note that one-time-scale RNNs have limitations for constrained global optimization problems and more general problem domains. The dynamic behaviors of one-time-scale RNNs can exhibit drastic changes and become unpredictable when dealing with certain optimization problems. Neuroscience studies have provided evidence for two time-scales in the brain, with different processes operating at different time scales \cite{spitmaan2020multiple}. Therefore, a neurodynamic model with two time-scales is considered more biologically plausible for emulating brain functions than a model with only one time-scale. Xia et al. \cite{xia2023two} prove that two-timescale RNNs converge faster than the one-timescale RNNs. This chapter proposes a two-timescale duplex neurodynamic approach for distributionally robust joint chance constrained optimization problems, formulated via a biconvex reformulation. Unlike existing methods that provide lower or upper bounds for this kind of problem, the proposed approach employs two recurrent neural networks that operate collaboratively at different timescales and converge almost surely to a global optimal solution of the given distributionally robust optimization problem. 

In this chapter, we rely on the deterministic reformulations proposed in \cite{liu2022distributionally} and propose two-timescale neural network-based solutions that do not use any convex approximations or relaxations. We also rely on the one-time scale neural network proposed in \cite{TASSOULI2023765} to construct our two-time scale neural network.

The main contributions of our work are threefold.

\begin{itemize}
    \item[(i)] On the formulation side, we reformulate two neurodynamic approaches to solve the equivalent deterministic problems of the initial robust programs.
    \item[(ii)] On the theoretical side, we show that 
    the proposed neurodynamic approaches are stable and convergent.
    \item[(iii)] On the numerical side, we show that the proposed neurodynamic methods cover well the risk area induced by the distributionally robust chance constraints.
\end{itemize}

This Section \ref{ch6:sec:introduction} introduces the neurodynamic approaches for solving distributionally robust joint chance constrained geometric optimization problems and gives the scientific literature review related to this topic. The rest of the chapter is organized as follows. In Section \ref{ch6:sec:problem_statement}, we study two uncertainty sets to solve a distributionally robust geometric chance constrained optimization problem and give four deterministic equivalent problems. In Section \ref{ch6:sec:single_recurrent_neural_network}, we propose a recurrent neural network to solve the first three resulting problems and prove its convergence and stability. We consider in Section \ref{ch6:sec:two-time_scale_neurodynamic_duplex} a duplex of two two-timescale recurrent neural networks to solve the last deterministic problem and prove its convergence almost surely to the global optimum. In Section \ref{ch6:sec:numerical_experiments}, we evaluate the performances of the proposed neurodynamic approaches by solving a shape optimization problem and a telecommunication problem. Section \ref{ch6:sec:conclusion} concludes the research study and presents the numerical results obtained, and provides perspectives for further research.

\section{Problem statement and reformulation}
\label{ch6:sec:problem_statement}

\noindent The mathematical reformulations of the robust problems considered in this section are inspired from \cite{liu2022distributionally}, however, our theoretical results and algorithms are completely different.
\\
A general form of a geometric program is given as follows 
\begin{eqnarray}
&\min\limits_{t \in \mathbb{R}_{++}^M} &\sum\limits_{i=1}^{I_0} c_i^0 \prod_{j=1}^M t_j^{a_{ij}^0},  \label{ch6:P1}\\
&{\text{s.t}}& 
      \sum\limits_{i=1}^{I_k} c_i^k \prod_{j=1}^M t_j^{a_{ij}^k} \leq 1, k=1, ...., K, \notag
\end{eqnarray}
where  $c_i^k$, $i=1,...,I_k$, $k=1, ...., K$ are positive constants and the exponents $a_{ij}^k, i=1,...,I_k, j=1,...,M, k=1, ..., K$ are real constants.
\\
In this chapter, we consider the case where the coefficients $c_i$ are not known. Consequently, we reformulate the optimization problem (\ref{ch6:P1}) as follows 

\begin{align}
&\min\limits_{t \in \mathbb{R}_{++}^M} &&\sup\limits_{\mathcal{F}_0 \in \mathcal{D}_0 } \mathbb{E}_{\mathcal{F}_0}\left [\sum\limits_{i=1}^{I_0} c_i^0 \prod_{j=1}^M t_j^{a_{ij}^0}\right ],  \tag{$JCP$} \label{ch6:JCP}\\
&{\text{s.t}} &&\inf\limits_{\mathcal{F} \in \mathcal{D} }\mathbb{P}_{\mathcal{F}}\left (\sum\limits_{i=1}^{I_k} c_i^k \prod_{j=1}^M t_j^{a_{ij}^k} \leq 1, k=1, ...., K \right) \geq 1-\epsilon,  \notag
\end{align}
where $\mathcal{F}_0$ is the probabilistic distribution of vector $C^0 = (c_1^0, .., c_{I_0}^0)^T$,  $\mathcal{F}$ is the joint distribution for $C^1 = (c_1^1, .., c_{I_1}^1)^T$, ...,  $C^k = (c_1^k, .., c_{I_k}^k)^T$, $\mathcal{D}_0$ is the uncertainty set for the probability distribution $\mathcal{F}_0$, $\mathcal{D}$ is the uncertainty set for the probability distribution $\mathcal{F}$ and $1-\epsilon$, $\epsilon \in [0, 0.5] $, is the confidence parameter for the joint constraint.
\\
This chapter considers the distributionally robust geometric programs (\ref{ch6:JCP}) using two different sets of uncertainty. The first set focuses on uncertainties
in distributions, considering both known and unknown first two order moments. The second set incorporates first-order moments along with nonnegative support constraints.

\subsection{Uncertainty Sets with First Two Order Moments}

\noindent We first consider that the mean vector of $C^k$, $k=1,...,K$ lies in an ellipsoid of size $\gamma_{1}^k \geq 0$ with center $\mu_k$ and that the covariance matrix of  $C^k$, $k=1,...,K$ lies in a positive semidefinite cone of
center  {$\Sigma_k = \left\{ \sigma_{i,j}^k, i = 1, ..., I_k, i=1, ..., M \right\}$}. We define for every $k=1,...,K$

\begin{align*}
\mathcal{D}^2_k(\mu_k, \Sigma_k)= \left\{\mathcal{F}_k \left|
\begin{array}{rcl} 
  (\mathbb{E}_{\mathcal{F}_k}[{C^k}]-\mu_k)^T \Sigma_k^{-1}  (\mathbb{E}_{\mathcal{F}_k}[{C^k}]-\mu_k)\leq \gamma_1^k\\
  \text{COV}_{\mathcal{F}_k}({C^k}) \preceq \gamma_2^k\Sigma_k\
\end{array}\right.
\right\}
\end{align*}

\noindent where $\mathcal{F}_k$ is the probability distribution of $C^k$, $\gamma_2^k \geq 0$ and $\text{COV}_{\mathcal{F}_k}$ is a covariance operator under probability distribution ${\mathcal{F}_k}$ of $C^k$.

\vspace{.5cm}

\noindent Based on whether the row vectors $C^k$, $k=1,..,K$ are mutually independent or dependent, we have two cases.

\subsubsection{Case \texorpdfstring{(\ref{ch6:JCP})}\ \ with Jointly Independent Row Vectors}

\begin{assumption}
\label{ch6:assmp1}
We assume that $\mathcal{D} = \left\{ \mathcal{F} |  \mathcal{F} = \mathcal{F}_1 \mathcal{F}_2 ...  \mathcal{F}_K \right\}$, where $\mathcal{F}$ is the joint distribution for mutually independent random vectors $C^1$, $C^2$, ..., $C^K$ with marginals $\mathcal{F}_1$, $\mathcal{F}_2 $, ..., $\mathcal{F}_K$. 
\end{assumption}

\begin{theorem}
Given Assumption \ref{ch6:assmp1}, (\ref{ch6:JCP}) is equivalent to
\begin{align} 
& \min \limits_{t \in \mathbb{R}_{++}^M, y \in \mathbb{R}_{+}^K } &&  \sum_{i =1}^{I_0} \mu_i^0 \prod_{j=1}^M t_j^{a_{ij}^0} + \sqrt{\gamma_1^0} \sqrt{\sum\limits_{i =1}^{ I_0}\sum\limits_{l =1}^{I_0} \sigma_{i,l}^0 \prod_{j=1}^M t_j^{a_{ij}^0+a_{lj}^0}} \tag{$JCP_{ind}$} \label{ch6:JCP_ind}\\
&\text{s.t} &&\sum_{i =1}^{I_k} \mu_i^k \prod_{j=1}^M t_j^{a_{ij}^k}+\sqrt{\gamma_1^k} \sqrt{\sum\limits_{i =1}^{ I_k}\sum\limits_{l =1}^{I_k} \sigma_{i,l}^k \prod_{j=1}^M t_j^{a_{ij}^k+a_{lj}^k}} \notag\\
& &&+ \sqrt{\frac{y_k}{1-y_k}}\sqrt{\gamma_2^k} \sqrt{\sum\limits_{i =1}^{ I_k}\sum\limits_{l =1}^{I_k} \sigma_{i,l}^k \prod_{j=1}^M t_j^{a_{ij}^k+a_{lj}^k}} \leq 1 \quad \forall k=1,..., K \notag\\
& &&\prod_{k=1}^K y_k \geq 1-\epsilon, \quad 0 < y_k \leq 1 \quad \forall k=1,...,K \notag
\end{align}   
\end{theorem}

\begin{proof}
As the row vectors $C^k$, $k=1,..., K$ are mutually independent, (\ref{ch6:JCP}) is written equivalently by introducing $K$ nonegative auxiliary variables $y_k$ as \cite{TASSOULI2023765}.
\begin{eqnarray}
&\min\limits_{t \in \mathbb{R}_{++}^M}   &  \sup\limits_{\mathcal{F}_0 \in \mathcal{D}_0 } \mathbb{E}_{\mathcal{F}_0}\left [\sum\limits_{i=1}^{I_0} c_i^0 \prod_{j=1}^M t_j^{a_{ij}^0}\right ],  \notag\\
&{\text{s.t}}& 
          \inf\limits_{\mathcal{F}_k \in \mathcal{D}_k }\mathbb{P}_{\mathcal{F}_k}\left (\sum\limits_{i=1}^{I_k} c_i^k \prod_{j=1}^M t_j^{a_{ij}^k} \leq 1 \right) \geq y_k, \forall k=1, ...., K,  \notag \\
& & \prod_{k=1}^K y_k \geq 1-\epsilon, \text{ }  0 < y_k \leq 1 \text{ , } k=1,...,K. \notag
\end{eqnarray}
\\
By Theorem 1 in \cite{liu2022distributionally}, we conclude that (\ref{ch6:JCP}) is equivalent to (\ref{ch6:JCP_ind}).
\end{proof}
\noindent Problem (\ref{ch6:JCP_ind}) is not convex. By applying the logarithmic transformation $r_j = log(t_j)$, $j=1,...,M$ and $x_k = \text{log}(y_k)$, $k=1, ..., K$, we have the following equivalent reformulation of  
(\ref{ch6:JCP_ind})
\begin{align} 
&\min \limits_{r \in \mathbb{R}^M, x \in \mathbb{R}^K } &  \sum_{i =1}^{I_0} \mu_i^0 \text{exp}\left\{\sum_{j=1}^M {a_{ij}^0}r_j\right\} + \sqrt{\gamma_1^0} \sqrt{\sum\limits_{i =1}^{ I_0}\sum\limits_{l =1}^{I_0} \sigma_{i,l}^0  \text{exp} \left\{\sum_{j=1}^M (a_{ij}^0+a_{lj}^0)r_j\right\}} \tag{$JCP_{ind}^{log}$} \label{ch6:JCP_ind^log} \\
&\text{s.t}& 
        \sum_{i =1}^{I_k} \mu_i^k  \text{exp}\left\{\sum_{j=1}^M {a_{ij}^k}r_j\right\}+\sqrt{\gamma_1^k}  \sqrt{\sum\limits_{i =1}^{ I_k}\sum\limits_{l =1}^{I_k} \sigma_{i,l}^k  \text{exp} \left\{\sum_{j=1}^M (a_{ij}^k+a_{lj}^k)r_j\right\}} \notag\\
        & & + \sqrt{\gamma_2^k} \sqrt{\sum\limits_{i =1}^{ I_k}\sum\limits_{l =1}^{I_k} \sigma_{i,l}^k  \text{exp} \left\{\sum_{j=1}^M (a_{ij}^k+a_{lj}^k)r_j+\text{log}\left(\frac{e^{x_k}}{1-e^{x_k}} \right)\right\}} \leq 1 \quad \forall k=1,..., K \notag\\
&  &\sum_{k=1}^K x_k \geq \text{log}(1-\epsilon), \quad x_k \leq 0 \quad \forall k=1,...,K \notag
\end{align}   

\begin{theorem} \cite{liu2022distributionally}
   If $\sigma_{i,l}^k \geq 0$ for all $i$, $l$ and $k$, problem (\ref{ch6:JCP_ind^log}) is a convex programming problem.
\end{theorem}

\subsubsection{Case \texorpdfstring{(\ref{ch6:JCP})}\ \ with Jointly Dependent Row Vectors.}
\noindent In this case, (\ref{ch6:JCP}) is equivalent to  \cite{liu2022distributionally}

\begin{align} 
&\min \limits_{t \in \mathbb{R}_{++}^M, y \in \mathbb{R}_{+}^K } &&\sum_{i =1}^{I_0} \mu_i^0 \prod_{j=1}^M t_j^{a_{ij}^0} + \sqrt{\gamma_1^0} \sqrt{\sum\limits_{i =1}^{ I_0}\sum\limits_{l =1}^{I_0} \sigma_{i,l}^0 \prod_{j=1}^M t_j^{a_{ij}^0+a_{lj}^0}} \tag{$JCP_{dep}$} \label{ch6:JCP_dep}\\
&\text{s.t}&&\sum_{i=1}^{I_k} \mu_i^k \prod_{j=1}^M t_j^{a_{ij}^k}+\sqrt{\gamma_1^k} \sqrt{\sum\limits_{i=1}^{ I_k}\sum\limits_{l=1}^{I_k} \sigma_{i,l}^k \prod_{j=1}^M t_j^{a_{ij}^k+a_{lj}^k}} \notag\\
& &&+ \sqrt{\frac{y_k}{1-y_k}}\sqrt{\gamma_2^k} \sqrt{\sum\limits_{i=1}^{ I_k}\sum\limits_{l=1}^{I_k} \sigma_{i,l}^k \prod_{j=1}^M t_j^{a_{ij}^k+a_{lj}^k}} \leq 1 \quad \forall k=1,..., K \notag\\
& &&\sum_{k=1}^K y_k \geq K-\epsilon, \text{ }  0 < y_k \leq 1 \quad \forall k=1,...,K \notag
\end{align} 
As for the independent case, we obtain, using the same logarithmic transformation, the following biconvex equivalent problem for (\ref{ch6:JCP_dep})

\begin{align} 
& \min \limits_{r \in \mathbb{R}^M, x \in \mathbb{R}^K } &  \sum_{i =1}^{I_0} \mu_i^0 \text{exp}\left\{\sum_{j=1}^M {a_{ij}^0}r_j\right\} + \sqrt{\gamma_1^0} \sqrt{\sum\limits_{i =1}^{ I_0}\sum\limits_{l =1}^{I_0} \sigma_{i,l}^0  \text{exp} \left\{\sum_{j=1}^M (a_{ij}^0+a_{lj}^0)r_j\right\}} \tag{$JCP_{dep}^{log}$} \label{ch6:JCP_dep^log} \\
& \text{s.t}& 
        \sum_{i =1}^{I_k} \mu_i^k  \text{exp}\left\{\sum_{j=1}^M {a_{ij}^k}r_j\right\}+\sqrt{\gamma_1^k}  \sqrt{\sum\limits_{i =1}^{ I_k}\sum\limits_{l =1}^{I_k} \sigma_{i,l}^k  \text{exp} \left\{\sum_{j=1}^M (a_{ij}^k+a_{lj}^k)r_j\right\}} \notag\\
        & & + \sqrt{\gamma_2^k} \sqrt{\sum\limits_{i =1}^{ I_k}\sum\limits_{l =1}^{I_k} \sigma_{i,l}^k  \text{exp} \left\{\sum_{j=1}^M (a_{ij}^k+a_{lj}^k)r_j+\text{log} \left(\frac{y_k}{1-y_k}\right)\right\}} \leq 1 \quad \forall k=1,..., K \notag\\
&  &\sum_{k=1}^K y_k \geq K-\epsilon \quad 0 < y_k \leq 1 \quad \forall k=1,...,K \notag
\end{align}   

\begin{theorem} \cite{liu2022distributionally}
    If $\epsilon \leq 0.5$ and $\sigma_{i,l}^k \geq 0$ for all $i$, $l$ and $k$, problem (\ref{ch6:JCP_dep^log}) is a convex programming problem.

\end{theorem}

\subsection{Uncertainty Sets with Known First Order Moment and Nonnegative Support}

\noindent In this section, we consider uncertainty sets with nonnegative supports and known first-order moments. The uncertainty sets for (\ref{ch6:JCP}) can be formulated as follows, with $\mu^k > 0$.

\begin{align*}
\mathcal{D}^3_k(\mu_k, \Sigma_k)=  \biggl \{\mathcal{F}_k \bigg|
\begin{array}{rcl} 
  \mathbb{E}[C^k] = \mu^k\\
  \mathbb{P}_{\mathcal{F}_k}[C^k \geq 0] = 1
\end{array}
 \biggl \} \quad \forall k=1,...,K
\end{align*}

\subsubsection{Case \texorpdfstring{(\ref{ch6:JCP})}\ \ with Jointly Independent Row Vectors.}

\noindent We first consider the case when the marginal distributions in the uncertainty set are jointly independent. Using the strong duality \cite{liu2022distributionally}, (\ref{ch6:JCP}) can be reformulated as follows \cite{peng2022bounds}

\vspace{.5cm}

\begin{align}
&\min\limits_{t \in \mathbb{R}_{++}^M, \lambda, \beta, \pi} &&\sum\limits_{i=1}^{I_0} \mu_i^0 \prod_{j=1}^M t_j^{a_{ij}^0} \tag{$JCP_{NS}^{ind}$} \label{ch6:JCP_NS^ind}\\
&{\text{s.t}} &&\prod_{k=1}^K y_k \geq 1-\epsilon \quad \forall y_k \in [0, 1] \quad \forall k=1,...,K \notag\\
& &&y_k \lambda_k^{-1} - \lambda_k^{-1}{\beta^k}^T\mu^k \leq 1 \quad \forall k=1, ...., K \notag\\
& &&\beta_k \leq 0, 0 < \lambda \leq 1 \quad \forall  k=1, ...., K \notag\\
& &&\lambda_k^{-1} \pi_k \geq 1 \quad \forall k=1, ...., K \notag\\
& &&(-\beta_k)^{-1} \pi_k  \prod_{j=1}^M t_j^{a_{ij}^k} \leq 1 \quad \forall i=1,...,I_k \quad \forall k=1, ...., K \notag
\end{align}

\noindent (\ref{ch6:JCP}) can be reformulated as a convex problem using a logarithmic transformation $x_j = \text{log}(y_j)$, $t_j = \text{log}(r_j)$, $\Tilde{\lambda_k} = \text{log}(\lambda_k)$, $\Tilde{\beta_k} = \text{log}(-\beta_k)$, $\Tilde{\pi} = \text{log}(\pi)$. Problem (\ref{ch6:JCP_NS^ind}) becomes,

\begin{align}
&\min\limits_{x, r, \Tilde{\lambda}, \Tilde{\beta}, \Tilde{\pi}} &&\sum\limits_{i=1}^{I_0} \mu_i^0 \text{exp}\left\{\sum_{j=1}^M a_{ij}^0 r_j\right\} \tag{$JCP_{NS-ind}^{log}$} \label{ch6:JCP_NS-ind^log} \\
& {\text{s.t}} &&\sum\limits_{k=1}^K x_k \geq \text{log}(1-\epsilon) \quad \forall x_k \leq 0 \quad \forall k=1,...,K \notag\\
& &&\text{exp}(x_k-\Tilde{\lambda}_k) + \sum_{i=1}^{I_k} \text{exp}\left\{-\Tilde{\lambda}_k+\Tilde{\beta}_i^k+\text{log}{\mu_i^k} \right\}\leq 1 \quad \forall k=1, ...., K \notag\\
& &&\Tilde{\lambda}_k \leq 0 \quad \forall k=1, ...., K \notag\\
& &&\Tilde{\lambda}_k \leq \Tilde{\pi}_k \quad \forall k=1, ...., K \notag\\
& &&\Tilde{\pi}_k +  \sum_{j=1}^M a_{ij}^kr_j - \Tilde{\beta}_i^k \leq 0, \quad \forall i=1,...,I_k \quad \forall k=1, ...., K \notag
\end{align}

\subsubsection{Case \texorpdfstring{(\ref{ch6:JCP})}\ \ with Jointly Dependent Row Vectors.}

\noindent In the case where the constraints of (\ref{ch6:JCP}) are jointly dependent, we have the following deterministic equivalent 

\begin{align}
&(\text{$\text{JCP}_{NS}^{\text{dep}}$ })\min\limits_{t \in \mathbb{R}_{++}^M, \lambda, \beta, \pi} &&\sum\limits_{i=1}^{I_0} \mu_i^0 \prod_{j=1}^M t_j^{a_{ij}^0}, \label{ch6:JCP_NS^dep}\\
&{\text{s.t}} &&\sum_{k=1}^K y_k \geq K-\epsilon, \text{ } 0 \leq y_k \leq 1 \text{ , }  k=1,...,K,\\
& && y_k \lambda_k^{-1} - \lambda_k^{-1}{\beta^k}^T\mu^k \leq1, k=1, ...., K, \\
& && \beta_k \leq 0, 0 < \lambda \leq 1, k=1, ...., K,\\
& && \lambda_k^{-1} \pi_k \geq 1,  k=1, ...., K,\\
& && (-\beta_k)^{-1} \pi_k  \prod_{j=1}^M t_j^{a_{ij}^k} \leq 1, i=1,...,I_k,  k=1, ...., K,\label{ch6:eq16}
\end{align}

\noindent We apply a log transformation to convert (\ref{ch6:JCP_NS^dep}) into a biconvex problem. We take $t_j = \text{log}(r_j)$, $\Tilde{\lambda_k} = \text{log}(\lambda_k)$, $\Tilde{\beta_k} = \text{log}(-\beta_k)$, $\Tilde{\pi} = \text{log}(\pi)$ and obtain

\begin{align}
&\min\limits_{x, r, \Tilde{\lambda}, \Tilde{\beta}, \Tilde{\pi}} &&\sum\limits_{i=1}^{I_0} \mu_i^0 \text{exp}\left\{\sum_{j=1}^M a_{ij}^0 r_j\right\} \tag{$JCP_{NS-dep}^{log}$} \label{ch6:JCP_NS-dep^log}\\
& {\text{s.t}} &&\sum_{k=1}^K y_k \geq K-\epsilon \quad \forall y_k \in [0,1] \quad \forall k=1,...,K \notag\\
& && y_k \text{exp}(-\Tilde{\lambda}_k) + \sum_{i=1}^{I_k} \text{exp}\left\{-\Tilde{\lambda}_k+\Tilde{\beta}_i^k+\text{log}{\mu_i^k} \right\}\leq 1 \quad \forall k=1, ...., K \notag\\
& && \Tilde{\lambda}_k \leq 0, \quad \forall k=1, ...., K \notag\\
& && \Tilde{\lambda}_k \leq \Tilde{\pi}_k \quad \forall k=1, ...., K \notag\\
& && \Tilde{\pi}_k +  \sum_{j=1}^M a_{ij}^kr_j - \Tilde{\beta}_i^k \leq 0 \quad \forall i=1,...,I_k \quad \forall k=1, ...., K \notag
\end{align}

\section{A dynamical recurrent neural network for
\texorpdfstring{(\ref{ch6:JCP_dep^log}), (\ref{ch6:JCP_ind^log})} \ \ and
(\texorpdfstring{\ref{ch6:JCP_NS-ind^log}} \ )}
\label{ch6:sec:single_recurrent_neural_network}

\noindent The proposed neural network algorithm in this section is an important extension of the one in Tassouli \& Lisser \cite{TASSOULI2023765}.

\vspace{.5cm}

\noindent Observe that (\ref{ch6:JCP_dep^log}), (\ref{ch6:JCP_ind^log}) and (\ref{ch6:JCP_NS-ind^log}) can be written in the following general form

\begin{eqnarray}
    &\min\limits_{z} & f(z), \label{ch6:eq:min_f}\\
    &{\rm s.t.}&  g(z) \leq 0, \notag
\end{eqnarray}
\noindent where $f$ and $g$ are two convex functions.

\vspace{.5cm}

\noindent For (\ref{ch6:JCP_ind^log}), $z=(r,x)^T$, $f(z) = \sum_{i =1}^{I_0} \mu_i^0 \text{exp}\left\{\sum_{j=1}^M {a_{ij}^0}r_j\right\} + \sqrt{\gamma_1^0} \sqrt{\sum\limits_{i =1}^{ I_0}\sum\limits_{l =1}^{I_0} \sigma_{i,l}^0  \text{exp} \left\{\sum_{j=1}^M (a_{ij}^0+a_{lj}^0)r_j\right\}}$ and 

\begin{align*}
g(z) = \left( \begin{array}{c}
  \sum\limits_{i =1}^{I_1} \mu_i^1  \text{exp}\left\{\sum_{j=1}^M {a_{ij}^1}r_j\right\}+\sqrt{\gamma_1^1}  \sqrt{\sum\limits_{i =1}^{ I_1}\sum\limits_{l =1}^{I_1} \sigma_{i,l}^1  \text{exp} \left\{\sum\limits_{j=1}^M (a_{ij}^1+a_{lj}^1)r_j\right\}} \\
  + \sqrt{\frac{e^{x_1}}{1-e^{x_1}}}\sqrt{\gamma_2^1} \sqrt{\sum\limits_{i =1}^{ I_1}\sum\limits_{l =1}^{I_1} \sigma_{i,l}^1  \text{exp} \left\{\sum\limits_{j=1}^M (a_{ij}^1+a_{lj}^1)r_j\right\}} -1\\
  \vdots \\
    \sum\limits_{i=1}^{I_K} \mu_i^K  \text{exp}\left\{\sum\limits_{j=1}^M {a_{ij}^K}r_j\right\}+\sqrt{\gamma_1^K}  \sqrt{\sum\limits_{i =1}^{ I_K}\sum\limits_{l =1}^{I_K} \sigma_{i,l}^K  \text{exp} \left\{\sum_{j=1}^M (a_{ij}^K+a_{lj}^K)r_j\right\}}+\\ \sqrt{\frac{e^{x_K}}{1-e^{x_K}}}\sqrt{\gamma_2^K} \sqrt{\sum\limits_{i =1}^{ I_K}\sum\limits_{l =1}^{I_K} \sigma_{i,l}^K  \text{exp} \left\{\sum\limits_{j=1}^M (a_{ij}^K+a_{lj}^K)r_j\right\}} -1\\
     \text{log}(1-\epsilon) - \sum_{k=1}^K x_k\\
     x_1\\
     \vdots\\
     x_K
\end{array} \right)
\end{align*}

\vspace{.5cm}

\noindent For (\ref{ch6:JCP_dep^log}), $z=(r,x)^T$, $f(z) = \sum_{i =1}^{I_0} \mu_i^0 \text{exp}\left\{\sum_{j=1}^M {a_{ij}^0}r_j\right\} + \sqrt{\gamma_1^0} \sqrt{\sum\limits_{i =1}^{ I_0}\sum\limits_{l =1}^{I_0} \sigma_{i,l}^0  \text{exp} \left\{\sum_{j=1}^M (a_{ij}^0+a_{lj}^0)r_j\right\}}$ and 

\begin{align*}
  g(z) = \left( \begin{array}{c}
  \sum\limits_{i =1}^{I_1} \mu_i^1  \text{exp}\left\{\sum_{j=1}^M {a_{ij}^1}r_j\right\}+\sqrt{\gamma_1^1}  \sqrt{\sum\limits_{i =1}^{ I_1}\sum\limits_{l =1}^{I_1} \sigma_{i,l}^1  \text{exp} \left\{\sum\limits_{j=1}^M (a_{ij}^1+a_{lj}^1)r_j\right\}} \\
  + \sqrt{\frac{e^{x_1}}{1-e^{x_1}}}\sqrt{\gamma_2^1} \sqrt{\sum\limits_{i =1}^{ I_1}\sum\limits_{l =1}^{I_1} \sigma_{i,l}^1  \text{exp} \left\{\sum\limits_{j=1}^M (a_{ij}^1+a_{lj}^1)r_j\right\}} -1\\
  \vdots \\
    \sum\limits_{i=1}^{I_K} \mu_i^K  \text{exp}\left\{\sum\limits_{j=1}^M {a_{ij}^K}r_j\right\}+\sqrt{\gamma_1^K}  \sqrt{\sum\limits_{i =1}^{ I_K}\sum\limits_{l =1}^{I_K} \sigma_{i,l}^K  \text{exp} \left\{\sum_{j=1}^M (a_{ij}^K+a_{lj}^K)r_j\right\}}+\\ \sqrt{\frac{e^{x_K}}{1-e^{x_K}}}\sqrt{\gamma_2^K} \sqrt{\sum\limits_{i =1}^{ I_K}\sum\limits_{l =1}^{I_K} \sigma_{i,l}^K  \text{exp} \left\{\sum\limits_{j=1}^M (a_{ij}^K+a_{lj}^K)r_j\right\}} -1\\
     \text{log}(K-\epsilon) - \sum_{k=1}^K x_k\\
     x_1\\
     \vdots\\
     x_K
\end{array} \right)
\end{align*}

\noindent For (\ref{ch6:JCP_NS-ind^log}),  $z = (r,x, \Tilde{\lambda}, \Tilde{\beta}, \Tilde{\pi})^T$, $f(z) =\sum\limits_{i=1}^{I_0} \mu_i^0 \prod_{j=1}^M t_j^{a_{ij}^0} $ and \begin{align*}
    g(z) = \left( \begin{array}{c}
 \text{log}(1-\epsilon) -  \sum\limits_{k=1}^K x_k\\
 x_1\\
 \vdots\\
 x_K\\
  \text{exp}(x_1-\Tilde{\lambda}_1) + \sum\limits_{i=1}^{I_1} \text{exp}\left\{-\Tilde{\lambda}_1+\Tilde{\beta}_i^1+\text{log}{\mu_i^1} \right\}-1\\
  \vdots\\
   \text{exp}(x_K-\Tilde{\lambda}_K) + \sum\limits_{i=1}^{I_K} \text{exp}\left\{-\Tilde{\lambda}_K+\Tilde{\beta}_i^K+\text{log}{\mu_i^K} \right\} -1\\
    \Tilde{\lambda}_1\\
    \vdots\\
    \Tilde{\lambda}_1 -\Tilde{\pi}_1 \\
    \vdots \\
     \Tilde{\lambda}_K -\Tilde{\pi}_K \\
  \Tilde{\pi}_1 +  \sum_{j=1}^M a_{ij}^1r_j - \Tilde{\beta}_i^1\leq 0, i=1,...,I_1\\
  \vdots\\
   \Tilde{\pi}_K +  \sum_{j=1}^M a_{ij}^Kr_j - \Tilde{\beta}_i^K\leq 0, i=1,...,I_K\\
\end{array} \right)
\end{align*}

\noindent We know that $z^*$ is an optimal solution to (\ref{ch6:eq:min_f}) if and only if the following Karush–Kuhn–Tucker (KKT) conditions hold.

\begin{align*}
    &\nabla f(z) + \nabla g(z)^T\gamma = 0\\
    & \gamma \geq 0, \gamma^Tg(z)=0&
\end{align*}

\noindent Now, let $z(.)$ and $\gamma(.)$ be two time-dependent variables. The objective is to develop a continuous-time dynamical system that converges to the KKT point of the nonlinear programming problem (\ref{ch6:eq:min_f}). Hence, our current goal is to construct a neural network that converges to the KKT point of the nonlinear programming problem (\ref{ch6:eq:min_f}). We can outline the neural network model associated with (\ref{ch6:eq:min_f}) by the following nonlinear dynamical system

\begin{align}
   & \kappa \frac{dz}{dt} = -\left( \nabla f(z)+ \nabla g(z)^T\left(\gamma+g(z)\right)_+ \right)&\label{ch6:eq:KKT_1}\\
   & \kappa \frac{d\gamma}{dt} = -\gamma+\left(\gamma+g(z)\right)_+&\label{ch6:eq:KKT_2}
\end{align}

\noindent where $\kappa$ is a given convergence rate and  {$(x)_+ = \left(\max(x_1,0), \max(x_2,0), ..., \max(x_n,0)\right)$, for each $x=(x_1,x_2, ..., x_n) \in \mathbb{R}^n$}.

\begin{lemma}\label{ch6:th2}
    $(z^*, \gamma^*)$ is an equilibrium point of (\ref{ch6:eq:KKT_1})-(\ref{ch6:eq:KKT_2}) if and only if $z^*$ is an optimal solution of (\ref{ch6:eq:min_f}) where $\gamma^*$ is the corresponding Lagrange multiplier.
\end{lemma}

\begin{lemma}

\noindent For any initial point $(z(t_0), \gamma(t_0))$, there exists
a unique continuous solution $(z(t), \gamma(t))$ for (\ref{ch6:eq:KKT_1})-(\ref{ch6:eq:KKT_2}).
\end{lemma}

\begin{lemma}
    The neural network proposed in equations (\ref{ch6:eq:KKT_1})-(\ref{ch6:eq:KKT_2}) exhibits global stability in the Lyapunov sense. Furthermore, the dynamical network globally converges to a KKT point denoted $(z^*, \gamma^*)$ where $z^*$ is the optimal solution of the problem (\ref{ch6:eq:min_f}).
\end{lemma}

\begin{proof}

\noindent Let $\zeta = (z, \gamma)$, we define 
\begin{align*}
    U(\zeta) =  \begin{bmatrix}
 -\left( \nabla f(z)+ \nabla g(z)^T\left(\gamma+g(z)\right)_+ \right)\\
-\gamma+\left(\gamma+g(z)\right)_+
\end{bmatrix}
\end{align*}
First, consider the following Lyapunov function
\begin{equation*}
  E(\zeta) = ||U(\zeta)||^2 + \frac{1}{2} ||\zeta-\zeta^*||, 
\end{equation*} where $\zeta^* = (z^*, \gamma^*)$ is an equilibrium point of (\ref{ch6:eq:KKT_1})-(\ref{ch6:eq:KKT_2}).\\
$\frac{dE(\zeta(t))}{dt} = \frac{dU}{dt}^T U + U^T\frac{dU}{dt}+ (\zeta-\zeta^*)^T\frac{d\zeta}{dt}$. Observe that $\frac{dU}{dt}= \frac{dU}{d\zeta} \times \frac{d\zeta}{dt} = \nabla U(\zeta)U(\zeta)$.
Without loss of generality suppose that there exists $p\in \mathbb{N}$ such that $(\gamma+g(z))_+ = (\gamma_1+g_1(z)), ..., (\gamma_p+g_p(z)), 0, ..., 0)$, and we define $g^p = (g_1, ..., g_p)$.\\
We have

\begin{align*}
  \nabla U(\zeta) =
  \begin{bmatrix}
     -\left( \nabla^2 f(z)+ \sum_{i=1}^p\nabla^2 g^p(z)\left(\gamma_p+g_p(z)\right)+\nabla g(z)^T\nabla g(z) \right) & -\nabla g^p(z)^T\\
    \nabla g^p(z) & S_p
  \end{bmatrix}
\end{align*}

\noindent where

\begin{align*}
    S_p =
    \begin{bmatrix}
    &O_{p \times p} & O_{p \times (N-p)}\\
    &O_{(N-p) \times q} & I_{(N-p) \times (N-p)}\\
    \end{bmatrix}
\end{align*}

\noindent and $N$ is the length of vector $\gamma$.\\
Since $f$ and $g$ are convex, the Hessian matrices $\nabla^2f$ and $\nabla^2g^p$ are positive semidefinite. Furthermore, $\nabla g^T\nabla g$ is positive semidefinite, so we conclude that $\nabla U$ is negative semidefinite.

\vspace{.5cm}

\noindent Back to the expression of $\frac{dE(\zeta(t))}{dt}$, we have
\begin{align*}
    \frac{dE(\zeta(t))}{dt} = \underbrace{U^T(\nabla U+ \nabla U^T) U}_{\leq 0 \text{ since $\nabla U$ is negative semidefinite}}+  \underbrace{(\zeta-\zeta^*)^T (U(\zeta)-U(\zeta^*))}_{\leq 0 \text{ by Lemma 4 in \cite{TASSOULI2023765}}} \leq 0
\end{align*}

\noindent Then, the neural network (\ref{ch6:eq:KKT_1})-(\ref{ch6:eq:KKT_2}) is globally stable in the sense of Lyapunov. Next, similarly to the proof of Theorem 5 in \cite{TASSOULI2023765}, we prove that the dynamical neural network (\ref{ch6:eq:KKT_1})-(\ref{ch6:eq:KKT_2}) is globally convergent to $(z^*, \gamma^*)$ where $z^*$ is the optimal solution of (\ref{ch6:eq:min_f}).
\end{proof}

\noindent The advantage of a dynamical recurrent neural network to solve problems (\ref{ch6:JCP_dep^log}), (\ref{ch6:JCP_ind^log}), and (\ref{ch6:JCP_NS-ind^log}) is to solve multiple instances of the problems at the same time after training the neural network. To do this, we consider a conditional recurrent neural network architecture \cite{lauria2024conditional}. This variant of RNN conditions the prediction based on a given set of external parameters $\theta \in \Theta$, which are not part of the sequential data. We consider problem data as external parameters modeling different instances of the same problem.

Let $\theta \in \Theta$ with $\Theta$ a compact set of parameters. The
conditional RNN associated to equations (\ref{ch6:eq:KKT_1})-(\ref{ch6:eq:KKT_2}) is given by the following system (\ref{ch6:eq:conditional_KKT_1})-(\ref{ch6:eq:conditional_KKT_2})

\begin{align}
    & \kappa \frac{dz}{dt} = -\left( \nabla f_{\theta}(z)+ \nabla g_{\theta}(z)^T\left(\gamma+g_{\theta}(z)\right)_+ \right)&\label{ch6:eq:conditional_KKT_1}\\
    & \kappa \frac{d\gamma}{dt} =
-\gamma+\left(\gamma+g_{\theta}(z)\right)_+&\label{ch6:eq:conditional_KKT_2}
\end{align}

\begin{figure}[!htb]
 \includegraphics[scale=1]{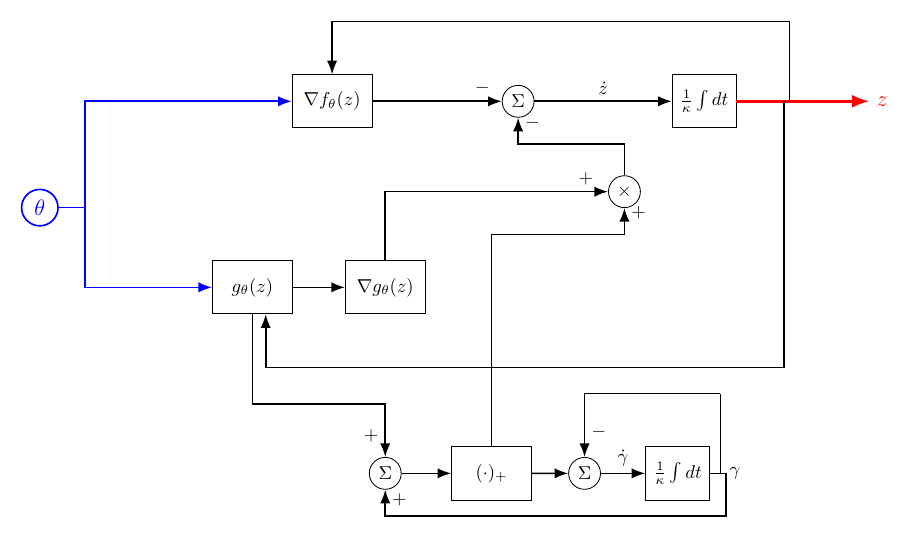}
 \caption{A block diagram for the neural network (\ref{ch6:eq:conditional_KKT_1}-\ref{ch6:eq:conditional_KKT_2})}
 \label{ch6:fig:block_diagram_circuit}
\end{figure}

\noindent To solve multiple instances of the same problem, we consider that
each $\theta$ represents a different instance of the problem data
\cite{wu2023deep}. In the case of problems (\ref{ch6:JCP_dep^log}),
(\ref{ch6:JCP_ind^log}) and (\ref{ch6:JCP_NS-ind^log}), we have $\theta = \{(\mu_i^k, a_i^k, \epsilon) \text{ } | \text{ } \forall k \in \llbracket 0, K \rrbracket \text{ } \forall i \in I_k\}$. Each $\theta$ can also represent a combination of such data. When solving one instance of an optimization problem, the parameter $\theta$ is constant, and the recurrent neural network
(\ref{ch6:eq:conditional_KKT_1})-(\ref{ch6:eq:conditional_KKT_2}) degrades to
(\ref{ch6:eq:KKT_1})-(\ref{ch6:eq:KKT_2}). To illustrate this feature, we present in Figure \ref{ch6:fig:block_diagram_circuit} a generalized circuit implementation realizing the system (\ref{ch6:eq:conditional_KKT_1})-(\ref{ch6:eq:conditional_KKT_2}).

\section{A two-time scale neurodynamic duplex for (\texorpdfstring{\ref{ch6:JCP_NS-dep^log}} \ )}
\label{ch6:sec:two-time_scale_neurodynamic_duplex}

\noindent (\ref{ch6:JCP_NS-dep^log}) can be written in the following general form 

\begin{eqnarray}
&\min\limits_{z,y} & f(z), \label{ch6:eq:min_f_z_y} \\
&{\rm s.t.}&  g(z,y) \leq 0, \notag
\end{eqnarray}

\noindent where $f$ is a convex function and $g$ is a biconvex function, $z = (r, \Tilde{\lambda}, \Tilde{\beta}, \Tilde{\pi})^T$, $f(z) =\sum\limits_{i=1}^{I_0} \mu_i^0 \prod_{j=1}^M t_j^{a_{ij}^0} $ and

\begin{align*}
g(z,y) = \left( \begin{array}{c}
K-\epsilon-\prod\limits_{k=1}^K y_k\\
 -y_1\\
 \vdots\\
 -y_K\\
  y_1-1\\
 \vdots\\
 y_K-1\\
  y_1\text{exp}(-\Tilde{\lambda}_1) + \sum\limits_{i=1}^{I_1} \text{exp}\left\{-\Tilde{\lambda}_1+\Tilde{\beta}_i^1+\text{log}{\mu_i^1} \right\}-1\\
  \vdots\\
  y_K \text{exp}(-\Tilde{\lambda}_K) + \sum\limits_{i=1}^{I_K} \text{exp}\left\{-\Tilde{\lambda}_K+\Tilde{\beta}_i^K+\text{log}{\mu_i^K} \right\} -1\\
    \Tilde{\lambda}_1\\
    \vdots\\
    \Tilde{\lambda}_1 -\Tilde{\pi}_1 \\
    \vdots \\
     \Tilde{\lambda}_K -\Tilde{\pi}_K \\
  \Tilde{\pi}_1 +  \sum_{j=1}^M a_{ij}^1r_j - \Tilde{\beta}_i^1\leq 0, i=1,...,I_1\\
  \vdots\\
   \Tilde{\pi}_K +  \sum_{j=1}^M a_{ij}^Kr_j - \Tilde{\beta}_i^K\leq 0, i=1,...,I_K\\
\end{array} \right)
\end{align*}

\noindent We denote $\mathcal{U} = \{z,y \text{ }| \text{ } g(z,y) \leq 0\}$ the feasible set of (\ref{ch6:eq:min_f_z_y}). The Lagrangian function of problem (\ref{ch6:eq:min_f_z_y}) is defined as follows: 

\begin{align}
    \mathcal{L}(z,y,\omega) = f(z) + \omega^T g(z,y).
\end{align}

\noindent For any $(z,y) \in \mathcal{U}$, the KKT conditions are stated as follows:

\begin{align}
    &\nabla L(z,y,\omega) = 0,\label{ch6:eq:KKT_Lagrangian_1}\\
    &\omega \geq 0, \quad \omega^Tg(z,y) = 0.\label{ch6:eq:KKT_Lagrangian_2}
\end{align}

\begin{definition}\label{ch6:def1}
    Let $(z,y) \in \mathcal{U}$, $(z,y)$ is called a partial optimum of (\ref{ch6:eq:min_f_z_y}) if and only if 
    \begin{equation*}
        f(z) \leq f(\tilde{z}), \forall \tilde{z} \in \mathcal{U}_y,
    \end{equation*}
    where $\mathcal{U}_y = \{z \text{ }| \text{ } g(z,y) \leq 0\}$.
\end{definition}

\begin{lemma}\label{ch6:th:KKT_equivalence}
    The KKT system (\ref{ch6:eq:KKT_Lagrangian_1})-(\ref{ch6:eq:KKT_Lagrangian_2}) is equivalent to the following system
    \begin{align}
    &\nabla f(z) +  \nabla_z g(z, y)^T (\omega+g(x,z))_+ = 0 &\label{ch6:eq:KKT_equivalent_1}\\
    &  \nabla_yg(z, y)^T(\omega+g(z,y))_+ =0&\\
    &(\omega+g(x, z))_+-\omega=0 & \label{ch6:eq:KKT_equivalent_2}
\end{align}
\end{lemma}

\begin{figure}[!htb] 
\hspace{2.8 cm}
 \includegraphics[scale=0.8]{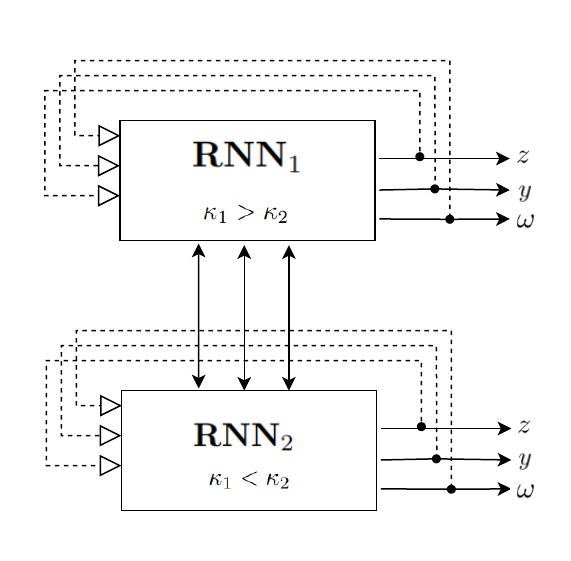}
 \caption{A block diagram depicting a duplex neurodynamic system with a two-timescale configuration}
\label{ch6:fig:block_diagram}
\end{figure}

\noindent Based on the equations (\ref{ch6:eq:KKT_equivalent_1})-(\ref{ch6:eq:KKT_equivalent_2}), we consider the following two-time-scale recurrent neural network model

\begin{flalign}
    &\kappa_1 \frac{dz}{dt} =-\left( \nabla f(z) +  \nabla_z g(z, y)^T (\omega+g(x,z))_+\right),& \label{ch6:NN1}\\
    &\kappa_2 \frac{dy}{dt} = -\left(\nabla_yg(z, y)^T(\omega+g(z,y))_+ \right),&\\
    &\kappa_2 \frac{d\omega}{dt} = -\omega + (\lambda+g(z,y))_+ ,&\label{ch6:NN2}
\end{flalign}

\noindent where $(z,y, \omega)$ are now time-dependent variables and $\kappa_1$ and $\kappa_2$ are two time scaling constants with $\kappa_1 \neq \kappa_2$. We propose a duplex of two two-time-scale recurrent neural networks (\ref{ch6:NN1})-(\ref{ch6:NN2}) for solving (\ref{ch6:eq:min_f}), one with $\kappa_1 > \kappa_2$ and the second with $\kappa_1 < \kappa_2$ as shown in Figure \ref{ch6:fig:block_diagram}.

\begin{theorem}
    $(z,y,\omega)$ is an equilibrium point of (\ref{ch6:NN1})-(\ref{ch6:NN2}) if and only if $(z,y,\omega)$ is a KKT point of (\ref{ch6:eq:min_f_z_y}).
\end{theorem}

\begin{proof}
    Let $(z,y,\omega)$ is an equilibrium point of (\ref{ch6:NN1})-(\ref{ch6:NN2}). We have then 
    \begin{align*}
        \frac{dz}{dt} &=0  \Longleftrightarrow -\left( \nabla f(z) +  \nabla_z g(z, y)^T (\omega+g(x,z))_+\right) = 0\\
        \frac{dy}{dt} &=0   \Longleftrightarrow -\left(\nabla_yg(z, y)^T(\omega+g(z,y))_+ \right)=0\\
        \frac{d\omega}{dt} &=0  \Longleftrightarrow -\omega + (\lambda+g(z,y))_+=0.
    \end{align*}
    We obtain system (\ref{ch6:eq:KKT_equivalent_1})-(\ref{ch6:eq:KKT_equivalent_2}). By Theorem \ref{ch6:th:KKT_equivalence}, the conclusion follows. The converse part of the Theorem is straightforward.
\end{proof}

\noindent The process begins by initializing the state variables of the neurodynamic models. Subsequently, each model undergoes a precise local search based on its dynamics to optimize its performance. Once all neurodynamic models have converged to their equilibria, the initial states of the recurrent neural networks are optimized using the particle swarm optimization (PSO) updating rule. In this context, we represent the position of the $i^{th}$ particle as $\Lambda_i = (\Lambda_{i1}, ..., \Lambda_{in})^T$, and its velocity as $v_i = (v_{i1}, ..., v_{in})^T$. The inertia weight $w \in [0, 1]$ determines the extent to which the particle retains its previous velocity. The best previous position that yielded the maximum fitness value for the $i^{th}$ particle is denoted as $\tilde{\Lambda}_i = (\tilde{\Lambda}_{i1}, ..., \tilde{\Lambda}_{in})^T$, and the best position in the entire swarm that yielded the maximum fitness value is represented by $\hat{\Lambda} = (\hat{\Lambda}_1, ..., \hat{\Lambda}_n)^T$. The initial state of each neurodynamic model is updated using the PSO updating rule, as described in reference \cite{clerc2002particle}.

\begin{align}
   &v_i(j+1) = wv_i(j)+c_1r_1(\tilde{\Lambda}_i-\Lambda_i(j))+c_2r_2(\hat{\Lambda}_i-\Lambda_i(j)) \label{ch6:eq:PSO_update_1}\\
    &\Lambda_i(j+1)=\Lambda_i(j)+v_i(j+1).\label{ch6:eq:PSO_update_2}
\end{align}

\noindent Where the iterative index is represented by $j$, while the two weighting parameters are denoted as $c_1$ and $c_2$ and $r_1$ and $r_2$ represent two random values from the interval $[0, 1]$.

\vspace{.5cm}

\noindent To achieve global convergence, the diversity of initial neuronal states is crucial. One approach to enhance this diversity is to introduce a mutation operator that generates a random $\Lambda_i(j + 1)$. This random generation of $\Lambda_i(j + 1)$ helps increase the variation among the initial neuronal states. To measure the diversity of these states, we employ the following function

\begin{equation*}
    d = \frac{1}{n} \sum_{i=1}^n \|\Lambda_i(j+1)-\hat{\Lambda}(j) \|.
\end{equation*}

\noindent We utilize the wavelet mutation operator proposed in \cite{ling2008hybrid}, which is performed for the $i$-th particle if $d < \zeta$. The mutation operation is carried out as follows

\begin{equation}
    \Lambda_i(j+1) = \left\{
    \begin{array}{ll}
        \Lambda_i(j)+\mu(h_i-\Lambda_i(j))  &\mbox{for } \mu > 0 \\
         \Lambda_i(j)+\mu(\Lambda_i(j)-l_i) &\mbox{for } \mu < 0 
    \end{array}
\right.\label{ch6:eq:wavelet_mutation}
\end{equation}

\noindent Where $h_i$ and $l_i$ are the upper and the lower bounds for $\Lambda_i$, respectively. $\zeta >0$ is a given threshold and $\mu$ is defined using a wavelet function 

\begin{equation}
    \mu = \frac{1}{\sqrt{a}}e^{-\frac{\phi}{2a}} \text{cos}(5\frac{\phi}{a})
\end{equation}

\noindent When the value of $\mu$ goes to 1, the mutated element of the particle moves towards the maximum value of $\Lambda_i(j+1)$. On the other hand, as $\mu$ approaches -1, the mutated element moves towards the minimum value of $\Lambda_i(j+1)$. The magnitude of $|\mu|$ determines the size of the search space for $\Lambda_i(j+1)$, with larger values indicating a wider search space. Conversely, smaller values of $|\mu|$ result in a smaller search space, allowing for fine-tuning.

\vspace{.5cm}

\noindent To achieve fine-tuning, the dilation parameter $a$ is adjusted at each iteration $j$ relative to the total number of iterations $T$. Specifically, $a$ is set as a function of $j/T$, with $a = e^{10\frac{j}{T}}$. Additionally, $\phi$ is randomly generated from the interval $[-2.5a, 2.5a]$.

\vspace{.5cm}

\noindent The algorithm details are given in Algorithm \ref{ch6:alg:neurodynamic_duplex} where $\Lambda = (z,y, \omega)$

\begin{algorithm}
\caption{The neurodynamic duplex}\label{ch6:alg:neurodynamic_duplex}
\begin{algorithmic}
 \Initialize{- Let $\Lambda_1(0)$ and $\Lambda_2(0)$ randomly in the feasible region. \\- Let the initial best previous position and best position $\tilde{\Lambda}(0)= \hat{\Lambda}(0) = y=\Lambda(0)$.\\- Set the convergence error $\zeta$. \\ }
\\
\While{$||\Lambda(j+1)-\Lambda(j)|| \geq \epsilon$}\\
{\hspace{0.6cm} Compute the equilibrium points $\Bar{\Lambda}_1(j)$ and $\Bar{\Lambda}_2(j)$ of $\text{RNN}_1$ and $\text{RNN}_2$.}
\If{$f(\Bar{z}_1(j)) < f(\tilde{z}(j))$}
    \State $\tilde{\Lambda}(j+1) = \bar{\Lambda}_1(j)$
\Else
    \State $\tilde{\Lambda}(j+1) = \tilde{\Lambda}(j)$
\EndIf
\If{$f(\Bar{z}_2(j)) < f(\tilde{z}(j))$}
    \State $\tilde{\Lambda}(j+1) = \bar{\Lambda}_2(j)$
\Else
    \State $\tilde{\Lambda}(j+1) = \tilde{\Lambda}(j)$
\EndIf
\If{$f(\tilde{z}(j)) < f(\hat{z}(j))$}
    \State $\hat{\Lambda}(j+1) = \tilde{\Lambda}(j+1)$
\Else
    \State $\hat{\Lambda}(j+1) = \hat{\Lambda}(j)$
\EndIf\\
{\hspace{0.6cm}Compute the value of $\Lambda(j+1)$ following (\ref{ch6:eq:PSO_update_1})-(\ref{ch6:eq:PSO_update_2}).}
\If{$d < \zeta$}
    \State {Perform the wavelet mutation (\ref{ch6:eq:wavelet_mutation})}.
\EndIf\\
{\hspace{0.6cm}j=j+1}
\EndWhile
\end{algorithmic}
\end{algorithm}

\begin{lemma} \cite{uryasev2013stochastic} \label{ch6:lemma1}
   Suppose that the objective function $f$ is measurable, and the feasible region $\mathcal{U}$ is a measurable subset, and for any Borel subset $\mathcal{B}$ of $\mathcal{U}$ with positive Lebesgue measure we have $ \prod\limits_{k=1}^{\infty} (1-\mathbb{P}_k(\mathcal{B}))= 0$. Let $\{y(k)\}_{k=1}^{\infty}$ be a sequence generated by a stochastic optimization algorithm. If $\{y(k)\}_{k=1}^{\infty}$ is a nonincreasing sequence, then it converges in probability to the global optimum set.
\end{lemma}

\begin{theorem}\label{ch6:th:convergence_two_timescales}
    If the state of the neurodynamic model with a single timescale, described by the following equations
    
    \begin{align}
        &\kappa \frac{dz}{dt} =-\left( \nabla f(z) +  \nabla_z g(z, y)^T (\omega+g(x,z))_+\right) \label{ch6:NN_single_timescale_1}\\
        &\kappa \frac{dy}{dt} = -\left(\nabla_yg(z, y)^T(\omega+g(z,y))_+ \right),&\\
        &\kappa \frac{d\omega}{dt} = -\omega + (\lambda+g(z,y))_+ \label{ch6:NN_single_timescale_2}
    \end{align}
    
    \noindent converges to an equilibrium point, then the state of the neurodynamic model with two timescales, as described by equations (\ref{ch6:NN1})-(\ref{ch6:NN2}), globally converges to a partial optimum of problem (\ref{ch6:eq:min_f_z_y}).
\end{theorem}

\begin{proof}
\noindent We recall the Lagrangian function of (\ref{ch6:eq:min_f_z_y})

\begin{equation*}
    \mathcal{L}(z,y,\omega) = f(z) + \omega^Tg(z,y)
\end{equation*}
An equilibrium point $(z^*,y^*,\omega^*)$ of (\ref{ch6:NN_single_timescale_1})-(\ref{ch6:NN_single_timescale_2}) corresponds to a KKT point of (\ref{ch6:eq:min_f_z_y}). We fix $y^*$, and take $z \in \mathcal{U}_{y^*}$, (\ref{ch6:eq:min_f_z_y}) becomes a convex optimization problem and we have

\begin{equation*}
    \mathcal{L}(z^*,y^*,\omega^*) \leq \mathcal{L}(z,y^*,\omega^*)
\end{equation*}
which is equivalent to

\begin{equation*}
    f(z^*) + {\omega^*}^Tg(z^*,y^*) \leq f(z) + {\omega^*}^Tg(z,y^*)
\end{equation*}
As ${\omega^*}^Tg(z,y^*) \leq {\omega^*}^Tg(z^*,y^*) = 0$, we have $f(z^*) \leq f(z)$. By Definition \ref{ch6:def1}, $(z^*,y^*)$ is a partial optimum of \ref{ch6:eq:min_f_z_y}.
\end{proof}

\begin{theorem}
The duplex of two two-timescale neural networks in Figure \ref{ch6:fig:block_diagram} is globally convergent to a global optimal solution of problem (\ref{ch6:eq:min_f}).
\end{theorem}

\begin{proof}
By Theorem \ref{ch6:th:convergence_two_timescales}, the two-timescale neurodynamic models $\text{RNN}_1$ and $\text{RNN}_2$ are proven to converge to a partial optimum. From Algorithm \ref{ch6:alg:neurodynamic_duplex}, the solution sequence is generated as follows

\begin{align*}
\begin{cases}
\hat{\Lambda}(j+1) = \tilde{\Lambda}(j+1) \text{ if } f(\tilde{z}(j)) < f(\hat{z}(j))\\
\hat{\Lambda}(j+1) = \hat{\Lambda}(j) \text{ otherwise }
\end{cases}
\end{align*}

\noindent We observe that the generated solution sequence is monotonically increasing $\{f(\tilde{\Lambda}(j)) \}_{j=1}^{\infty}$. Let $\mathcal{M}_{i,j}$ represent the supporting set of the initial state of $\text{RNN}i$ at iteration $j$. According to equation (\ref{ch6:eq:wavelet_mutation}), the mutation operation ensures that the initial states of the recurrent neural networks are constrained to the feasible region $\mathcal{U}$. Therefore, for every iteration index $J \geq 1$, the supporting sets satisfy the following condition:

\begin{equation*}
    \mathcal{U} \subseteq \mathcal{M} = \bigcup_{j=1}^J \bigcup_{i=1}^2 \mathcal{M}_{i,j}.
\end{equation*}

\noindent Consequently, we have $v(\mathcal{U}) = v(\mathcal{M}) > 0$.\\
By Lemma \ref{ch6:lemma1}, we have 

\begin{equation*}
    \lim_{j -> \infty} \mathbb{P}({\hat{\Lambda}(j) \in \Phi}) = 1
\end{equation*}

\noindent where $\Phi$ is the set of the global optimal solutions of (\ref{ch6:eq:min_f}). The conclusion follows.
\end{proof}

\noindent Similarly as developed in the previous Section \ref{ch6:sec:single_recurrent_neural_network}, the neurodynamic duplex allows
solving multiple instances of optimization problems of the form (\ref{ch6:JCP_NS-dep^log}) by considering conditional RNNs for $\text{RNN}_1$ and $\text{RNN}_2$. Let $\theta \in \Theta$ be the parameter representing the
problem data, as defined for the single recurrent neural network described by
equations (\ref{ch6:eq:KKT_1})-(\ref{ch6:eq:KKT_2}). We define the duplex of recurrent neural networks as in equations (\ref{ch6:conditional_NN1})-(\ref{ch6:conditional_NN2})

\begin{flalign}
    &\kappa_1 \frac{dz}{dt} =-\left( \nabla f_{\theta}(z) + \nabla_z g_{\theta}(z, y)^T (\omega+g_{\theta}(x,z))_+\right),& \label{ch6:conditional_NN1}\\
    &\kappa_2 \frac{dy}{dt} = -\left(\nabla_y g_{\theta}(z, y)^T(\omega + g_{\theta}(z,y))_+ \right),&\\
    &\kappa_2 \frac{d\omega}{dt} = -\omega + (\lambda+g_{\theta}(z,y))_+ ,&\label{ch6:conditional_NN2}
\end{flalign}

\begin{figure}[!htb]
 \hspace{0.75cm}
 \includegraphics[scale=0.75]{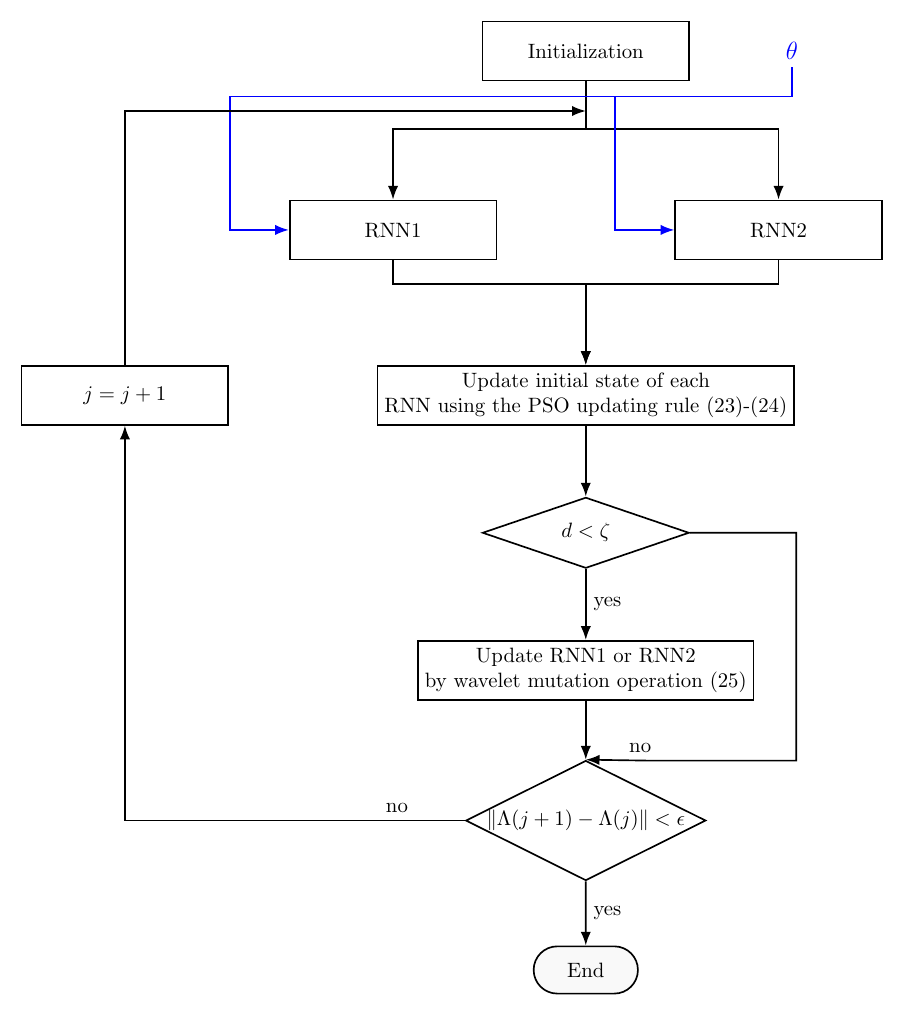}
 \caption{A block diagram of the neurodynamic duplex for the neural network (\ref{ch6:conditional_NN1})-(\ref{ch6:conditional_NN2})}
\label{ch6:fig:block_diagram_flowchart_PSO}
\end{figure}

\noindent The flowchart of the neurodynamic duplex, as described in the Algorithm \ref{ch6:alg:neurodynamic_duplex}, using conditional RNNs is presented in Figure \ref{ch6:fig:block_diagram_flowchart_PSO}.

\section{Numerical experiments}
\label{ch6:sec:numerical_experiments}

\noindent We consider three geometric optimization problems to evaluate the
performance of our neurodynamic approaches. All the algorithms in this Section
are implemented in Python. We run our algorithms on Intel(R) Core(TM) i7-10610U
CPU @ 1.80GHz. The random instances are generated with numpy.random, and we
solve the ODE systems with solve\_ivp of scipy.integrate. The deterministic
equivalent programs are solved with the package GEKKO \cite{beal2018gekko} and
the gradients and partial derivatives are computed with \textbf{autograd.grad} and \textbf{autograd.jacobian}. For the following numerical experiments, we set
$\gamma^k_{1}=2$,  $\gamma^k_{2}=2$ and the error tolerance for the neurodynamic duplex $\zeta = 10^{-4}$. In Subsection \ref{ch6:subsec:numerical_exp_2}, we evaluate the quality of our neurodynamic duplex by comparing the obtained solutions with the ones given by the Convex Alternate Search (CAR) from \cite{biconvex}. The gap between the two solutions is computed as follows GAP = $\frac{\text{Sol}_{\text{CAR}} - \text{Sol}_{\text{Duplex}}}{\text{Sol}_{\text{CAR}}}$, where $\text{Sol}_{\text{CAR}}$ and $\text{Sol}_{\text{Duplex}}$ are the solutions obtained using the CAR and the neurodynamic duplex, respectively. For the neurodynamical duplex, we take $\frac{\kappa_1}{\kappa_2}=0.1$ for the first dynamical neural network and $\frac{\kappa_1}{\kappa_2}=10.0$ for the second one. We introduce conditional RNNs in the neurodynamic duplex using \textit{cond\_rnn} library, available at \url{https://github.com/philipperemy/cond_rnn} to solve multiple instances of the problem. To evaluate the robustness of our approaches, we generate 100 out-of-sample random scenarios of the stochastic constraints for each problem and visualize the number of scenarios in which the constraints were not satisfied. We call such scenarios violated scenarios (VS).

\subsection{Uncertainty Sets with First Two Order Moments}

\vspace{.5cm}

\subsubsection{A three-dimensional shape optimization problem}

\begin{figure}[!htb]
\centering
\includegraphics[width=0.55\columnwidth]{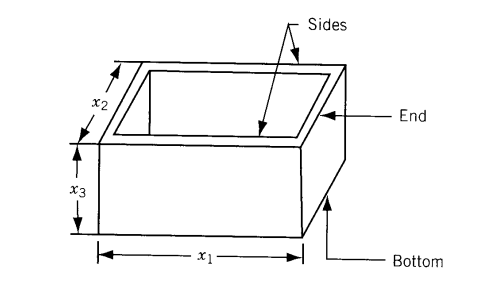}
\caption{3D-box shape \cite{rao2009geometric}}
\label{ch6:fig1}
\end{figure}

\noindent We first consider a transportation problem involving the shifting of
grain from a warehouse to a factory. The grain is transported within an open
rectangular box, with dimensions of length $x_1$ meters, width $x_2$ meters, and height $x_3$ meters, as illustrated in Figure \ref{ch6:fig1}. The objective of the problem is to maximize the volume of the rectangular box, given by the product of its length, width, and height ($x_1 x_2 x_3$). However, two constraints must be satisfied. The first constraint relates to the floor area of the box, and the second constraint relates to the wall area. These constraints are necessary to ensure that the shape of the box aligns with the requirements of a given truck. In our analysis, we assume that the wall area $A_{wall}$ and the floor area $A_{floor}$ are random variables.

\noindent We formulate our shape optimization problem as follows 

\begin{figure}
 \begin{subfigure}{.5\textwidth}
  \centering
 \includegraphics[scale = 0.5]{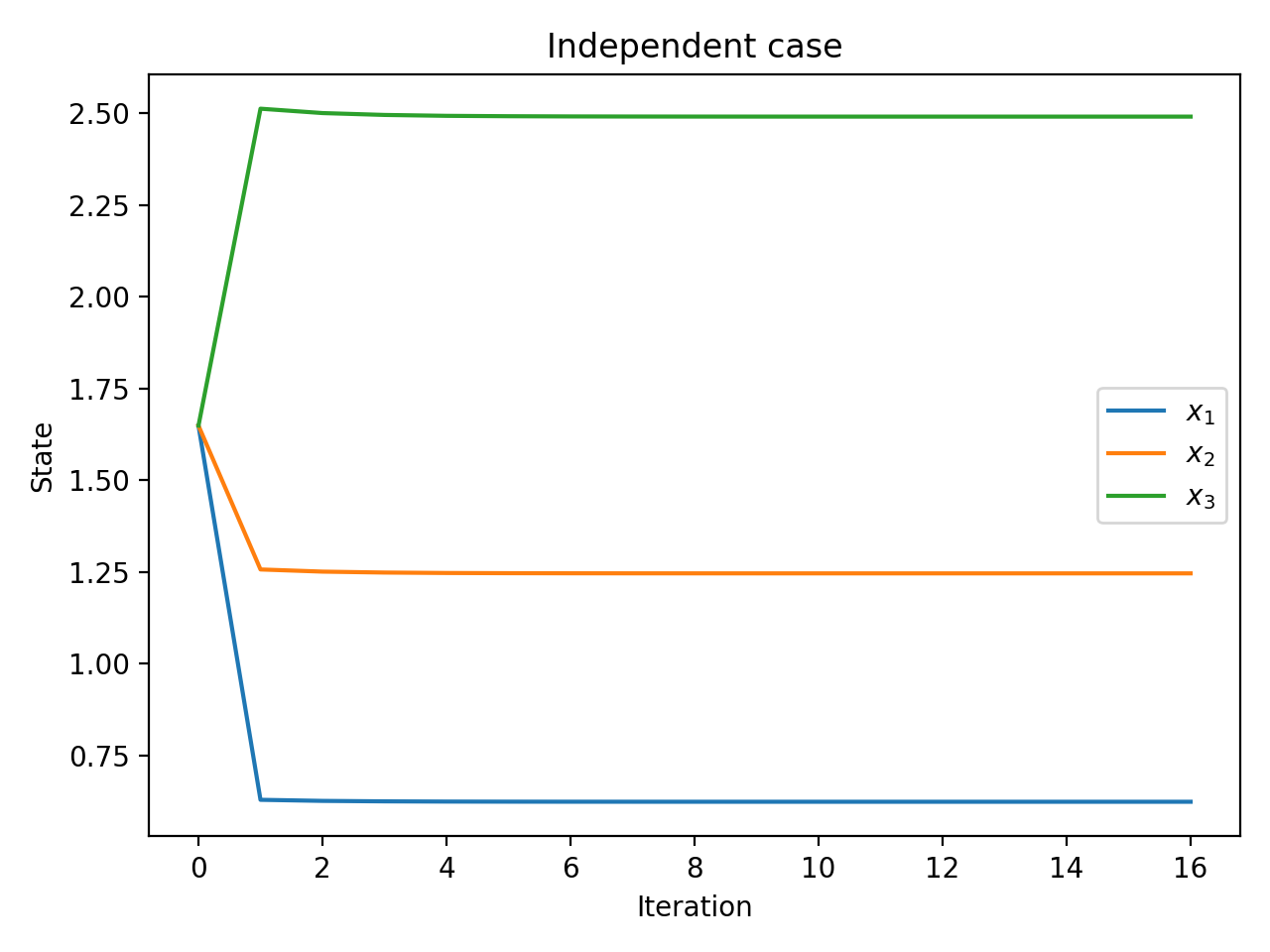}
\end{subfigure}%
\begin{subfigure}{.5\textwidth}
  \centering
 \includegraphics[scale = 0.5]{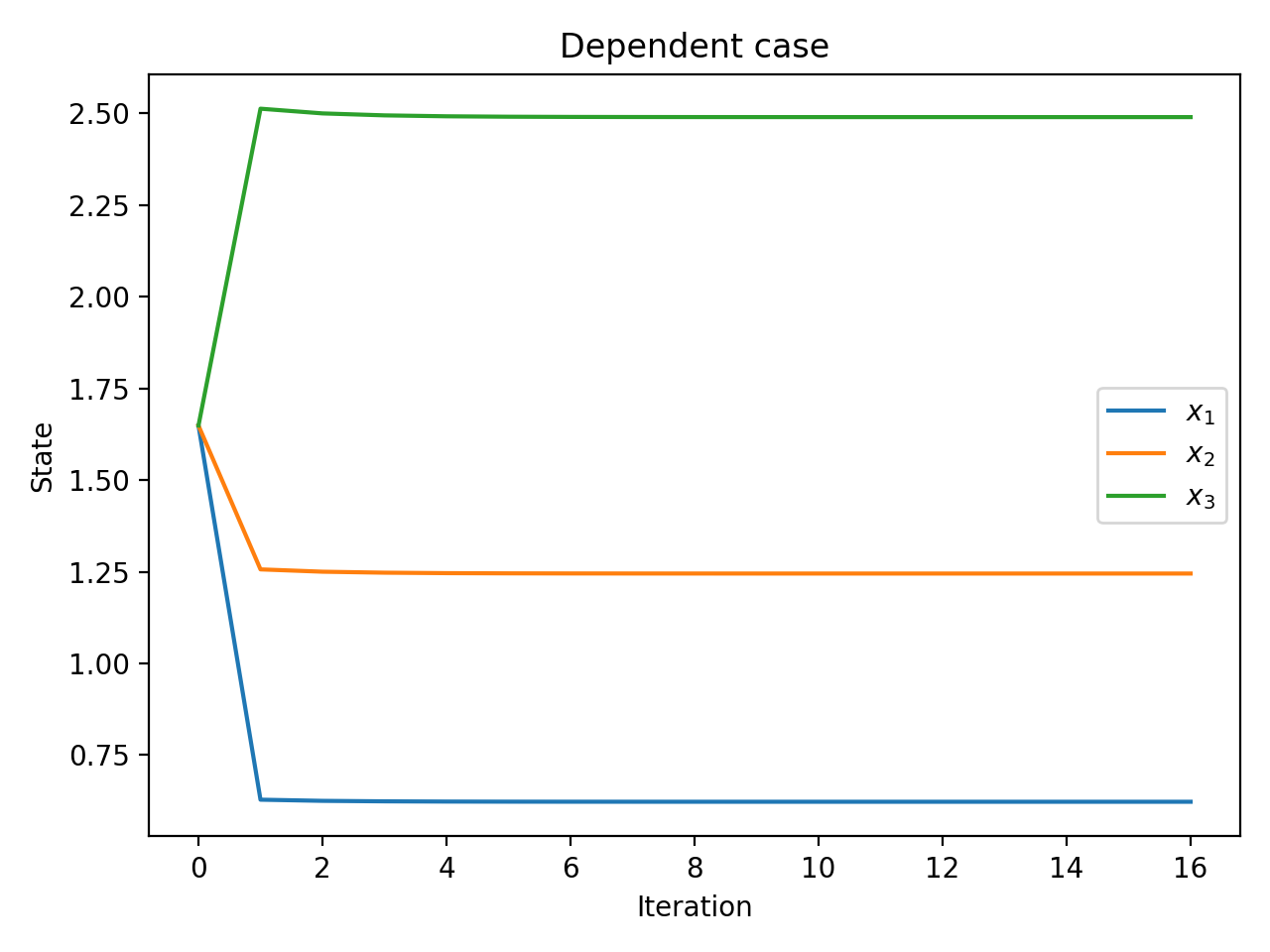}
\end{subfigure}%
\caption{{Transient behaviors of the state variables}}
\label{ch6:fig:convergence_shape_optimization_problem}
\end{figure}

\begin{center}
    \begin{eqnarray}
        &\min\limits_{x \in {\mathbb{R}^3_{++}}} & x_1^{-1} x_2^{-1}x_3^{-1}, \label{ch6:eq:shape_optimization_pb_1} \\
        &\text{s.t}& 
               \inf\limits_{\mathcal{F} \in \mathcal{D} }\mathbb{P}_{\mathcal{F}}\left(  \frac{1}{A_{wall}} (2x_3x_2 + 2x_1x_3) \leq 1, \frac{1}{A_{floor}}x_1x_2\leq 1\right)  \geq 1-\epsilon. \notag
    \end{eqnarray}
\end{center}

\noindent where $\mathcal{F}$ is the joint distribution for $\frac{1}{A_{wall}}$ and $\frac{1}{A_{floor}}$ and $\mathcal{D}$ is the uncertainty set for the probability distribution $\mathcal{F}$. We solve the problem (\ref{ch6:eq:shape_optimization_pb_1}) when the uncertainty set is equal to $\mathcal{D}^2$ using the dynamical neural network (\ref{ch6:eq:KKT_1}) - (\ref{ch6:eq:KKT_2}). For the numerical experiments, we take the mean and the covariance describing the uncertainty sets for $\frac{1}{A_{wall}}$ $m_{wall} =0.05 $, $\sigma_{wall}=0.01$, respectively and for $\frac{1}{A_{floor}}$ $m_{floor} =0.5 $, $\sigma_{floor}=0.1$,  respectively. We recapitulate the obtained results in Table \ref{ch6:table1}. Columns 1, 2, and 3 give the optimal value, the CPU time, and the number of violated scenarios (VS) in the independent case, respectively. Columns four, five, and six show the optimal value, the CPU time, and the number of VS in the dependent case, respectively. The dynamic neural network covers the risk region well in both cases. Figure \ref{ch6:fig:convergence_shape_optimization_problem} shows the convergence of the state variables.

\begin{table}
\centering
 \hspace{1.8cm}   \begin{tabular}{ccccccccccccc}
  \firsthline
 \multicolumn{3}{c}{Independent case} & & \multicolumn{3}{c}{ Dependent case}  \\
\cline{1-3} \cline{5-7} 
    Obj value& CPU Time & VS & & Obj value &CPU Time & VS   \\ \hline
    $0.296$  &0.43 &0&  & $0.298$&0.46 & 0   \\
\hline
\end{tabular}
\caption{{Results of solving problem (\ref{ch6:eq:shape_optimization_pb_1}) when $\mathcal{D}=\mathcal{D}^2$}} \label{ch6:table1}
\end{table}

\subsubsection{Multidimensional shape optimization problem}

\noindent To further assess the performance of our dynamical neural network, we use the multidimensional shape optimization problem with joint chance constraints from \cite{liu2022distributionally}.

\begin{eqnarray}
    &\min_{x \in \mathbb{R}_{++}^M} & \prod_{i=1}^m x_i^{-1}, \notag\\
    &\text{s.t}& 
              \inf\limits_{\mathcal{F} \in \mathcal{D} }\mathbb{P}_{\mathcal{F}}\left(  \sum\limits_{j=1}^{m-1}(\frac{m-1}{{A_{wall}}_j}x_1 \prod_{i=1, i\neq j}^m x_i)\leq 1,  \frac{1}{A_{floor} }\prod_{j=2}^m x_j  \leq 1 \right)  \geq 1-\epsilon, \label{ch6:eq:multidimensional_shape_optimization} \\ 
    & &         \frac{1}{\gamma_{i,j} }x_ix_j^{-1} \leq 1, 1\leq i\neq j \leq m. \notag
\end{eqnarray}

\noindent In our numerical experiments, we fixed the following parameters $\frac{1}{\gamma_{i,j}}=0.5$ and $\epsilon = 0.15$. The inverse of the floor's area ($\frac{1}{A_{floor}}$) and the inverse of wall area ($\frac{1}{A_{wall_j}}$) for each $j=1, ..., m$ were considered as random variables. To define the uncertainty set $\mathcal{D}^2$, we generate the components of $\mu$ uniformly in $[1.0/40.0, 1.0/20.0]$ and the components of the matrix $\Sigma$ uniformly in $[0.001, 0.01]$ We test the robustness of the different approaches by creating 100 random samples of the variables $\frac{1}{A_{wall_j}}$ and $\frac{1}{A_{floor}}$. We then examine if the solutions meet the constraints of  \ref{ch6:eq:multidimensional_shape_optimization}) for all 100 cases for the normal distribution. If the solutions are not feasible for a particular case, it is referred to as a violated scenario (VS).

\vspace{.5cm}

\begin{figure}[ht!]
\begin{center}
 \includegraphics[scale=0.8]{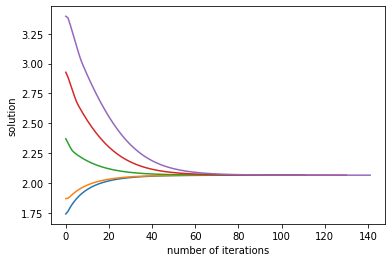}
 \caption{Convergence of the dynamical neural network (\ref{ch6:eq:KKT_1})-(\ref{ch6:eq:KKT_2}) for different initial points for equation (\ref{ch6:eq:multidimensional_shape_optimization}).}
 \label{ch6:fig:convergence_joint}
 \end{center}
\end{figure}

\noindent We first solve equation (\ref{ch6:eq:multidimensional_shape_optimization}) for $m=5$ and when the uncertainty set is $\mathcal{D}^2$ in the independent case for different initial points, we observe that the dynamical neural network \ref{ch6:eq:KKT_1})-(\ref{ch6:eq:KKT_2}) converges to the same final value independently of the starting value as shown in Figure \ref{ch6:fig:convergence_joint}.

\noindent Now we solve equation (\ref{ch6:eq:multidimensional_shape_optimization}) for known first-order moments of $\frac{1}{A_{floor}}$ and $\frac{1}{A_{wall_j}}$ for both the dependent and the independent case. We present the obtained results in Table \ref{ch6:tab:results_different_m_values}. We again observe that the dependent case is more conservative than the independent case, as the final objective function values are lower. Nevertheless, the dependent case better covers the risk area, as the number of violated scenarios is lower than in the independent case.

\begin{scriptsize}
\begin{table}[t]
\centering
    \hspace{1.0 cm} \begin{tabular}{lllllllllllll}
  \hline
  $m$ & & \multicolumn{3}{c}{Independent case} &&  \multicolumn{3}{c}{ Dependent case}\\
 \cline{3-5}\cline{7-9}
  & & Obj value & CPU Time & VS &  & Obj value & CPU Time &VS  \\ 
   \cline{3-5}\cline{7-9}
 3 & &1.03 &1.05 &4 & &  1.30 & 1.39 & 0 &\\
   \hline
 5 & &2.09 &5.11  &3& & 2.15 & 5.20 & 1 & \\
   \hline
  10 && 14.79  & 4.83  & 2 && 15.10 & 5.04 &0& \\
   \hline
   15  & & 7.76 & 47.80 & 3 & & 7.99 & 58.04 & 1 &\\
   \hline
   20 & & 10.68 & 97.72 & 2 && 10.87 & 100.91 & 0 & \\
   \hline
\end{tabular}
    \caption{Results for different values of $m$}
    \label{ch6:tab:results_different_m_values}
\end{table}
\end{scriptsize}

\subsection{Uncertainty Sets with Known First Order Moment and Nonnegative Support}
\label{ch6:subsec:numerical_exp_2}

\subsubsection{A generalized shape optimization problem}

\noindent We solve equation (\ref{ch6:eq:multidimensional_shape_optimization}) when the
uncertainty set is $\mathcal{D}^3$ for both the independent and the dependent case.

\vspace{.5cm}

\noindent For the numerical experiments, we take $\epsilon=0.2$. We solve problem (\ref{ch6:eq:multidimensional_shape_optimization}) using the neurodynamic duplex in the dependent case. We recapitulate the obtained results in Table \ref{ch6:tab:results_different_m_values_D_3}. Column 1 gives the number of variables $m$. Columns 2, 3, and 4 give the objective value, CPU time, and number of VS, respectively, for the normal distribution in the independent case. Columns 5, 6, and 7 provide the objective value, CPU time, and the number of VS for the dependent case, respectively. We observe that the problem with dependent variables is more conservative. Nevertheless, the solution in this case covers the risk area well, as the number of VS is equal to 0 for all values of $m$.

\begin{scriptsize}
\begin{table}[t]
\centering
    \hspace{1.0 cm} \begin{tabular}{lllllllllllll}
  \hline
  $m$& & \multicolumn{3}{c}{Independent case} &&  \multicolumn{3}{c}{ Dependent case}\\
 \cline{3-5}\cline{7-9}
  & & Obj value & CPU Time & VS &  & Obj value & CPU Time &VS  \\ 
   \cline{3-5}\cline{7-9}
   3& &0.204&2.28 &3  & & 0.491& 10.12& 0 \\
   \hline
  5&&1.03&6.25 & 2&&1.82& 98.68&  0\\
   \hline
   10 &&6.99 &15.26& 2 &&9.79 &86.35 &0  \\
   \hline
   15 &&18.43 &23.84 &3  &&23.45  &201.13& 0  \\
   \hline
   20 &&32.09&94.76& 5  &&38.71 &744.26&0   \\
   \hline
    30 &&42.37&100.23& 3  &&51.56&1155.42 &0   \\
   \hline
\end{tabular}
    \caption{(Equation \ref{ch6:eq:multidimensional_shape_optimization}) for different values of $m$ for $\mathcal{D}= \mathcal{D}^3$}
    \label{ch6:tab:results_different_m_values_D_3}
\end{table}
\end{scriptsize}

\noindent Now, we additionally solve problem (\ref{ch6:eq:multidimensional_shape_optimization}) using a stochastic approach, assuming that the random variables follow a normal distribution \cite{TASSOULI2023765}, for $m=5$. To compare the solutions obtained with the stochastic and robust approaches, we evaluate the robustness of the solutions under different hypotheses about the true distribution of the random parameters: uniform, normal, log-normal, logistic, and Gamma. The results are presented in Table \ref{ch6:tab:violated_scenarios}, which shows the number of violated scenarios for both the distributed normal solutions and the robust ones, along with the objective value for each solution. We can infer that distributionally robust approaches are conservative approximations of stochastic programs. We observe that solutions with nonnegative support are more conservative than those with stochastic support. Notice that the distributionally robust solutions are more robust, i.e., the number of VS when the true distribution is the Logistic distribution is equal to 23 and 19 for the nonnegative support solutions, and is equal to 0 for the robust solutions.

\begin{table}[ht!]
    \centering
    \caption{Number of violated scenarios for the stochastic and the robust solutions}
    \label{ch6:tab:violated_scenarios}
    \resizebox{\textwidth}{!}{%
        \begin{tabular}{l|cc cc c cc}
            \hline
            & \multicolumn{2}{c}{Normal solutions} & & \multicolumn{2}{c}{Robust solutions} \\
            \cline{2-3} \cline{5-6}
            & Independent & Dependent & & Independent & Dependent \\ 
            \hline
            Objective Value & 0.86 & 0.99 & & 2.43 & 4.14 \\
            \hline
            Uniform distribution & 22 & 15 & & 0 & 0 \\
            Normal distribution  & 18 & 11 & & 1 & 0 \\
            Log-normal distribution & 7 & 4 & & 2 & 1 \\
            Logistic distribution & 23 & 19 & & 0 & 0 \\
            Gamma distribution    & 16 & 12 & & 2 & 2 \\
            \hline
        \end{tabular}%
    }
\end{table}

\subsubsection{Maximizing
the worst user signal-to-interference noise ratio}

\noindent We consider the problem of maximizing the worst user signal-to-interference noise ratio (SINR) for Massive Multiple Input Multiple Output (MaMIMO) systems subject to antenna assignment and multiuser interference constraints taken from \cite{adasme2023stochastic} and given by

\begin{eqnarray}
    &\max\limits_{p \in {\nbR_{++}^K}} \min\limits_{i \in \mathcal{U}} &  \frac{p_i|g_i^Hg_i|^2}{\sum\limits_{j \in \mathcal{U}, j \neq i}p_j|g_i^Hg_j|^2 + |\sigma_i|^2}, \label{ch6:eq:MaMIMO_max_min_obj}  \\
    &\text{s.t}& P_{min} \leq p_i \leq P_{max}, \forall i \in \mathcal{U}, \label{ch6:eq:MaMIMO_max_min_constraint}
\end{eqnarray}

\noindent where $p_i$ is the power to be assigned for each user $i \in \mathcal{U}$. $g_i \in \mathbb{C}^{T \times 1}$, $g_i^H \in \mathbb{C}^{1 \times T}$, and $\sigma_i^2$ are the beam domain channel vector associated with user $i \in \mathcal{U}$, its Hermitian transpose, and Additive White Gaussian Noise (AWGN), respectively.

\vspace{.5cm}

\noindent Let $a_{ij} = |g_i^Hg_j|^2|g_i^Hg_i|^{-2} $ and $b_i =  |\sigma_i|^2 |g_i^Hg_i|^{-2} $, we derive a geometric reformulation of (\ref{ch6:eq:MaMIMO_max_min_obj})-(\ref{ch6:eq:MaMIMO_max_min_constraint})

\begin{eqnarray} 
&\min\limits_{p \in {\nbR_{++}^K}, w \in \nbR_{++} } &w^{-1} \notag\\
&\text{s.t}& 
      \sum\limits_{j \in \mathcal{U}, j \neq i} a_{ij}p_jp_i^{-1}w + b_ip_i^{-1}w \leq 1 \quad \forall i \in \mathcal{U} \notag\\
& &   P_{min} \leq p_i \leq P_{max} \quad \forall i \in \mathcal{U} \notag
\end{eqnarray}

\noindent We assume that the coefficients $a_{ij}$ and $b_i$ are independent random variables, and we propose the following optimization problem with individual and joint chance constraints

\begin{eqnarray} 
&\min\limits_{p \in {\nbR_{++}^K}, w \in \nbR_{++} } &w^{-1},\notag  \\
&\text{s.t}& 
     \inf\limits_{\mathcal{F}_i \in \mathcal{D}_i } \mathbb{P}_{\mathcal{F}_i } \left\{  \sum\limits_{j \in \mathcal{U}, j \neq i} a_{ij}p_jp_i^{-1}w + b_ip_i^{-1}w \leq 1 \right\} \geq 1-\epsilon_i,  \forall i \in \mathcal{U} \label{ch6:POI}\tag{$POI$}\\
& &       P_{min} \leq p_i \leq P_{max} \quad \forall i \in \mathcal{U}.\notag
\end{eqnarray}

\noindent and

\begin{eqnarray} 
&\min\limits_{p \in {\nbR_{++}^K}, w \in \nbR_{++} } &w^{-1}, \notag  \\
&\text{s.t}& 
     \inf\limits_{\mathcal{F} \in \mathcal{D} } \mathbb{P}_{\mathcal{F}}  \left\{  \sum\limits_{j \in \mathcal{U}, j \neq i} a_{ij}p_jp_i^{-1}w + b_ip_i^{-1}w \leq 1, \forall i \in \mathcal{U}  \right\} \geq 1-\epsilon \label{ch6:POJ}\tag{$POJ$}\\
& &  P_{min} \leq p_i \leq P_{max} \quad \forall i \in \mathcal{U}\notag
\end{eqnarray}

\begin{figure}
\hspace{1.0 cm}{
\begin{center}
 \includegraphics[scale=0.7]{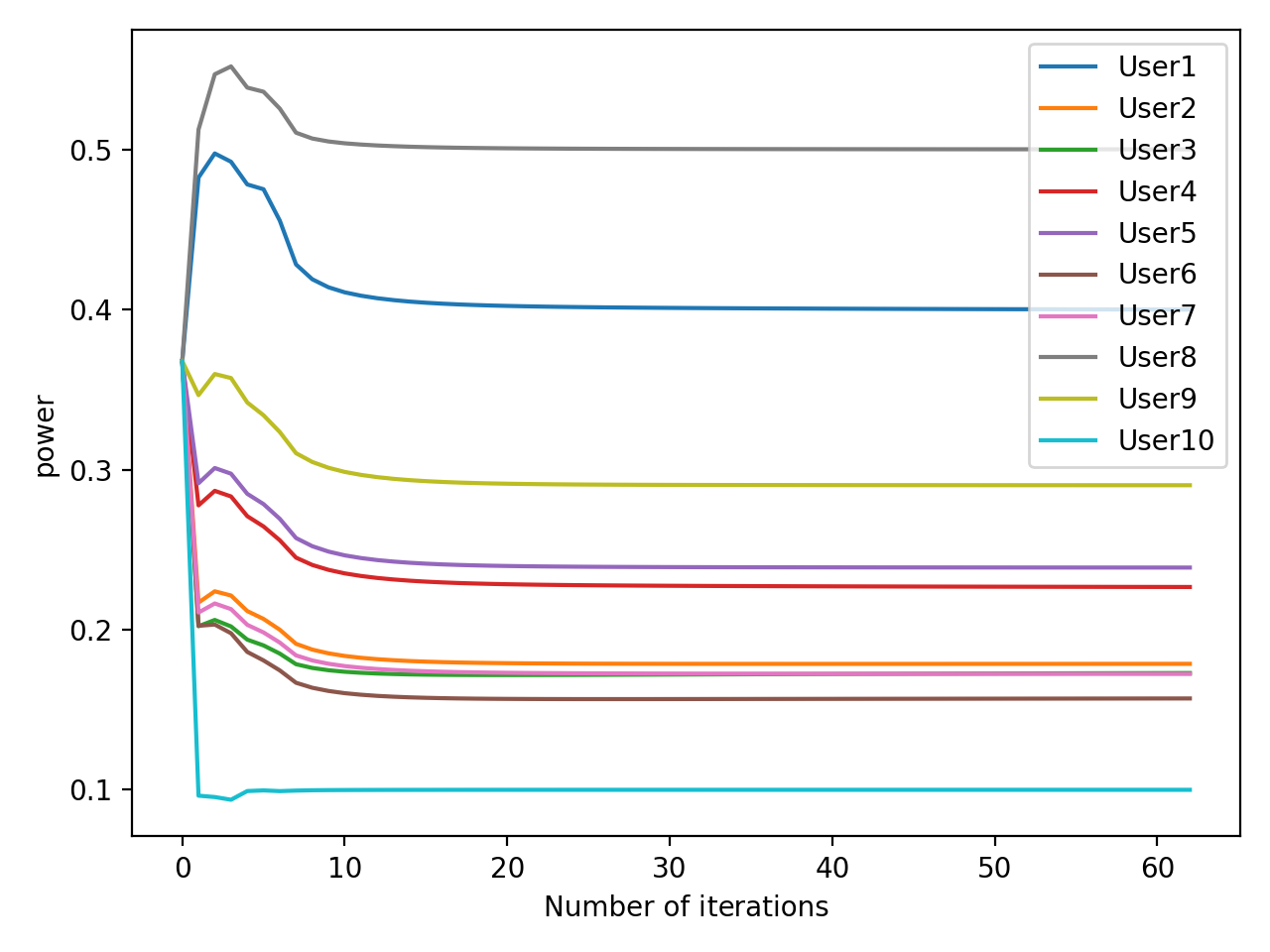}
 \caption{Convergence of the power variables}
  \label{ch6:fig:powersjoint}
 \end{center}}
\end{figure}

\noindent We assume that the uncertainty set for the distributionally robust problems (\ref{ch6:POI}) and (\ref{ch6:POJ}) is $\mathcal{D}^3$. We fix $\epsilon=0.2$. We first solve problem (\ref{ch6:POJ}) for $K=10$. Figure \ref{ch6:fig:powersjoint} shows the convergence of the power variables. Next, we solve (\ref{ch6:POI}) and (\ref{ch6:POJ}) for different values of the number of users $K$. Table \ref{ch6:tab:results_different_K_values} presents the obtained results. Column 1 gives the number of users $K$. Columns 2 and 3 give the optimal value and the number of VS, with respect to the normal distribution, for (\ref{ch6:POI}), respectively. Columns four and five show the optimal value and the number of VS for (\ref{ch6:POJ}), respectively. As observed in the previous Section \ref{ch6:sec:two-time_scale_neurodynamic_duplex}, the use of joint constraints leads to a more conservative minimization problem, but covers well the risk area compared to the problem with individual constraints, since the number of VS is lower.

\begin{scriptsize}
\begin{table}[t]
    \hspace{4.0 cm} \begin{tabular}{lllllllllll}
  \hline
  $K$ & & \multicolumn{2}{c}{Individual constraints} && \multicolumn{2}{c}{ Joint constraints}\\
 \cline{3-4}\cline{6-7}
& & Obj value & VS & & Obj value &VS  \\ 
   \cline{3-4}\cline{6-7}
5& &27.27&5 & &29.07& 0  \\
   \hline
10 &&47.36&4 &&50.23&0  \\
   \hline
15&&66.03& 5&&68.76 &1 \\
   \hline
20 &&123.48&3 &&127.43 &0  \\
   \hline
\end{tabular}
    \caption{Results for different values of $K$}
    \label{ch6:tab:results_different_K_values}
\end{table}
\end{scriptsize}

\noindent Now, we compare our neurodynamic duplex to the CAR method. We recapitulate the obtained results in Table \ref{ch6:tab:neurodynamic_duplex_alternate_convex_search}.

\begin{scriptsize}
\begin{table}[t]
    \hspace{1.0 cm} \begin{tabular}{llllllllllll}
  \hline
  $K$ & & \multicolumn{2}{c}{The neurodynamic Duplex } &&  \multicolumn{2}{c}{ The Alternate Convex Search} && GAP\\
 \cline{3-4}\cline{6-7}
& & Obj value & VS & & Obj value &VS && \\ 
   \cline{3-4}\cline{6-7}
5& &29.03&1 & &31.14& 4&& 6.77\%  \\
   \hline
10 &&50.23&1 &&52.04&3 && 3.47\% \\
   \hline
15&&66.03& 0&&68.66 &4&& 3.82\% \\
   \hline
20 &&123.48&1 &&125.34 &5  &&1.48\%\\
   \hline
30 &&187.55&1 &&189.36 &4  && 0.95\%\\
   \hline
40 &&213.89&2 &&210.43 &4  &&1.61\%\\
   \hline
\end{tabular}
    \caption{The neurodynamic Duplex vs. The Alternate Convex Search }
    \label{ch6:tab:neurodynamic_duplex_alternate_convex_search}
\end{table}
\end{scriptsize}

\noindent For the different values of $K$, the GAP between both methods does not exceed $6\%$. Therefore, they yield similar performance results, as the differences in constraint violations and objective values are not significant. The advantage of considering the neurodynamic duplex approach over the CAR method is that it allows for obtaining solutions to multiple instances of the same problem without requiring further training. We can solve different instances of the problem by changing the parameter $\theta$, whereas the CAR method must be applied to each instance. Once the training of the conditional recurrent neural networks $\text{RNN}_1$ and $\text{RNN}_2$ in the neurodynamic duplex has been done, the model can directly output a solution adapted to a change in the numerical values of $(a_{i,j})_{i,j \in \mathcal{U}, i \neq j}$, $(b_i)_{i \in \mathcal{U}}$ or $\epsilon$ in (\ref{ch6:POJ}), represented by $\theta$, which is a flexibility that the CAR algorithm could not offer. In Table \ref{ch6:tab:multiple_instances}, we show the computation time for multiple instances of the problem solved by both methods. We observe that our neurodynamic duplex is 100 times faster than the alternate convex search when solving 100 instances of the problem, since solving multiple instances takes the same CPU time as solving one, whereas the alternate convex search method must be applied again entirely for each instance.

\begin{scriptsize}
\begin{table}[t]
    \hspace{1.0 cm}
\begin{tabular}{llll}
  \hline
  Number of instances & The neurodynamic Duplex && The Alternate Convex Search\\
 \cline{2-2}\cline{4-4}
1 & 5.11 && 5.03 \\
   \hline
10 & 4.85 && 50.06 \\
   \hline
20 & 5.22 && 100.21 \\
   \hline
50 & 5.06 && 250.40 \\
   \hline
100 & 5.01 && 500.62
\end{tabular}
\caption{Comparison of CPU times, in seconds, between the neurodynamic
Duplex and the Alternate Convex Search on solving multiple instances of
(\ref{ch6:POJ}).}
\label{ch6:tab:multiple_instances}
\end{table}
\end{scriptsize}

\section{Conclusion}
\label{ch6:sec:conclusion}

\noindent This chapter \ref{chap6} studies a distributionally robust joint chance constrained geometric optimization problem for two different moments-based uncertainty sets. We propose two neurodynamic approaches to solve the resulting optimization problems. To assess the performance of the proposed approaches, we solve a shape optimization problem and a telecommunication problem. We observe that our approach is robust, as it effectively mitigates fluctuations in the risk area. The neurodynamic approach has a key advantage: it converges closer to the optimal solution, whereas the alternate convex search method provides only an upper bound due to its convex approximation. In our numerical experiments, we obtain similar results for both methods in terms of objective value and constraint violations, but the neurodynamic duplex is significantly faster than the alternate convex search in CPU time when solving multiple instances of the problem. This distinction underscores the superior accuracy and effectiveness of our approach. We note that the performance of our approaches can be significantly improved by developing new ODE solvers, particularly those based on machine learning techniques. Further research directions could explore how to use other neural network architectures, such as physics-informed neural networks, to solve distributionally robust joint chance constrained geometric optimization problems. This chapter investigates moment-based distributionally robust chance constrained optimization. Another research direction is to leverage recent advances in distributionally robust optimization based on the Wasserstein distance or $\phi$-divergence, which also admit tractable reformulations, as discussed in Chapter \ref{chap5}. Recent research advances in signomial programming \cite{filabadi2024exponentialconicrelaxationssignomial, xu2025cutting}, as already discussed in Chapter \ref{chap2}, Section \ref{ch2:sec:geometric_optimization}, pave the way for further research on neurodynamic approaches for signomial programs. Signomial programs generalize geometric programs with negative coefficients, thereby rendering the problem nonconvex.

\vspace{.5cm}

\noindent This chapter discusses neurodynamic approaches and neural network architectures for solving geometric optimization problems under uncertainty in a moment-based distributionally robust fashion. It introduces conditional recurrent neural networks to solve the convex and biconvex reformulations of those optimization problems. The KKT conditions provide reformulations of optimization problems as systems of ordinary differential equations, as does Pontryagin's Maximum Principle for optimal control problems, as we developed in Chapter \ref{chap4}. Chance constrained optimization and distributionally robust optimization provide tools for handling stochastic disturbances and preventing constraint violations in the solutions of both optimization and optimal control problems under uncertainty. We show in Chapters \ref{chap4} and \ref{chap6} the interest of reformulating those problems as ODE systems. To broaden the scope of this approach, we explore the high-dimensional behavior of systems of ordinary differential equations in the next Chapter \ref{chap7}. The value of using neural networks to solve these problems lies in their ability to scale to high-dimensional systems and to accelerate the solving time compared to state-of-the-art methods.

\chapter{Physics-Informed Neural Networks for high-dimensional ODE systems}
\label{chap7}

\noindent In this chapter, we investigate architectures of physics-informed neural networks (PINNs) for solving systems of ordinary differential equations (ODEs). In the previous chapters of this thesis, we explored how to solve optimization and optimal control problems formulated as systems of ODEs. We explored the case of optimal control problems in Chapter \ref{chap4} and the case of optimization problems in Chapter \ref{chap6}. The optimization problems are reformulated as initial value problems (IVPs) using Karush-Kuhn-Tucker (KKT) conditions, and the optimal control problems are reformulated as two-point boundary value problems (TPBVPs) using Pontryagin's Maximum Principle (PMP).

The advantage of a PINN architecture is that it captures the dynamics of ordinary differential equations and partial differential equations (PDEs) within the loss function. The purpose of this research is to discuss the capacity of PINNs to solve high-dimensional ODE systems. This chapter focuses on initial value problems, and a perspective on the development of PINNs for two-point boundary value problems is discussed in Appendix \ref{appendixB}.

\section{Introduction}
\label{ch7:sec:introduction}

\noindent First introduced in \cite{raissi2019physics}, PINNs are useful to solve supervised learning tasks while integrating constraints derived from the laws of physics. They are appreciated by practitioners for their capacity to provide solutions tailored to their problem, using a data-driven approach in both space and time. They are widely used for solving general partial differential equations, including ODEs.

Various problems can be formulated as a system of ODEs, as many physical problems are modeled by them. Examples include Newton's law of cooling \cite{newton1701scala} in fluid mechanics, the Hodgkin–Huxley model \cite{hodgkin1952quantitative} in chemistry, and the Lotka-Volterra model, which applies in biology \cite{davis2022methods}. It also finds applications in machine learning, with recent techniques proposed in the scientific literature, such as flow matching for generative models \cite{chen2018neural}, agent-based models \cite{fonseca2025optimal}, and neural ODEs \cite{lipman2023flow}. Furthermore, systems described by PDEs can be approximated by ODEs using the method of lines \cite{hyman1976method}, which provides a framework for spatial discretization of PDEs that leads to a large-scale ODE system defined on the grid mesh. The spatial discretization is performed using classical methods, such as finite differences, first introduced by Taylor in 1717 \cite{taylor1717methodus} and later used for PDE discretization by Richardson in the early 20th century \cite{richardson1911ix}.

Standard state-of-the-art solvers often fail to scale to high-dimensional problems, which are pla\-gued by the curse of dimensionality \cite{hsu2022ordinary}. Runge-Kutta methods divide into explicit methods, which compute the next step of the iteration from the past information, such as RK23 or RK45 \cite{dormand1980family}, \cite{bogacki19893}, and implicit methods, which require solving a system of equations to define the next step of the iteration, such as the Radau method \cite{butcher1964integration} and backward differentiation formulas \cite{curtiss1952integration}. Nowadays, these methods are being replaced by neural network-based solvers \cite{wu2023deep}, \cite{he2023learning} to address scalability issues.

The Section \ref{ch7:sec:introduction} introduces physics-informed neural networks and their scope of applications. The Section \ref{ch7:sec:related_work} gives an overview of the scientific literature on physics-informed neural networks and the architectures designed to solve optimization problems and optimal control problems. In Section \ref{ch7:sec:initial_value_problems}, we present how to build a PINN architecture for solving initial value problems with the use of Stein's Identity \cite{stein1981estimation} to accelerate training. In Section \ref{ch7:sec:experiments}, we conduct numerical experiments to assess the efficiency of PINNs and the gradient approximation using Stein's method for solving initial value problems. First, we assess the performance of our neural network on the Lorenz system, a chaotic system highly sensitive to the initial conditions. We introduce causal learning to learn the system dynamics. Then, we derive a high-dimensional ODE system by the spatial discretization of PDEs. The system represents the Gray-Scott model, a reaction-diffusion model describing the interaction between two chemical species. To capture the system dynamics correctly, we preprocess the input time with a Random Fourier Feature mapping. The Section \ref{ch7:sec:conclusion} concludes with the numerical results and discusses further research perspectives to enhance the proposed model.

\section{Related Work}
\label{ch7:sec:related_work}

\noindent Physical systems exhibit complex behaviors that are cumbersome to model. Simulating a physical system requires complex modeling, which is a central challenge in research. Even for well-established models, such as the Gray-Scott model for simulating reaction-diffusion systems \cite{gray1983autocatalytic, gray1984autocatalytic, gray1985sustained}, recent research investigates efficient numerical schemes \cite{haggar2025linearized, randrianasolo2025convergence}. Indeed, this system is nonlinear and can exhibit complex spatiotemporal patterns depending on the parameters $F$, $\kappa$, $\mu_u$, and $\mu_v$ \cite{nishiura2001spatio, mcgough2004pattern, giampaolo2022physics}, which make it challenging to model.

Practitioners leverage the strengths of PINNs to solve general PDEs \cite{luo2025physics}, and they apply them in various fields of physics \cite{guilbery2025solving}. Multiple PINN architectures have emerged in the scientific literature \cite{farea2024understanding}. Physical laws can be enforced in the loss function by penalty, as soft constraints, or as hard constraints on the network's output. The framework is versatile and allows incorporating prior information about the problem into the initialization of the PINN input, for example, to solve inverse problems \cite{hu2024priori} or to handle errors caused by nonlinearities in the physical problem \cite{badura2024regularizing}, \cite{wang2024piratenets}. Some research builds PINN architectures in cascade to model multiple tasks \cite{chen2024development} and to represent different modules within the architecture \cite{hu2024priori}. A lot of work has been done to quantify error bounds and to alleviate them \cite{wang2024piratenets}, \cite{wu2025error}, making PINNs more reliable for practical applications.

The structure of the PINNs has been enhanced as solvers for PDEs and ODEs, going from vanilla PINN methods to more complex structures to handle nonlinearities and nonsmoothness \cite{wang2025wf}, by combining them with neural operators \cite{goswami2023physics} or multiple subnetworks including gated networks \cite{hu2023augmented}. The complexity of these architectures often leads to longer training times, prompting several studies to explore techniques to accelerate training. One method is adaptive sampling, which selects collocation points from relevant regions to learn the domain and avoid spending computational time on flat regions of the training data. It uses techniques such as bootstrapping \cite{zeng2025bootstrap}, Monte-Carlo integration \cite{gao2025global}, or reinforcement learning, see \cite{baniya2025comprehensive} and references therein. Another method is to replace automatic differentiation (AD) with other gradient-computation methods. Approximations using finite differences \cite{sharma2022accelerated} or sampling of the weights of the neural network \cite{bolager2023sampling} have been proposed. In our work, we use Stein's Identity to estimate gradients in PINNs by injecting Gaussian noise into the input data, as proposed by \cite{he2023learning} for solving PDEs.

Specific PINNs have been designed to solve a specific class of ODE systems, namely boundary value problems, such as the two-point boundary value problem (TPBVP) derived from Pontryagin's Maximum Principle for optimal control problems. Pontryagin Neural Networks (PoNNs) \cite{d2021pontryagin} are physics-informed neural networks based on the Extreme Theory of Functional Connections (X-TFC) to approximate solutions to the TPBVP via constrained expressions. Recent research \cite{schiassi2024pontryagin} \cite{d2025physics} extends PoNNs for optimal control problems with integral quadratic cost and path-constrained optimal control problems. Other approaches explore learning the control function by deep learning \cite{yin2023optimal}. Recently, authors in \cite{lian2025co} proposed a neural network architecture trained on a set of trajectories obtained from solving the TPBVP with evenly distributed different initial state values. Authors in \cite{ballentine2025trajectory} propose a pair of PINNs to learn the states and the costates from a pair of initial and final states.

\section{Initial value problems}
\label{ch7:sec:initial_value_problems}

\noindent We define an initial value problem as given in \cite{wu2023deep}. Let $n \in \mathbb{N}$, $y(t) : \mathbb{R}^+ \longmapsto \mathbb{R}^n$ a time-dependent function and $\Phi : \mathbb{R}^n \longmapsto \mathbb{R}^n$ which defines the ODE (\ref{ch7:eq:ode_definition})
\begin{align}
    \forall t \geq 0 \quad \frac{dy(t)}{dt} = \Phi(y(t))
    \label{ch7:eq:ode_definition}
\end{align}

\noindent Let an initial condition $y_0 \in \mathbb{R}^n$ at time $t_0 \geq 0$ and $T \geq t_0$ the time horizon. The IVP is defined by the system (\ref{ch7:eq:ivp})
\begin{align}
    \begin{cases}
    \frac{dy(t)}{dt} = \Phi(y(t))\\
    y(t_0) = y_0\\
    t \in [t_0, T]
    \end{cases}
    \label{ch7:eq:ivp}
\end{align}

\noindent Physics-informed neural networks \cite{raissi2019physics} are part of a deep learning framework that minimizes a loss function defined from the physical equation of a system and its boundary conditions. Let $N(t; \theta): \mathbb{R}^+ \times \Theta \longmapsto \mathbb{R}^n$ be a fully-connected neural network parametrized by $\theta \in
\Theta$, with $\Theta$ the set of possible weights of the neural network. We define $f(x; \theta)$ in equation (\ref{ch7:eq:ivp_nn}) to be a neural network from the deep learning framework given in \cite{wu2024neuro} to solve the IVP problem defined in equation (\ref{ch7:eq:ivp}).

\begin{align}
\forall t \in [t_0, T] \quad f(t; \theta) = y_0 + (1 - e^{-(t-t_0)})N(t;\theta)
\label{ch7:eq:ivp_nn}
\end{align}

\noindent The loss function is defined by equation (\ref{ch7:eq:loss_function_ivp}).

\begin{align}
    \forall t \in [t_0, T] \quad \mathcal{L}(t; \theta) = \bigg\| \frac{\partial f(t, \theta)}{\partial t} - \Phi(f(t; \theta)) \bigg\|
    \label{ch7:eq:loss_function_ivp}
\end{align}

\noindent So the optimization problem writes as equation (\ref{ch7:eq:optimization_problem}).

\begin{align}
    \argmin_{\theta \in \Theta} \mathcal{J}(\theta) = \int_{t_0}^T\mathcal{L}(t; \theta) dt
    \label{ch7:eq:optimization_problem}
\end{align}

\noindent To train the neural network model, we use Monte-Carlo methods to approximate the integral by sampling uniformly time points over the interval $[t_0, T]$. Let $\mathbb{T}$ be the set of sampled time points. We define the estimation of the batch loss $\hat{\mathcal{J}}(\mathbb{T}; \theta)$ by equation (\ref{ch7:eq:batch_loss})

\begin{align}
    \hat{\mathcal{J}}(\mathbb{T}; \theta) = \frac{1}{| \mathbb{T}|} \sum_{t \in \mathbb{T}} \mathcal{L}(t; \theta)
    \label{ch7:eq:batch_loss}
\end{align}

\noindent The approach described in the next Subsection \ref{ch7:sec:stein_approx} has been proposed by \cite{he2023learning} to solve partial differential equations. We derive a physics-informed neural network to solve ordinary differential equations formulated as initial value problems. The Appendix \ref{appendixB} supplements this Subsection \ref{ch7:sec:stein_approx} by presenting a physics-informed neural network for solving two-point boundary value problems.

\section{Stein's derivative estimation to approximate gradients 
\texorpdfstring{\cite{stein1981estimation, he2023learning}}{}}
\label{ch7:sec:stein_approx}

\noindent Let $\sigma \geq 0$ be the noise level of the Gaussian distribution, $d \in \mathbb{N}$ and $x \in \mathbb{R}^d$ a given input for a neural network $g$ parametrized by $\theta$. We define a Gaussian smoothed function $h$ from $g$ by injecting Gaussian noise into the input $x$, as in equation (\ref{ch7:eq:definition_u})
\begin{align}
h(x; \theta) = \mathbb{E}_{\delta \sim \mathcal{N}(0, \sigma^2I)} \big[ g(x + \delta; \theta) \big]
\label{ch7:eq:definition_u}
\end{align}
The Stein's theorem is defined by the following Theorem \ref{ch7:thm:stein_identity}:
\begin{theorem}
\cite{stein1981estimation}
For any $x \in \mathbb{R}^d$ and measurable function $g(x)$, we define $h(x) =
\mathbb{E}_{\delta \sim \mathcal{N}(0, \sigma^2I)} \big[ g(x + \delta; \theta)
\big]$ and equation (\ref{ch7:eq:stein_theorem}) holds.
\begin{align}
\nabla_x h(x; \theta) = \mathbb{E}_{\delta \sim \mathcal{N}(0, \sigma^2I)} \bigg[\frac{\delta}{\sigma^2} g(x + \delta; \theta) \bigg]
\label{ch7:eq:stein_theorem}
\end{align}
\label{ch7:thm:stein_identity}
\end{theorem}

\noindent The expectation can be determined using Monte-Carlo approximation, which is an unbiased estimator. For $K \in \mathbb{N}$, we consider $(\delta_k)_{k \in \llbracket 1, K \rrbracket}$ independent and identically distributed samples from the Gaussian distribution $\mathcal{N}(0, \sigma^2I)$. Therefore, we can define $\nabla \hat{h}(x; \theta)$ an estimation of the gradient of $h$ with respect to $x$ by equation (\ref{ch7:eq:monte_carlo_approx})

\begin{align}
\nabla_x \hat{h}(x; \theta) = \frac{1}{K} \sum^K_{k=1} \frac{\delta_k}{\sigma^2} g(x+\delta_k; \theta)
\label{ch7:eq:monte_carlo_approx}
\end{align}

\noindent To efficiently train the neural network using Monte-Carlo estimators, we consider variance-reduction techniques, such as the control variate method and the antithetic variable method \cite{he2023learning}. For the control variate method \cite{evans2000approximating, fishman2013monte, hammersley2013monte}, we introduce a baseline such as in equations (\ref{ch7:eq:control_variate_1}) - (\ref{ch7:eq:control_variate_2}):

\begin{align}
\nabla_x h(x; \theta) &= \mathbb{E}_{\delta \sim \mathcal{N}(0, \sigma^2 \mathbf{I})} \left[ \frac{\delta}{\sigma^2} (g(x + \delta; \theta) - g(x; \theta)) \right] \label{ch7:eq:control_variate_1}\\
&\implies \nabla_x \hat{h}(x; \theta) = \frac{1}{K} \sum_{k=1}^K \left[ \frac{\delta_k}{\sigma^2} (g(x + \delta_k; \theta) - g(x; \theta)) \right] \nonumber \\
\Delta h(x; \theta) &= \mathbb{E}_{\delta \sim \mathcal{N}(0, \sigma^2 \mathbf{I})} \left[ \left( \frac{\|\delta\|^2 - \sigma^2 d}{\sigma^4} \right) (g(x + \delta; \theta) - g(x; \theta)) \right] \label{ch7:eq:control_variate_2}\\
&\implies \Delta \hat{h}(x; \theta) = \frac{1}{K} \sum_{k=1}^K \left[ \left( \frac{\|\delta_k\|^2 - \sigma^2 d}{\sigma^4} \right) (g(x + \delta_k; \theta) - g(x; \theta)) \right] \nonumber
\end{align}

\noindent For the antithetic variable method \cite{hammersley1956new}, we use the symmetry of the Gaussian distribution to derive equations  (\ref{ch7:eq:antithetic_variable_1}) - (\ref{ch7:eq:antithetic_variable_2}):

\begin{align}
\nabla_x h(x; \theta) &= \mathbb{E}_{\delta \sim \mathcal{N}(0, \sigma^2 \mathbf{I})} \left[ \frac{\delta}{2\sigma^2} (g(x + \delta; \theta) - g(x - \delta; \theta)) \right] \label{ch7:eq:antithetic_variable_1}\\
&\implies \nabla_x \hat{h}(x; \theta) = \frac{1}{K} \sum_{k=1}^K \left[ \frac{\delta_k}{2\sigma^2} (g(x + \delta_k; \theta) - g(x - \delta_k; \theta)) \right] \nonumber \\
\Delta h(x; \theta) &= \mathbb{E}_{\delta \sim \mathcal{N}(0, \sigma^2 \mathbf{I})} \left[ \left( \frac{\|\delta\|^2 - \sigma^2 d}{2\sigma^4} \right) (g(x + \delta; \theta) + g(x - \delta; \theta) - 2g(x; \theta)) \right] \nonumber \\
&\implies \Delta \hat{h}(x; \theta) \frac{1}{K} \sum_{k=1}^K \left[ \left( \frac{\|\delta_k\|^2 - \sigma^2 d}{2\sigma^4} \right) \cdot \left( g(x + \delta_k; \theta) + g(x - \delta_k; \theta) - 2g(x; \theta) \right) \right] \label{ch7:eq:antithetic_variable_2}
\end{align}

\noindent From equations (\ref{ch7:eq:ivp_nn}) and (\ref{ch7:eq:definition_u}), we consider the neural network $h(t; \theta)_{t \in [t_0, T]}$ defined by equation (\ref{ch7:eq:u_ode}).

\begin{align}
    \forall t \in [t_0, T] \quad h(t; \theta) = y_0 + (1 - e^{-(t-t_0)}) \mathbb{E}_{\delta \sim \mathcal{N}(0, \sigma^2I)} \big[N(t + \delta;\theta) \big]
    \label{ch7:eq:u_ode}
\end{align}

\noindent Therefore, the Theorem \ref{ch7:thm:stein_identity} holds, and we can write the gradient of $h(x; \theta)$ as in equation (\ref{ch7:eq:gradient_u_ode}).

\begin{align}
    \forall t \in [t_0, T] \quad \nabla_t h(t; \theta) &= \nabla_t \Big( y_0 + (1 - e^{-(t-t_0)})\,\mathbb{E}_{\delta \sim \mathcal{N}(0, \sigma^2I)} \big[ N(t + \delta; \theta) \big] \Big) \nonumber \\
    &= \frac{d(1 - e^{-(t-t_0)})}{dt}\,\mathbb{E}_{\delta \sim \mathcal{N}(0, \sigma^2I)} \big[ N(t + \delta; \theta) \big] \nonumber \\
    &+ (1 - e^{-(t-t_0)})\,\nabla_t\!\Big( \mathbb{E}_{\delta \sim \mathcal{N}(0, \sigma^2I)} \big[ N(t + \delta; \theta) \big] \Big) \nonumber \\
    &= e^{-(t-t_0)}\,\mathbb{E}_{\delta \sim \mathcal{N}(0, \sigma^2I)} \big[ N(t + \delta;\theta) \big] + (1 - e^{-(t-t_0)})\,\mathbb{E}_{\delta \sim \mathcal{N}(0, \sigma^2I)} \Big[\tfrac{\delta}{\sigma^2} N(t + \delta; \theta) \Big] \nonumber \\
    &= \mathbb{E}_{\delta \sim \mathcal{N}(0, \sigma^2I)} \Big[ \big( e^{-(t-t_0)} + (1 - e^{-(t-t_0)}) \tfrac{\delta}{\sigma^2} \big) N(t + \delta; \theta) \Big] \label{ch7:eq:gradient_u_ode}
\end{align}
And we can obtain the estimate in the equation (\ref{ch7:eq:estimation_gradient_u_ode}) 
\begin{align}
    \forall t \in [t_0, T] \quad \nabla_t \hat{h}(t; \theta) = \frac{1}{K} \sum_{k=1}^K \Big( e^{-(t-t_0)} + (1 - e^{-(t-t_0)}) \tfrac{\delta_k}{\sigma^2} \Big) N(t + \delta_k; \theta)
    \label{ch7:eq:estimation_gradient_u_ode}
\end{align}

\section{Numerical experiments}
\label{ch7:sec:experiments}

\noindent The numerical experiments presented in Subsections \ref{ch7:subsec:lorenz} and \ref{ch7:subsec:gray-scott} were made on computer with a Intel(R) Core(TM) i9-9900 CPU @ 3.10GHz and Python 3.12.3

\subsection{Lorenz system}
\label{ch7:subsec:lorenz}

\begin{figure}[ht!]
 \centering
 \includegraphics[scale=0.5]{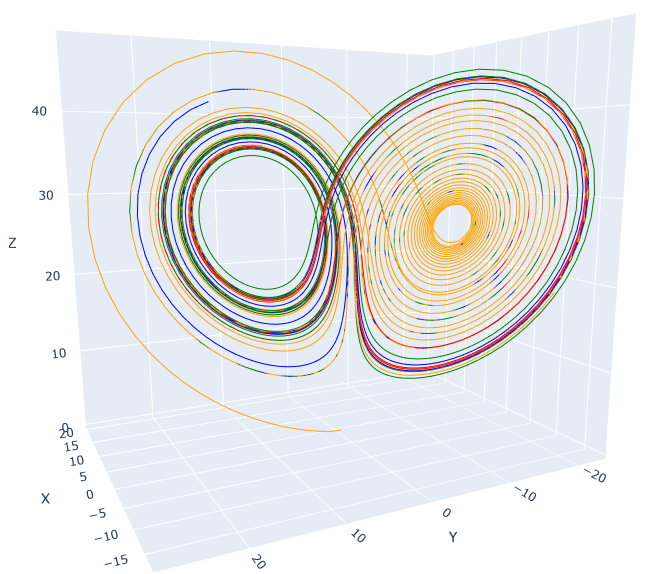}
 \caption{Butterfly effect on the Lorenz system, visualization from \textbf{scipy.integrate.solve\_ivp} integration}
 \label{ch7:fig:lorenz_chaos}
\end{figure}

\noindent The Lorenz chaotic system \cite{lorenz1963deterministic} has been developed as a pioneering research in chaos theory. The system is described by a 3-dimensional ODE system given by the initial value problem (\ref{ch7:eq:lorenz_ivp}).

\begin{align}
    \begin{cases}
    &\frac{dx(t)}{dt} = s(y(t)-x(t))\\
    &\frac{dy(t)}{dt} = rx(t) - y(t) - x(t)z(t)\\
    &\frac{dz(t)}{dt} = -qz(t) + x(t)y(t)\\
    &x(0) = x_0, y(0) = y_0, z(0) = z_0\\
    &t \in [0, T]
    \end{cases}
    \label{ch7:eq:lorenz_ivp}
\end{align}

\noindent with $s$ the Prandtl number, $r$ the Rayleigh number and $q$ a geometric aspect ratio. We consider common values for the parameters \cite{zhai2023parameter} i.e $s = 10$, $q = \frac{8}{3}$ and $r = 28$. A small value of $r$ is responsible for regular oscillations while a high value of $r$ creates the chaotic behavior illustrated in Figure \ref{ch7:fig:lorenz_chaos}. Sensitivity to initial conditions is a hallmark of chaotic systems, leading to trajectories that diverge over time even with infinitesimal differences in initial conditions. For our experiments, we consider the initial conditions $x_0 = 1$, $y_0 = 1$, and $z_0 = 1$.

\noindent We define the neural network $h(t; \theta)$ as in equation (\ref{ch7:eq:u_ode}) to estimate the following Lorenz system in equation (\ref{ch7:eq:lorenz_estimate_nn})

\begin{align}
    h(t; \theta) =
    \begin{pmatrix}
        \hat x(t; \theta)\\
        \hat y(t;\theta)\\
        \hat z(t; \theta)
    \end{pmatrix}
    \label{ch7:eq:lorenz_estimate_nn}
\end{align}

\noindent The Lorenz system is learned by the physics-informed neural network $h(t; \theta)$ with the following loss function in equation (\ref{ch7:eq:temporal_residual_loss_lorenz}).

\begin{align}
    \forall t \in [0, T] \quad \mathcal{L}(t; \theta) &= \bigg\|\frac{\partial \hat x(t; \theta)}{\partial t} - s(\hat y(t; \theta) - \hat x(t; \theta)) \bigg\| + \bigg\| \frac{\partial \hat y(t, \theta)}{\partial t} - r \hat x(t; \theta) + \hat y(t; \theta) + \hat x(t; \theta) \hat z(t; \theta) \bigg\| \label{ch7:eq:temporal_residual_loss_lorenz}\\
    &+ \bigg\| \frac{\partial \hat z(t; \theta)}{\partial t} + q \hat z(t; \theta) - \hat x(t; \theta) \hat y(t; \theta) \bigg\| \nonumber
\end{align}

\noindent Given that the Lorenz system is chaotic, the vanilla PINN architecture fails to learn its dynamics, even with the hard-constrained architecture given by equation (\ref{ch7:eq:u_ode}). To ensure convergence during training, we use causal learning \cite{wang2024respecting} and apply Stein's method to directly estimate gradients for this neural network architecture. We consider the parameters given in Appendix E of the article \cite{wang2024respecting}, described in Table \ref{ch7:tab:lorenz_parameters}.

\begin{table}[ht!]
\centering
\caption{PINN Architecture for Lorenz System}
\resizebox{\textwidth}{!}{%
\begin{tabular}{ll}
\hline
\textbf{Parameter} & \textbf{Value / Description} \\ \hline
Time horizon ($T$) & 30 \\
Domain decomposition & 60 disjoint time windows in $[0, T]$ \\
Window size ($\Delta t$) & 0.5 \\
Nb of hidden Layers & 5 \\
Nb of neurons per layer & 512 \\
Nb of epochs & 10000 \\
Nb of time samples ($N_t$) & 256\\
Learning rate & Exponential decay from $10^{-3}$ with decay rate $0.9$ \\
Standard deviation for Gaussian augmentation ($\sigma$) & 0.01\\
Nb of causality parameters ($N_\epsilon$) & 5\\
Causality parameters $(\epsilon_j)_{j \in \llbracket 1, N_{\epsilon} \rrbracket}$ & [$10^{-3}$, $10^{-2}$, $10^{-1}$, $10^0$, $10^1$]\\
Stopping criterion for training ($\delta$) & $0.99$\\ \hline
\end{tabular}
}
\label{ch7:tab:lorenz_parameters}
\end{table}

\noindent We sample uniformly the time $t$ over the intervals [$(k-1)\Delta t$, $k\Delta t$] for $k \in \llbracket 1, \lfloor \frac{T}{\Delta t} \rfloor \rrbracket$. To preserve the temporal causality, we suppose $N_t$ samples of the time $t$ such that $t_1 < t_2 < ... < t_{N_t}$ for each time window. For any $t \in (t_i)_{i \in \llbracket 1, N_t \rrbracket}$, the temporal residual loss is given by equation (\ref{ch7:eq:temporal_residual_loss_lorenz}). To perform causal learning, we need to ensure that the residual terms at previous time samples are minimized properly. For this, we define a weighted residual loss in equation (\ref{ch7:eq:batch_loss}). Let $i \in \llbracket 2, N_t \rrbracket$, we define $w_{i, \epsilon}$ for a given $\epsilon > 0$ the weight associated to the temporal residual loss $\mathcal{L}(t_i; \theta)$ at time $t_i$ such as in equation (\ref{ch7:eq:weights_causal_learning}).

\begin{align}
    \forall \epsilon \in (\epsilon_j)_{j \in \llbracket 1, N_{\epsilon} \rrbracket} \quad w_{i,  \epsilon} = \exp \bigg(- \epsilon \sum_{k=1}^{i-1} \mathcal{L}(t_k; \theta) \bigg)
    \label{ch7:eq:weights_causal_learning}
\end{align}

\noindent With $(\epsilon_j)_{j \in \llbracket 1, N_{\epsilon} \rrbracket}$ an increasing sequence of $N_{\epsilon}$ strictly positive weights called the causality parameters. The stopping criterion for training is defined by equation (\ref{ch7:eq:stopping_criterion_causal_learning}) for any fixed $\epsilon \in (\epsilon_j)_{j \in \llbracket 1, N_{\epsilon} \rrbracket}$.

\begin{align}
    \min_{i \in \llbracket 1, N_t \rrbracket} \quad w_{i,\epsilon} > \delta
    \label{ch7:eq:stopping_criterion_causal_learning}
\end{align}

\noindent Hence, the minimization of $\mathcal{L}_r(t_i; \theta)$ is achieved only if the residuals $(\mathcal{L}(t_k; \theta))_{k \in \llbracket 1, i-1 \rrbracket}$ before $t_i$ are minimized properly. The residual loss is given by equation (\ref{ch7:eq:residual_loss_lorenz}) for any $\epsilon \in (\epsilon_j)_{j \in \llbracket 1, N_{\epsilon} \rrbracket}$.

\begin{align}
    \mathcal{J}_r(\theta) = \frac{1}{N_t} \sum_{i=1}^{N_t} & w_{i, \epsilon} \bigg( \bigg\|\frac{\partial \hat x(t; \theta)}{\partial t} - s(\hat y(t; \theta) - \hat x(t; \theta)) \bigg\| + \bigg\| \frac{\partial \hat y(t, \theta)}{\partial t} - r \hat x(t; \theta) + \hat y(t; \theta) + \hat x(t; \theta) \hat z(t; \theta) \bigg\| \label{ch7:eq:residual_loss_lorenz} \\
    & + \bigg\| \frac{\partial \hat z(t; \theta)}{\partial t} + q \hat z(t; \theta) - \hat x(t; \theta) \hat y(t; \theta) \bigg\| \bigg) \nonumber
\end{align}

\noindent For each time window, the initial state of the next window should be predicted from a standard forward pass. Let $k \in \llbracket 1, \lfloor \frac{T}{\Delta t} \rfloor \rrbracket$. After training the neural network on interval [$(k-1)\Delta t$, $k\Delta t$], the initial states of [$k\Delta t$, $(k+1)\Delta t$] are obtained with vanilla PINN gradient computation at $k\Delta t$. Indeed, the Monte Carlo approach using Stein's method introduces noise into the input time point $k\Delta t$. Due to the Lorenz system's sensitivity to initial conditions, a small perturbation in the prediction of the initial states in the current window grows exponentially, leading the neural network to learn the wrong dynamics. Training the neural network with the Stein method yields good gradient approximations, so the weights are updated correctly, but inference at the connection of time windows still requires standard gradient computation.

\begin{figure}[ht!]
 \centering
 \includegraphics[width=\textwidth, height=0.4\textheight, keepaspectratio]{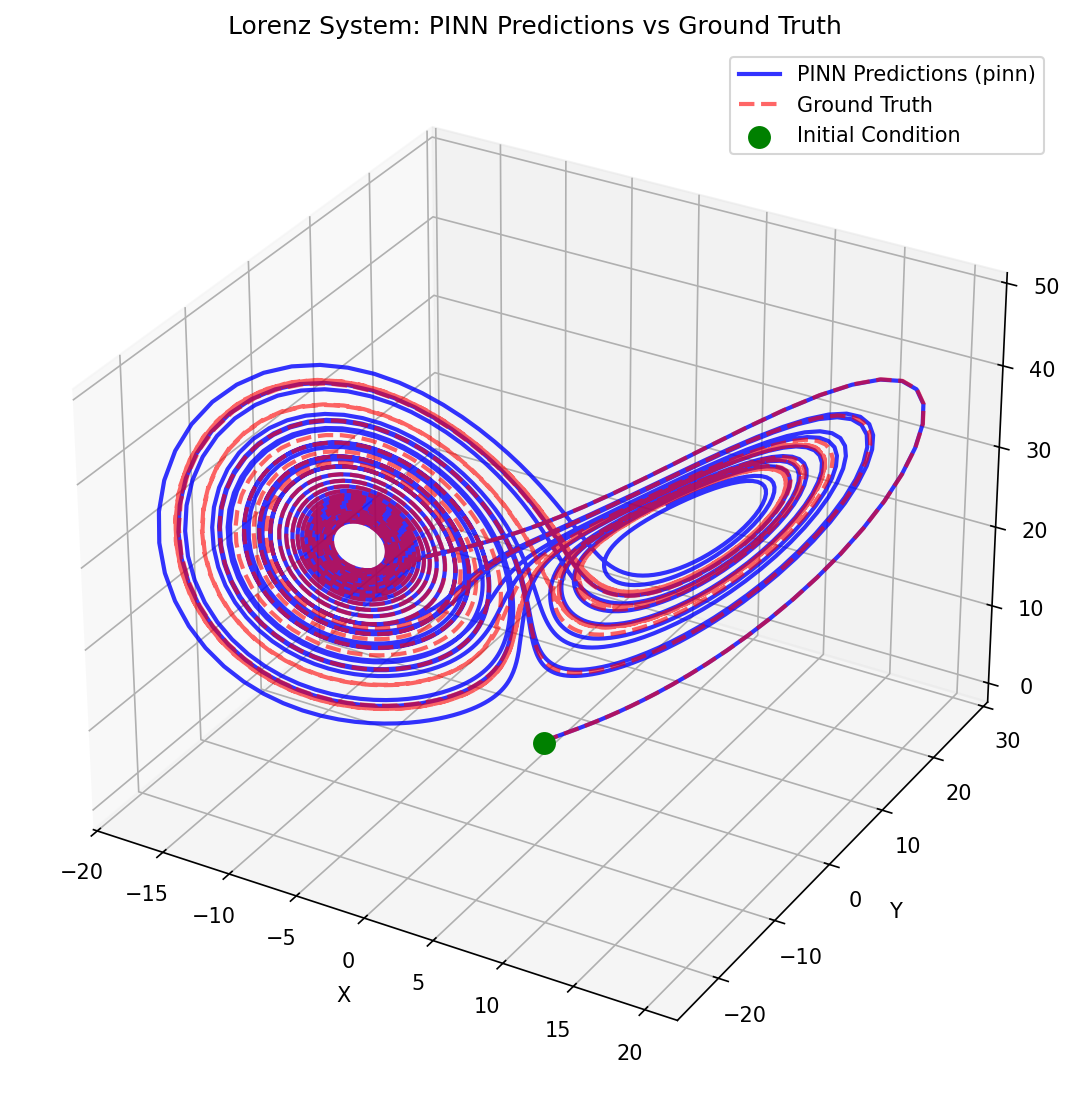}
 \caption{Butterfly effect on the Lorenz system, comparison between ODE integration and causal learning with standard PINN training}
 \label{ch7:fig:lorenz_chaos_pinn}
\end{figure}

\begin{figure}[p]
    \centering
    \includegraphics[width=\textwidth, height=0.4\textheight, keepaspectratio]{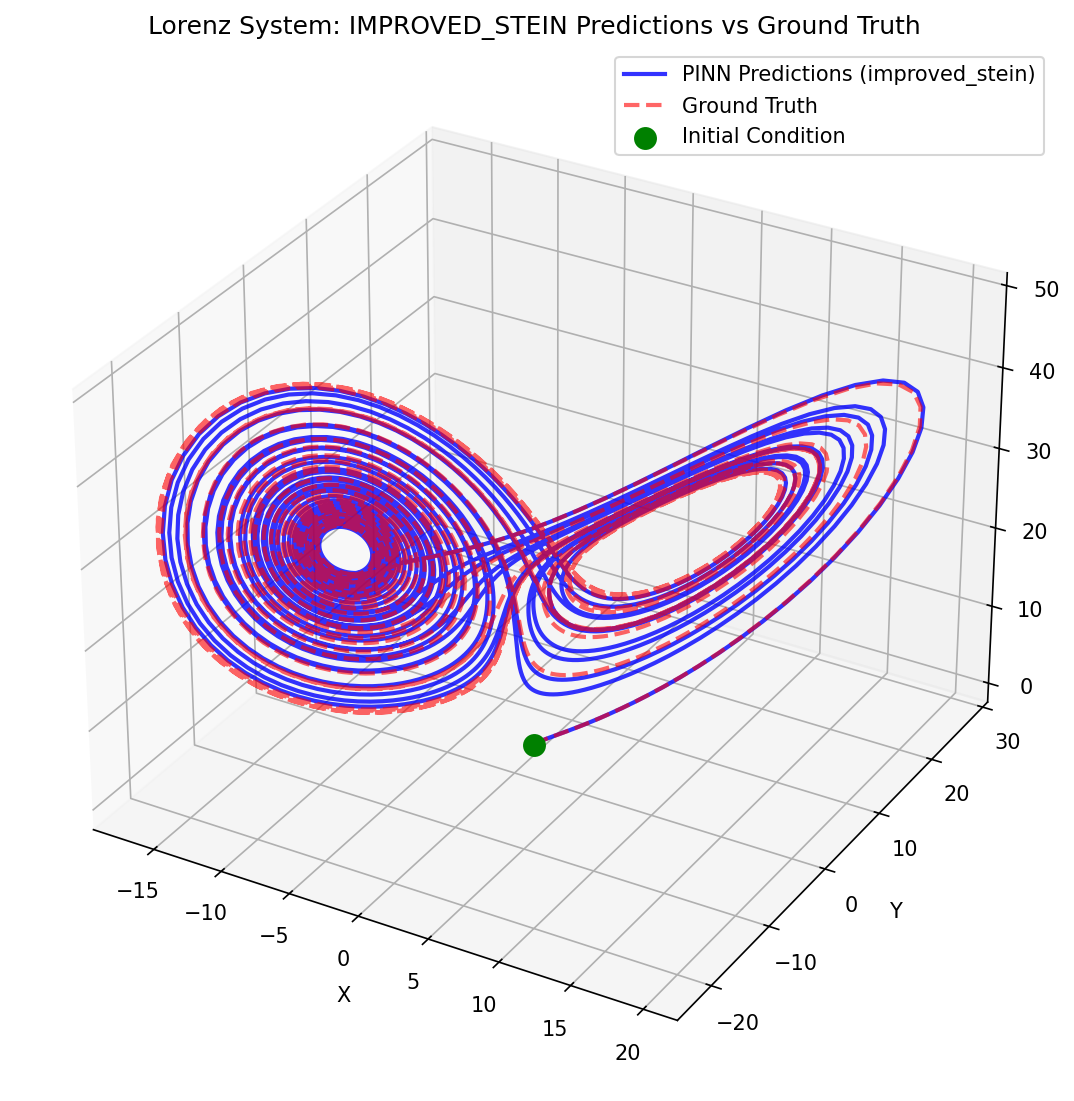}
    \caption{Butterfly effect on the Lorenz system, comparison between ODE integration and causal learning with PINN training using Stein's method with control variate and antithetic variable for gradient approximation and $K=8$ Gaussian samples.}
    \label{ch7:fig:lorenz_chaos_improved_stein_sample_cnt_8}
    
    \vfill 
    
    \centering
    \includegraphics[width=\textwidth, height=0.4\textheight, keepaspectratio]{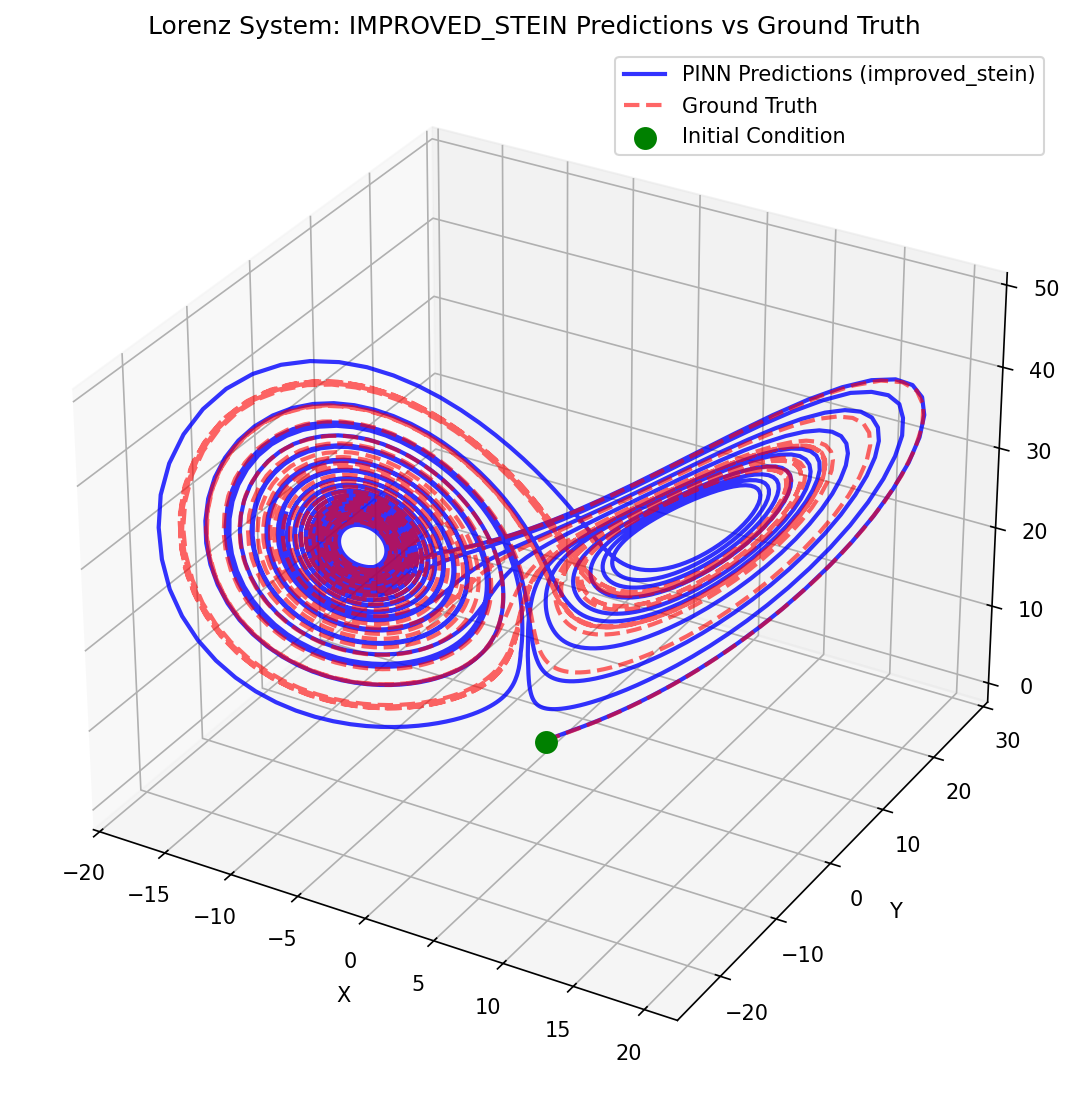}
    \caption{Butterfly effect on the Lorenz system, comparison between ODE integration and causal learning with PINN training using Stein's method with control variate and antithetic variable for gradient approximation and $K=2$ Gaussian samples.}
    \label{ch7:fig:lorenz_chaos_improved_stein}
\end{figure}


\noindent Vanilla Stein's method exhibits excessive variance and fails to capture the system's dynamics. In Figure \ref{ch7:fig:lorenz_chaos_pinn}, we visualize that the standard PINN approach succeeds in reproducing the same behavior as the standard ODE integrator and captures the butterfly effect correctly. The improved Stein's method, visualized in Figure \ref{ch7:fig:lorenz_chaos_improved_stein}, captures the system's dynamics with high fidelity. The curves are not overlapped as close as they are on Figure \ref{ch7:fig:lorenz_chaos_pinn}, but it succeeds in solving this IVP problem, which is highly sensitive to the initial conditions respected.

The number of Gaussian samples $K$ used to augment the input $t$ serves as a trade-off between training time and solution accuracy. For the Stein's method, $K=1$, and for the improved Stein's method, $K=2$, are the minimum number of samples required. Figure \ref{ch7:fig:lorenz_chaos_improved_stein_sample_cnt_8} represents the prediction for $K=8$ samples using the improved Stein's approach, and Figure \ref{ch7:fig:lorenz_chaos_improved_stein} represents the solution for $K=2$.

The training times for the 3 configurations are given in Table \ref{ch7:tab:training_time_lorenz}. For the Lorenz system, a state-of-the-art solver using \textbf{scipy.integrate.solve\_ivp} outputs the solution in a few seconds, compared to several hours of training required for a PINN approach. Nevertheless, Stein's method provides a 2.35x faster approximation than a standard gradient computation and reproduces the butterfly effect correctly, despite some gaps with the ODE integration.

\begin{table}[ht!]
\centering
\caption{Training times for learning the Lorenz system}
\begin{tabular}{ll}
\hline
\textbf{Neural network} & \textbf{Training times} \\ \hline
PINN with standard gradient & 13h20min\\ \hline
PINN with improved Stein's method and $K=8$ & 16h48min\\ \hline
PINN with improved Stein's method and $K=2$ & 5h40min\\ \hline
\end{tabular}
\label{ch7:tab:training_time_lorenz}
\end{table}

\noindent The overall relative L2 errors for each PINN architecture is given in Table \ref{ch7:tab:errors_lorenz}. Let $(x(t), y(t), z(t))_{[t_0, T]}$ be the ground truth obtained from \textbf{scipy.integrate.solve\_ivp} and $(\hat x(t), \hat y(t), \hat z(t))_{[t_0, T]}$ be the prediction from the neural network. We consider the sampled time steps $t_1 < ... < t_{N_t}$ on the entire time span $[t_0, T]$. We define the overall relative L2 error by equation (\ref{ch7:eq:overall_l2_error}).

\begin{align}
    \frac{\sqrt{\sum_{i=1}^{N_t} \Big( \big(\hat{x}(t_i) - x(t_i)\big)^2 + \big(\hat{y}(t_i) - y(t_i)\big)^2 + \big(\hat{z}(t_i) - z(t_i)\big)^2 \Big)}}{\sqrt{\sum_{i=1}^{N} \Big( x(t_i)^2 + y(t_i)^2 + z(t_i)^2 \Big)}}
    \label{ch7:eq:overall_l2_error}
\end{align}

\begin{table}[ht!]
\centering
\caption{Errors for learning the Lorenz system}
\begin{tabular}{ll}
\hline
\textbf{Neural network} & \textbf{Overall relative L2 errors} \\ \hline
PINN with standard gradient &  0.48 \\ \hline
PINN with improved Stein's method and $K=8$ & 0.53 \\ \hline
PINN with improved Stein's method and $K=2$ & 0.58 \\ \hline
\end{tabular}
\label{ch7:tab:errors_lorenz}
\end{table}

\noindent The improved Stein's method reduces training time, as shown in Table \ref{ch7:tab:training_time_lorenz}, while maintaining good performance, as evidenced by the small overall L2 relative errors in Table \ref{ch7:tab:errors_lorenz}. For a chaotic system such as the Lorenz system, standard solvers for initial value problems perform well and produce a solution in a few seconds. This Subsection \ref{ch7:subsec:lorenz} shows the interest of a Stein's approximation to solve ODE systems formulated as initial value problems and shows that a PINN architecture is able to solve an initial value problem. However, the interest in using a neural network solver lies in high-dimensional systems.

\subsection{Gray-Scott model}
\label{ch7:subsec:gray-scott}

\noindent The Gray-Scott model represents a chemical reaction involving 3 chemical species $U$, $V$, and $P$ governed by the equations (\ref{ch7:eq:gray_scott_reaction_1}) and (\ref{ch7:eq:gray_scott_reaction_2}):

\begin{align}
    U + 2V \rightarrow 3V \label{ch7:eq:gray_scott_reaction_1}\\
    V \rightarrow P \label{ch7:eq:gray_scott_reaction_2}
\end{align}

\noindent Let $\Omega \subset \mathbb{R}^2$ be a two-dimensional bounded spatial domain and let $x, y \in \Omega$ be the cartesian coordinates on this spatial domain. We define $F$ as the feed rate, and $\kappa$ as the decay rate of the second reaction. The concentration of reactive species $u(x, y, t)$ and $v(x, y, t)$ at coordinates $(x, y)$ and time $t \in [0, T]$, with $T$ the time horizon, are governed by the following PDEs (\ref{ch7:eq:gray_scott_pde_1}) and (\ref{ch7:eq:gray_scott_pde_2}) \cite{song2021convergence}, with periodic boundary conditions on $\Omega$. The diffusion coefficients are noted $\mu_v$ and $\mu_u$. Finally, for all $x, y \in \Omega$, $u_0(x, y)$ and $v_0(x, y)$ are initial conditions for concentrations $u(x, y, t)$ and $v(x, y, t)$.

\begin{align}
&\forall (x, y) \in \Omega \quad \forall t \in [0, T] \quad \frac{\partial u(x, y, t)}{\partial t} = \mu_u \Delta u(x, y, t) - u(x, y, t) v^2(x, y, t) + F(1-u(x, y, t)) \label{ch7:eq:gray_scott_pde_1}\\
&\forall (x, y) \in \Omega \quad \forall t \in [0, T] \quad \frac{\partial v(x, y, t)}{\partial t} = \mu_v \Delta v(x, y, t) + u(x, y, t) v^2(x, y, t) - (F+\kappa)v(x, y, t) \label{ch7:eq:gray_scott_pde_2}\\
&\forall (x, y) \in \quad \Omega u(x, y, 0) = u_0(x, y), v(x, y, 0) = v_0(x, y) 
\end{align}

\noindent The Gray-Scott model is a PDE system. To apply our ODE solver for initial value problems from Subsection \ref{ch7:sec:stein_approx}, we use the method of lines \cite{hyman1976method}, which consists of discretizing the spatial domain $\Omega$ by a classical method, such as the finite-differences method for two-dimensional spatial problems. We consider a uniform grid with $N_x$ and $N_y$ points in the $x$ and $y$ directions, respectively. Let $\delta x$ and $\delta y$ be the corresponding step sizes. We denote by $u_{i,j}(t)$ and $v_{i,j}(t)$ the approximations of $u(x_i, y_j, t)$ and $v(x_i, y_j, t)$ at grid point $(x_i, y_j)$ where $x_i = i \delta x$ and $y_j = j \delta y$ for $i \in \llbracket 0, N_x - 1 \rrbracket$ and $j \in \llbracket 0, N_y - 1 \rrbracket$. Using central finite differences, we approximate the Laplacian operator $\Delta$ at each grid point as follows:

\begin{align}
\Delta u_{i,j}(t) &\approx \frac{u_{i+1,j}(t) - 2u_{i,j}(t) + u_{i-1,j}(t)}{(\delta x)^2} + \frac{u_{i,j+1}(t) - 2u_{i,j}(t) + u_{i,j-1}(t)}{(\delta y)^2} \label{ch7:eq:laplacian_u_approx} \\
\Delta v_{i,j}(t) &\approx \frac{v_{i+1,j}(t) - 2v_{i,j}(t) + v_{i-1,j}(t)}{(\delta x)^2} + \frac{v_{i,j+1}(t) - 2v_{i,j}(t) + v_{i,j-1}(t)}{(\delta y)^2} \label{ch7:eq:laplacian_v_approx}
\end{align}

\noindent Applying this discretization to the PDEs (\ref{ch7:eq:gray_scott_pde_1}) and (\ref{ch7:eq:gray_scott_pde_2}), we obtain a system of ODEs as in equation (\ref{ch7:eq:gray_scott_ode_system}):

\begin{align}
\begin{cases} 
\frac{du_{0,0}(t)}{dt} = \mu_u \Delta u_{0,0}(t) - u_{0,0}(t) v_{0,0}^2(t) + F(1-u_{0,0}(t)) \\
\frac{du_{0,1}(t)}{dt} = \mu_u \Delta u_{0,1}(t) - u_{0,1}(t) v_{0,1}^2(t) + F(1-u_{0,1}(t)) \\
\vdots \\
\frac{du_{i,j}(t)}{dt} = \mu_u \Delta u_{i,j}(t) - u_{i,j}(t) v_{i,j}^2(t) + F(1-u_{i,j}(t)) \\
\vdots \\
\frac{du_{N_x-1, N_y-1}(t)}{dt} = \mu_u \Delta u_{N_x-1, N_y-1}(t) - u_{N_x-1, N_y-1}(t) v_{N_x-1, N_y-1}^2(t) + F(1-u_{N_x-1, N_y-1}(t)) \\
\\
\frac{dv_{0,0}(t)}{dt} = \mu_v \Delta v_{0,0}(t) + u_{0,0}(t) v_{0,0}^2(t) - (F+\kappa)v_{0,0}(t) \\
\frac{dv_{0,1}(t)}{dt} = \mu_v \Delta v_{0,1}(t) + u_{0,1}(t) v_{0,1}^2(t) - (F+\kappa)v_{0,1}(t) \\
\vdots \\
\frac{dv_{i,j}(t)}{dt} = \mu_v \Delta v_{i,j}(t) + u_{i,j}(t) v_{i,j}^2(t) - (F+\kappa)v_{i,j}(t) \\
\vdots \\
\frac{dv_{N_x-1, N_y-1}(t)}{dt} = \mu_v \Delta v_{N_x-1, N_y-1}(t) + u_{N_x-1, N_y-1}(t) v_{N_x-1, N_y-1}^2(t) - (F+\kappa)v_{N_x-1, N_y-1}(t)
\label{ch7:eq:gray_scott_ode_system}
\end{cases}
\end{align}

\noindent This results in a large system of coupled ODEs, which can be solved using our ODE solver based on Stein's method. The total number of ODEs in the system is $2 \times N_x \times N_y$, accounting for both $u$ and $v$ at each grid point.

\vspace{.5cm}

\noindent We define a neural network with a Random Fourier Feature (RFF) mapping as a preprocessing step for the input \cite{tancik2020fourier}. This technique has shown promise for training PINNs \cite{wang2021eigenvector}, and in our case, it helps the neural network satisfy the equation's physics at much higher resolutions. For the input scalar time $t$, the Fourier embedding acts as a basis expansion. It compensates for the resolution problem appearing in a standard multilayer perceptron (MLP). Standard MLPs are biased and tend to infer the simplest solution that fits the data. Therefore, the output of a standard MLP is smoother than desired; it rounds off spikes or sharp corners and struggles to learn a spike or a rapid oscillation. The RFF generates scale multiplications for small changes in the input variable $t$, making it easier for the MLP network to capture. The input mapping is defined by equation (\ref{eq:rff_mapping}).

\begin{align}
    \gamma(t) =
    \begin{pmatrix}
    \sin(2 \pi \textbf{B} t)\\
    \cos(2 \pi \textbf{B} t)
    \end{pmatrix}
    \label{eq:rff_mapping}
\end{align}

\noindent With $\textbf{B}$ the projection matrix of size $n_{Fourier}$. The projection matrix $\textbf{B}$ is sampled from a Gaussian distribution $\textbf{B} \sim \mathcal{N}(0, \sigma^2_{Fourier})$ with $\sigma_{Fourier} > 0$ the Fourier scale factor. The Fourier-augmented neural network obtained is a fully connected neural network with input dimension $1*2*n_{Fourier} = 2n_{Fourier}$. The Table \ref{ch7:tab:gray-scott_parameters} summarizes the architecture of the neural network. 

\begin{table}[ht!]
\centering
\caption{PINN Architecture for Gray-Scott system}
\begin{tabular}{ll}
\hline
\textbf{Parameter} & \textbf{Value / Description} \\ \hline
Time horizon ($T$) & $200$ \\
Fourier scale factor ($\sigma_{Fourier}$) & $5$\\
Fourier dimension $n_{Fourier}$ & $128$\\
Nb of hidden Layers & $5$ \\
Nb of neurons per layer & $[2n_{Fourier}, 256, 512, 512, 2N_xN_y]$ \\
Nb of epochs & 500 \\
Nb of time samples ($N_t$) & 128 \\
Learning rate & $5*10^{-4}$ \\
Standard deviation for Gaussian augmentation ($\sigma$) & 0.01\\ \hline
\end{tabular}
\label{ch7:tab:gray-scott_parameters}
\end{table}

\noindent Let $M(t;\theta)$ be a standard multilayer perceptron parameterized by $\theta$ having the architecture described in Table \ref{ch7:tab:gray-scott_parameters} with RFF mapping as pre-processing input. We define the neural network $h(t; \theta)$ from equation (\ref{ch7:eq:u_ode}) with $M(t;\theta)$ for the fully-connected neural network and we obtain equation ($\ref{ch7:eq:gray_scott_estimate_nn}$).

\begin{align}
    h(t; \theta) =
    \begin{pmatrix}
        \hat u_{i,j}(t; \theta)\\
        \hat v_{i,j}(t;\theta)
    \end{pmatrix}
    _{i \in \llbracket 0, N_x - 1 \rrbracket, j \in \llbracket 0, N_y - 1 \rrbracket}
    \label{ch7:eq:gray_scott_estimate_nn}
\end{align}

\noindent The loss function of the physics-informed neural network designed for the system (\ref{ch7:eq:gray_scott_ode_system}) is given by equation (\ref{ch7:eq:gray_scott_loss}):

\begin{align}
    \forall t \in [0, T] \quad \mathcal{L}(t; \theta) &= \sum_{i=0}^{N_x-1} \sum_{j=0}^{N_y-1} \bigg\| \frac{d \hat u_{i,j}(t; \theta)}{dt} - \mu_u \Delta \hat u_{i,j}(t; \theta) + \hat u_{i,j}(t; \theta) \hat v_{i,j}^2(t; \theta) - F(1-\hat u_{i,j}(t; \theta)) \bigg\| \label{ch7:eq:gray_scott_loss}\\
    &+ \bigg\| \frac{d \hat v_{i,j}(t; \theta)}{dt} - \mu_v \Delta \hat v_{i,j}(t; \theta) - \hat u_{i,j}(t; \theta) \hat v_{i,j}^2(t; \theta) + (F+\kappa)\hat v_{i,j}(t; \theta) \bigg\| \nonumber
\end{align}

\begin{figure}[ht!]
 \centering
 \includegraphics[width=1\textwidth]{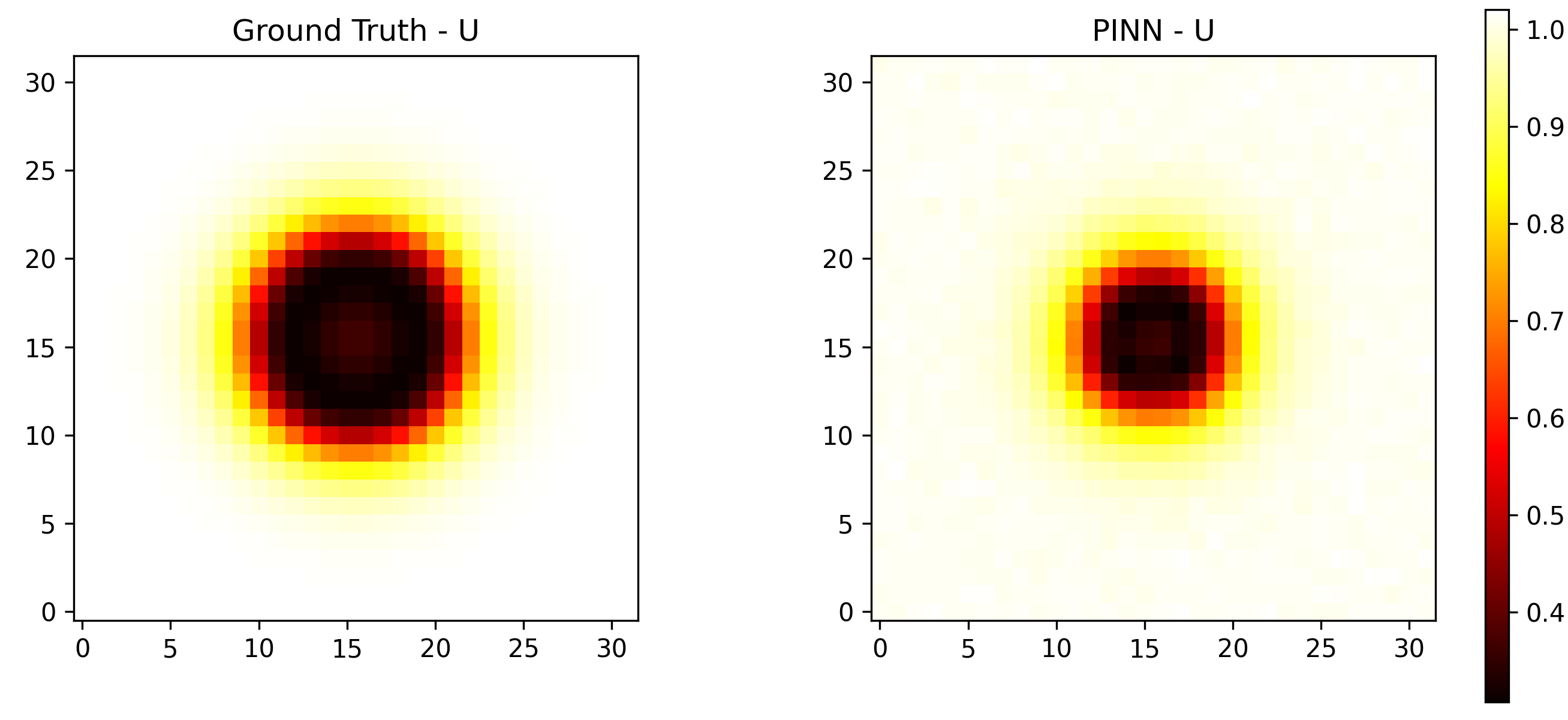}
 \caption{Concentrations of $U$ on the spatial domain $\Omega = 32 \times 32$ at time horizon $t = 200$ for the Gray-Scott model with parameters $N_x=32$, $N_y=32$, $F=0.055$, $\kappa=0.062$. Solution from \textbf{scipy.integrate.solve\_ivp} and standard PINN.}
 \label{ch7:fig:gray_scott_32x32_2D_U_PINN_Ground_truth}
\end{figure}

\begin{figure}[ht!]
 \centering
 \includegraphics[width=1\textwidth]{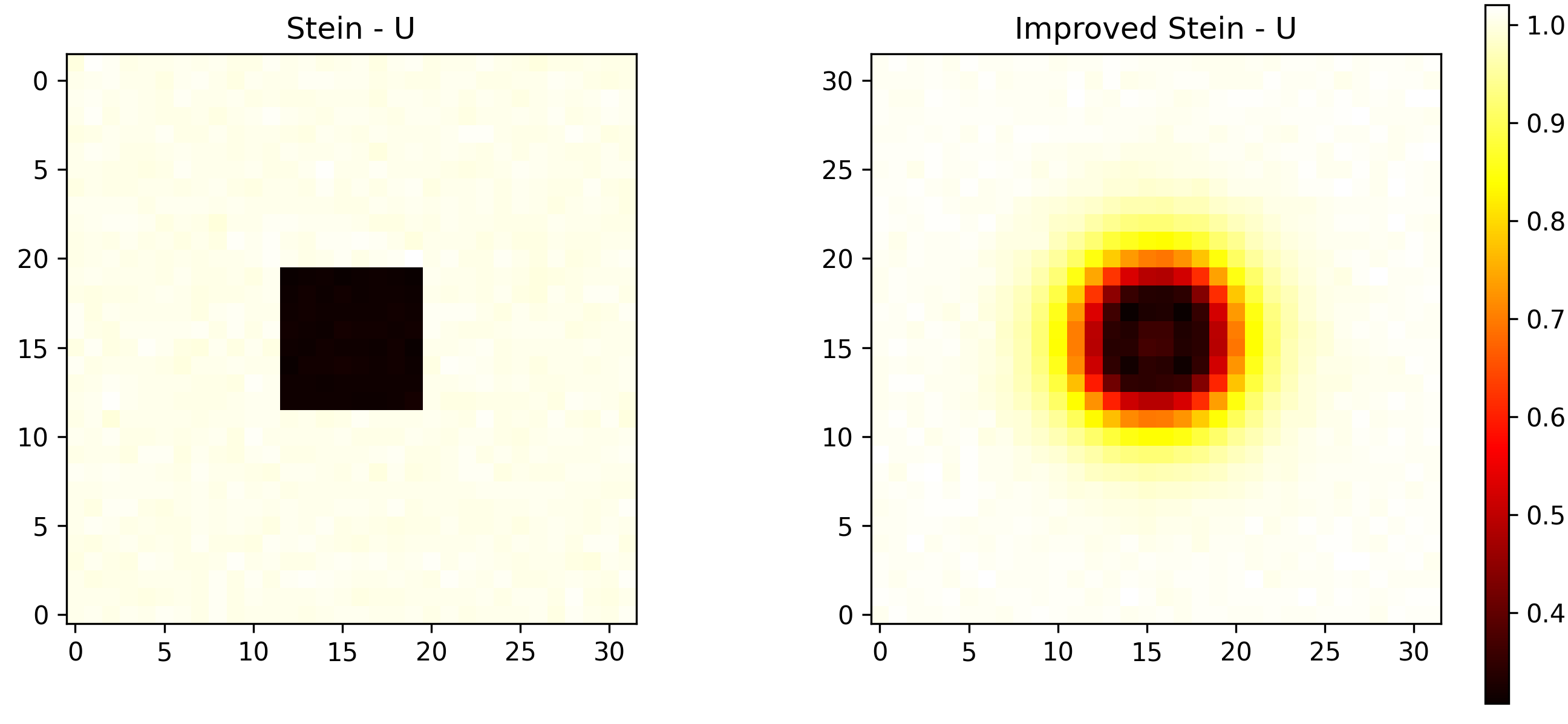}
 \caption{Concentrations of $U$ on the spatial domain $\Omega = 32 \times 32$ at time horizon $t = 200$ for the Gray-Scott model with parameters $N_x=32$, $N_y=32$, $F=0.055$, $\kappa=0.062$. Solution from PINN with vanilla Stein's method and Stein's method with variance-reduction techniques.}
 \label{ch7:fig:gray_scott_32x32_2D_U_Stein_Improved_Stein}
\end{figure}

\begin{figure}[ht!]
 \centering
 \includegraphics[width=1\textwidth]{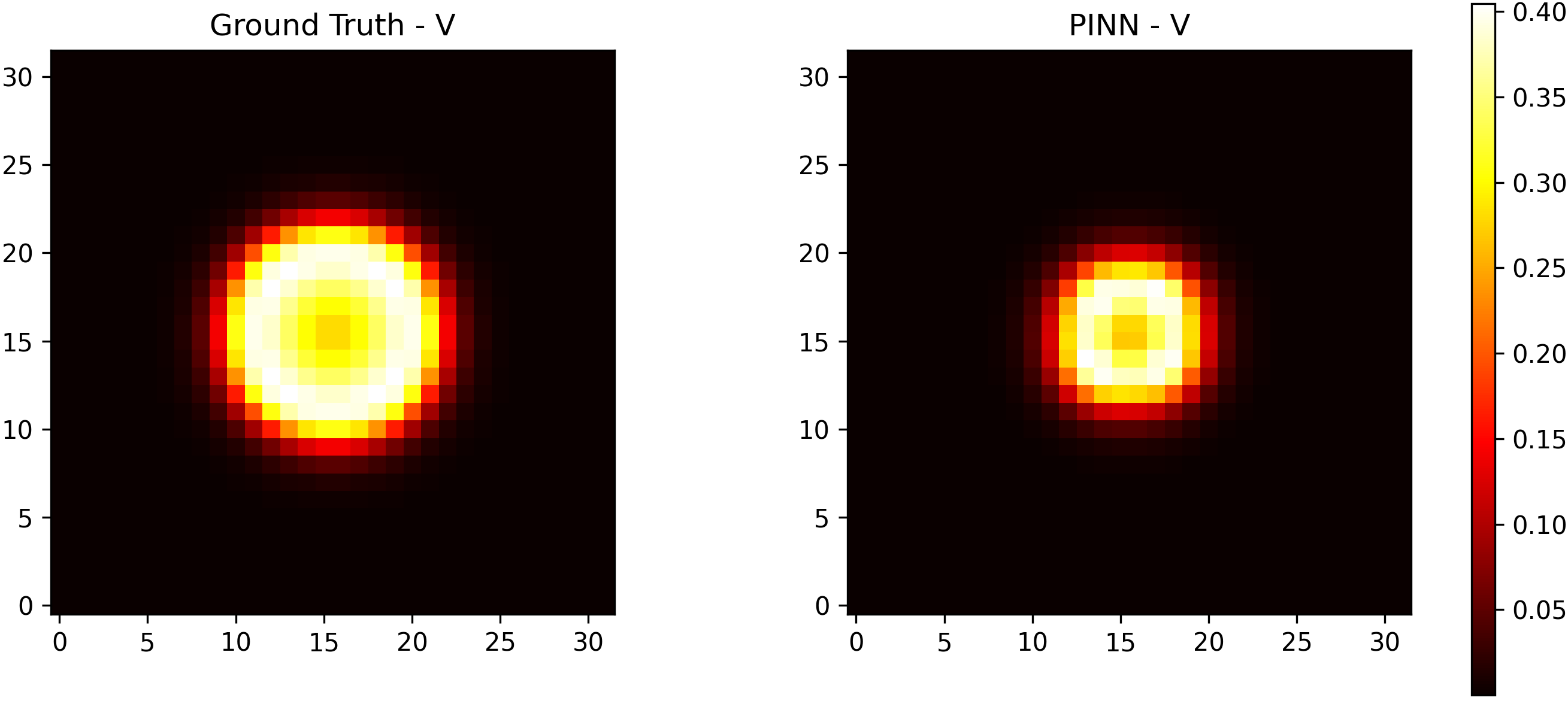}
 \caption{Concentrations of $V$ on the spatial domain $\Omega = 32 \times 32$ at time horizon $t = 200$ for the Gray-Scott model with parameters $N_x=32$, $N_y=32$, $F=0.055$, $\kappa=0.062$. Solution from \textbf{scipy.integrate.solve\_ivp} and standard PINN.}
 \label{ch7:fig:gray_scott_32x32_2D_V_PINN_Ground_truth}
\end{figure}

\begin{figure}[ht!]
 \centering
 \includegraphics[width=1\textwidth]{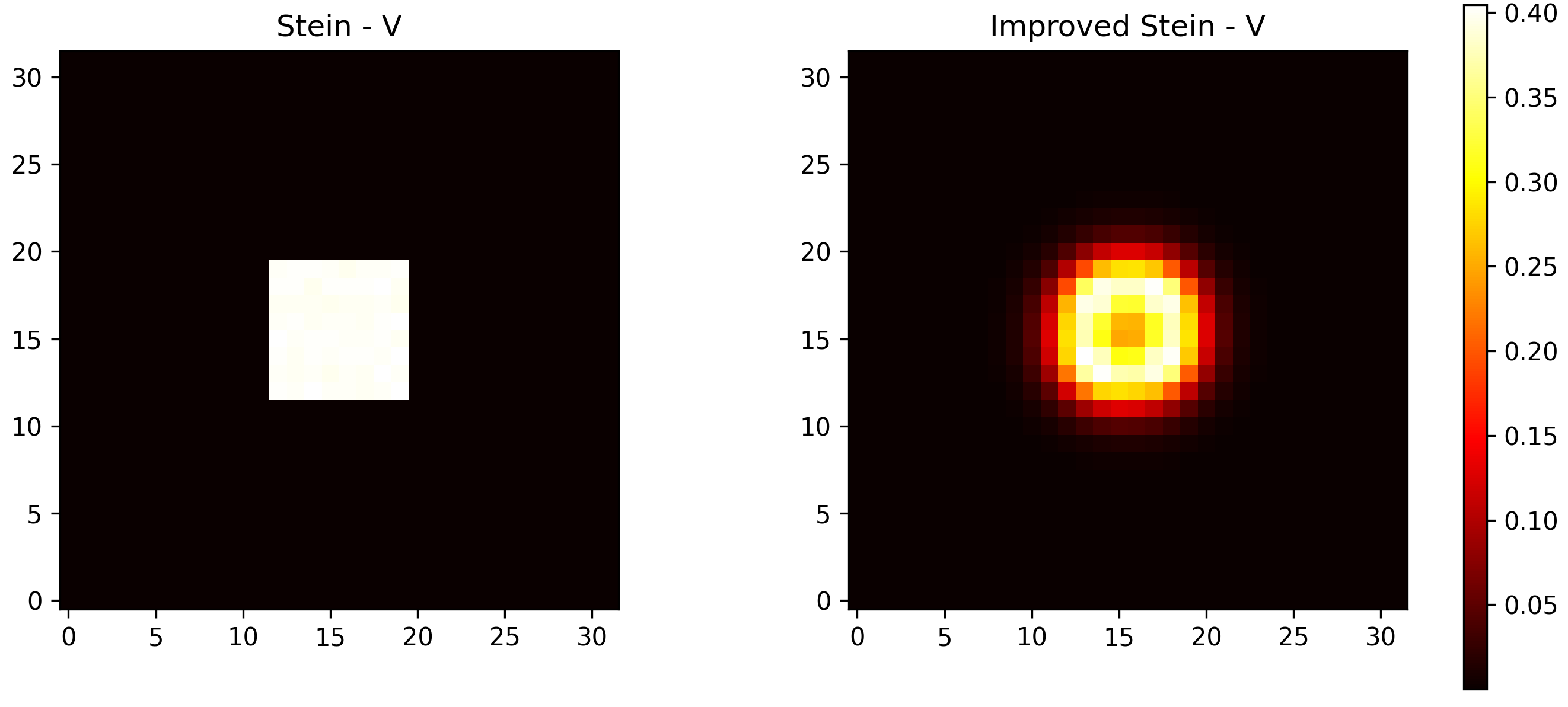}
 \caption{Concentrations of $V$ on the spatial domain $\Omega = 32 \times 32$ at time horizon $t = 200$ for the Gray-Scott model with parameters $N_x=32$, $N_y=32$, $F=0.055$, $\kappa=0.062$. Solution from PINN with vanilla Stein's method and Stein's method with variance-reduction techniques.}
 \label{ch7:fig:gray_scott_32x32_2D_V_Stein_Improved_Stein}
\end{figure}

\begin{figure}[ht!]
 \centering
 \includegraphics[width=1\textwidth]{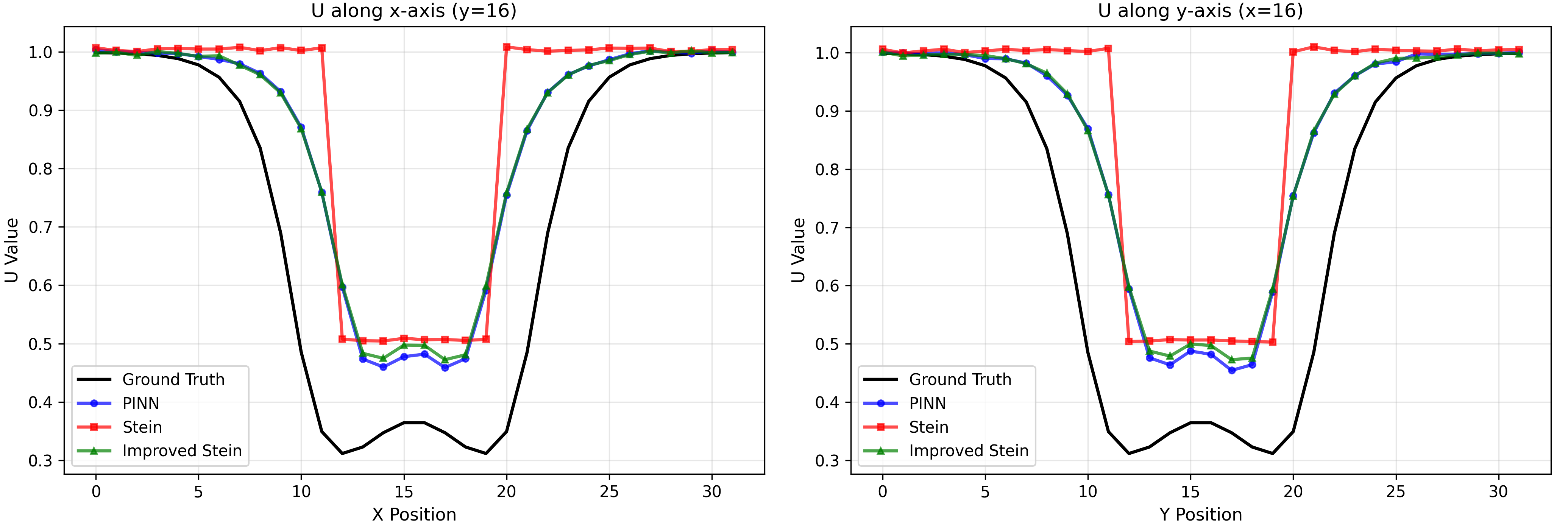}
 \caption{Concentrations of $U$ at the center of the spatial domain $\Omega = 32 \times 32$ for the Gray-Scott model with $N_x=32$, $N_y=32$, $F=0.055$, $\kappa=0.062$.}
 \label{ch7:fig:gray_scott_32x32_1D_U}
\end{figure}

\begin{figure}[ht!]
 \centering
 \includegraphics[width=1\textwidth]{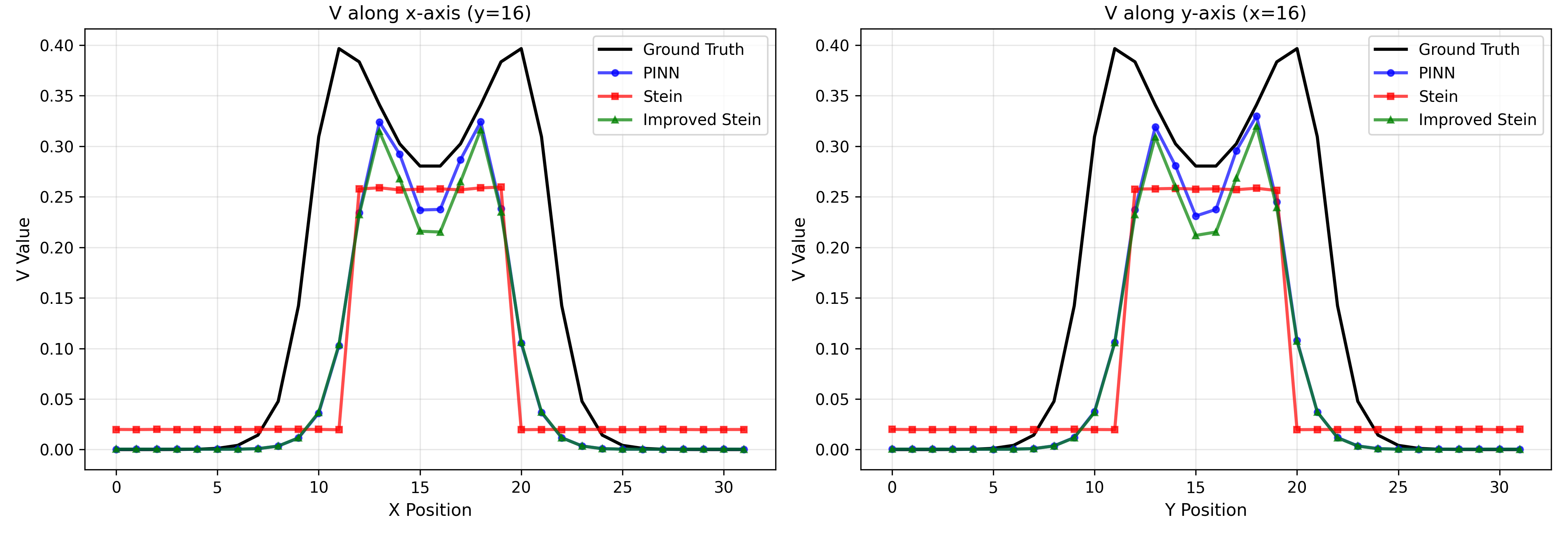}
 \caption{Concentrations of $V$ at the center of the spatial domain $\Omega = 32 \times 32$ for the Gray-Scott model with $N_x=32$, $N_y=32$, $F=0.055$, $\kappa=0.062$.}
 \label{ch7:fig:gray_scott_32x32_1D_V}
\end{figure}

\noindent With the approximations of the Laplacian operators $\Delta \hat u_{i,j}(t; \theta)$ and $\Delta \hat v_{i,j}(t; \theta)$ as in equations (\ref{ch7:eq:laplacian_u_approx}) and (\ref{ch7:eq:laplacian_v_approx}), respectively. We consider input parameters $\mu_u = 0.16$, $\mu_v = 0.08$, $F = 0.055$, $\kappa = 0.062$ and a time horizon $T = 200$. The spatial domain $\Omega$ is discretized using a $32 \times 32$ uniform grid with $\delta x = \delta y = 1.0$. The initial conditions are defined by a perturbation in the center of the grid. We define a square region of size $8 \times 8$ centered at the middle of the grid, with species $V$ having an initial concentration of $0.25$ and species $U$ having an initial concentration of $0.50$ in this region. As time passes, the high concentration of $V$ in the center consumes the quantity of $U$ surrounding it and diffuses to the rest of the grid, creating a pattern of concentric rings that expand over time. Changes in input parameters, the feed rate $F$ and the decay rate $\kappa$, can lead to different patterns, including spots, stripes, and Turing patterns. The numerical results for this experiment are given in Figures \ref{ch7:fig:gray_scott_32x32_2D_U_PINN_Ground_truth}, \ref{ch7:fig:gray_scott_32x32_2D_U_Stein_Improved_Stein} and \ref{ch7:fig:gray_scott_32x32_1D_U} for the concentration of $U$ and in Figures \ref{ch7:fig:gray_scott_32x32_2D_V_PINN_Ground_truth}, \ref{ch7:fig:gray_scott_32x32_2D_V_Stein_Improved_Stein} and \ref{ch7:fig:gray_scott_32x32_1D_V} for the concentration of $V$ at the final time horizon $T$. Figures \ref{ch7:fig:gray_scott_32x32_2D_U_PINN_Ground_truth} and \ref{ch7:fig:gray_scott_32x32_2D_V_PINN_Ground_truth} are the solutions obtained from \textbf{scipy.integrate.solve\_ivp} and the standard PINN technique, and Figures \ref{ch7:fig:gray_scott_32x32_2D_U_Stein_Improved_Stein} and \ref{ch7:fig:gray_scott_32x32_2D_V_Stein_Improved_Stein} are the solutions obtained from vanilla Stein's method and improved Stein's method with variance reduction techniques. The training times are presented in Table $\ref{eq7:tab:training_time_gray_scott_32*32}$.

\begin{table}[ht!]
\centering
\caption{PINN Architecture for Gray-Scott system}
\begin{tabular}{ll}
\hline
\textbf{Method} & \textbf{Training times} \\ \hline
PINN with standard gradient & 8.70s\\ \hline
PINN with vanilla Stein's method and $K=1$ & 6.65s\\ \hline
PINN with improved Stein's method and $K=2$ & 5.95s\\ \hline
\end{tabular}
\label{eq7:tab:training_time_gray_scott_32*32}
\end{table}

\noindent We observe that vanilla Stein's method performs worse than explicitly computing gradients in the PINN method, as it fails to capture the model's dynamics with the same level of precision. In Figures \ref{ch7:fig:gray_scott_32x32_1D_U} and \ref{ch7:fig:gray_scott_32x32_1D_V}, we observe that the model fails to capture the amplitude of the curve at the center of the perturbation. We obtain better results with the improved Stein's method for approximating gradients described in equation (\ref{ch7:eq:antithetic_variable_1}), as it correctly captures the model dynamics. The improved Stein's method accelerates PINN training and yields results similar to those of standard gradient computation. The neural network approach still shows a bias toward values closer to $0$, even with a Random Fourier Feature preprocessing. The amplitude of the curve with the neural networks is smaller than the amplitude of the curve with integration of the system of ordinary differential equations using \textbf{scipy.integrate.solve\_ivp}, but its shape is captured correctly.

\newpage

\newpage

\newpage

\section{Conclusion}
\label{ch7:sec:conclusion}

\noindent This chapter discusses physics-informed neural networks to solve systems of ordinary differential equations. It proposes an architecture for physics-informed neural networks to solve initial value problems and implements Stein's method to approximate gradients during training. In the numerical experiments, the PINN is trained to solve two systems of ordinary differential equations, both obtained from the spatial discretization of partial differential equations. The first is the Lorenz system, a 3-dimensional nonlinear chaotic ODE system that is highly sensitive to initial conditions, and the second is the Gray-Scott model, a reaction-diffusion model represented by a PDE system. The spatial domain of the PDE system is discretized using the method of lines \cite{hyman1976method}, which yields a high-dimensional ODE system. The vanilla Stein's method for gradient approximation fails to accurately capture the system dynamics, whereas variance-reduction techniques for the Stein's method yield results comparable to explicit gradient computation during PINN training while accelerating computation time. The high sensitivity of the Lorenz system to initial conditions requires performing causal learning \cite{wang2024respecting}, a technique that explicitly accounts for physical causality during model training. Random Fourier Feature mapping \cite{tancik2020fourier} is a preprocessing feature introduced to capture the system dynamics of the Gray-Scott model. The results show that the PINN architectures presented in this Chapter \ref{chap7} accurately capture the dynamics of physical systems, but the computational time for small-dimensional systems is too high compared to standard methods, especially when sensitivity to initial conditions is important. Further research would investigate how to enhance those methods, as the results show that the neural network is biased toward low variations and does not account for high-frequency variations observed with standard methods. This PINN is applicable to solving optimization problems reformulated as initial value problems using KKT conditions, as presented in Chapter \ref{chap6}. Another perspective is to develop a PINN architecture to solve optimal control problems reformulated as two-point boundary value problems, as presented in Chapter \ref{chap4}. A discussion about this approach is presented in Appendix \ref{appendixB}.

\chapter{Conclusion}
\label{chap8}

\section{Conclusion}
\label{ch8:sec:conclusion}

\noindent As modern engineering systems grow in complexity and operate under unpredictable conditions, state-of-the-art deterministic frameworks are often insufficient to capture the stochasticity inherent to those problems. This thesis explores robust mathematical foundations for optimal control and optimization problems involving stochastic disturbances and operating in uncertain environments. The necessary conditions for those problems are written as systems of ordinary differential equations, which pave the way for the use of solvers for systems of partial differential equations and ordinary differential equations to solve optimization and optimal control problems. We leverage modern techniques, including neural network architectures, to provide a powerful approach for solving high-dimensional systems of ordinary differential equations, ubiquitous in optimization and optimal control problems arising from dynamical systems. This research develops methods for solving optimization and optimal control problems.

The first chapters of this manuscript detail the development of direct and indirect methods for chance constrained optimal control, with applications relevant to industry. The Chapter \ref{chap3} shows the interest of the continuous-time formulation of a direct method, represented by a nonlinear optimization problem, to solve an optimal control problem. We investigate an applied problem in trajectory planning for autonomous vehicles through numerical experiments in real-world driving scenarios. Our research has shown the efficiency of chance constrained optimal control for generating reference trajectories, providing a generic model that can be developed for the optimal control of various dynamical systems, evolving within different environments and subject to various constraints. At this stage, the added value of the optimal control approach using probabilistic constraints is demonstrated. Next, the Chapter \ref{chap4} develops an indirect method using Pontryagin's Maximum Principle to derive a two-point boundary value problem characterizing the chance constrained optimal control. The two-point boundary value problem is a system of ordinary differential equations with unknown initial conditions for the costates of the dynamical system. Our method is applied to the reference trajectory planning problem for autonomous vehicles, thereby reaffirming the efficiency of chance constrained optimal control for real-world applications. We use the tools developed in Chapter \ref{chap3} to propose a procedure for obtaining an estimate of the solution using a direct method, and then derive the optimal command of the system by optimizing an initial value problem of ordinary differential equations using the Levenberg-Marquardt algorithm. The optimal solution obtained minimizes energy consumption and is more stable than that of the direct method, demonstrating the indirect method's ability to capture randomness via chance constraints.
    
The study of optimization and optimal control problems with stochastic disturbances continues in this thesis, in Chapter \ref{chap5}, with a detailed review of scientific literature on chance constrained optimization and distributionally robust chance constrained optimization. The literature review highlights seminal contributions to the study of stochastic optimization problems, particularly those with probabilistic constraints, and discusses the motivations for developing distributionally robust optimization. It also presents the major contributions and results in approximating solutions to such problems and in developing tractable reformulations that enable the use of standard methods to solve them. Researchers have developed powerful tools for handling uncertainty in optimization problems, and advances in these fields have opened new research challenges and perspectives. An extension of the chance constrained optimal control approach for reference trajectory planning for autonomous vehicles is developed, introducing joint chance constraints and copulas. The problem presents a two-sided chance constraint, and a tractable reformulation for it is obtained via a sequential convex approximation that converges to the solution of the optimal control problem. By introducing copulas, the solution accounts for dependencies among random variables and allows for mild conditions on the probability distributions. The introduction of joint chance constraints relaxes the assumption of independence between random variables and models each variable's contribution to the system's random behavior independently. The problem uses the Gumbel-Hougaard copula for reference trajectory planning of autonomous vehicles. This approach provides a deterministic reformulation of the chance constraints and introduces a parameter that directly models the dependency between the problem's constraints.
    
By showing interest in distributionally robust chance constrained optimization in Chapter \ref{chap5}, the dissertation proceeds to examine distributionally robust joint chance constrained geometric optimization problems in Chapter \ref{chap6}. The exploration of these problems focuses on the neurodynamic methods for solving them. The approach is a moment-based distributionally robust optimization that provides solutions to optimization problems under worst-case scenarios, given available information about the moments of the random variables. Reformulations of geometric optimization problems lead to convex and biconvex problems. Thanks to the Karush-Kuhn-Tucker (KKT) conditions, the neurodynamic approach defines a dynamical system as a system of ordinary differential equations that converges to the optimal solution, thereby forming an initial value problem. Convex reformulations of the geometric optimization problems are solved as a dynamical system by a recurrent neural network. The introduction of a conditional recurrent neural network architecture allows solving multiple instances of a problem, a flexibility that a state-of-the-art method does not offer. For biconvex reformulations, it proposes a neurodynamic duplex of recurrent neural networks with particle swarm optimization and wavelet mutations to ensure convergence to the optimum. In Chapter \ref{chap6}, theoretical guarantees are provided, and conditional recurrent neural networks enable solving multiple instances simultaneously, including for biconvex reformulations. Therefore, multiple neural network architectures for solving distributionally robust joint chance constrained geometric optimization problems are given. The numerical experiments assess the efficiency of the approach on a multidimensional shape optimization problem and a telecommunication engineering problem, showing that the neurodynamic methods perform as well as the state-of-the-art methods for solving convex and biconvex optimization problems. The neurodynamic approaches offer the additional advantage of solving multiple problem instances simultaneously, a task that is infeasible for standard techniques.

Neural networks for solving optimization problems offer the advantage of handling multiple instances of the same problem, as presented in Chapter \ref{chap6}. Chapter \ref{chap7} explores architectures of physics-informed neural networks for solving high-dimensional systems of ordinary differential equations. As discussed in previous chapters, the necessary conditions for both optimization and optimal control problems, the Karush-Kuhn-Tucker conditions and Pontryagin's Maximum Principle, respectively, give characterizations of the solutions that are determined by solving a system of ordinary differential equations, formulated as an initial value problem for optimization problems and a two-point boundary value problem for optimal control problems. In Chapter \ref{chap7}, the focus is on the construction of a physics-informed neural network to solve initial value problems. This physics-informed neural network uses Stein's method to approximate gradients and accelerate training of high-dimensional systems. The numerical experiments assess the neural network's performance on two models of physical systems. First, the Lorenz chaotic system, which is an initial value problem formulated as a system of ordinary differential equations in a small dimension. Its chaotic behavior results in high sensitivity to initial conditions. The neural network has a higher computational cost than standard techniques due to curriculum learning, but it produces an accurate solution. The second system is the Gray-Scott system, a system of partial differential equations that models reaction-diffusion arising from the interaction between two chemical species. The spatial discretization of this system yields an initial value problem as a high-dimensional system of ordinary differential equations, which is thus of interest to our study. Stein's approximation yields good results and accelerates neural network training. The numerical results provide accurate solutions for neural networks and indicate interest in developing architectures of physics-informed neural networks to solve optimization and optimal control problems.

In conclusion, the thesis investigates how to solve optimization and optimal control problems subject to stochastic disturbances, leveraging stochastic optimization techniques such as chance constrained optimization and distributionally robust optimization. The reformulation of problems as systems of ordinary differential equations leverages novel machine learning techniques to solve large-scale systems of equations arising from the optimization and control of physical models.

\section{Further research directions}
\label{ch8:sec:perspectives}

\noindent The work presented in this thesis contributes to understanding how to solve stochastic optimization and optimal control problems efficiently. Nevertheless, there are still open research questions to address for improving the application of machine learning techniques as solvers for high-dimensional optimization and optimal control problems with stochastic components. This Section \ref{ch8:sec:perspectives} supplements the perspectives of research presented in the conclusions of each chapter of this manuscript. We investigate the immediate perspectives that arise from the work presented in this thesis in the Subsection \ref{ch8:subsec:short-term-perspectives}. In the Subsection \ref{ch8:subsec:mid-term-perspectives}, we discuss the perspectives of research arising from our work in a more general setting, and in the Subsection \ref{ch8:subsec:long-term-perspectives}, we present the long-term perspectives that can be achieved in the future.

\subsection{Short-term research directions}
\label{ch8:subsec:short-term-perspectives}

\noindent In chapter \ref{chap3}, we presented a generic model of chance constrained optimal control that can be derived for other types of vehicles. Therefore, one can develop a model for other environments. Considering other environments corresponds to adding more constraints to the optimal control problem. For spacecraft, aircraft, or submarines, each environment imposes additional constraints beyond those considered in our generic model for controlling those vehicles. Physical parameters such as height, depth, wind velocity, and ocean current strength are essential to include in the control, which opens opportunities for further research. Different settings for autonomous vehicle driving were not discussed in this thesis, such as overtaking a car, avoiding multiple cars on the road, or navigating traffic jams. The model of the optimal control problem can be extended to include such scenarios, along with more complex constraints to account for traffic restrictions, speed variations, and red lights.

The reference trajectory planning problem with joint chance-constraints with copulas in Chapter \ref{chap5} can be applied with a moment-based distributionally robust framework, similarly to the approach developed for geometric optimization in Chapter \ref{chap6}. Distributionally robust chance constrained optimization gives tools for the construction of the ambiguity set with known first two order moments, unknown second order moments, and unknown moments \cite{liu2022distributionally, madanihal05599309}. We can adapt those tools for the joint chance constrained optimal control with copulas. Furthermore, the reformulation of the chance constraints with copulas can also be extended to other types of copulas, such as the Clayton copula or the Frank copula, which are presented in Chapter \ref{chap5}, Section \ref{ch5:sec:copulas}. The use of different copulas allows for modeling different types of dependencies between random variables, which can be useful for modeling more complex environments.

A two-point boundary value problem formulation of the chance constrained optimal control problem for reference trajectory planning for autonomous vehicles is detailed in Chapter \ref{chap4}. As presented in chapter \ref{chap5}, a joint chance constrained optimal control problem with copulas can be reformulated as a deterministic equivalent optimal control problem. Therefore, it is possible to derive a two-point boundary value problem for the joint chance constrained optimal control problem with copulas. The solution to this two-point boundary value problem can be obtained by the same method as in Chapter \ref{chap4}, which consists of using the solution of the direct method as an estimate of the unknown initial conditions for the costates, and then optimizing this estimate using the Levenberg-Marquardt algorithm. The application of this method to the joint chance constrained optimal control problem with copulas would allow us to compare the results with those obtained in Chapter \ref{chap4} and to investigate how the dependence between random variables affects the optimal solution.

In Chapter \ref{chap7}, we present a physics-informed neural network architecture for solving high-dimen\-sional systems of ordinary differential equations. The architecture is designed to solve initial value problems, and we introduce Stein's method to approximate gradient computation and accelerate training. As discussed in Chapter \ref{chap6}, we can reformulate optimization problems as initial value problems thanks to Karush-Kuhn-Tucker conditions. The numerical experiments would be extended to applications of such optimization problems. Because neural networks are biased toward low frequencies, a short-term goal is to enhance physics-informed neural networks to match solutions from standard state-of-the-art ODE solvers.

\subsection{Mid-term research directions}
\label{ch8:subsec:mid-term-perspectives}    

\noindent The chance constrained optimal control of autonomous vehicles presented in this thesis can be extended with other chance constrained approaches. Recent research discusses elliptical distributions \cite{nguyen2022random} and mixture distributions \cite{peng2021chance} for modeling randomness in chance constraints. The application of chance constraints to the optimal control problem of trajectory planning can lead to the exploration of other distributions when the environment is more complex.

The two-point boundary value problem derived in Chapter \ref{chap4} relies on a direct method to estimate the unknown initial conditions of the costates. A research perspective is to develop a procedure that breaks free from the use of a direct method. Depending on the nature of the optimal control problem, it may be possible to derive such a procedure by focusing on estimating the system's final state without solving the optimal control problem directly. One approach would be to use a shooting method to estimate the final state of the system: we guess the final state of the system, and verify the quality of this guess by integrating the ODE system starting from the final time to obtain the initial states. This approach can be parallelized to perform multiple ODE integrations simultaneously, retaining only the best initial-condition guess to obtain the initial costates required for the Levenberg-Marquardt algorithm.

In the supplementary material of this manuscript, in Appendix \ref{appendixA}, we derive a framework for Wasserstein distributionally robust optimal control using Pontryagin's Maximum Principle. The application of this framework to an optimal control problem of industrial relevance, such as the reference trajectory planning optimal control problem for autonomous vehicles, would strengthen interest in this research direction. Under specific conditions, the Wasserstein distributionally robust optimal control problem admits tractable reformulations. Thanks to Pontryagin's Maximum Principle, it can be reformulated as a two-point boundary value problem. The solution can be derived by the same method illustrated in Chapter \ref{chap4}, Figure \ref{ch4:alg:seq}. We could provide theoretical guarantees under milder assumptions than those formulated in Appendix \ref{appendixA}.

In Chapter \ref{chap6}, we solve the distributionally robust joint chance constrained geometric optimization problem with a neurodynamic duplex of two-timescale recurrent neural networks. The neurodynamic duplex is designed to solve biconvex optimization problems. In Chapter \ref{chap7}, we discuss how physics-informed neural networks can be used to solve initial value problems. As the KKT conditions allow reformulating optimization problems as initial value problems, we would explore how to design a PINN architecture to solve convex and biconvex optimization problems and compare this method with results from Chapter \ref{chap6} on the moment-based distributionally robust joint chance constrained geometric optimization problem.

In the supplementary material of this manuscript, in Appendix \ref{appendixB}, we discuss how to design a physics-informed neural network for solving two-point boundary value problems. The application of optimal control problems reformulated as two-point boundary value problems, as derived in Chapter \ref{chap4}, would investigate the efficiency of a physics-informed neural network approach for solving optimal control problems. In Appendix \ref{appendixB}, we adapt the procedure from Chapter \ref{chap4} to estimate the system's unknown initial costates using a direct method. The use of physics-informed neural networks for solving optimal control problems is a promising research direction, as it can yield efficient solutions to high-dimensional optimal control problems.

\subsection{Long-term research directions}
\label{ch8:subsec:long-term-perspectives}

\noindent A development perspective for our work on reference trajectory planning for autonomous vehicles is to model the problem as a stochastic control problem. The Context of research, Section \ref{ch1:sec:context}, in the Introduction, Chapter \ref{chap1} of this manuscript, specifies that the research presented in this thesis lies in optimal control and optimization problems with random variables, which should be distinguished from the field of stochastic control. This approach, applied to reference trajectory planning, would benefit from the tools of stochastic control and dynamic programming, which are not discussed in this thesis. Pontryagin's Maximum Principle is also valid for stochastic control problems, and the development of this research axis will allow the comparison of the work done in Chapter \ref{chap4} with its stochastic control counterpart. It also opens the perspective to study dynamic programming approaches and their extensions to constrained optimal control problems.

In the Chapter \ref{chap6} of this thesis, we propose a neurodynamic approach for a moment-based chance constrained distributionally robust optimization problem. Further improvements could be achieved through $\phi$-divergence-based and Wasserstein-based distributionally robust optimization, which are applied across various fields of research to solve optimization problems. Wasserstein distributionally robust optimization is discussed in Chapter \ref{chap5}, with recent advances using tools from optimal transport theory to provide theoretical results that guarantee tractable reformulations. Our work could benefit from those advances to tackle chance constrained geometric optimization problems. As already mentioned in the conclusion of Chapter \ref{chap6}, recent advances in the scientific literature on signomial programming, a generalization of geometric programming, also open the way to investigate the development of neurodynamic approaches for these problems.

The supplementary material provided in Appendix \ref{appendixA}, Section \ref{appendixA:sec:sinkhorn_distance}, presents tractable reformulations for the Sinkhorn distance, an entropic regularization of the Wasserstein distance. This reformulation opens perspectives of development in distributionally robust chance constrained optimization, as presented in Chapter \ref{chap5}, and in distributionally robust optimal control using Pontryagin's Maximum Principle, as discussed in the same appendix. Those tractable reformulations pave the way to investigate neurodynamic approaches to solve Sinkhorn distributionally robust joint chance constrained geometric optimization problems, as developed in Chapter \ref{chap6} for moment-based distributionally robust optimization. The Sinkhorn distance is computationally more efficient than the Wasserstein distance, and it can be used to model the ambiguity set of probability distributions in distributionally robust optimization and optimal control problems.

In our research, we present algorithms introducing conditional recurrent neural networks, in Chapter \ref{chap6}, and physics-informed neural networks, in Chapter \ref{chap7}, for solving optimization and optimal control problems. The capacities of those neural networks could be enhanced through parallel computing, GPU acceleration, and distributed computing.

\clearpage
\thispagestyle{empty}

\begin{center}
    \vspace*{\fill}
    
    {\Huge \textbf{Appendices} \\[1.5cm]}
    {\Large Supplementary Material}
    
    \vspace*{\fill}
\end{center}

\clearpage

\appendix

\chapter{Distributionally robust optimization for optimal control problems with Pontryagin's Maximum Principle}
\label{appendixA}

\noindent This appendix supplements the Chapter \ref{chap5}, Section \ref{ch5:sec:DRO}, which presents Wasserstein-based distributionally robust optimization, and the Chapter \ref{chap4}, which discusses the reformulation of optimal control problems as two-point boundary value problems using Pontryagin's Maximum Principle. This research has been presented at the PGMO Days 2025 conference \cite{valli2025distributionally}. It develops a Wasserstein-based distributionally robust optimal control problem, reformulates it as a two-point boundary-value problem, and presents perspectives of development for a Sinkhorn-based distributionally robust optimal control problem.

\section{Preliminaries on Wasserstein distance}
\label{appendixA:sec:preliminaries_wasserstein}

\noindent Let $(\Omega, \mathcal{F}, \mathbb{P})$ be a complete probability space. Let $d \in \mathbb{N}$ and $\mathcal{Z} \subseteq \mathbb{R}^d$ be a measurable set, with $\mathcal{P}(\mathcal{Z})$ the set of probability distributions supported on $\mathcal{Z}$. We define $\xi: \Omega \to \mathcal{Z}$ as a random vector. We recall the definition of the $1$-Wasserstein distance with the Euclidean cost function in Definition (\ref{appendixA:def:Wasserstein}). The general case for the $p$-Wasserstein distance with any $p \geq 1$ and any cost function $c: \mathbb{R}^d \times \mathbb{R}^d \rightarrow \mathbb{R}^+$ is given in Chapter \ref{chap5}, equation (\ref{ch5:eq:wasserstein_ball}).

\begin{definition}[$1$-Wasserstein distance \cite{vaserstein1969markov}]
Let $\mathbb{Q}_1, \mathbb{Q}_2 \in \mathcal{P}(\mathcal{Z})$ be two probability distributions. The Wasserstein distance between $\mathbb{Q}_1$ and $\mathbb{Q}_2$ is defined by equation (\ref{appendixA:eq:wasserstein_distance}).
\begin{align}
    \mathcal{W}_1(\mathbb{Q}_1, \mathbb{Q}_2) = \inf_{\pi \in \Pi(\mathbb{Q}_1, \mathbb{Q}_2)} \int_{\mathcal{Z} \times \mathcal{Z}} \|\xi_1 - \xi_2 \| \pi(d\xi_1, d\xi_2)
    \label{appendixA:eq:wasserstein_distance}
\end{align}
\label{appendixA:def:Wasserstein}
\end{definition}

\noindent with $\Pi(\mathbb{Q}_1, \mathbb{Q}_2)$ the set of all joint probability distributions of $\xi_1 \in \mathcal{Z}$ and $\xi_2 \in \mathcal{Z}$ with marginals $\mathbb{Q}_1$ and $\mathbb{Q}_2$. From the point of view of optimal transport, the Wasserstein distance is the optimal transport discrepancy associated with the Euclidean transportation cost $\| \cdot \|$, see Section \ref{ch5:sec:DRO}.

\begin{definition}[Wasserstein ball]
Let $\mathbb{P} \in \mathcal{P}(\mathcal{Z})$ be a reference distribution. The Wasserstein ball centered on $\mathbb{P}$ with radius $\rho > 0$ is defined by equation (\ref{appendixA:eq:wasserstein_ball}).
\begin{align}
    \mathcal{B}_1(\mathbb{P}, \rho) = \left\{ \mathbb{Q} \in \mathcal{P} \middle| \mathcal{W}_p(\mathbb{P}, \mathbb{Q}) \leq \rho \right\}
    \label{appendixA:eq:wasserstein_ball}
\end{align}
\label{appendixA:def:wasserstein_ball}
\end{definition}

\begin{definition}[Discrete empirical distribution]
Let assume we draw $N \in \mathbb{N}$ samples from the reference distribution $\mathbb{P}$, denoted $\hat \xi_1, ..., \hat \xi_N$. We define the discrete empirical distribution $\mathbb{P}^N$ by equation (\ref{appendixA:eq:empirical_distribution}).
\begin{align}
    \mathbb{\hat P}^N = \frac{1}{N} \sum_{i=1}^N \delta_{\hat \xi_i}
    \label{appendixA:eq:empirical_distribution}
\end{align}
with $\delta_{\hat \xi_i}$ is the Dirac distribution centered at $\hat \xi_i$.
\label{appendixA:def:empirical_distribution}
\end{definition}

\section{Optimal control problem}
\label{appendixA:sec:optimal_control_problem}

\noindent Let $n, m \in \mathbb{N}$. Let $\mathcal{X} \subseteq \mathbb{R}^n $ and $\mathcal{U} \subseteq \mathbb{R}^m$ be the feasible set of states and control inputs, respectively. We introduce the loss function $\ell: \mathcal{X} \times \mathcal{U} \times \mathcal{Z} \rightarrow \mathbb{R}$. We assume the random vector $\xi$ has bounded support $\xi \in [\bar \xi, \underbar{$\xi$}]$. Let $t > 0$, $x(t) \in \mathcal{X}$, and $u(t) \in \mathcal{U}$. For any random vector $\xi$, we define the cost function in equation (\ref{appendixA:eq:integrand}).

\begin{align}
    L_{\xi}(x(t), u(t)) = \sup_{\mathbb{Q}\in \mathcal{B}_1(\mathbb{P}^N, \rho)} \mathbb{E}_\mathbb{Q}[\ell(x(t), u(t), \xi)]
    \label{appendixA:eq:integrand}
\end{align}

\noindent We suppose integrability for all valid trajectories and probability distributions over the entire time horizon, i.e $\forall x(t) \in \mathbb{R}^n$, $\forall \mathbb{Q} \in \mathcal{B}_1(\mathbb{P}^N, \rho)$, equation (\ref{appendixA:eq:integrability}) is valid.

\begin{align}
    \mathbb{E}_\mathbb{Q} \bigg[\int_0^{t_f}|\ell(x(t), u(t), \xi)| dt \bigg] < \infty
    \label{appendixA:eq:integrability}
\end{align}

\noindent Let $t_f > 0$ and $f: \mathcal{X} \times \mathcal{U} \rightarrow \mathcal{X}$ the control-state relationship. We define the optimal control problem by equations (\ref{appendixA:eq:integral_cost_function})-(\ref{appendixA:eq:control-state_equation}).

\begin{align}
    &\min_{u \in \mathcal{U}} \int_0^{t_f} L_{\xi}(x(t), u(t)) dt \label{appendixA:eq:integral_cost_function}\\
    &\text{s.t } \quad \frac{d x(t)}{dt} = f(x(t), u(t)) \label{appendixA:eq:control-state_equation}
\end{align}

\section{Tractable reformulation and two-point boundary value problem}

\noindent The strong duality result for Wasserstein distributionally robust optimization is described in Theorem \ref{appendixA:thm:strong_duality}

\begin{theorem}[Strong duality \cite{mohajerin2018data}]
Let the following assumptions be verified.
\begin{itemize}
    \item The transportation cost function, here $||\cdot||$ for the $1$-Wasserstein distance, be lower semi-continuous;
    \item For any $t > 0$, $x(t) \in \mathcal{X}$ and $u(t) \in \mathcal{U}$, the loss function $\ell: \xi \longmapsto \ell(x(t), u(t), \xi)$ is upper semicontinuous and $\mathbb{\hat P}^N$-integrable in $\xi$.
\end{itemize}
Then, equality (\ref{appendixA:eq:strong_duality}) holds.
\begin{align}
    L_{\xi}(x(t), u(t)) = \min_{\lambda \geq 0} \bigg[\lambda \rho + \frac{1}{N}\sum_{i=1}^N \sup_{\xi \in \mathcal{Z}} \big\{\ell(x(t), u(t), \xi) - \lambda ||\xi-\hat \xi_i||\big\}\bigg]
    \label{appendixA:eq:strong_duality}
\end{align}
\label{appendixA:thm:strong_duality}
\end{theorem}

\noindent As $\xi \in [\bar \xi, \underbar{$\xi$}]$, the inner supremum is well-defined. Let $x(t) \in \mathcal{X}$, $u(t) \in \mathcal{U}$ and $\lambda \geq 0$. For $i \in \llbracket 1, N \rrbracket$, we define $g: \mathcal{X}, \mathcal{U}, \mathbb{R}^+, \mathcal{Z}\rightarrow \mathbb{R}$ by equation ($\ref{appendixA:eq:inner_supremum}$).
\begin{align}
    g(x(t), u(t), \lambda, \hat{\xi}_i) = \sup_{\xi \in \mathcal{Z}} \big\{\ell(x(t), u(t), \xi) - \lambda \|\xi-\hat \xi_i\|\big\}
    \label{appendixA:eq:inner_supremum}
\end{align}

\noindent We can rewrite the cost function of the optimal control problem (\ref{appendixA:eq:integral_cost_function}) by equation (\ref{appendixA:eq:cost_function_duality}).

\begin{align}
    &\min_{u \in \mathcal{U}} \int_0^{t_f} \min_{\lambda \geq 0} \bigg( \lambda \rho + \frac{1}{N}\sum_{i=1}^N g(x(t), u(t), \lambda, \hat{\xi}_i) \bigg) dt \label{appendixA:eq:cost_function_duality}\\
    &\text{s.t } \quad \frac{d x(t)}{dt} = f(x(t), u(t)) \nonumber
\end{align}

\noindent From Fubini's theorem, we obtain equation (\ref{eq:reformulated_problem}).
\begin{align}
    &\min_{u \in \mathcal{U}, \lambda \geq 0} \int_0^{t_f} \bigg( \lambda \rho + \frac{1}{N}\sum_{i=1}^N g(x(t), u(t) \lambda, \hat{\xi}_i) \bigg) dt \label{eq:reformulated_problem}\\
    &\text{s.t } \quad \frac{d x(t)}{dt} = f(x(t), u(t)) \nonumber
\end{align}

\noindent We apply Pontryagin's Maximum Principle to the optimal control problem (\ref{eq:reformulated_problem}), as presented in Chapter \ref{chap4}. The Hamiltonian of the system is given by equation (\ref{appendixA:eq:hamiltonian}).

\begin{align}
    H(x(t), u(t), y(t), \lambda) &= \lambda \rho + \frac{1}{N}\sum_{i=1}^N g(x(t), u(t), \lambda, \hat{\xi}_i) + y^T(t) \cdot f(x(t), u(t))
    \label{appendixA:eq:hamiltonian}
\end{align}

\noindent with $y(t) \in \mathbb{R}^n$ the costates associated to $x(t)$. The Euler-Lagrange equations give the relationship defined in equation (\ref{appendixA:eq:euler-lagrange_equations}).

\begin{align}
    \frac{dy(t)}{dt} = -\frac{\partial H(x(t), u(t), y(t), \lambda)}{\partial x(t)}
    \label{appendixA:eq:euler-lagrange_equations}
\end{align}

\begin{remark*}
For non-smooth Hamiltonians, equality (\ref{appendixA:eq:euler-lagrange_equations}) becomes an inclusion, and the right-hand side corresponds to Clarke's generalized gradient of the Hamiltonian \cite{clarke1975generalized}. We consider the case of equality only in this appendix.
\end{remark*}

\noindent We do not consider state constraints at the final time, so the transversality conditions give equation (\ref{appendixA:eq:transversality_conditions}).

\begin{align}
    y(t_f)=0
    \label{appendixA:eq:transversality_conditions}
\end{align}

\noindent The optimal command $u^*(t)$ is obtained by equation (\ref{appendixA:eq:optimal_command_u_star}).
\begin{align}
    u^*(t) = \argmin_{u \in \mathcal{U}} H(x(t), u(t), y(t), \lambda)
    \label{appendixA:eq:optimal_command_u_star}
\end{align}

\noindent which verifies condition (\ref{appendixA:eq:argmin}).

\begin{align}
    \frac{\partial H(x(t), u^*(t), y(t), \lambda)}{\partial u(t)} = 0
    \label{appendixA:eq:argmin}
\end{align}

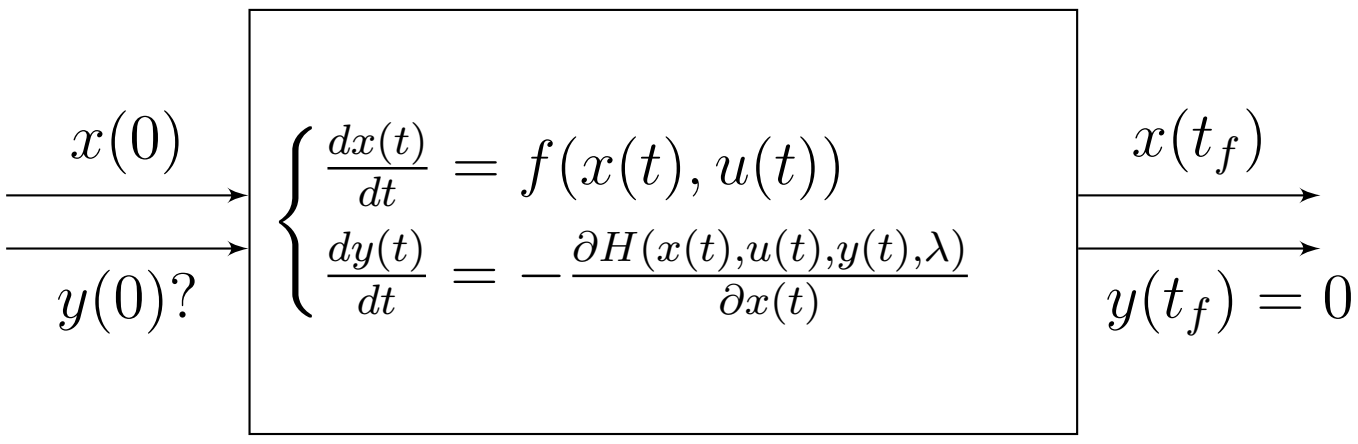
\begin{figure}[ht]
    \centering
    \begin{tikzpicture}[node distance=2.5cm,auto,>=latex']
        \node [int,align=center] (a) {
        $\begin{cases}
        \frac{dx(t)}{dt} = f(x(t), u(t)) \vspace{.1cm}\\
        \frac{dy(t)}{dt} = -\frac{\partial H(x(t), u(t), y(t), \lambda)}{\partial x(t)}
        \end{cases}$
        };    
        \draw[<-] ([yshift=5pt]a.west)  -- node[above]{$x(0)$} ++(-4em,0em);
        \draw[<-] ([yshift=-5pt]a.west) -- node[below]{$y(0)?$} ++(-4em,0em);
        \draw[->] ([yshift=5pt]a.east)  -- node[above]{$x(t_f)$} ++(4em,0em);
        \draw[->] ([yshift=-5pt]a.east) -- node[below]{\quad $y(t_f)=0$} ++(4em,0em);
    \end{tikzpicture}
    \caption{Two-point boundary value problem with unknown initial conditions for the costates $y(t)$}
    \label{appendixA:fig:TPBVP}
\end{figure}

\noindent We formulate a two-point boundary value problem with unknown initial conditions for the costates $y(0)$, illustrated in Figure \ref{appendixA:fig:TPBVP}. The classical approach to solving the two-point boundary value problem is to use the shooting method \cite{morrison1962multiple}. Alternatively, we can apply the procedure described in Chapter \ref{chap4}, Figure \ref{ch4:alg:seq}. We obtain an estimation of the unknown initial conditions for the costates by solving the optimal control problem with a direct method and solving the following optimization problem (\ref{appendixA:eq:optim}).

\begin{align}
    y^*(0) = \argmin_{y(0)} \|y(t_f)\|
    \label{appendixA:eq:optim}
\end{align}

\section{Construction of the ambiguity set based on Sinkhorn distance}
\label{appendixA:sec:sinkhorn_distance}

\noindent Alternatively to the Wasserstein distance, the ambiguity set can be constructed based on Sinkhorn distance \cite{wang2025sinkhorn, kuhn2025distributionally, cescon2025data}, which is an entropy-regularized distance.

\begin{definition}[Sinkhorn distance \cite{wang2025sinkhorn}]
    Let $\mathbb{Q}_1, \mathbb{Q}_2 \in \mathcal{P}(\mathcal{Z})$ be two probability distributions and $\mu, \nu \in \mathcal{M}(\mathcal{Z})$ be two reference probability measures over $\mathcal{Z}$ such that $\mathbb{Q}_1 \ll \mu$ and $\mathbb{Q}_2 \ll \nu$. Let $c: \mathcal{Z} \times \mathcal{Z} \rightarrow \mathbb{R}$ be any transport cost function and $\epsilon\geq 0$ be a regularization parameter. The Sinkhorn distance between $\mathbb{Q}_1$ and $\mathbb{Q}_2$ is defined by equation (\ref{appendixA:eq:sinkhorn_distance}).
    \begin{align}
        \mathcal{W}^{\epsilon}_c(\mathbb{Q}_1, \mathbb{Q}_2) = \inf_{\pi \in \Pi(\mathbb{Q}_1, \mathbb{Q}_2)} \big\{ \mathbb{E}_{(x,y) \sim \pi} [c(x, y)] + \epsilon KL(\pi \| \mu \otimes \nu) \big\}
        \label{appendixA:eq:sinkhorn_distance}
    \end{align}
    with $\Pi(\mathbb{Q}_1, \mathbb{Q}_2)$ defined as in Definition \ref{appendixA:def:Wasserstein} . The term $KL(\pi \| \mu \otimes \nu)$ is the Kullback-Leibler divergence of $\pi$ with respect to the product measure $\mu \otimes \nu$ defined in equation (\ref{appendixA:eq:kullback-leibler_divergence}).
    \begin{align}
        KL(\pi \| \mu \otimes \nu) = \mathbb{E}_{(x,y) \sim \pi} \bigg[ \log \bigg( \frac{d\pi(x,y)}{d\mu(x)d\nu(y)} \bigg) \bigg]
        \label{appendixA:eq:kullback-leibler_divergence}
    \end{align}
    where $\frac{d\pi(x,y)}{d\mu(x)d\nu(y)}$ stands for the density ratio of $\pi$ with respect to the product measure $\mu \otimes \nu$ evaluated at $(x,y)$.
    \label{appendixA:def:sinkhorn_distance}
\end{definition}

\noindent We consider the equivalent setting defined in Section \ref{appendixA:sec:preliminaries_wasserstein} for Wasserstein distance to define the ambiguity set by the Sinkhorn ball. We consider the worst-case risk on this ambiguity set, equivalently as in equation (\ref{appendixA:eq:strong_duality}). We choose $\mu = \mathbb{P}^N$ for the first reference measure. For a given reference measure $\nu$ and under assumptions detailed in \cite{wang2025sinkhorn}, the strong duality result from equation (\ref{appendixA:eq:sinkhorn_strong_duality}) holds.
\begin{align}
    L_{\xi}(x(t), u(t)) = \min_{\lambda \geq 0} \bigg[ \lambda\rho + \lambda \epsilon\mathbb{E}_{\xi' \sim \mathbb{P}^N} \bigg[ \log \Big(\mathbb{E}_{\xi\sim \nu} \Big[ e^{(\ell(x(t), u(t), \xi)-\lambda c(\xi',\xi))/(\lambda \epsilon)} \Big] \Big) \bigg] \bigg]
    \label{appendixA:eq:sinkhorn_strong_duality}
\end{align}

\noindent A further perspective of research will investigate the optimal control problem (\ref{appendixA:eq:integral_cost_function})-(\ref{appendixA:eq:control-state_equation}) with Sinkhorn distributionally robust optimization using the relationship (\ref{appendixA:eq:sinkhorn_strong_duality}).

\chapter{Physics-informed neural networks for two-point boundary value problems}
\label{appendixB}

\noindent This appendix supplements Chapter \ref{chap7} by developing a physics-informed neural network approach to solve optimal control problems reformulated as two-point boundary value problems thanks to Pontryagin's Maximum Principle. 

\section{Two-point boundary value problems with unknown initial conditions for the costates}

\noindent Two-point boundary value problem appears when applying Pontryagin's Maximum Principle \cite{bryson1975applied}, whi\-ch defines first-order necessary conditions for solving optimal control problems. The two-point boun\-dary value problem is a system of ordinary differential equations made of state and costate equations with unknown initial conditions for the costates. We denote by $n,m \in \mathbb{N}$ the dimensions of state and control vectors $z(t) \in \mathbb{R}^n$ and $u(t) \in \mathbb{R}^m$ respectively. We define $\mathbf{z} = z(t)_{t \in [t_0, T]}$ and $\mathbf{u} = u(t)_{t \in [t_0, T]}$ with $t_0, T \in \mathbb{R}^*_+$ the initial and final time, respectively. Let $F: \mathbb{R}^n \times \mathbb{R}^m \longmapsto \mathbb{R}^n$ be the control-state function and $J: \mathbb{R}^m \longmapsto \mathbb{R}$ be the criteria, defined by a sum of an integral cost function with integrand $\ell: \mathbb{R}^n \times \mathbb{R}^m \longmapsto \mathbb{R}$ and a boundary condition on the state $\Psi : \mathbb{R}^n \longmapsto \mathbb{R}$. Let $\chi: \mathbb{R}^n \longmapsto \mathbb{R}$ be the constraint on the final value of the state $z(T)$ at time horizon $T$. We formulate the optimal control problem in equations (\ref{appendixB:eq:obj_function}) - (\ref{appendixB:eq:boundary_conditions_2}).

\begin{align}
    &J(\mathbf{u}) = \int^{T}_{t_0} \ell(z(t),u(t)) dt + \Psi(z(T)) \label{appendixB:eq:obj_function}\\
    \text{s.t.} \quad &\frac{dz(t)}{dt} = F(z(t), u(t)) \label{appendixB:eq:control-state_equation}\\
    &z(t_0) = z_0, z_0 \in \mathbb{R}^n \label{appendixB:eq:boundary_conditions_1}\\
    &\chi(z(T)) = 0, t \in[t_0, T] \label{appendixB:eq:boundary_conditions_2}
\end{align}

\noindent Let $t \in [0, T]$. The Hamiltonian of the system $H: \mathbb{R}^n \times \mathbb{R}^m \times \mathbb{R}^n \longmapsto \mathbb{R}$ can be written as in equation (\ref{appendixB:eq:hamiltonian}).

\begin{align}
    H(z(t), u(t), \lambda(t)) = \ell(z(t), u(t)) + \lambda^T(t) F(z(t), u(t))
    \label{appendixB:eq:hamiltonian}
\end{align}

\noindent Variants of the optimal control problem (\ref{appendixB:eq:obj_function} - \ref{appendixB:eq:boundary_conditions_2}) with equality and/or inequality constraints on the state and/or the control are considered by integrating the constraints with Lagrangian multipliers in the Hamiltonian \cite{bryson1975applied}. The Euler-Lagrange equations (\ref{appendixB:eq:costates_equation}) determines the ODE equations for the costates $\lambda(t)$

\begin{align}
    \frac{d\lambda(t)}{dt} = - \frac{\partial H(z(t), u(t), \lambda(t))}{\partial z(t)}
    \label{appendixB:eq:costates_equation}
\end{align}

\noindent The transversality conditions are given by the following equation (\ref{appendixB:eq:transversality_conditions}) with $\nu \in \mathbb{R}$ the Lagrangian multiplier associated to the state constraint at time horizon $T$.

\begin{align}
    \lambda(T) = \frac{\partial}{\partial z(T)} \Big( \Psi(z(T)) + \nu^T \chi(z(T)) \Big) 
    \label{appendixB:eq:transversality_conditions}
\end{align}

\noindent The optimal command $u(t)$ is obtained by equation (\ref{appendixB:eq:optimal_command})

\begin{align}
    u^*(t) = \argmin_{u(t) \in \mathbb{R}^m}(H(z(t), u(t), \lambda(t))) \Longleftrightarrow \frac{\partial H(z(t), u^*(t), \lambda(t))}{\partial u(t)} = 0
    \label{appendixB:eq:optimal_command}
\end{align}

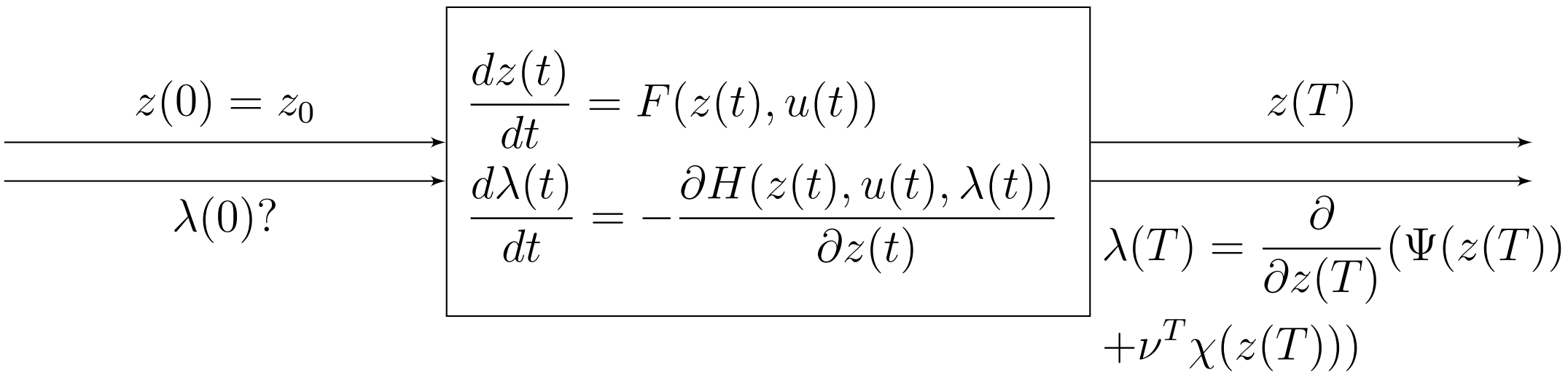
\begin{figure}
    \centering
    \begin{tikzpicture}[node distance=2.5cm,auto,>=latex']
    \node [int,align=center] (a) {
    $\begin{nocases}
    \frac{dz(t)}{dt} = F(z(t), u(t))\\
    \frac{d\lambda(t)}{dt} = -\frac{\partial H(z(t), u(t), \lambda(t))}{\partial z(t)}
    \end{nocases}$
    };    
    \draw[<-] ([yshift=5pt]a.west)  -- node[above]{$z(0) = z_0$} ++(-10em,0em);
    \draw[<-] ([yshift=-5pt]a.west) -- node[below]{$\lambda(0)?$} ++(-10em,0em);
    \draw[->] ([yshift=5pt]a.east)  -- node[above]{$z(T)$} ++(10em,0em);
    \draw[->] ([yshift=-5pt]a.east) -- node[below]{\quad
    $\begin{nocases}
    \lambda(T)=\frac{\partial}{\partial z(T)} (\Psi(z(T)) \\
    + \nu^T \chi(z(T)))
    \end{nocases}$} ++(10em,0em);
    \end{tikzpicture}
    \caption{Two-point boundary value problem (TPBVP) with unknown
    initial costates}
    \label{appendixB:fig:TPBVP}
\end{figure}

\noindent Additional geometric considerations have to be considered to determine the optimal command for optimal control problems with constraints \cite{bryson1975applied}. The equations (\ref{appendixB:eq:costates_equation}) and (\ref{appendixB:eq:control-state_equation}) together with boundary conditions (\ref{appendixB:eq:boundary_conditions_1}) - (\ref{appendixB:eq:boundary_conditions_2}) and transversality conditions (\ref{appendixB:eq:transversality_conditions}) constitute the two-point boundary value problem illustrated in Figure \ref{appendixB:fig:TPBVP}.

\begin{align}
    \lambda^*(0) = \argmin_{\lambda(0) \in \mathbb{R}^n} \bigg \Vert \lambda(T) - \frac{\partial}{\partial z(T)} \Big(\Psi(z(T)) + \nu^T \chi(z(T)) \Big) \bigg \Vert
    \label{appendixB:eq:optimization_problem_levenberg_marquardt}
\end{align}

\noindent The optimal command is determined by solving the optimization problem (\ref{appendixB:eq:optimization_problem_levenberg_marquardt}), which determines the initial costates of the TPBVP. Standard methods to solve this optimization problem are shooting methods \cite{morrison1962multiple}. The shooting method is often cumbersome due to the instability of the costates dynamics. Even if the system is stable, the costates dynamics are highly sensitive to their initial conditions. Therefore, we estimate those initial conditions by solving the optimal control problem using a direct method and applying the procedure described in Figure \ref{ch4:alg:seq}. Let $t \geq 0$, we define

\begin{center}
    \begin{minipage}{.25\linewidth}
      \begin{equation*}
        y(t) =
        \begin{pmatrix}
            z(t)\\
            \lambda(t)
        \end{pmatrix},
      \end{equation*}
    \end{minipage}
    \begin{minipage}{.35\linewidth}
      \begin{equation*}
        \Phi(y(t)) =
        \begin{pmatrix}
            F(z(t), u(t))\\
            -\frac{\partial H(z(t), u(t), \lambda(t))}{\partial z(t)}
        \end{pmatrix},
      \end{equation*}
    \end{minipage}
    \begin{minipage}{.15\linewidth}
      \begin{equation*}
        y_0 =
        \begin{pmatrix}
            z_0\\
            \lambda(0)
        \end{pmatrix},
      \end{equation*}
    \end{minipage}
    \begin{minipage}{.15\linewidth}
      \begin{equation*}
        y_f =
        \begin{pmatrix}
            z(T)\\
            \lambda(T)
        \end{pmatrix}
      \end{equation*}
    \end{minipage}
\end{center}

\noindent In our problem, the initial costates $\lambda(0)$ are unknown. We determine an estimation $\tilde \lambda(0)$ of those costates by discretizing the optimal control problem (\ref{appendixB:eq:obj_function}) - (\ref{appendixB:eq:boundary_conditions_2}) to obtain a nonlinear optimization problem which is solved using standard nonlinear programming techniques \cite{kuhn1951nonlinear, betts2010practical}. We obtain an estimation of the final state $\tilde z(T)$. Then, we reverse the ODE system starting from the final time $T$, and we solve the IVP problem described by equation (\ref{appendixB:eq:ivp_initial_costate_estimation}).

\begin{center}
    \begin{minipage}{.5\linewidth}
    \begin{equation*}
    \tilde y_f =
    \begin{pmatrix}
        \tilde z(T)\\
        \frac{\partial}{\partial z(T)} \Big(\Psi(\tilde z(T)) + \nu^T \chi(\tilde z(T)) \Big)
    \end{pmatrix},
    \end{equation*}
    \end{minipage}
    \begin{minipage}{.5\linewidth}
    \begin{equation}
    \begin{cases}
        \frac{dy(t)}{dt} = -\Phi(y(t))\\
        y(T) = \tilde y_f\\
        t \in [T, t_0]
    \end{cases}
    \label{appendixB:eq:ivp_initial_costate_estimation}
    \end{equation}
    \end{minipage}
\end{center}

\section{Physics-informed neural network for TPBVP}
\label{appendixB:sec:PINN}

\noindent We define a PINN to solve IVP (\ref{appendixB:eq:ivp_initial_costate_estimation}), as developed in Chapter \ref{chap7}, Section \ref{ch7:sec:initial_value_problems}. Let $N(t; \theta): \mathbb{R}^+ \times \Theta \longmapsto \mathbb{R}^n$ be a fully-connected neural network parametrized by $\theta \in \Theta$, with $\Theta$ the set of possible weights of the neural network, and $f(t;\theta)$ defined in equation (\ref{appendixB:eq:ivp_nn_reverse_estimate}).

\begin{align}
    \forall t \in [T, t_0] \quad f(t; \theta) = \tilde y_f + (1 - e^{-(t-T)})N(t; \theta)
    \label{appendixB:eq:ivp_nn_reverse_estimate}
\end{align}

\noindent The loss function writes as in equation (\ref{appendixB:eq:loss_function_reverse_ivp})

\begin{align}
    \forall t \in [T, t_0] \quad \mathcal{L}(t; \theta) = \bigg\| \frac{\partial f(t, \theta)}{\partial t} + \Phi(f(t; \theta)) \bigg\|
    \label{appendixB:eq:loss_function_reverse_ivp}
\end{align}

\noindent As developed in Chapter \ref{chap7}, we solve the optimization problem (\ref{appendixB:eq:optimization_problem}) with the estimate of the batch loss (\ref{appendixB:eq:batch_loss}) by sampling uniformly a set $\mathbb{T}$ of time points on the time span $[t_0, T]$.

\begin{align}
    \argmin_{\theta \in \Theta} \mathcal{J}(\theta) = \int_{t_0}^T\mathcal{L}(t; \theta) dt
    \label{appendixB:eq:optimization_problem}
\end{align}

\begin{align}
    \hat{\mathcal{J}}(\mathbb{T}; \theta) = \frac{1}{| \mathbb{T}|} \sum_{t \in \mathbb{T}} \mathcal{L}(t; \theta)
    \label{appendixB:eq:batch_loss}
\end{align}

\noindent The initial costate estimation is then given by $\tilde \lambda(t_0)$. Therefore, we solve the optimal control problem by optimizing the costates on the IVP problem (\ref{appendixB:eq:final_ivp}).

\begin{center}
    \begin{minipage}{.5\linewidth}
        \begin{equation*}
        \tilde y_0 =
        \begin{pmatrix}
            z_0\\
            \tilde \lambda(0)
        \end{pmatrix},
        \end{equation*}
    \end{minipage}
    \begin{minipage}{.5\linewidth}
        \begin{equation}
        \begin{cases}
            \frac{dy(t)}{dt} = \Phi(y(t))\\
            y(0) = \tilde y_0\\
            t \in [t_0, T]
        \end{cases}
        \label{appendixB:eq:final_ivp}
        \end{equation}
    \end{minipage}
\end{center}

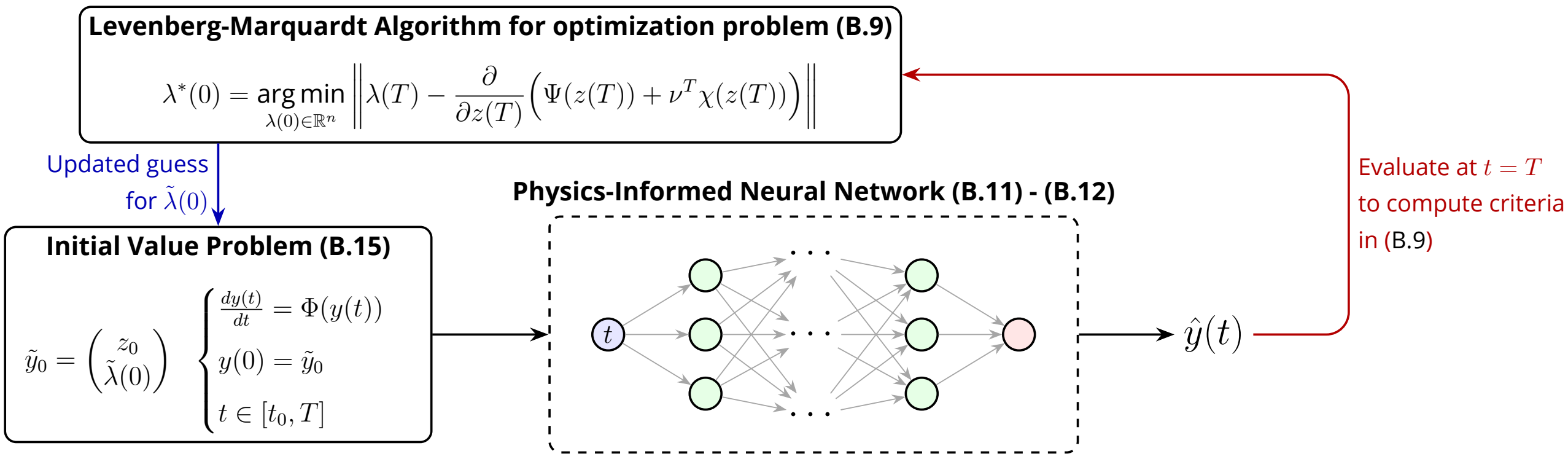
\begin{figure}
    \centering
    \resizebox{\textwidth}{!}{%
    \begin{tikzpicture}[
    >=Stealth,
    scale=0.8, transform shape,
    block/.style={rectangle, draw, rounded corners, thick, minimum height=1.5cm, align=center, fill=white},
    bbox/.style={rectangle, draw, dashed, rounded corners, thick, fill=none},
    neuron/.style={circle, draw, thick, minimum size=0.5cm, inner sep=0pt},
    arrow/.style={->, thick},
    dotnode/.style={circle, minimum size=0.5cm, inner sep=0pt, draw=none, fill=none, font=\Large}
    ]
    
    \node[block] (ivp) {
        \textbf{Initial Value Problem (\ref{appendixB:eq:final_ivp})} \\[2ex]
        $\begin{array}{cl}
            \displaystyle \tilde y_0 = \begin{pmatrix} z_0 \\ \tilde \lambda(0) \end{pmatrix} &
            \displaystyle \begin{cases} \frac{dy(t)}{dt} = \Phi(y(t)) \\[1ex] y(0) = \tilde y_0 \\[1ex] t \in [t_0, T] \end{cases}
        \end{array}$
    };
    
    \node[neuron, fill=blue!10, right=2.5cm of ivp] (i1) {$t$};
    
    \node[neuron, fill=green!10, right=1cm of i1] (h12) {};
    \node[neuron, fill=green!10, above=0.4cm of h12] (h11) {};
    \node[neuron, fill=green!10, below=0.4cm of h12] (h13) {};
    
    \node[dotnode, right=1cm of h12] (d2) {$\cdots$};
    \node[dotnode, above=0.4cm of d2] (d1) {$\cdots$};
    \node[dotnode, below=0.4cm of d2] (d3) {$\cdots$};
    
    \node[neuron, fill=green!10, right=1cm of d2] (h22) {};
    \node[neuron, fill=green!10, above=0.4cm of h22] (h21) {};
    \node[neuron, fill=green!10, below=0.4cm of h22] (h23) {};
    
    \node[neuron, fill=red!10, right=1cm of h22] (o1) {};
    
    \foreach \dest in {1,2,3} { \draw[->, gray!70] (i1) -- (h1\dest); }
    
    \foreach \source in {1,2,3} {
        \foreach \dest in {1,2,3} {
            \draw[->, gray!70] (h1\source) -- (d\dest);
        }
    }
    
    \foreach \source in {1,2,3} {
        \foreach \dest in {1,2,3} {
            \draw[->, gray!70] (d\source) -- (h2\dest);
        }
    }

    \foreach \source in {1,2,3} { \draw[->, gray!70] (h2\source) -- (o1); }

    \node[bbox, fit=(i1) (h11) (h13) (h21) (h23) (o1), inner sep=15pt, label={[font=\bfseries]above:Physics-Informed Neural Network (\ref{appendixB:eq:ivp_nn_reverse_estimate}) - (\ref{appendixB:eq:loss_function_reverse_ivp})}] (nn) {};
    
    \node[right=1.5cm of nn, font=\Large] (out) {$\hat y(t)$};
    
    \path (ivp.east) -- (nn.west) coordinate[midway] (mid);
    \node[block, above=3cm of mid] (lm) {
        \textbf{Levenberg-Marquardt Algorithm for optimization problem (\ref{appendixB:eq:optimization_problem_levenberg_marquardt})} \\[1.5ex]
        $\displaystyle \lambda^*(0) = \argmin_{\lambda(0) \in \mathbb{R}^n} \bigg \Vert \lambda(T) - \frac{\partial}{\partial z(T)} \Big(\Psi(z(T)) + \nu^T \chi(z(T)) \Big) \bigg \Vert$
    };
    
    \draw[arrow] (ivp) -- (nn);
    \draw[arrow] (nn) -- (out);
    
    \draw[arrow, blue!70!black] (lm.south -| ivp.north) -- 
        node[left, align=right, font=\small] {Updated guess\\[0.5ex]for $\tilde{\lambda}(0)$} (ivp.north);
    
    \draw[arrow, red!70!black, rounded corners=8pt] (out.east) -- ++(1.5,0) |- 
        node[pos=0.25, right, align=left, font=\small] {Evaluate at $t=T$\\[0.5ex]to compute criteria\\[0.5ex] in (\ref{appendixB:eq:optimization_problem_levenberg_marquardt})} (lm.east);
    
    \end{tikzpicture}
    }
    \caption{Diagram for solving optimal control problem described in Figure \ref{appendixB:fig:TPBVP}}
    \label{appendixB:fig:TPBVP_PINN}
\end{figure}

\noindent As described in Figure \ref{ch4:alg:seq} from Chapter \ref{chap4}, we use the Levenberg-Marquardt algorithm to solve the optimization problem (\ref{appendixB:eq:optimization_problem_levenberg_marquardt}), starting from the estimation $\tilde \lambda(0)$. An illustration of the procedure is given in Figure \ref{appendixB:fig:TPBVP_PINN}. The dynamics of the initial value problem (\ref{appendixB:eq:final_ivp}) are encoded in the loss function (\ref{appendixB:eq:loss_function_reverse_ivp}). We train the neural network on sampled time points $\mathbb{T}$ and obtain an estimate $\hat y(t)$. We compute the estimate $\tilde \lambda(T)$ in the criteria of the optimization problem (\ref{appendixB:eq:optimization_problem_levenberg_marquardt}) to update the Levenberg-Marquardt algorithm \cite{gavin2019levenberg}.


\begingroup
\raggedright
\bibliographystyle{unsrt}
{
\bibliography{references}}
\endgroup

\end{document}